\documentclass[11pt,letterpaper]{article}
\usepackage[T1]{fontenc}
\usepackage[utf8]{inputenc}
\usepackage{amsmath,amssymb,amsthm,mathtools,fancyhdr}
\usepackage{microtype,booktabs,array,longtable,enumitem}
\usepackage{needspace,mparhack}
\usepackage[svgnames]{xcolor}
\usepackage{tikz,float}
\usepackage[letterpaper,margin=1.05in,headheight=14pt,headsep=14pt,marginparwidth=19mm,marginparsep=3mm]{geometry}
\usepackage[hyphens]{url}

\definecolor{paperlink}{RGB}{0,0,114}
\usepackage[colorlinks=true,linktoc=all,linkcolor=paperlink,citecolor=paperlink,urlcolor=paperlink,unicode]{hyperref}
\hypersetup{pdftitle={Every K\_\{t+1\}-minor-free graph is 30t-colourable},
 pdfauthor={Sang-il Oum, Luke Postle and David R. Wood},
 pdfsubject={Colouring and list colouring graphs with no complete minor}}
\newcommand{\doi}[1]{\href{https://doi.org/#1}{\textcolor{Navy}{\textup{doi:}\,\nolinkurl{#1}}}}
\newcommand{\defn}[1]{\textcolor{Maroon}{\emph{#1}}}
\newtheorem{theorem}{Theorem}[section]
\newtheorem{lemma}[theorem]{Lemma}
\newtheorem{proposition}[theorem]{Proposition}
\newtheorem{corollary}[theorem]{Corollary}
\theoremstyle{remark}

\newtheorem*{remark*}{Remark}
\usepackage{usedby}
\UsedByEnvs{theorem,lemma,proposition,corollary,remark}
\AddToHook{env/theorem/begin}{\needspace{3\baselineskip}}
\AddToHook{env/lemma/begin}{\needspace{3\baselineskip}}
\AddToHook{env/proposition/begin}{\needspace{3\baselineskip}}
\AddToHook{env/corollary/begin}{\needspace{3\baselineskip}}
\newcommand{\had}{\operatorname{had}}
\setlist{itemsep=1pt,parsep=0pt,topsep=4pt}
\newcommand{\defmath}[1]{\textcolor{Maroon}{#1}}
\renewcommand{\leq}{\leqslant}
\renewcommand{\le}{\leqslant}
\renewcommand{\geq}{\geqslant}
\renewcommand{\ge}{\geqslant}

\makeatletter
\renewcommand{\paragraph}{\@startsection{paragraph}{4}{\z@}%
  {1.6ex plus 0.4ex minus 0.2ex}{-0.6em}{\normalfont\emph}}
\makeatother

\begin{document}
\thispagestyle{plain}
\begin{center}
{\Large\bfseries\boldmath Every $K_{t+1}$-minor-free graph is $30t$-colourable\par}
\bigskip
 \begin{minipage}[t]{0.31\textwidth}\centering
 {\normalsize Sang-il Oum}\par\vspace{3pt}
 {\small Discrete Mathematics Group\par
 Institute for Basic Science\par Daejeon, South Korea\par
 \texttt{sangil@ibs.re.kr}}
 \end{minipage}\hfill
 \begin{minipage}[t]{0.35\textwidth}\centering
 {\normalsize Luke Postle}\par\vspace{3pt}
 {\small Department of Combinatorics\par and Optimization\par
 University of Waterloo\par Waterloo, Canada\par
 \texttt{lpostle@uwaterloo.ca}}
 \end{minipage}\hfill
 \begin{minipage}[t]{0.31\textwidth}\centering
 {\normalsize David R. Wood}\par\vspace{3pt}
 {\small School of Mathematics\par Monash University\par
 Melbourne, Australia\par
 \texttt{david.wood@monash.edu}}
 \end{minipage}
\end{center}
\renewcommand{\thefootnote}{\fnsymbol{footnote}}
\footnotetext[0]{Oum is supported by the Institute for Basic Science (IBS-R029-C1).
Postle is partially supported by the Natural Sciences and Engineering
Research Council of Canada under Discovery Grant No. 2026-04610.
Wood is supported by the Australian Research Council and by the Natural
Sciences and Engineering Research Council of Canada.}
\renewcommand{\thefootnote}{\arabic{footnote}}
\begin{abstract}
Norin and Steiner recently proved the Linear Hadwiger Conjecture, which states that every $K_{t+1}$-minor-free graph is $ct$-colourable for some constant $c$. Norin and Steiner estimated that $c$ can be about $10^{100}$. Shortly afterwards, OpenAI proved the Linear List Hadwiger Theorem, which states that every $K_{t+1}$-minor-free graph is $ct$-choosable for some unspecified constant $c$. This paper proves that every $K_{t+1}$-minor-free graph is $30t$-colourable and $34t$-choosable. Both theorems (together with all results on which they depend) have been formally verified in Lean.
\end{abstract}
\begin{center}
\begin{minipage}{0.91\linewidth}
\end{minipage}
\end{center}

\bigskip
\begin{center}
\begin{minipage}{0.84\textwidth}
\small
\medskip\noindent\textbf{Statement of AI use.}
This project started with the goal of understanding the OpenAI proof of
the Linear List Hadwiger Conjecture and proving the theorem with an
explicit constant. Claude Opus first reproduced the proof with the
explicit constant $2{,}455{,}813$. The authors, Claude Opus, Gemini Neon, and GPT Astra then identified improvements through several iterations. AI tools assisted
with the proofs, numerical checks, development of the Lean formalisation
and preparation of this manuscript, which the authors thoroughly revised. 
\end{minipage}
\end{center}
\clearpage
\tableofcontents
\clearpage
\section{Introduction}\label{sec:introduction}

Hadwiger's Conjecture~\cite{ref18} has been a central question in combinatorics.
The conjecture asserts that $\chi(G)\leq\had(G)$ for every graph $G$.
For a nonnegative integer $k$, a \defn{$k$-colouring} of a graph assigns one of $k$ colours to each vertex so that adjacent vertices receive different colours.
The \defn{chromatic number} $\defmath{\chi(G)}$ is the least such $k$.
A graph $H$ is a \defn{minor} of a graph $G$ if a graph isomorphic to $H$ can be obtained from a subgraph of $G$ by contracting edges.
The \defn{Hadwiger number} $\defmath{\had(G)}$ is the largest $t$ for which the complete graph $K_t$ is a minor of~$G$.
Thus Hadwiger's Conjecture connects graph colouring with the complete minors of a graph.
Equivalently, the conjecture asserts that every $K_{t+1}$-minor-free graph is $t$-colourable, for every integer $t\geq1$.
See the surveys by Seymour~\cite{refSeymourSurvey} and Norin~\cite{refNorinSurvey}.

Hadwiger's Conjecture is immediate when $t\leq2$.
Hadwiger~\cite{ref18} and Dirac~\cite{refDirac1952} proved the case
$t=3$. Wagner's structure theorem~\cite{refWagner1937} implies that the
case $t=4$ is equivalent to the Four Colour
Theorem for planar graphs~\cite{refAppelHaken,refAppelHakenKoch,refFourColour}.
Robertson, Seymour and Thomas~\cite{refHadwigerK6} reduced the case
$t=5$ to the Four Colour Theorem. Table~\ref{tab:ordinary-history} summarises upper bounds for Hadwiger's Conjecture.

\begin{table}[htbp]
\centering
\small
\caption{Upper bounds on $\chi(G)$ when $\had(G)=t$. }
\label{tab:ordinary-history}
\begin{tabular}{@{}p{0.14\textwidth}p{0.33\textwidth}p{0.45\textwidth}@{}}
\toprule
Date & Bound on $\chi(G)$ & Reference \\
\midrule
1964 & $2^{t-1}$ & Wagner~\cite{refWagner1964} \\
1968 & $O(t\log t)$ & Mader~\cite{ref30} \\
1982/84 & $O(t\sqrt{\log t})$ & Kostochka~\cite{ref25,ref26}, Thomason~\cite{ref48} \\
2001 & $(2\alpha+o(1))t\sqrt{\log t}$ & Thomason~\cite{refThomason2001} \\
2019 & $O(t(\log t)^\beta)$ & Norin, Postle and Song~\cite{ref37} \\
2021 & $O(t\log\log t)$ & Delcourt and Postle~\cite{ref9} \\
Sep 2026 & $O(t\sqrt{\log\log t})$ & Liu and Luo~\cite{refLiuLuoV1}, Lin~\cite{refLinColouring} \\
Sep 2026 & $O(t\log\log\log t)$ & Liu and Luo~\cite{ref28} \\
Oct 2026 & $O(t)$ & Norin and Steiner~\cite{ref38} \\
this paper & $30t$ & Theorem~\ref{thm:ordinary-main} \\
\bottomrule
\end{tabular}
\end{table}

The bounds from 1968 to 2001 follow from degeneracy.
For an integer $d\geq0$, a graph is \defn{$d$-degenerate} if every
subgraph with at least one vertex has a vertex of degree at most $d$.
Repeatedly delete a vertex of degree at most $d$, then colour the
vertices in reverse order. At each step at most $d$ neighbours are already coloured.
Thus $d+1$ colours suffice.
Mader~\cite{ref29} used this extremal approach to show that $K_{t+1}$-minor-free graphs have average
degree $O(t\log t)$~\cite{ref30}. Kostochka~\cite{ref25,ref26} and
Thomason~\cite{ref48} independently improved this bound to
$O(t\sqrt{\log t})$.
Thomason~\cite{refThomason2001} later determined the asymptotically sharp
average degree bound of $(2\alpha+o(1))t\sqrt{\log t}$, where $\alpha=0.3190863\ldots$.
The corresponding colouring bound is
$\chi(G)\leq(2\alpha+o(1))t\sqrt{\log t}$.

Random graphs show why this approach stops short of a linear bound. Bollob\'as, Catlin and
Erd\H{o}s~\cite{refBCE1980} showed that asymptotically almost surely, the uniform random
graph $G(n,1/2)$ has Hadwiger number $(1+o(1))n/\sqrt{\log_2 n}$ and minimum degree $(1+o(1))n/2$, so some
$K_{t+1}$-minor-free graphs have degeneracy $\Omega(t\sqrt{\log t})$.
This is the \defn{degeneracy barrier}. Thomason~\cite{refThomason2001}
showed that suitable random graphs attain the constant~$\alpha$, and
Myers~\cite{refMyers2002} studied the structure of extremal graphs.
On the other hand, Bollob\'as~\cite{refBollobas1988} showed that asymptotically almost surely, $G(n,1/2)$ has chromatic number $(1+o(1))n/(2\log_2 n)$, which is asymptotically smaller than the Hadwiger number of $G(n,1/2)$.
Indeed, Bollob\'as, Catlin and Erd\H{o}s~\cite{refBCE1980} proved that almost every graph satisfies Hadwiger's Conjecture.
Independent sets give further evidence for a linear bound.
The Duchet--Meyniel theorem~\cite{refDuchetMeyniel} says every $K_{t+1}$-minor-free $n$-vertex graph $G$ has an independent set of size at least $n/(2t)$; see \cite{refBaloghKostochkaIndependence,refFoxIndependence} for subsequent improvements to the constant.
More generally,
Reed and Seymour~\cite{ref43} proved that
$\chi_f(G)\leq2\had(G)$ for every graph $G$.
Here $\defmath{\chi_f(G)}$ is the \defn{fractional chromatic number},
the minimum total weight obtained by assigning nonnegative weights
to independent sets so that the weights of the sets containing each
vertex sum to at least~$1$. In the same paper, Reed and Seymour asked whether
there is an absolute constant $c$ such that $\chi(G)\leq c\had(G)$
for every graph $G$, now called the \defn{Linear Hadwiger Conjecture}.

Norin, Postle and Song~\cite{ref37} overcame the degeneracy barrier by
proving $O(t(\log t)^\beta)$-colourability for every fixed
$\beta>\frac14$.
The approach of Norin, Postle and Song finds small highly connected subgraphs in a graph of
large chromatic number and joins many such subgraphs to obtain a
clique minor. Their density-increment theorem supplies a small dense
subgraph unless a minor reaches a prescribed larger density.
The bound of Norin and Postle~\cite{ref36} for unbalanced bipartite
$K_{t+1}$-minor-free graphs later helped Delcourt and
Postle~\cite{ref9} find small dense subgraphs.

Delcourt and Postle~\cite{ref9} then reduced the Linear Hadwiger Conjecture to graphs on a small number of vertices. In particular, they showed that a $O(t)$ colouring bound for $K_{t+1}$-minor-free graphs with $O(t(\log t)^4)$ vertices implies a $O(t)$ colouring bound for all $K_{t+1}$-minor-free graphs.
Repeatedly removing independent sets of size at least $|V(G)|/(2t)$, until at most $t$
vertices remain, gives $O(t(1+\log(|V(G)|/t)))$ colours when $|V(G)|\geq t$.
For graphs with at most $O(t(\log t)^4)$ vertices, this is $O(t\log\log t)$.
A quantitative form of the reduction therefore gives the
$O(t\log\log t)$ bound of Delcourt and Postle.
Lin~\cite{ref27} later reduced the number of vertices required by the reduction to
$O(t(\log t)^2)$.

The remaining difficulty was to colour graphs whose number of vertices is more than
linear in $t$ but at most $t(\log t)^{O(1)}$.
Liu and Luo~\cite{refLiuLuoV1} and, independently,
Lin~\cite{refLinColouring} improved the colouring of these graphs and
obtained a $O(t\sqrt{\log\log t})$ bound for arbitrary $K_{t+1}$-minor-free graphs. Liu and Luo~\cite{ref28} then improved the bound to
$O(t\log\log\log t)$.

Norin and Steiner~\cite{ref38} subsequently proved the Linear Hadwiger
Conjecture. For fixed $0<\varepsilon<\frac12$ and sufficiently large $t$,
they first prove a $O(t)$ colouring bound for $K_{t+1}$-minor-free graphs with at most $t(\log t)^{1/2-\varepsilon}$ vertices.
The proof uses fractional colouring, a quantitative form of the
Pippenger--Frankl--R\"odl theorem and linear programming.
They bootstrap the small-graph bound to graphs with $t(\log t)^5$ vertices
and then apply the reduction of Delcourt and Postle.

\begin{samepage}
Norin and Steiner~\cite[Section~4]{ref38} discuss the constant in their proof as follows\footnote{Wood~\cite{ref56} introduced several optimisations to the argument of Norin and Steiner~\cite{ref38}, and obtained the explicit constant $1{,}118{,}430$. Wood's manuscript~\cite{ref56} is incorporated into the present paper.}:
\begin{quote}
``It is natural to wonder what value of $C$ can be guaranteed by the
presented proof approach $[\ldots]$. We made no effort to optimize this
value. A rough estimate $[\ldots]$ indicates one may take $C$ to be about
$10^{100}$. There is a lot of room for improvement, and we see no clear
barriers to reducing the value of $C$ below $10^{10}$. Proving Theorem~2 [the Linear Hadwiger Theorem]
with, say, $C=100$ would likely require substantial new ideas.''
\end{quote}
\end{samepage}

A construction by OpenAI~\cite{ref39} disproved Hadwiger's Conjecture by constructing graphs with arbitrarily large Hadwiger number that satisfy
\[
 \chi(G)\geq\frac{75}{52}\had(G)-\frac{25}{26}.
\]
Ryan~\cite{refRyan} modified the parameter choices in OpenAI's construction to obtain a stronger lower bound. For every $\varepsilon>0$, Ryan's construction gives graphs $G$ with arbitrarily large Hadwiger number such that
\[
 \chi(G)\geq\left(\frac{3}{2}-\varepsilon\right)\had(G).
\]
Both the OpenAI graphs and Ryan's graphs have independence number~$2$.
The coefficient $\frac32$ is best possible within this class. Indeed, B\"ohme, Kostochka and Thomason~\cite[Lemma~2.3]{refBohmeKostochkaThomason} proved that every graph $G$ of independence number~$2$ satisfies
\[
 \had(G)\geq\frac{4\chi(G)-|V(G)|}{3} \geq\frac23\,\chi(G).
\]
The last inequality follows from $|V(G)|\leq2\chi(G)$, since every colour class has at most two vertices.

Determining the best constant in the Linear Hadwiger Theorem is a natural replacement for the original conjecture. We prove the following explicit bound.

\begin{theorem}\label{thm:ordinary-main}
Every graph $G$ satisfies $\chi(G)\leq 30\,\had(G)$.
\end{theorem}

Let $\defmath{c_\chi}$ be the infimum of the real numbers $c$ such that
$\chi(G)\leq c\had(G)$ for every graph~$G$.
The counterexamples of Ryan~\cite{refRyan}, together with Theorem~\ref{thm:ordinary-main}, give
\[\frac32\leq c_\chi\leq30.\]
The equality $c_\chi=\frac32$ seems plausible, since $\frac32$ is the optimal coefficient for graphs of independence number~$2$.
In this direction,
Steiner~\cite{refSteinerHypergraphs} conjectured that
every graph $G$, and more generally every hypergraph, satisfies
$\chi(G)\leq\lceil\frac32\had(G)\rceil$.

\subsection{List Colouring}

Much of the proof of Theorem~\ref{thm:ordinary-main} works in the setting of list colourings, which we now introduce. A \defn{list assignment} $\mathcal L$ for a graph $G$ assigns a set $\mathcal L(v)$
of colours to each vertex $v$. An \defn{$\mathcal L$-colouring} is a proper
colouring $f$ with $f(v)\in\mathcal L(v)$ for every vertex $v$. For a real number
$k\geq0$, a graph $G$ is \defn{$k$-choosable} if $G$ has an $\mathcal L$-colouring for every list
assignment $\mathcal L$ with $|\mathcal L(v)|\geq k$ for every vertex $v$.
Since list sizes are integers, this means that each list has at
least $\lceil k\rceil$ colours.
The \defn{list chromatic number}
$\defmath{\chi_\ell(G)}$ is the least integer $k$ such that $G$ is $k$-choosable.
Taking all lists equal shows that $\chi(G)\leq\chi_\ell(G)$.
List colouring was introduced independently by Vizing~\cite{ref51}
and Erd\H{o}s, Rubin and Taylor~\cite{ref12}.

The list analogue of Hadwiger's Conjecture, which would assert that
$\chi_\ell(G)\leq\had(G)$, fails even for planar graphs, which are $K_5$-minor-free. Indeed, Voigt~\cite{ref52} constructed a planar graph that is not $4$-choosable,
thereby confirming a conjecture of Erd\H{o}s, Rubin and Taylor and
answering a question of Borowiecki~\cite{ref6}. Smaller examples were
found by Gutner~\cite{ref17} and Mirzakhani~\cite{ref34}, and Voigt and
Wirth~\cite{ref53} obtained a $3$-colourable planar graph that is not
$4$-choosable. For larger excluded minors, Bar\'at, Joret and
Wood~\cite{ref3} constructed, for every integer $s\geq1$, a $K_{3s+2}$-minor-free graph that is not $4s$-choosable.
Steiner~\cite{ref46} subsequently proved that, for every $\varepsilon>0$
and all sufficiently large $t$, some $K_{t+1}$-minor-free graph has list
chromatic number at least $(2-\varepsilon)t$.
Fischer and Steiner~\cite{ref13} and Gu, Jiang, Wood and
Zhu~\cite{ref15} proved related lower bounds.

These lower bounds are linear in $t$, so they do not rule out a linear
upper bound on the list chromatic number. Indeed,
Kawarabayashi and Mohar~\cite[Conjecture~1.3]{ref24}
conjectured%
\footnote{Kawarabayashi and Mohar~\cite{ref24} wrote that they `believe'
that every $K_t$-minor-free graph is $\frac32t$-choosable.
Steiner's lower bound~\cite{ref46} disproves that assertion.
The coefficient $\frac32$ may still be correct for colouring.} that every $K_{t+1}$-minor-free graph is $ct$-choosable for some
absolute constant $c$. We call this the \defn{Linear List Hadwiger
Conjecture}. In support of this conjecture, for every integer $t\in\{0,1,2,3,4\}$, every graph $G$ with $\had(G)=t$ is
$(t+1)$-choosable. The cases $t\leq3$ follow from degeneracy.
The case $t=4$ follows from Thomassen's $5$-choosability theorem for
planar graphs~\cite{ref50} and its extension to $K_5$-minor-free graphs by \v{S}krekovski~\cite{ref45}.
Further proofs and strengthenings of the case $t=4$ were given by
He, Miao and Shen~\cite{ref20}, Wood and Linusson~\cite{ref57}, and
Abe, Kim and Ozeki~\cite{ref1}.

The general upper bounds are summarised in Table~\ref{tab:list-history}. Greedy colouring from lists shows that every $d$-degenerate graph is $(d+1)$-choosable. Thus the average-degree bounds of Mader,
Kostochka and Thomason give the same list-colouring bounds as their
colouring bounds.
Norin and Postle~\cite{ref36} improved the bound to
$O(t(\log t)^\beta)$ for every fixed $\beta>\frac14$.
Postle~\cite{ref42} subsequently proved
$O(t(\log\log t)^6)$-choosability.
In the first preprint~\cite[Section~6]{ref8}, Delcourt and Postle outlined an
$O(t(\log\log t)^2)$ bound, and Gu and Xu~\cite{ref16} proved a
$O(t\log\log t)$ bound.

\begin{table}[htbp]
\centering
\small
\caption{Upper bounds on $\chi_\ell(G)$ when $\had(G)=t$.}
\label{tab:list-history}
\begin{tabular}{@{}p{0.14\textwidth}p{0.33\textwidth}p{0.45\textwidth}@{}}
\toprule
Date & Bound on $\chi_\ell(G)$ & Reference \\
\midrule
1968 & $O(t\log t)$ & Mader~\cite{ref30} \\
1982/84 & $O(t\sqrt{\log t})$ & Kostochka~\cite{ref25,ref26}, Thomason~\cite{ref48} \\
2001 & $(2\alpha+o(1))t\sqrt{\log t}$ & Thomason~\cite{refThomason2001} \\
2020 & $O(t(\log t)^\beta)$ & Norin and Postle~\cite{ref36} \\
2020 & $O(t(\log\log t)^6)$ & Postle~\cite{ref42} \\
2021 & $O(t(\log\log t)^2)$ & Delcourt and Postle~\cite[outline]{ref8} \\
Oct 2026 & $O(t\log\log t)$ & Gu and Xu~\cite{ref16} \\
Oct 2026 & $O(t)$ & OpenAI~\cite{ref40}, Gu and Xu~\cite{refGuXuLinear} \\
this paper & $34t$ & Theorem~\ref{thm:list-main} \\
\bottomrule
\end{tabular}
\end{table}

In a second paper, OpenAI~\cite{ref40} proved that there is a constant~$c$ such that
$\chi_\ell(G)\leq c\had(G)$ for every graph $G$, now called the
Linear List Hadwiger Theorem. Gu and Xu~\cite{refGuXuLinear} then gave a
shorter proof by establishing a linear list-colouring bound for $K_{t+1}$-minor-free graphs with at most $t(\log t)^5$ vertices.
Neither paper states an explicit numerical value for the constant.
We prove the following list-colouring bound.

\begin{theorem}\label{thm:list-main}
Every graph $G$ satisfies $\chi_\ell(G)\leq34\,\had(G)$.
\end{theorem}

Let $\defmath{c_\ell}$ be the infimum of the real numbers $c$ such that
$\chi_\ell(G)\leq c\had(G)$ for every graph~$G$.
Steiner's lower bound~\cite{ref46} and Theorem~\ref{thm:list-main} give
\[2\leq c_\ell\leq34.\]
Steiner~\cite{ref46} asked whether every $K_t$-minor-free graph is
$2t$-choosable.

\paragraph{Organisation of the paper.}
Sections~\ref{sec:preliminaries}--\ref{sec:proof-strategy} introduce the notation, review previous proofs and outline our common proof strategy.
Section~\ref{sec:simple} illustrates the strategy with a short proof that every $K_t$-minor-free graph is $221(t-1)$-choosable.
Sections~\ref{sec:joins}--\ref{sec:fixed-lists} provide the joining, colouring and path tools, and develop the framework of non-extendable sets that produces highly connected regions.
Section~\ref{sec:marked-packing} packs disjoint regions and bounds the edges within and around the vertices used in the packing, which we call the history.
Section~\ref{sec:affine-routing} routes paths between regions.
Section~\ref{sec:local-estimate} relates list sizes to density, and Section~\ref{sec:list-histories} gives the ambient small-set colouring bound and shows how to colour a history.
Section~\ref{sec:mixed} proves the lemma for lists of two lengths.
Section~\ref{sec:four} combines packing and routing in the construction with four occurrences per label.
Sections~\ref{sec:list34} and~\ref{sec:colouring-theorem} complete the construction for list colouring and ordinary colouring, respectively.
Appendix~\ref{sec:verification} documents the numerical checks, and Appendix~\ref{sec:lean} describes the Lean formalisation.

The margin references beside a result indicate where it is used.
Those beside a proof indicate which results it uses.

\section{Preliminaries}\label{sec:preliminaries}

This section collects the notation, definitions, and known graph-theoretic and probabilistic results used in the proofs.

\subsection{Notation and definitions}\label{subsec:pre-notation}

All graphs are finite and simple.
All colour sets are finite.
All logarithms are natural unless a base is displayed.
For a positive integer $n$, put $\defmath{[n]}:=\{1,\ldots,n\}$.

For a graph $G$, let $\defmath{v(G)}:=|V(G)|$ and $\defmath{e(G)}:=|E(G)|$.
The \defn{density} of $G$ is $\defmath{d(G)}:=e(G)/v(G)$ when $v(G)>0$.
Set $\defmath{d(G)}:=0$ otherwise.
For $v(G)>0$, the density equals half the average degree.
An \defn{independent set} in $G$ is a set of pairwise nonadjacent vertices.
The \defn{independence number} $\defmath{\alpha(G)}$ is the maximum size of an independent set in $G$.
A \defn{clique} in $G$ is a set of pairwise adjacent vertices.
The \defn{clique number} $\defmath{\omega(G)}$ is the maximum size of a clique in $G$.
For a real number $r\geq0$, a graph $G$ is \defn{$r$-colourable} if $\chi(G)\leq r$.
From this section onward, $\defmath{h}$ usually denotes the order of the excluded clique.
Thus $t=h-1$ in the notation of Section~\ref{sec:introduction}, and $\had(G)<h$ means that $G$ is $K_h$-minor-free.

For $X\subseteq V(G)$, write $\defmath{G[X]}$ for the subgraph of $G$ induced by $X$, and put $\defmath{G-X}:=G[V(G)\setminus X]$.
Unless specified otherwise, a subgraph given by its vertex set is induced.
For a vertex $v$, write $\defmath{N_G(v)}$ for the set of neighbours of $v$.
The \defn{closed neighbourhood} of $v$ is $\defmath{N_G[v]}:=N_G(v)\cup\{v\}$, and the \defn{degree} of $v$ is $\defmath{d_G(v)}:=|N_G(v)|$.
Write $\defmath{\delta(G)}$ for the minimum degree of $G$.
For a vertex set $X\subseteq V(G)$, let $\defmath{N_G(X)}$ be the set of vertices outside~$X$ that have a neighbour in $X$.
For a vertex $u$ and a vertex set $Y$, put $\defmath{d_G(u,Y)}:=|N_G(u)\cap Y|$.
For disjoint vertex sets $A,B$, let $\defmath{e_G(A,B)}$ be the number of edges with one end in $A$ and the other in $B$.

For an integer $k\geq0$, a graph $G$ is \defn{$k$-connected} if $v(G)>k$ and $G$ remains connected after deleting any set of fewer than $k$ vertices.
The \defn{connectivity} $\defmath{\kappa(G)}$ is the largest integer $k$ such that $G$ is $k$-connected.
Set $\defmath{\kappa(G)}:=0$ if no such integer exists.
A \defn{separation} of $G$ is a pair $(U_1,U_2)$ of vertex sets with $U_1\cup U_2=V(G)$ such that no edge joins $U_1\setminus U_2$ to $U_2\setminus U_1$.
The \defn{order} of this separation is $|U_1\cap U_2|$, and the set $U_1\cap U_2$ is the \defn{separator}.
A separation is \defn{non-trivial} if both $U_1\setminus U_2$ and $U_2\setminus U_1$ are nonempty.
For a graph $G$ with a specified root set $X\subseteq V(G)$, a \defn{rooted separation} of $(G,X)$ is a separation $(U_1,U_2)$ of $G$ with $X\subseteq U_1$.

A \defn{model} of a graph $H$ in $G$ is a family $(B_x:x\in V(H))$ of pairwise disjoint nonempty vertex sets of $G$, called \defn{branch sets}.
Each $G[B_x]$ must be connected.
Some edge of $G$ must join $B_x$ to $B_y$ whenever $xy\in E(H)$.
We also call this an \defn{$H$-model}.
An $H$-model is \defn{rooted} at an assignment $(r_x:x\in V(H))$ of distinct vertices of $G$ if $r_x\in B_x$ for every~$x$.
A graph $G$ has an $H$ minor if and only if $G$ has an $H$-model.

For a real number $d\geq0$, a graph is \defn{$d$-degenerate} if every subgraph with at least one vertex has a vertex of degree at most $d$.
Equivalently, the vertices can be ordered so that each vertex has at most $d$ neighbours later in the order.
Colouring greedily in the reverse of such an order is called colouring in \defn{reverse degeneracy order}.

A \defn{fractional colouring} of $G$ assigns a nonnegative weight $y_I$ to each independent set $I$ of~$G$ so that $\sum_{I\ni v}y_I\geq1$ for every vertex $v$.
The \defn{fractional chromatic number} $\defmath{\chi_f(G)}$ is the least total weight $\sum_Iy_I$ of a fractional colouring of $G$.
By linear programming duality,
\begin{equation}\label{pre:fractionaldual}
 \chi_f(G)=\max\left\{\sum_{v\in V(G)}w(v):w\geq0,\quad
       \sum_{v\in I}w(v)\leq1\text{ for every independent set }I\right\}.
\end{equation}
For $r>0$, this has an equivalent probabilistic formulation.
We have $\chi_f(G)\leq r$ if and only if there is a distribution on the independent sets of $G$ under which each vertex is included with probability at least $1/r$.
To obtain this distribution, divide the weights of a fractional colouring of total weight at most $r$ by $r$.
Put the missing probability mass on the empty set.
Conversely, multiplying the probabilities of such a distribution by $r$ gives a fractional colouring of total weight $r$.
Passing to an induced subgraph does not increase $\chi_f$.
Adding a vertex increases $\chi_f$ by at most $1$.

A \defn{path} is a sequence of distinct vertices in which consecutive vertices are adjacent.
The \defn{length} of a path is the number of edges in the path.
In particular, a one-vertex path has length $0$.
A \defn{linkage} is a set of pairwise vertex-disjoint paths.
For vertex sets $A,B$, an \defn{$A$--$B$ path} meets $A$ exactly in the first vertex and meets $B$ exactly in the last vertex.
In particular, each vertex of $A\cap B$ forms a one-vertex $A$--$B$ path.
For an integer $\ell\geq0$, a graph $G$ is \defn{$\ell$-linked} if $G$ has at least $2\ell$ vertices and every choice of $2\ell$ distinct vertices $s_1,\ldots,s_\ell,t_1,\ldots,t_\ell$ admits pairwise vertex-disjoint paths $P_1,\ldots,P_\ell$ with $P_i$ joining $s_i$ to $t_i$ for every $i$.

Let $G$ be a graph, let $X\subseteq V(G)$, and let $\{S_1,\ldots,S_r\}$ be a partition of $X$ into nonempty subsets, called \defn{groups}.
A \defn{realisation} of this partition in $G$ is a family of pairwise disjoint vertex sets $T_1,\ldots,T_r\subseteq V(G)$ with $S_i\subseteq T_i$ and $G[T_i]$ connected for every $i\in[r]$.
The sets $T_i$ are called \defn{realising sets}.
The partition is \defn{realised} if such a family exists.
For an integer $m\geq1$, a graph $G$ with at least $m$ vertices is \defn{$m$-knitted} if every partition of every $m$-element subset of $V(G)$ is realised in~$G$.

We repeatedly use three elementary list-colouring properties.
For every subgraph $H$ of $G$, we have $\chi_\ell(H)\leq\chi_\ell(G)$.
For every $Z\subseteq V(G)$, colouring $G[Z]$ first and deleting the used colours from lists at its neighbours gives $\chi_\ell(G-Z)\geq\chi_\ell(G)-|Z|$.
Here a greedy colouring of $G[Z]$ suffices.
Finally, if $G$ is $q$-degenerate for a real number $q\geq0$, then reverse greedy colouring gives $\chi_\ell(G)\leq q+1$.

Let $d$ be a prime power, and let $\mathbb F_d$ be the field with $d$ elements.
The \defn{projective plane of order $d$} has the one-dimensional subspaces of $\mathbb F_d^3$ as \defn{points} and the two-dimensional subspaces as \defn{lines}.
A point lies on a line when the point is contained in the line.
There are $d^2+d+1$ points and $d^2+d+1$ lines.
Every line contains exactly $d+1$ points, and every point lies on exactly $d+1$ lines.
Any two distinct points lie on a unique common line.
Any two distinct lines meet in a unique point.
See Hughes and Piper~\cite{refHP} or Dembowski~\cite{ref10} for these properties.

\subsection{Colouring and linkage}\label{subsec:pre-colouring-linkage}

This subsection records the colouring and linkage results that we use, starting with the following
 fractional relaxation of the linear Hadwiger conjecture by  Reed and Seymour.

\begin{theorem}[Reed and Seymour~{\cite[(1.3)]{ref43}}]\label{pre:fractional}
Every graph $G$ satisfies $\chi_f(G)\leq2\had(G)$.
\end{theorem}

We use the next theorem to find a highly connected subgraph
that retains almost all of the chromatic number.

\begin{theorem}[Nguyen~{\cite[Theorem~1.1]{ref35}}]\label{pre:nguyen}
For every integer $k\geq1$, every graph $G$ with $\chi(G)\geq\frac{49}{16}k$ has a $(k+1)$-connected subgraph $J$ with $\chi(J)\geq\chi(G)-2k+2$.
\end{theorem}

The linkage results (Theorems~\ref{pre:tw-massed} and~\ref{pre:kky}, and Corollary~\ref{pre:tw-refined}) give density and degree conditions under which a graph is $\ell$-linked; Section~\ref{sec:marked-packing} uses them to weave districts. Section~\ref{sec:joins} derives knittedness bounds from Theorem~\ref{pre:lry}.

For $Y\subseteq V(G)$, let $\defmath{\rho_G(Y)}$ count the edges of $G$
with at least one end in~$Y$.
Thomas and Wollan~\cite{ref47} introduced the following notion.
For a real number $\lambda>0$, a pair $(G,X)$ of a graph~$G$ and a subset $X$ of $V(G)$ is \defn{$\lambda$-massed} if:
\begin{enumerate}[label=(M\arabic*)]
\item $\rho_G(V(G)\setminus X)>\lambda|V(G)\setminus X|$, and
\item every non-trivial separation $(U_1,U_2)$ of $G$ with $X\subseteq U_1$ and $|U_1\cap U_2|\leq|X|-1$ satisfies $\rho_G(U_2\setminus U_1)\leq\lambda|U_2\setminus U_1|$.
\end{enumerate}

\begin{theorem}[Thomas and Wollan~{\cite[Theorem~1.1]{ref47}}]\label{pre:tw-massed}
Let $j\geq1$ be an integer, let $G$ be a graph, and let
$X\subseteq V(G)$ satisfy $|X|\leq2j$.
If $(G,X)$ is $5j$-massed, then for every integer $\ell\geq0$ with $2\ell\leq|X|$
and every choice of distinct vertices
$s_1,\ldots,s_\ell,t_1,\ldots,t_\ell$ in $X$, there are pairwise
vertex-disjoint $s_i$--$t_i$ paths whose internal vertices lie outside $X$.
\end{theorem}
The following consequence retains the edge bound needed for small dense regions.

\begin{corollary}\label{pre:tw-refined}
Let $j\geq1$ be an integer and let $G$ be a $2j$-connected graph
on $n$ vertices. If
\[
 e(G)>5j(n-2j)+\binom{2j}{2},
\]
then $G$ is $j$-linked.
\end{corollary}
\begin{proof}
Choose any $2j$ distinct prescribed ends, and let $X$ be their set.
Then
\[
 \rho_G(V(G)\setminus X)=e(G)-e(G[X])
 \geq e(G)-\binom{2j}{2}>5j(n-2j).
\]
Consider a separation $(A,B)$ with $X\subseteq A$ and
$|A\cap B|<2j$. Connectivity excludes a non-trivial separation
of this order. The alternative $A\subseteq B$ is impossible,
since $A\subseteq B$ would give $|A\cap B|=|A|\geq|X|=2j$.
Thus $B\subseteq A$ and $B\setminus A=\varnothing$.
The second hypothesis of Theorem~\ref{pre:tw-massed} therefore holds.
Apply that theorem to the prescribed $j$ pairs. Since the ends and
their pairing were arbitrary, $G$ is $j$-linked.
\end{proof}

\begin{theorem}[Kawarabayashi, Kostochka and Yu~{\cite[Theorem~1.1]{ref23}}]\label{pre:kky}
Let $\ell\geq2$ and $n\geq4\ell-1$ be integers. Every graph on $n$ vertices with minimum degree at least $\lceil\frac{n-3}{2}\rceil+\ell$ is $\ell$-linked.
\end{theorem}

\subsection{Density and connectivity}\label{subsec:pre-density}

The following explicit bound of Wood~\cite{refWoodExtremal} refines the results of Kostochka~\cite{ref25,ref26} and
Thomason~\cite{ref48}.
\begin{theorem}[Wood~{\cite{refWoodExtremal}}]\label{pre:kostochka}
Let $s\geq2$ be an integer. Every graph $G$ with $d(G)\geq\frac{9}{2}s\sqrt{\log s}$ has a $K_s$ minor. Consequently, every $K_s$-minor-free graph has list chromatic number at most $9s\sqrt{\log s}+1$.
\end{theorem}
The colouring consequence follows by applying the density bound to every
subgraph with at least one vertex, which therefore has a vertex of degree less than
$9s\sqrt{\log s}$, and then colouring greedily in reverse degeneracy order.

We use the following form of Mader's connectivity theorem~\cite[Satz~1]{refMader1972}.

\begin{lemma}[Mader~{\cite[Satz~1]{refMader1972}}]\label{dist:mader}
Let $k\geq1$ be an integer and let $\mu\geq2k$ be real.
Every graph $G$ of density at least $\mu$ has a
$(k+1)$-connected induced subgraph $H$ such that
\[
 \delta(H)>\mu\qquad\text{and}\qquad e(H)>\mu(v(H)-k).
\]
\end{lemma}
\begin{proof}
Put $\defmath{\gamma}:=d(G)\geq\mu$.
The minimum-subgraph construction in the proof of Diestel~\cite[Theorem~1.4.3]{refDiestel} produces a $(k+1)$-connected subgraph $H$ with $\delta(H)>\gamma$ and $e(H)>\gamma(v(H)-k)$.
Replacing $H$ by $G[V(H)]$ preserves these properties.
\end{proof}

Mader~\cite{ref30} also showed that a dense graph has a minor with few
vertices and large minimum degree. This is
Exercise~21 in Chapter~7 of Diestel~\cite{refDiestel}, and the case of
average degree $2k$ of a lemma of Reed and
Wood~\cite[Lemma~2.2]{refReedWoodSparseMinor}, who include a proof.

\begin{lemma}[Mader~{\cite{ref30}}]\label{lem:finite-neighbourhood}
Let $G$ be a graph and let $k$ be a positive integer.
If $d(G)\geq k$, then $G$ has a
minor $J$ with
\[
 k<v(J)\leq2k,\qquad \delta(J)\geq k.
\]
\end{lemma}

\begin{theorem}[Norin and Postle~{\cite[Theorem~3.2]{ref36}}]\label{pre:np}
Let $\defmath{C_{\mathrm{NP}}}:=6400$ and let $h\geq3$ be an integer. Every bipartite graph $G$ with bipartition $(A,B)$ and $\had(G)<h$ satisfies
\[
 e(G)\leq C_{\mathrm{NP}}h\sqrt{\log h}\sqrt{|A||B|}
       +(h-2)(|A|+|B|).
\]
\end{theorem}
\begin{remark*}
The statement of~\cite[Theorem~3.2]{ref36} leaves the constant unspecified.
The proof yields $C_{\mathrm{NP}}=6400$ when Theorem~\ref{pre:kostochka} supplies the explicit density bound.\footnote{In~\cite{ref36}, the internal parameters $s$ and $\ell$ give an exponential bound $\exp(-s\ell/(18h))$, which for $K_h$-minor-free graphs is at most $\exp(-\frac{C_{\mathrm{NP}}}{1296}\log h)$ rather than $\exp(-\frac{C_{\mathrm{NP}}}{72}\log h)$.
Since $6400/1296>3$, the required $h^{-3}$ bound still holds. Also, when $|A|\geq|B|>0$, Theorem~\ref{pre:kostochka} supplies a vertex of $A$ of degree less than $9h\sqrt{\log h}\leq\frac{C_{\mathrm{NP}}}{4}\sqrt{|A|/|B|}\,h\sqrt{\log h}$.}
\end{remark*}

\subsection{Probabilistic inequalities}\label{subsec:pre-probability}
\begin{lemma}[Markov's inequality~{\cite[Appendix~A]{AS2000}}]\label{pre:markov}
If $X$ is a nonnegative random variable and $a>0$, then
\[
 \mathbb P(X\geq a)\leq\frac{\mathbb E X}{a}.
\]
In particular, for a real random variable $Y$, $t\in\mathbb R$ and $\lambda>0$,
\[
 \mathbb P(Y\geq t)\leq e^{-\lambda t}\mathbb E e^{\lambda Y}.
\]
\end{lemma}

\paragraph{Concentration.}
A trial may occasionally have a large effect on a random quantity
but usually have very little effect. The following special case of
Freedman's inequality~\cite{refFreedman1975} in the form given by Tropp~\cite[Theorem~1.1]{refTroppFreedman} takes
account of both the largest change and the mean square change.
We include the short proof.

\begin{lemma}\label{pre:concentration}
Expose $n$ trials one at a time. Let $X_i$ be determined by the first
$i$ trials, and write $\mathbb E_{i-1}$ for expectation conditional on
the first $i-1$ trials. Suppose that for some constants $B>0$ and
$v_1,\ldots,v_n\geq0$, almost surely
\[
 \mathbb E_{i-1}X_i=0,\qquad |X_i|\leq B,\qquad
 \mathbb E_{i-1}(X_i^2)\leq v_i
 \qquad (1\leq i\leq n).
\]
Put $V=\sum_i v_i$. For every $t>0$,
\[
 \mathbb P\Bigl(\sum_i X_i\geq t\Bigr)
 \leq\exp\left(-\frac{t^2}{2(V+Bt/3)}\right).
\]
\end{lemma}
\begin{proof}
If $V=0$, every $X_i$ vanishes almost surely. Otherwise fix
$0<\lambda<3/B$. Since $k!\geq2\cdot3^{k-2}$ for $k\geq2$,
the exponential series gives, for $|x|\leq B$,
\[
 e^{\lambda x}\leq1+\lambda x+
 \frac{\lambda^2x^2}{2}\sum_{j\geq0}(\lambda B/3)^j
 =1+\lambda x+\frac{\lambda^2x^2}{2(1-\lambda B/3)}.
\]
Put $c=\lambda^2/(2(1-\lambda B/3))$. Taking conditional expectations
gives $\mathbb E_{i-1}e^{\lambda X_i}\leq1+cv_i\leq e^{cv_i}$.
Since $X_1,\ldots,X_{n-1}$ are known before the last trial,
\[
 \mathbb E e^{\lambda\sum_{i=1}^n X_i}
 \leq e^{cv_n}\mathbb E e^{\lambda\sum_{i=1}^{n-1} X_i}.
\]
Repeating this step gives $\mathbb E\exp(\lambda\sum_i X_i)\leq e^{cV}$.
The exponential form of Markov's inequality (Lemma~\ref{pre:markov}) gives the bound $e^{cV-\lambda t}$.
Taking $\lambda=t/(V+Bt/3)$ proves the result.
\end{proof}

To apply the lemma to a quantity $S$ determined by the trials, keep
track of its conditional expectation as we expose them. It starts at
$\mathbb ES$ and ends at $S$. The change $X_i$ at each step has
conditional mean zero, so the lemma bounds the upper tail of
$S-\mathbb ES=\sum_i X_i$. For the lower tail use $-X_i$.

Here is a useful way to bound these changes. Fix the previous trials
and let $g(z)$ be the new conditional expectation if the next outcome
is $z$. For two independent draws $Z,Z'$ from the conditional
distribution of that outcome, we have
\[
 |X_i|\leq\sup_{z,z'}|g(z)-g(z')|,\qquad
 \mathbb E_{i-1}(X_i^2)
 =\tfrac12\mathbb E_{i-1}\bigl[(g(Z)-g(Z'))^2\bigr].
\]
Indeed $X_i=g(Z)-\mathbb E_{i-1}g(Z)$, and the identity follows by
expanding the square.

We use the same error bound whenever we reserve colours for several lists.

\begin{lemma}\label{pre:simultaneous-reservation}
Let $\log h\geq135$. For any family of at most $h^3$ binomial
random variables on a common probability space, each of mean at most
$60h$, there is an outcome in which every variable differs from its
mean by less than $h^{9/10}$.
\end{lemma}
\begin{proof}
Consider each variable separately as a sum of independent Bernoulli
trials. Subtract the mean from each trial. The resulting terms have
absolute value at most one, and their variances sum to at most the
mean of the original variable. Apply Lemma~\ref{pre:concentration}
to both signs with $B=1$, $V\leq60h$ and $t=h^{9/10}$.
Since $2(V+t/3)\leq121h$, the union bound gives failure probability
at most $2h^3\exp(-h^{4/5}/121)<1$, since for $u=\log h\geq135$
we have $e^{4u/5}\geq(4u/5)^3/6>121(1+3u)$.
\end{proof}

The following is the symmetric case of the Lov\'asz Local Lemma~\cite{refErdosLovasz}.
\begin{lemma}[Lov\'asz Local Lemma, see Alon and Spencer~{\cite[Corollary~5.1.2]{AS2000}}]
\label{pre:local}
Let $A_1,\ldots,A_N$ be events in a probability space, where
$N\geq1$ is an integer.
Let $J$ be a graph on $[N]$ of maximum degree at most an integer
$D\geq0$.
Suppose that each $A_i$ is independent of every event determined
by the family $\{A_j:j\ne i,\ ij\notin E(J)\}$.
Let $p\in[0,1]$ satisfy $\mathbb P(A_i)\leq p$ for every $i$.
If $ep(D+1)\leq1$, then
\[
 \mathbb P\left(\bigcap_{i=1}^N A_i^c\right)>0.
\]
\end{lemma}

\paragraph{Taylor bounds for $e^x$.}
For exact rational verification of exponential inequalities in Sections~\ref{sec:smallgraphs}--\ref{sec:finite-range} and Appendix~\ref{sec:verification}, we write, for every integer $N\geq1$ and real $x\geq0$,
\[
 \defmath{T_N(x)}:=\sum_{j=0}^{N-1}\frac{x^j}{j!},
 \qquad
 \defmath{E_N(x)}:=T_N(x)+\frac{(N+1)x^N}{N\,N!}.
\]
The lower bound $T_N(x)\leq e^x$ holds for all $x\geq0$.
For $0\leq x\leq1$, the ratios of successive terms in the Taylor tail are at most $1/(N+1)$.
Bounding that tail by a geometric series gives $e^x\leq E_N(x)$.

\section{Previous proofs}\label{sec:previous-proofs}

This section reviews the mechanisms behind three proofs that lead to the present
argument. Section~\ref{sec:proof-strategy} explains our proofs and their
quantitative changes.

\subsection{The Delcourt--Postle proof}\label{previous:delcourt-postle}
Delcourt and Postle reduce a linear colouring bound for arbitrary
graphs to a linear bound for graphs with $O(h(\log h)^4)$ vertices.
Their main theorem measures the worst ratio $\chi(H)/s$ among small
$K_s$-minor-free subgraphs, over a range of smaller integers $s$. A uniform bound on these ratios gives the unrestricted
linear bound~\cite[Theorem~1.6 and Corollary~1.7]{ref9}.
This reduction makes the cost of assembling a minor depend on the colouring of small subgraphs.

Their density argument supplies the required small connecting regions.
They maximise a family of disjoint connected sets whose contraction
loses few edges. A bound for unbalanced bipartite graphs controls the
edges incident with the contracted sets. The untouched vertices still
contain a substantial dense part. Maximality of the contractions then
forces a small neighbourhood with large minimum degree.
A density-to-connectivity argument produces a small highly connected
subgraph~\cite[Theorem~2.3]{ref9}.

The minor construction distinguishes whether two disjoint subgraphs
can each retain nearly all the original chromatic number.
When such separation is impossible, the construction proceeds
sequentially. Small regions provide new minor pieces and disjoint
connecting paths. A fresh region with large chromatic number must
overlap the previous region substantially, since a small intersection
would yield the forbidden separation. This overlap carries the growing
branch sets forward. After each step, the branch sets are pruned around
a small set witnessing the required adjacencies.
Outside that set, their total chromatic cost is
linear~\cite[Lemmas~6.2 and~6.4]{ref9}.

The general case uses three recursive calls, each handling about
$2/3$ of the labels. Every pair of labels occurs together in a call.
The crucial order is to arrange the connecting paths before separating
the graph. Descendants then preserve connections between siblings
rather than all connections inherited from their ancestors.
The losses decrease geometrically with the number of labels.
This prevents an additional logarithmic factor in the final
bound~\cite[Section~7.1]{ref9}.
We too build a $K_h$ minor from highly connected regions of high
chromatic number. We join the pieces through a single central hub.
In our proof of the list colouring theorem we use induction on $h$ only
when applying the lemma for lists of two lengths in Section~\ref{sec:mixed}.

\subsection{The Norin--Steiner proof}\label{previous:norin-steiner}
Norin and Steiner first prove a $(4+\varepsilon)h$ colouring bound
for graphs with at most $h(\log h)^{1/2-\varepsilon}$ vertices, for fixed
$0<\varepsilon<1/2$ and sufficiently large $h$.
They then enlarge the logarithmic exponent allowed in the vertex-count bound~\cite[Theorems~4 and~5]{ref38}.
The first step removes unusually large independent sets using
$o(h)$ colours. The remaining graph has small independence number.

The challenge is to round a fractional colouring into disjoint colour classes.
Norin and Steiner impose additional linear-programming constraints
on the weight of sets containing each pair of vertices.
The dual programme identifies a graph of bounded maximum degree to
add to the original graph. The modified programme supplies fractional
weights with small pair coverage, at a cost controlled by the augmented
graph's fractional chromatic number.
Treating the independent sets as edges of a weighted hypergraph now
allows a quantitative Pippenger--Frankl--R\"odl matching theorem to
apply. The resulting hypergraph matching gives disjoint independent sets covering almost all vertices. The uncovered vertices contribute the controlled
rounding error~\cite[Lemma~7 and Theorem~9]{ref38}.

Adding edges need not preserve the minor-exclusion hypothesis.
Their second key lemma therefore bounds the augmented fractional chromatic number by applying
Reed--Seymour (Theorem~\ref{pre:fractional}) to minors of the original graph.
A carefully chosen matching is contracted. A heavy independent set
in the minor lifts to a heavy induced submatching.
The choice of matching excludes short cycles containing matching
edges. A forest argument then selects an independent set containing
exactly one end of each selected edge in the augmented graph.
The matching controls the total imbalance between endpoint weights.
The selected ends therefore retain enough weight for the
fractional bound needed for the
rounding~\cite[Lemma~8 and Observation~11]{ref38}.

The bootstrap changes the logarithmic exponent in the vertex bound from $\alpha$
to $4\alpha/3$. Large connected induced bipartite subgraphs are
contracted, and a colouring of the resulting minor lifts with a
factor of $2$. In the remainder, every such bipartite subgraph is small.
A Gy\'arf\'as path argument~\cite{Gyarfas1987} finds a highly chromatic subgraph with small
independence number whenever two disjoint subgraphs cannot each retain
nearly all the chromatic number. Reed--Seymour bounds the number of vertices of
this subgraph, allowing the earlier colouring bound to apply.
A consequence of the Delcourt--Postle separability argument controls
the remainder~\cite[Theorem~15 and Lemma~16]{ref38}.
Repeated bootstrap steps reach $h(\log h)^5$ vertices.
The Delcourt--Postle reduction~\cite[Theorem~3]{ref38} then gives the bound for arbitrary graphs.
Our proof keeps the fractional-colouring starting point on small graphs,
but replaces both the augmented-LP rounding and the Gy\'arf\'as-path
bootstrap with multi-stage random thinning and projective-plane
minor assembly.

\subsection{The OpenAI proof}\label{previous:openai}
OpenAI prove a linear list-colouring bound by first treating graphs
with at most $h^{1.1}$ vertices~\cite[Proposition~3.1]{ref40}.
The union of all vertex lists is partitioned into bins.
A vertex can use a bin when its list contains a colour assigned to
that bin. Each sampled independent set removes only vertices eligible
for its bin. Every removed vertex chooses an available colour from
that bin. A colour belongs to only one bin, so vertices receiving the
same colour lie in a common independent set.

The sampling repeatedly halves a bound on the fractional chromatic
number. If every outcome fails, a separator decomposition locates a
fixed highly connected subgraph where the expected surviving
fractional chromatic number remains large.
Independent repetitions contain disjoint private sets supporting clique
models. A family of matching tests, fixed before sampling, ensures
that the complement of the private sets retains enough connectivity.
Joining equally labelled branch sets through this complement produces
the excluded minor. The stage costs sum to $O(h)$ bins.
A final sampling step covers the remaining
vertices~\cite[Lemmas~3.2--3.6]{ref40}.

For graphs on an arbitrary number of vertices, a cost bound for precoloured vertices
and forbidden colours yields connectivity extraction with linear
list-colouring loss. A separate reservation argument colours a small
set while controlling colours lost at exterior vertices.
Only polynomially many vertices have many neighbours in the small
set, so the probability estimate is independent of the ambient number of vertices.
Minimum-length path systems provide bounded density and bounded
exterior adjacency even when their paths are arbitrarily
long~\cite[Lemmas~4.2--4.5 and Section~6]{ref40}.

The sequential construction records every original minimising path
system in its history, including vertices discarded by later rerouting.
Exceptional vertices are counted at every intermediate history.
Together with the small connecting regions and path ends, these
vertices form a small set.
Outside that set, every subgraph of the remaining history has a vertex
of degree $O(h)$.
Every vertex outside both the history and that set has $O(h)$ neighbours
in the remaining history.
The reservation argument therefore pays a linear loss for the entire
construction~\cite[Lemmas~7.1--7.2]{ref40}.
Finally, a recursive theorem constructs clique models whose branch
sets contain prescribed roots, together with disjoint paths for
prescribed terminal pairs.
Separability supplies three regions for calls on about $2/3$ of the
labels. Every pair of labels shares a region.
The simultaneous path conclusion allows rerouting through these regions while preserving the required disjointness.
This completes the global list bound~\cite[Theorem~8.1]{ref40}.
We adopt their separator-tree localisation, matching
tests, minimum-length path systems, and history accounting, while
replacing the recursive minor-with-paths theorem by our projective-plane hub
construction and sharpening each quantitative step.

\section{Proof strategy}\label{sec:proof-strategy}

This section outlines the proof of our two main theorems.

\subsection{Small values of \texorpdfstring{$h$}{h}}\label{subsec:strategy-small}
Section~\ref{sec:finite-range} settles the initial ranges by proving that every
$K_h$-minor-free graph is $30(h-1)$-choosable for $h\leqslant e^{152}$ and
$34(h-1)$-choosable for $h\leqslant e^{190}$. The first bound also supplies
the initial cases of the colouring theorem.

For $h\leqslant40000$, greedy list colouring and Wood's explicit
refinement~\cite{refWoodExtremal} of the density bounds of
Kostochka~\cite{ref25,ref26} and Thomason~\cite{ref48} suffice.

For larger $h$ in the initial ranges, Mader's
reduction~\cite{ref30}, in the form stated by Reed and
Wood~\cite[Lemma~2.2]{refReedWoodSparseMinor}, supplies a minor with
bounded order and large minimum degree. We sample disjoint vertex sets,
retain connected blocks with few non-neighbours, and repair missing
adjacencies using unused vertices. Small connected sets adjacent to
almost every remaining vertex are central to Thomason's
construction~\cite{ref48}. Reed and
Wood~\cite[Lemma~5.1]{refReedWoodSparseMinor} also sample disjoint sets
and repair missing adjacencies. The particular probability bounds and
numerical interval checks used here are proved in
Section~\ref{sec:finite-range} and Appendix~\ref{sec:verification}.

For the bound with coefficient $30$, the interval
$e^{135}<h\leqslant e^{152}$ also uses the local estimate in
Section~\ref{sec:local-estimate}. A smallest induced subgraph that cannot
be coloured from its lists would then be denser than the explicit bounds
allow. Kelly and Postle~\cite{refKellyPostleLocalReed,refKellyPostleCorrigendum}
use the same density contradiction in their proof of Corollary~1.17,
which improves a list-colouring bound for $K_h$-minor-free graphs. Our local estimate uses their matching
inequality, stated in Lemma~\ref{repair:critical-matching}. The random
colouring procedure uses vertex priorities, as suggested by Molloy and
Reed~\cite[concluding remarks]{refMolloyReedPriority} and analysed by
Hurley, de Joannis de Verclos and Kang~\cite{refHurleyDeVerclosKangPriority}.

\subsection{Building a clique minor}\label{subsec:strategy-overview}
The rest of this outline concerns the larger values of $h$.
Imagine trying to construct a model of $K_h$ inside a graph $G$. Each vertex
of $K_h$ corresponds to a connected vertex set of $G$ (its \defn{branch set}).
Different branch sets must be disjoint, and each pair of branch sets must be joined by
an edge. \defn{Label} the branch sets $1,\ldots,h$. Here is a useful way to divide the work. Make models of smaller complete graphs (each corresponding to a subset of $\{1,\dots,h\}$) in pairwise disjoint vertex sets called \defn{regions}. A label may occur in several models. Every pair of labels must receive an adjacency in at least one model. The branch sets with the same label must then be connected. We make these connections in one further part of the graph, called the \defn{hub}. The more often a label occurs, the more paths we must send to the hub.

The use of smaller models covering every pair of labels also appears in
the recursive construction of Delcourt and
Postle~\cite[Section~7.1]{ref9}. OpenAI's small-graph argument joins
equally labelled branch sets of local models through a common remaining
subgraph~\cite[proof of Lemma~3.2]{ref40}. Our projective-plane
construction below uses both of these assembly principles.

\begin{figure}[htb]
\centering
\begin{tikzpicture}[scale=0.7]
\begin{scope}[shift={(-6.0,0)},scale=2.5]
\draw[red!80!black,thick] (90:1.2)--(210:1.2);
\draw[blue!80!black,thick] (90:1.2)--(330:1.2);
\draw[green!55!black,thick] (90:1.2)--(270:0.6);
\draw[orange!90!black,thick] (210:1.2)--(330:1.2);
\draw[violet,thick] (210:1.2)--(30:0.6);
\draw[cyan!60!black,thick] (330:1.2)--(150:0.6);
\draw[brown,thick] (0,0) circle (0.6);
\node[circle,fill=white,draw,inner sep=0.9pt,font=\scriptsize] at (90:1.2) {1};
\node[circle,fill=white,draw,inner sep=0.9pt,font=\scriptsize] at (210:1.2) {2};
\node[circle,fill=white,draw,inner sep=0.9pt,font=\scriptsize] at (330:1.2) {4};
\node[circle,fill=white,draw,inner sep=0.9pt,font=\scriptsize] at (150:0.6) {3};
\node[circle,fill=white,draw,inner sep=0.9pt,font=\scriptsize] at (270:0.6) {6};
\node[circle,fill=white,draw,inner sep=0.9pt,font=\scriptsize] at (30:0.6) {5};
\node[circle,fill=white,draw,inner sep=0.9pt,font=\scriptsize] at (0,0) {7};
\end{scope}
\begin{scope}[shift={(3,0)},scale=1.45]
\fill[black!5] (0,0) circle (1.6);
\fill[red!80!black!22] (0.000,2.550) circle (0.85);
\fill[blue!80!black!22] (1.994,1.590) circle (0.85);
\fill[green!55!black!22] (2.486,-0.567) circle (0.85);
\fill[orange!90!black!22] (1.106,-2.297) circle (0.85);
\fill[violet!22] (-1.106,-2.297) circle (0.85);
\fill[cyan!60!black!22] (-2.486,-0.567) circle (0.85);
\fill[brown!22] (-1.994,1.590) circle (0.85);
\draw[red!80!black] (0.000,2.130)--(0.364,2.760);
\draw[red!80!black] (0.000,2.130)--(-0.364,2.760);
\draw[red!80!black] (0.364,2.760)--(-0.364,2.760);
\draw[blue!80!black] (1.665,1.328)--(2.385,1.436);
\draw[blue!80!black] (1.665,1.328)--(1.931,2.005);
\draw[blue!80!black] (2.385,1.436)--(1.931,2.005);
\draw[green!55!black] (2.077,-0.474)--(2.610,-0.969);
\draw[green!55!black] (2.077,-0.474)--(2.772,-0.260);
\draw[green!55!black] (2.610,-0.969)--(2.772,-0.260);
\draw[orange!90!black] (0.924,-1.919)--(0.870,-2.644);
\draw[orange!90!black] (0.924,-1.919)--(1.525,-2.329);
\draw[orange!90!black] (0.870,-2.644)--(1.525,-2.329);
\draw[violet] (-0.924,-1.919)--(-1.525,-2.329);
\draw[violet] (-0.924,-1.919)--(-0.870,-2.644);
\draw[violet] (-1.525,-2.329)--(-0.870,-2.644);
\draw[cyan!60!black] (-2.077,-0.474)--(-2.772,-0.260);
\draw[cyan!60!black] (-2.077,-0.474)--(-2.610,-0.969);
\draw[cyan!60!black] (-2.772,-0.260)--(-2.610,-0.969);
\draw[brown] (-1.665,1.328)--(-1.931,2.005);
\draw[brown] (-1.665,1.328)--(-2.385,1.436);
\draw[brown] (-1.931,2.005)--(-2.385,1.436);

\draw[draw=black!65,line width=0.8pt,line cap=round,line join=round,preaction={draw=white,line width=2.8pt}] (0.00000,2.13000)--(0.00000,1.30000)--(0.52423,0.56078) (1.66500,1.32800)--(1.01632,0.81061)--(0.52423,0.56078) (2.07700,-0.47400)--(1.26741,-0.28924)--(0.52423,0.56078);
\draw[draw=black!65,line width=0.8pt,line cap=round,line join=round,preaction={draw=white,line width=2.8pt}] (0.36400,2.76000)--(0.16998,1.28884)--(0.24062,-0.53053) (0.92400,-1.91900)--(0.56398,-1.17129)--(0.24062,-0.53053) (-0.92400,-1.91900)--(-0.56398,-1.17129)--(0.24062,-0.53053);
\draw[draw=black!65,line width=0.8pt,line cap=round,line join=round,preaction={draw=white,line width=2.8pt}] (-0.36400,2.76000)--(-0.16998,1.28884)--(-0.46813,1.12661) (-2.07700,-0.47400)--(-1.26741,-0.28924)--(-0.46813,1.12661) (-1.66500,1.32800)--(-1.01632,0.81061)--(-0.46813,1.12661);
\draw[draw=black!65,line width=0.8pt,line cap=round,line join=round,preaction={draw=white,line width=2.8pt}] (2.38500,1.43600)--(1.11371,0.67056)--(-0.21805,-0.33832) (0.87000,-2.64400)--(0.40633,-1.23487)--(-0.21805,-0.33832) (-2.77200,-0.26000)--(-1.29432,-0.12140)--(-0.21805,-0.33832);
\draw[draw=black!65,line width=0.8pt,line cap=round,line join=round,preaction={draw=white,line width=2.8pt}] (1.93100,2.00500)--(0.90180,0.93636)--(-0.21129,0.60339) (-1.52500,-2.32900)--(-0.71214,-1.08759)--(-0.21129,0.60339) (-1.93100,2.00500)--(-0.90180,0.93636)--(-0.21129,0.60339);
\draw[draw=black!65,line width=0.8pt,line cap=round,line join=round,preaction={draw=white,line width=2.8pt}] (2.61000,-0.96900)--(1.21872,-0.45247)--(0.63742,-0.06110) (1.52500,-2.32900)--(0.71214,-1.08759)--(0.63742,-0.06110) (-2.38500,1.43600)--(-1.11371,0.67056)--(0.63742,-0.06110);
\draw[draw=black!65,line width=0.8pt,line cap=round,line join=round,preaction={draw=white,line width=2.8pt}] (2.77200,-0.26000)--(1.29432,-0.12140)--(-0.09899,-1.21598) (-0.87000,-2.64400)--(-0.40633,-1.23487)--(-0.09899,-1.21598) (-2.61000,-0.96900)--(-1.21872,-0.45247)--(-0.09899,-1.21598);
\filldraw[fill=white,draw=black!65,line width=0.4pt] (0.00000,1.60000) circle (0.025);
\filldraw[fill=white,draw=black!65,line width=0.4pt] (1.25085,0.99768) circle (0.025);
\filldraw[fill=white,draw=black!65,line width=0.4pt] (1.55989,-0.35599) circle (0.025);
\filldraw[fill=white,draw=black!65,line width=0.4pt] (0.20920,1.58626) circle (0.025);
\filldraw[fill=white,draw=black!65,line width=0.4pt] (0.69413,-1.44159) circle (0.025);
\filldraw[fill=white,draw=black!65,line width=0.4pt] (-0.69413,-1.44159) circle (0.025);
\filldraw[fill=white,draw=black!65,line width=0.4pt] (-0.20920,1.58626) circle (0.025);
\filldraw[fill=white,draw=black!65,line width=0.4pt] (-1.55989,-0.35599) circle (0.025);
\filldraw[fill=white,draw=black!65,line width=0.4pt] (-1.25085,0.99768) circle (0.025);
\filldraw[fill=white,draw=black!65,line width=0.4pt] (1.37072,0.82531) circle (0.025);
\filldraw[fill=white,draw=black!65,line width=0.4pt] (0.50010,-1.51984) circle (0.025);
\filldraw[fill=white,draw=black!65,line width=0.4pt] (-1.59301,-0.14942) circle (0.025);
\filldraw[fill=white,draw=black!65,line width=0.4pt] (1.10990,1.15244) circle (0.025);
\filldraw[fill=white,draw=black!65,line width=0.4pt] (-0.87648,-1.33857) circle (0.025);
\filldraw[fill=white,draw=black!65,line width=0.4pt] (-1.10990,1.15244) circle (0.025);
\filldraw[fill=white,draw=black!65,line width=0.4pt] (1.49996,-0.55688) circle (0.025);
\filldraw[fill=white,draw=black!65,line width=0.4pt] (0.87648,-1.33857) circle (0.025);
\filldraw[fill=white,draw=black!65,line width=0.4pt] (-1.37072,0.82531) circle (0.025);
\filldraw[fill=white,draw=black!65,line width=0.4pt] (1.59301,-0.14942) circle (0.025);
\filldraw[fill=white,draw=black!65,line width=0.4pt] (-0.50010,-1.51984) circle (0.025);
\filldraw[fill=white,draw=black!65,line width=0.4pt] (-1.49996,-0.55688) circle (0.025);
\node[circle,fill=white,draw=black!65,inner sep=0.7pt,font=\scriptsize] at (0.52423,0.56078) {1};
\node[circle,fill=white,draw=black!65,inner sep=0.7pt,font=\scriptsize] at (0.24062,-0.53053) {2};
\node[circle,fill=white,draw=black!65,inner sep=0.7pt,font=\scriptsize] at (-0.46813,1.12661) {3};
\node[circle,fill=white,draw=black!65,inner sep=0.7pt,font=\scriptsize] at (-0.21805,-0.33832) {4};
\node[circle,fill=white,draw=black!65,inner sep=0.7pt,font=\scriptsize] at (-0.21129,0.60339) {5};
\node[circle,fill=white,draw=black!65,inner sep=0.7pt,font=\scriptsize] at (0.63742,-0.06110) {6};
\node[circle,fill=white,draw=black!65,inner sep=0.7pt,font=\scriptsize] at (-0.09899,-1.21598) {7};
\node[circle,fill=red!80!black!45,draw=red!80!black,inner sep=0.5pt,font=\scriptsize] at (0.000,2.130) {\;1\;};
\node[circle,fill=red!80!black!45,draw=red!80!black,inner sep=0.5pt,font=\scriptsize] at (0.364,2.760) {\;2\;};
\node[circle,fill=red!80!black!45,draw=red!80!black,inner sep=0.5pt,font=\scriptsize] at (-0.364,2.760) {\;3\;};
\node[circle,fill=blue!80!black!45,draw=blue!80!black,inner sep=0.5pt,font=\scriptsize] at (1.665,1.328) {\;1\;};
\node[circle,fill=blue!80!black!45,draw=blue!80!black,inner sep=0.5pt,font=\scriptsize] at (2.385,1.436) {\;4\;};
\node[circle,fill=blue!80!black!45,draw=blue!80!black,inner sep=0.5pt,font=\scriptsize] at (1.931,2.005) {\;5\;};
\node[circle,fill=green!55!black!45,draw=green!55!black,inner sep=0.5pt,font=\scriptsize] at (2.077,-0.474) {\;1\;};
\node[circle,fill=green!55!black!45,draw=green!55!black,inner sep=0.5pt,font=\scriptsize] at (2.610,-0.969) {\;6\;};
\node[circle,fill=green!55!black!45,draw=green!55!black,inner sep=0.5pt,font=\scriptsize] at (2.772,-0.260) {\;7\;};
\node[circle,fill=orange!90!black!45,draw=orange!90!black,inner sep=0.5pt,font=\scriptsize] at (0.924,-1.919) {\;2\;};
\node[circle,fill=orange!90!black!45,draw=orange!90!black,inner sep=0.5pt,font=\scriptsize] at (0.870,-2.644) {\;4\;};
\node[circle,fill=orange!90!black!45,draw=orange!90!black,inner sep=0.5pt,font=\scriptsize] at (1.525,-2.329) {\;6\;};
\node[circle,fill=violet!45,draw=violet,inner sep=0.5pt,font=\scriptsize] at (-0.924,-1.919) {\;2\;};
\node[circle,fill=violet!45,draw=violet,inner sep=0.5pt,font=\scriptsize] at (-1.525,-2.329) {\;5\;};
\node[circle,fill=violet!45,draw=violet,inner sep=0.5pt,font=\scriptsize] at (-0.870,-2.644) {\;7\;};
\node[circle,fill=cyan!60!black!45,draw=cyan!60!black,inner sep=0.5pt,font=\scriptsize] at (-2.077,-0.474) {\;3\;};
\node[circle,fill=cyan!60!black!45,draw=cyan!60!black,inner sep=0.5pt,font=\scriptsize] at (-2.772,-0.260) {\;4\;};
\node[circle,fill=cyan!60!black!45,draw=cyan!60!black,inner sep=0.5pt,font=\scriptsize] at (-2.610,-0.969) {\;7\;};
\node[circle,fill=brown!45,draw=brown,inner sep=0.5pt,font=\scriptsize] at (-1.665,1.328) {\;3\;};
\node[circle,fill=brown!45,draw=brown,inner sep=0.5pt,font=\scriptsize] at (-1.931,2.005) {\;5\;};
\node[circle,fill=brown!45,draw=brown,inner sep=0.5pt,font=\scriptsize] at (-2.385,1.436) {\;6\;};
\end{scope}
\end{tikzpicture}
\caption{Lines in the Fano plane (left) correspond to $K_3$-model regions (right). Branch sets are joined in the grey hub.}
\label{UsingFano}
\end{figure}
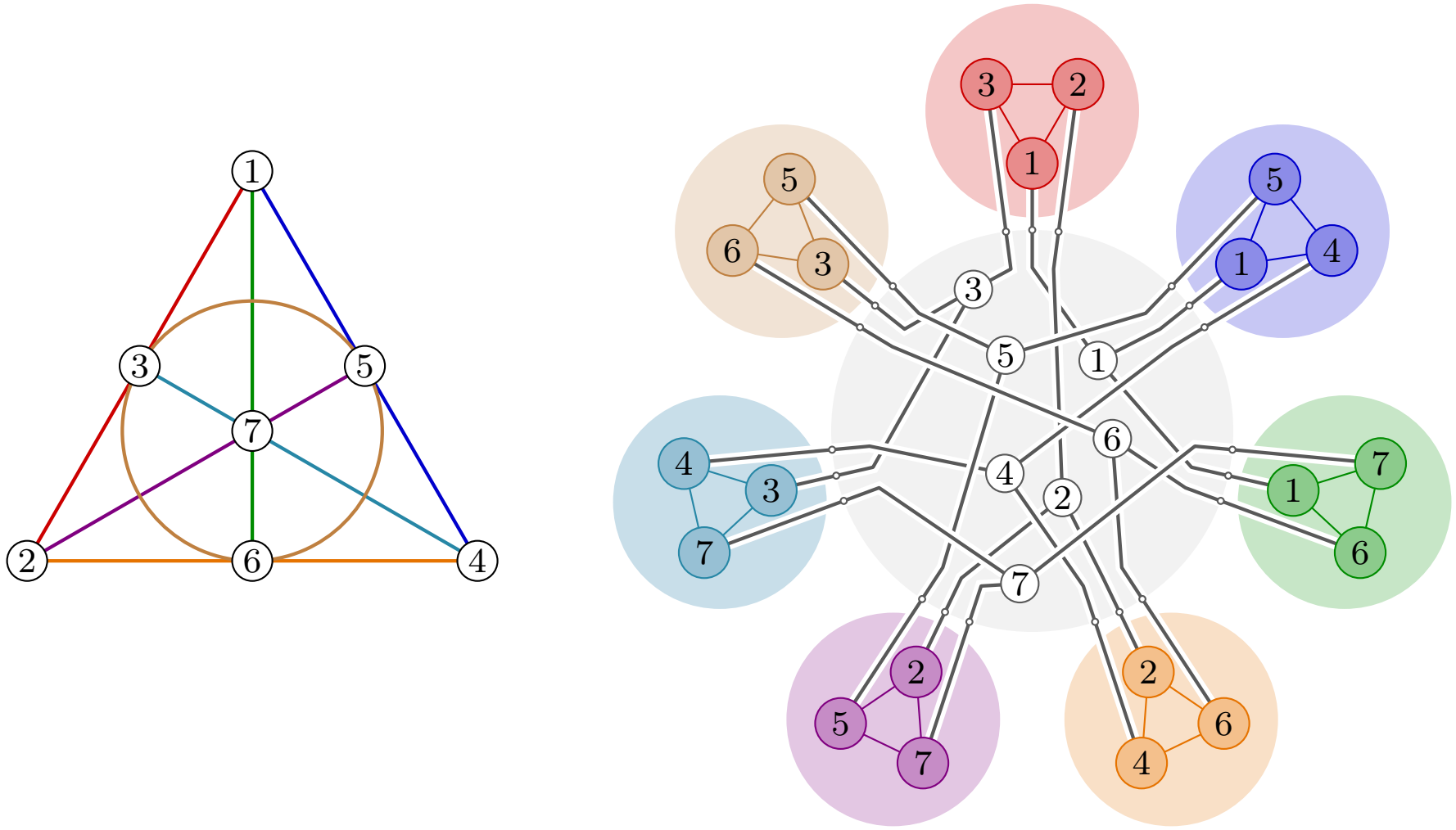

As an example, consider the seven points $1,\dots,7$ and seven triples
$123$, $145$, $167$, $246$, $257$, $347$, $356$ of the Fano plane.  Each pair of points occurs in exactly one triple. In a graph $G$, if we can find seven pairwise disjoint models of $K_3$ (one for each triple), and we can connect the three copies of each point by disjoint trees in the hub, then we obtain a $K_7$ model, as illustrated in Figure~\ref{UsingFano}.

\begin{figure}[htbp]
\centering
\begin{tikzpicture}[x=1cm,y=1cm,every node/.style={font=\small}]
\foreach \x/\name in {0/A,3/B,6/C,9/D}{
 \draw[rounded corners,fill=blue!4] (\x-0.95,0) rectangle (\x+0.95,1);
 \node at (\x,0.73) {$\name$};
 \foreach \i in {-0.48,0,0.48} \fill (\x+\i,0.32) circle (1.8pt);
}
\draw[Maroon,thick] (-0.48,0.32)--(0.48,0.32);
\draw[Maroon,thick] (-0.48,0.32) to[bend left=40] (0.48,0.32);
\foreach \x/\y in {0/3,3/6,6/9} \draw[thick] (\x+0.95,0.5)--(\y-0.95,0.5);
\foreach \x/\y in {0/6,3/9} \draw[thick] (\x,1) to[bend left=17] (\y,1);
\draw[thick] (0,0) to[bend right=10] (9,0);
\end{tikzpicture}

\caption{A line with three labels in each group. Each black link represents a $K_{3,3}$, and maroon edges form a clique within the matched group~$A$. In general, each of $A$, $B$, $C$ and $D$ have size roughly $h/13$. }
\label{fig:four-groups}
\end{figure}
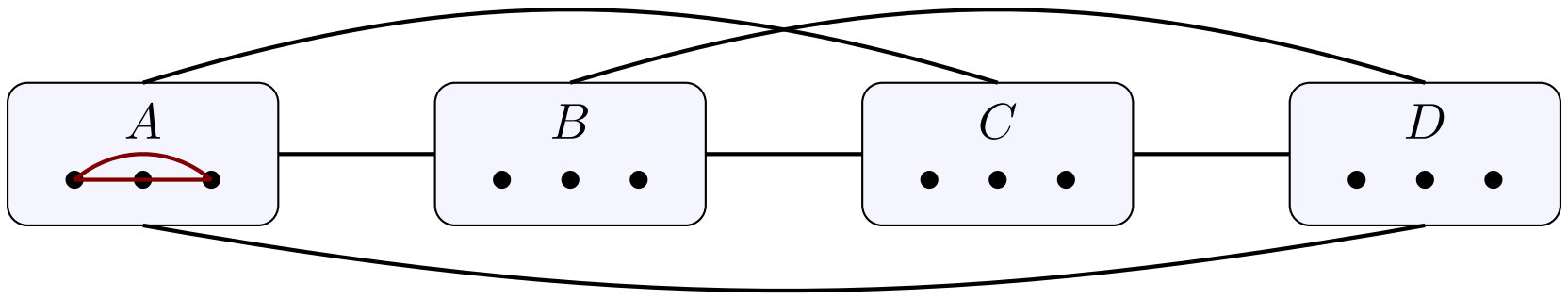

Our proof in fact uses the next smallest projective plane, with thirteen points and thirteen lines. Each line contains four points and each point lies on four lines. Associate a group of roughly
$h/13$ labels to each point. Two labels at different points now have
a unique line on which to meet. The bipartite incidence graph between points and lines is 4-regular, and thus has a perfect matching by Hall's Theorem. So each point can choose 
one of its four lines, so that each line is chosen by exactly one point. 
The region associated with a line supplies all edges between its
four groups of labels and all edges within the one group from the matching.
Figure~\ref{fig:four-groups} illustrates the graph required on one line.

Every label needs four paths into the hub, so we need $4h$ places in the hub.
For the large values of $h$ used here, Section~\ref{sec:joins} proves that a graph of density at least $3.06352(4h)$ contains a set where we can join the ends of all these
paths in any prescribed groups of size 4. Since any of the fourteen
regions may later be selected as the hub, we require every region
to contain a subgraph of density at least $12.27h$.

\subsection{Finding the regions}\label{subsec:strategy-palettes}
We start with a $K_h$-minor-free graph $G$ that cannot be coloured
from its lists. For the colouring theorem, every vertex receives the
same list of $30(h-1)$ colours. For the list-colouring theorem, the
lists may differ and each has $34(h-1)$ colours.
Colour part of the graph and delete the used colours from the lists of neighbours of coloured vertices. The remaining graph still cannot be
coloured from its lists; otherwise the two colourings together
would colour the whole graph.

How does this give us a region? We allow ourselves to precolour
a few vertices and to forbid some additional colours at other
vertices. We put a bound on the total cost of doing so.
Now choose a smallest set on which such a partial colouring can
fail to extend. This is the constraint-budget method of Gir\~ao and
Narayanan~\cite{ref14}. List-colouring versions appear in
Nguyen~\cite[Section~5]{ref35} and
OpenAI~\cite[Lemmas~4.2--4.3]{ref40}. Section~\ref{sec:fixed-lists} shows that this
minimal obstruction is highly connected.

How do we find fourteen \emph{disjoint} regions? In
Section~\ref{sec:marked-packing} we try to build the minor directly,
carrying a partial model from one region to the next. Each branch set
has one chosen vertex, its \defn{tip}, in the current region. A
successful transition extends the branch sets to new tips in a fresh
region. If no qualifying region permits such a transition, we save
the current region and start again. The failed transitions yield
small vertex cuts. We keep track of these cuts so that the intersection
graph of the saved regions is a forest. Of $27$ saved regions, at least
$14$ belong to the same class of a bipartition.

As in the sequential construction of Delcourt and
Postle~\cite[Corollary~6.1 and Lemma~6.4]{ref9}, the transitions use
small highly connected subgraphs inside the current region to extend
a partial minor.
Section~\ref{sec:schedules-districts} extracts these subgraphs by
adapting Lin's weighted contraction method~\cite[Section~3]{ref27},
which builds on the controlled-loss contraction argument of Delcourt
and Postle~\cite[Section~4]{ref9}.

\begin{figure}[htb]
\centering
\begin{tikzpicture}[x=1cm,y=1cm,every node/.style={font=\small},
 recorded/.style={draw=black!48,line width=0.8pt},
 newpath/.style={draw=black,line width=0.75pt},
 oldvertex/.style={circle,fill=black!48,inner sep=1.25pt},
 tip/.style={circle,fill=black,inner sep=1.8pt}]
\draw[rounded corners=12pt,fill=black!3] (4,0.8) rectangle (8.4,3.65);
\draw[rounded corners=12pt,dashed,fill=black!3] (9.3,0.8) rectangle (12.3,3.65);
\node at (6.2,3.98) {current region $C$};
\node at (10.8,3.98) {next region $C'$};
\node[text=black!65] at (1.9,3.98) {previous history $F$};
\draw[recorded] (0.5,2.9)--(1.3,2.9)--(1.9,2.9)
 .. controls (2.2,3.1) and (2.5,3.1) .. (2.8,3.1)
 .. controls (3.3,3.1) and (3.5,2.9) .. (4,2.9);
\draw[recorded] (0.5,2.2)--(1.3,2.2)--(2.4,2.2)--(3.2,2.2)--(4,2.2);
\draw[recorded] (0.5,1.5)
 .. controls (0.9,1.5) and (1.1,1.3) .. (1.5,1.3)
 .. controls (1.8,1.2) and (2.1,1.1) .. (2.4,1.1)
 .. controls (2.8,1.1) and (2.9,1.35) .. (3.2,1.35)--(4,1.5);
\draw[recorded,dashed] (1.3,2.9)
 .. controls (1.55,2.65) and (1.7,2.55) .. (2,2.55)
 .. controls (2.5,2.55) and (2.8,2.7) .. (2.8,3.1);
\foreach \x/\y in {0.5/2.9,1.3/2.9,1.9/2.9,2.8/3.1,
 0.5/2.2,1.3/2.2,2.4/2.2,3.2/2.2,
 0.5/1.5,1.5/1.3,2.4/1.1,3.2/1.35,2/2.55}
 \node[oldvertex] at (\x,\y) {};
\draw[fill=Maroon!9,draw=Maroon,line width=0.7pt]
 (6.4,2.2) ellipse (0.75 and 0.9);
\node[text=Maroon] at (6.4,3.28) {$J$};
\draw[newpath] (4,2.9) .. controls (4.7,2.9) and (5.1,2.65) .. (5.85,2.65);
\draw[newpath] (4,2.2)--(5.85,2.2);
\draw[newpath] (4,1.5) .. controls (4.7,1.5) and (5.1,1.75) .. (5.85,1.75);
\draw[newpath] (9.9,2.9) .. controls (8.8,2.9) and (8,2.65) .. (6.95,2.65);
\draw[newpath] (9.9,2.2)--(6.95,2.2);
\draw[newpath] (9.9,1.5) .. controls (8.8,1.5) and (8,1.75) .. (6.95,1.75);
\foreach \y in {2.9,2.2,1.5}{
 \node[tip] at (4,\y) {};
 \node[tip,fill=Maroon] at (9.9,\y) {};
}
\foreach \x in {5.85,6.95}{\foreach \y in {2.65,2.2,1.75}
 \fill[black] (\x,\y) circle (1.2pt);}
\node at (4.8,1.05) {tips $W$};
\node[text=Maroon] at (10.55,1.05) {new tips $W'$};
\end{tikzpicture}

\caption{A schematic transition through a small highly connected subgraph $J\subseteq C\setminus F$. The grey dashed path is retained in the history after rerouting.}
\label{fig:history-transition}
\end{figure}
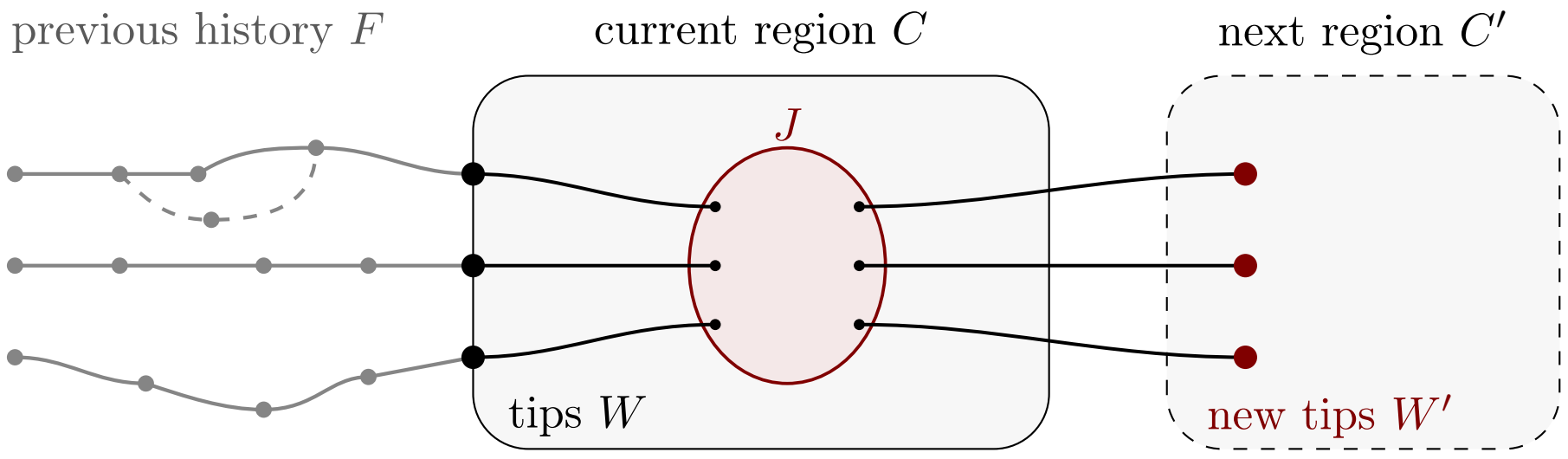

The vertices used so far form the \defn{history}, as illustrated in 
Figure~\ref{fig:history-transition}. The path systems 
used in a transition join the old and new tips to the small highly
connected subgraph inside the current region. These paths may be
arbitrarily long. The paths from the line regions to the hub,
described in Section~\ref{subsec:strategy-overview}, are chosen after
the regions have been found.

How can we afford to colour all these
vertices and still have enough colours left to find another region?
Following OpenAI~\cite[Lemma~7.2]{ref40}, we retain the original
minimising path systems in the history even when later rerouting
discards some of their vertices. We also record exceptional vertices
at intermediate histories. These records allow the eventual colouring
cost to cover every stage of the construction.

The point is that colouring the history costs a vertex outside the history
only the colours used on its neighbours in the history. By choosing our
paths carefully we can control both the edges within the history
and the edges leaving it. The first bound helps us colour the
history itself. The second tells us that, in a large fresh region,
the average list size is still large. The local estimate in
Section~\ref{sec:local-estimate} turns this into a density bound.
If the region is small, we argue directly that without a dense
subgraph we could extend the partial colouring.
The incidence estimates use the unbalanced bipartite bound of Norin
and Postle~\cite[Theorem~3.2]{ref36} after suitable path segments have
been contracted.

\subsection{Making room for the paths}\label{subsec:strategy-routing}
A path to the hub might have to cross a region where we still need
to build a model. We first find a flow that specifies where paths
enter and leave each region. Inside the region we choose disjoint
paths of minimum total length from the entries to some of the exits.
These are the \defn{transit paths}. A line contains four points, each
carrying roughly $h/13$ labels, so the number $a$ of labels on the line
is roughly $4h/13$. There are $a$ more exits than entries. We want to use these extra
exits to send one path to the hub for each label.
The flow respects a capacity chosen so that the connectivity of
the region is at least the number of exits.

The use of minimum-length path systems to control their density and
exterior neighbours follows Postle~\cite[Lemma~4.14]{ref42} and the
extensions used by OpenAI~\cite[Lemma~6.8]{ref40}.

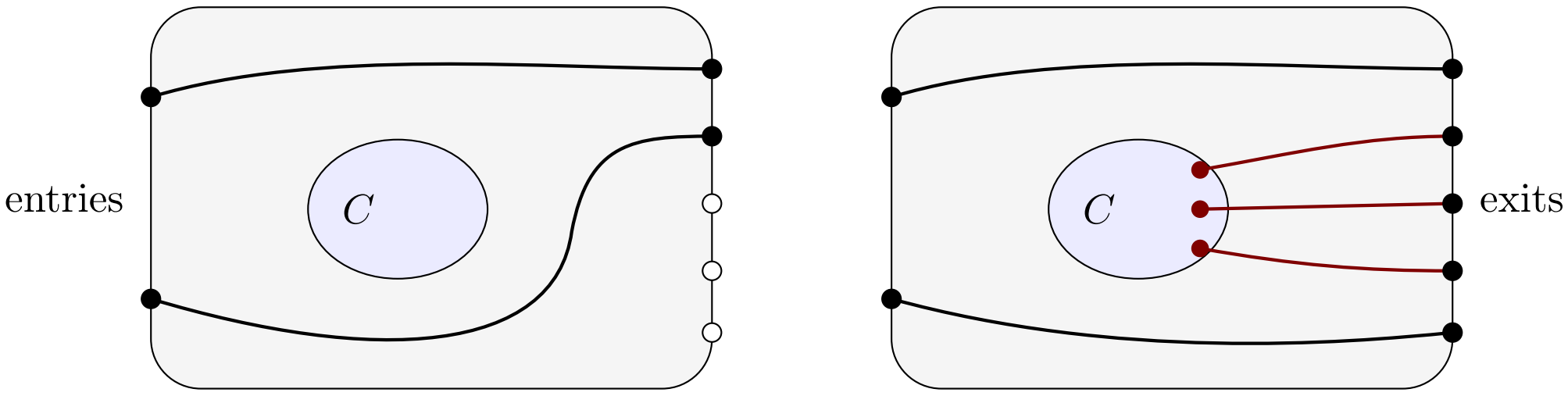
\begin{figure}[htbp]
\centering
\begin{tikzpicture}[x=0.95cm,y=0.95cm,every node/.style={font=\small},
 port/.style={circle,draw,inner sep=1.6pt},
 used/.style={port,fill=black},free/.style={port,fill=white},
 root/.style={circle,fill=Maroon,inner sep=1.5pt}]
\foreach \s in {0,6.6}{
\begin{scope}[shift={(\s,0)}]
 \draw[rounded corners=12pt,fill=black!4] (0,0) rectangle (5,3.4);
 \draw[fill=blue!8] (2.2,1.6) ellipse (0.8 and 0.62);
 \node at (1.85,1.6) {$C$};
 \draw[thick] (0,2.6) .. controls (1.5,3.05) and (3.5,2.85) .. (5,2.85);
\end{scope}}
\draw[thick] (0,0.8) .. controls (2,0.2) and (3.6,0.3) .. (3.75,1.4)
 .. controls (3.9,2.2) and (4.3,2.25) .. (5,2.25);
\foreach \y in {2.85,2.25}{\node[used] at (5,\y) {};}
\foreach \y in {1.65,1.05,0.5}{\node[free] at (5,\y) {};}
\begin{scope}[shift={(6.6,0)}]
 \draw[thick] (0,0.8) .. controls (2,0.25) and (4,0.4) .. (5,0.5);
 \draw[Maroon,thick] (2.75,1.95) .. controls (3.6,2.1) and (4.2,2.25) .. (5,2.25);
 \draw[Maroon,thick] (2.75,1.6) -- (5,1.65);
 \draw[Maroon,thick] (2.75,1.25) .. controls (3.6,1.1) and (4.2,1.05) .. (5,1.05);
 \foreach \y in {2.85,2.25,1.65,1.05,0.5}{\node[used] at (5,\y) {};}
 \foreach \y in {1.95,1.6,1.25}{\node[root] at (2.75,\y) {};}
\end{scope}
\foreach \s in {0,6.6}{\foreach \y in {2.6,0.8}{\node[used] at (\s,\y) {};}}
\node[left] at (-0.1,1.7) {entries};
\node[right] at (11.7,1.7) {exits};
\end{tikzpicture}
\caption{Black transit paths before (left) and after rerouting (right), with three new paths from the core $C$ shown in maroon. White circles mark unused exits.}
\label{fig:transit-core}
\end{figure}

Where can we build the model for this line? Suppose we find an
$a$-connected induced subgraph of the region that avoids the transit
paths. Call this subgraph the \defn{core}. We still have to get from
the core to the exits.
The transit paths might be in the way. Fortunately, we need not
keep them fixed. Lemma~\ref{path:relative-augmentation} lets us
reroute them and add $a$ disjoint paths from the core. Together
the paths use every exit, although the exits used by the transit
paths may change. Figure~\ref{fig:transit-core} illustrates this.
Allowing existing paths to be rerouted while a minor is inserted
is also a feature of the replacement arguments of Delcourt and
Postle~\cite[Lemma~5.15]{ref9} and
OpenAI~\cite[Lemma~6.5]{ref40}.

The starting vertices in the core are now fixed. Their labels are
still free. This distinction lets us ask for a smaller minor in the
core. Recall that we need all edges within only one of the four
groups on our line. Each of the other three groups gives an
independent set of about $a/4$ vertices. The
free-rooting lemma (Theorem~\ref{hx:root}) needs a clique minor of order about
$2a-a/4$, or $7h/13$. We use $p=\lceil0.539h\rceil$.

\subsection{What if a core fails?}\label{subsec:strategy-list}
Suppose we can build the model for a line no matter which $a$
vertices of the core turn out to be the starting vertices, provided
we can choose their labels. We call such a core \emph{adequate}.
If we could find an adequate core avoiding the transit paths on
every line, we would have our $K_h$ minor.

So there is a line on which we cannot find such a core
(Lemma~\ref{four:assembly}). How can this help us? We know that
every $a$-connected induced subgraph left after deleting the transit
paths has no $K_p$ minor. This gives us a smaller excluded minor
to work with when we try to colour the region from its residual
lists. Such a colouring would contradict the uncolourability used
to choose the region.

Most vertices have large lists. For large $h$, the
difficulty is a small set $E$ of vertices that may have lost many
colours to neighbours in the history or on the transit paths, or
may have many forbidden colours.

Using colouring bounds for graphs of bounded order to control these
costs follows the principle of the Delcourt--Postle
reduction~\cite[Theorem~1.6 and Corollary~1.7]{ref9}.
The list-colouring implementation follows
OpenAI~\cite[Lemmas~4.5 and~7.2]{ref40}.
Two observations help us.
\begin{enumerate}[label=(\roman*)]
\item How can we colour $E$? As in Norin and
Steiner~\cite[Section~2.1]{ref38}, we start from the fractional
colouring bound of Reed and Seymour~\cite{ref43} when treating
graphs of bounded order. Liu~and~Luo~\cite[Lemma~4.1]{ref28} supply
the bounded-size independent-set sampling. Following Gu and
Xu~\cite[Lemma~2.3]{ref16}, we sample an independent set for each
colour and give that colour only to vertices in the sampled set whose
lists contain it, breaking ties arbitrarily.
If the expected fractional chromatic number of the uncoloured
graph stays too large, several independent repetitions help build
the very model we were looking for. Section~\ref{sec:smallgraphs}
develops this alternative using the failed-stage localisation and
predetermined matching tests of
OpenAI~\cite[Lemmas~2.6 and~3.4--3.6]{ref40}. The independent
repetitions supply disjoint vertex sets supporting local minor models.
The matching tests preserve connectivity in the complement of these
sets, so equally labelled branch sets can be joined there.
In particular, inside a core that is
not adequate, every set of at most $a^{1.25}$ vertices induces a
$\lceil23.4a\rceil$-choosable graph when $\log a\geq598$
(Lemma~\ref{root}).

\item What happens after we colour $E$? The few vertices with many
neighbours in $E$ may have smaller lists than the others.
For $\log p\geq599$, Lemma~\ref{mixed} lets us use lists of
size $42(p-1)$ even if up to $p^{1.295}$ of them have only $28p$
colours. If we cannot colour from these lists, we find a
$k$-connected induced subgraph containing a $K_p$ minor, where
$k=5p+\lfloor9p/16\rfloor>a$. This gives an adequate core by
Lemma~\ref{plane:four}. Why can we afford these smaller lists?
Inside the proof of Lemma~\ref{mixed} we find ourselves with a still
smaller excluded minor, of order $p_*=\lceil0.402p\rceil$. We can
then use the list colouring theorem at $p_*$. In the list colouring
proof this is our induction hypothesis. By the time we come to
colouring we have proved the list colouring theorem for
all orders.
\end{enumerate}

For colouring we can give a whole colour class a new name
at once. We use this freedom to colour $E$ and the uncoloured
transit vertices together. We rotate the colours through a common
palette until few vertices receive a forbidden colour. We split
each of these vertices off as a singleton and use Hall's theorem
to give the resulting pieces distinct colours, each allowed
throughout its piece.

With arbitrary lists there may be no colour common to a whole
class. We instead reserve colours at random. Reserving colours for
a small set while controlling losses outside that set follows
OpenAI~\cite[Lemmas~4.4--4.5]{ref40}. As in their proof, only
polynomially many exceptional exterior vertices require probabilistic
tests, keeping the estimates independent of the ambient graph order.
In our allocation, the vertices with the smallest lists get a larger
reserve. To limit the cost of this extra reserve, we include in $E$
all remaining vertices off the transit paths that have many neighbours
among those receiving it.

The numerical estimates work in different ranges. Section~\ref{sec:finite-range}
starts both proofs by finding clique minors directly in dense graphs.
Only for large $h$ do we need all the preceding ideas.

\subsection{Where the constants \texorpdfstring{$30$ and $34$}{30 and 34} come from}\label{subsec:strategy-constants}

Why does our proof give $30$ for colouring and $34$ for
list colouring? In both proofs we have
to find a region dense enough to serve as the hub. For this it
helps to know how many colours a vertex has left \emph{on average}.
When we come to colour the exceptional vertices from their lists,
we also need to know how many colours are left in the \emph{shortest}
list.

Suppose we start with $c(h-1)$ colours at each vertex.
To make the arithmetic easier to follow, we divide list sizes,
degrees and densities by $h$ and ignore terms that tend to zero
as $h$ grows.

\paragraph{Why $30$?}
Work backwards from the hub. Each label occurs on four lines,
so we need to join $4h$ path ends. The joining result in
Section~\ref{sec:joins} calls for density $4\cdot3.06352$ in our
units. We aim a little higher, at $12.27$.

How many colours does it take to force this density? Recall that
density is half the average degree. If a graph is minimally
uncolourable from its lists, each vertex has degree at least the
size of its list. Otherwise we could colour the other vertices
and then colour this one. This suggests asking for an average
list size of $2\cdot12.27=24.54$ in a fresh region.

We have already used $15.83$ colours to colour the history.
Fortunately, a vertex loses a colour only if one of its neighbours
in the history received that colour. In a large fresh region
Lemma~\ref{pack:averaged-incidences} bounds the average loss by
$6(1+0.008)=6.048$. So our first estimate for $c$ is
\[
  2\cdot12.27+6.048=30.588.
\]
This would leave us just short of proving the result with $30$.

Where can we save the missing $0.588$? Imagine colouring a
vertex $v$ last. Each neighbour can rule out one colour on the
list of $v$. But if two neighbours use the same colour, they rule
out at most one colour between them. And if a neighbour uses a
colour missing from the list of $v$, it rules out none.
The local colouring argument in Section~\ref{sec:local-estimate}
shows how to arrange enough such savings at many vertices.
In Lemma~\ref{hx:fresh-density-lemma} this replaces twice the
density by $2-\epsilon$ times the density, at a cost of
$1.01\epsilon$, where $\epsilon=0.0525$. The saving is
\[
  0.0525(12.27-1.01)=0.59115.
\]
Even allowing $0.00001$ for the remaining error in
Section~\ref{sec:colouring-theorem}, we need only
\[
  c>30.588-0.59115+0.00001=29.99686.
\]
This is how $30$ just fits.

\paragraph{Why $34$?}
For colouring, every colour we leave unused on the history
is available at \emph{every} remaining vertex. With arbitrary lists,
a colour we leave unused may not even be on the list of the vertex
where we need it. How can we make sure that even the smallest lists
are large enough?

Again work backwards, this time from the exceptional vertices
in Section~\ref{sec:list34} when $\log h>801$. A line has
$a$ labels, where $a$ is about $4h/13$. By Lemma~\ref{root}, we want to leave each
exceptional vertex that survives in the core
$23.4\cdot4/13=7.2$ colours in our units. We must allow another
$0.77$ for the precolouring and bans used to find the core.
The transit paths themselves need $2.848$ colours by
Lemma~\ref{four:assembly}(ii). To keep the paths from using the
colours we are saving for their exceptional neighbours, we give
them separate shares of the palette. Thus, just before colouring
the paths, we would like even the smallest list to have room for
\[
  2.848+0.77+7.2=10.818
\]
colours.

How many can we guarantee at that point? We first have to colour
the history. Some of its vertices must get $15.83$ colours from
a random reserve, and their lists may already have lost
$r=1.00002$ colours. So we put each colour in the reserve with
probability about $15.83/(c-r)$. A vertex outside the history
may lose its entire share of this reserve, as well as $r$ colours
from precolouring and bans. This leaves us with the estimate
\[
  c-r-\frac{15.83c}{c-r}
\]
for the shortest remaining list. We then use
Lemma~\ref{new:prefix-elimination} to precolour a small set of additional
vertices in the region. This limits the further loss from precolouring
and forbidden colours to $5.386$.

Now try $c=33$. Our estimate after colouring the history is below
$15.68$, so the guarantee before colouring the paths is below
$15.68-5.386=10.294$. This falls short of $10.818$. With $c=34$
the estimate after the history exceeds $16.68$, leaving us
$16.68-5.386=11.294$ colours. How should we divide them?

The transit paths need a little over a quarter of the shortest
list, since $2.848/11.294\approx0.252$. We set aside a share of
$0.28$ for the uncoloured transit vertices adjacent to $E$.
This leaves $0.72$ for the vertices with the smallest lists. It would be
expensive to let all of $E$ use so many colours, since we still
have to colour the neighbours of $E$.

Who really needs the larger share? Among the uncoloured vertices
off the paths, put in $D$ those with at least $6.06h$ neighbours
in the history, precoloured set and transit paths combined, or at
least $0.001h$ regional bans. Give these vertices the full $0.72$.

We form $E$ by adding to $D$ those other uncoloured vertices off
the paths with at least $2h$ neighbours in $D$. Since they are
outside $D$, they still have at least $34-6.06-0.002=27.938$
colours in our units before we colour the paths. To leave them
$7.2+0.77$ colours, we need a share of about $7.97/27.938\approx
0.285$. We give them $0.29$ out of the $0.72$.
Indeed, after allowing for the second precolouring and bans, we obtain
\[
 \begin{aligned}
 D\colon                &\quad 0.72\cdot11.294-0.77>7.36,\\
 E\setminus D\colon     &\quad 0.29\cdot27.938-0.77>7.33.
 \end{aligned}
\]
Both exceed the $7.2$ we wanted. Moreover, each vertex still to be
coloured outside $E$ has fewer than $2h$ neighbours in $D$. This is what lets us finish with the two list
lengths of Lemma~\ref{mixed}.

These calculations explain the choices in our proofs. They leave
open whether different choices could improve either bound.

\section{A simpler linear bound}\label{sec:simple}

Before proving the main results, this section shows how the ideas of
Section~\ref{sec:proof-strategy} combine into a complete proof of a
weaker bound. The proof below cites lemmas proved later in the paper,
but it uses no optimisation beyond them. We aim for a short argument
rather than a small constant. No exceptional vertex
needs special treatment, and the failure of a core leads straight to
induction on the order of the excluded minor. The end of the section
describes what the main proofs add to reach $30$ and $34$.

\begin{theorem}\label{simple:main}
For every integer $t\geq1$, every $K_t$-minor-free graph is
$221(t-1)$-choosable.
\end{theorem}

\begin{proof}
We induct on $t$. For $t=1$ the graph is empty. If $t\geq2$ and
$\log t<598$, Theorem~\ref{pre:kostochka} gives
\[
 \chi_\ell(G)\leq 9t\sqrt{\log t}+1<221(t-1).
\]
Indeed, for $t\leq1000$ use $\log t<9$ and $t\leq2(t-1)$.
For $t>1000$ use $9\sqrt{598}<220.5$.

Now suppose that $u:=\log t\geq598$ and that a $K_t$-minor-free
graph $G$ has lists of size $b:=221(t-1)$ that admit no colouring.

\paragraph{Finding connected subgraphs.}
We use the following observation three times. Suppose we have
uncolourable lists of size at least $q$, where $q\geq4k$ and
$k\geq1$ are integers. Take a minimally $k$-non-extendable set
and let $H$ be the graph it induces. Such a set exists since the
empty template witnesses non-extendability of the whole graph
(Section~\ref{sec:fixed-lists}).
By Lemma~\ref{new:list-minimal-density}, $H$ is $k$-connected.
Moreover,
\[
 \chi_\ell(H)>q-3k.
\]
Indeed, take a witnessing template $(P,f,B)$ on $H$. Delete $P$
and remove from each remaining list the bans and the colours of
precoloured neighbours. By~\eqref{pre:template-cost}, we lose at
most $|P|+|B(v)|<3k$ colours at each vertex $v$. A colouring from
the remaining lists would extend $f$ and respect the bans.
Thus even $H-P$ is not $(q-3k)$-choosable.

Apply the observation with $q=b$ and $k=4t$ to obtain $M$ with
$\chi_\ell(M)>208t$, since $b>220t$. By the same lemma, an unprecoloured vertex has
degree at least $b-4t$, so $v(M)>216t$ and
$d(M)>(b/2)(1-8t/v(M))>105t$. Thus
Corollary~\ref{hub:dense-connected} gives the joining property needed in
Lemma~\ref{four:assembly}. Namely, $M$ realises every partition of
at most $4t$ terminals with at most $t$ nonsingleton parts.

\paragraph{Finding the regions.}
Fix uncolourable lists of size $208t$ on $M$. Call a region qualifying
if it is $d$-connected, where $d=\lceil2.154t\rceil$, and has list
chromatic number greater than $173t$. Such a region contains a
subgraph of minimum degree at least $173t$, since otherwise we
could delete vertices of smaller degree one by one and colour in
reverse order. Its density is at least $173t/2>12.27t$, as required
for the districts and the hub. As in Section~\ref{sec:four}, we apply Theorem~\ref{pack:forest-packing} with $27$ saved regions.
To obtain fourteen disjoint qualifying regions, we need only find
one outside each allowed history.

Apply Lemma~\ref{pack:history-decomposition} to the history, including
the reserved vertices in the seed. Put $A=A_t(0.02)$. The size
estimates in Section~\ref{sec:list34} give
\[
 (1+A)\max\{|X|,B_{\rm hist}\}<10^{56}tu^6<t^{1.28}.
\]
We need to control the colours used on $X$, since a vertex outside
$X\cup Y$ has fewer than $6.06t$ neighbours in $Y$ but may see all of $X$.

Reserve each colour independently with probability $1/10$.
Test the number of reserved colours at every vertex of $X$ and at
every vertex outside $X\cup Y$ with at least $1.02t$ neighbours in $X$.
By Lemma~\ref{del:incidence} there are at most $(1+A)|X|<t^3$
tests. Each count has mean $20.8t$, so Lemma~\ref{pre:simultaneous-reservation}
lets us make every count lie between $20t$ and $21t$, since $t^{0.9}<0.2t$.

Colour $X\cup Y$, restricting only the vertices of $X$ to reserved
colours. If this is impossible, take a smallest induced subgraph
$J$ that cannot be coloured from these lists. Put $Z=V(J)\cap Y$.
Every vertex of $Z$ still has its full list, so it has degree at
least $208t$ in $J$, since otherwise we could colour it last.
If $|Z|>\max\{B_{\rm hist},A|X|\}$, summing these degrees and using~\eqref{pack:history-density} and
Lemma~\ref{del:incidence} gives
\[
 208t|Z|\leq 2e(M[Z])+e_M(X,Z)<(2\cdot7.56+1.02)t|Z|,
\]
a contradiction. Otherwise
\[
 v(J)\leq |X|+|Z|\leq(1+A)\max\{|X|,B_{\rm hist}\}<t^{1.28}.
\]
Every list on $J$ has at least $20t$ colours, so
Proposition~\ref{koenig-five:small-list} colours $J$.

Each remaining vertex loses at most $21t$ colours to $X$.
Indeed, we tested its list or it has fewer than $1.02t$ neighbours
in $X$. It loses fewer than $6.06t$ further colours to $Y$. The remaining lists are uncolourable and have
size at least $180t$. Our observation with $k=d$ gives a qualifying
region since $180t-3d>173t$.

\paragraph{The failed line.}
Lemma~\ref{four:assembly} chooses one of the fourteen regions as
a hub and assigns the thirteen lines of $\mathrm{PG}(2,3)$ to the
others. If every line had an adequate core avoiding its transit paths,
we would obtain a $K_t$ minor. Thus for some line of load $a$ with
$|a-4t/13|<4$, no $a$-connected induced subgraph of $M[R\setminus W]$
is adequate for that line. Here $R$ is its region and $W$ is the
vertex set of its shortest transit system. By Lemma~\ref{plane:four},
every such subgraph therefore excludes a $K_p$ minor for
$p=\lceil0.539t\rceil$.

Take uncolourable lists of size $173t$ on $M[R]$.
Colour $W$ from them, using Lemma~\ref{four:assembly}(ii).
Each remaining vertex has at most three neighbours on each of the
at most $d-a$ paths by Lemma~\ref{path:geodesic}. Deleting their
colours leaves uncolourable lists of size at least $167t$, since
$3(d-a)<6t$. Our observation with $k=a$ gives an $a$-connected
induced subgraph of $M[R\setminus W]$ with list chromatic number
greater than
\[
 167t-3a>166t>221(p-1).
\]
This contradicts the induction hypothesis at $p<t$.
\end{proof}

\paragraph{What the main proofs add.}
The constant $221$ comes from applying Theorem~\ref{pre:kostochka}
up to $\log t=598$. How few colours would the induction step alone
require? Suppose we could prove $c(t-1)$-choosability for all
$\log t<598$, with $c=63$ or even $c=58$.

For $\log t\geq598$ put $b=c(t-1)$. Choose $M$ as before.
In both cases $v(M)>53t$ and $d(M)>28.9t(1-8/53)>24t$,
so we still have the joining property. Now we must save colours
at each step. In particular, we keep the original lists and the
witnessing template on $M$.

Apply Proposition~\ref{research:joint-history} as in
Section~\ref{sec:list34}, with $k_0=4t$, $q=15.83t$, $q_1=q_0$,
$\eta=10^{-5}$, $S_0=\varnothing$, $b_0=B_{\rm hist}$ and
$N_{\rm small}=t^{1.40}$. Indeed, $b-12t>q_0$,
Proposition~\ref{koenig-five:small-list} gives~(2), and the same
history and size estimates as in Section~\ref{sec:list34} give~(3)
and~(4). In both cases
\[
 p_Mb=(15.83t+t^{0.9})\frac{b}{b-1.00002t}<17t.
\]
Substituting the two values of $b$ in~\eqref{research:joint-floor}
leaves more than $45.91t$ and $40.89t$ colours, respectively.
Take a minimally $d$-non-extendable region $R$ for these lists
and keep its witness. By Lemma~\ref{new:list-minimal-density},
$M[R]$ is $d$-connected and each unprecoloured vertex has degree
greater than $38t$. Thus $d(M[R])>19t(1-4.31/38)>12.27t$.
These properties suffice for the same packing and assembly.

For $c=63$, apply Lemma~\ref{new:prefix-elimination} at $d$ in
the failed region, colour the remaining vertices of $W$, and
minimise at $a$ off the coloured set. Apply the same lemma at $a$
in the resulting core. The three losses are bounded by
$2.5d<5.386t$, $3(d-a)<5.541t$ and $2.5a<0.77t$, respectively.
This leaves more than
\[
 (45.91-5.386-5.541-0.77)t>63(p-1)
\]
colours. This closes the induction for $c=63$. The last
inequality leaves little room to spare. How can we reduce the
cost of colouring the paths?
\begin{itemize}
\item For $c=58$, applying Lemma~\ref{new:prefix-elimination} at $d$
leaves more than $(40.89-5.386)t>35.50t$ colours.
Use the reservation argument of
Section~\ref{sec:mixed}, now reserving each colour with probability
$1/12$. The paths need only $\lceil2.848t\rceil$ colours, and
$35.50t/12-t^{0.9}>\lceil2.848t\rceil$. For each remaining
vertex with at least $3.06t$ neighbours on the paths we test its
unreserved colours and the reserved colours of its uncoloured
path neighbours, just as in Lemma~\ref{research:list-transit-core}.
The same count gives fewer than $t^3$ tests, each of mean at most
$58t$. Such a vertex keeps its unreserved colours, while each
other vertex loses fewer than $3.06t$ colours to path neighbours.
Minimise at $a$ as before. After applying
Lemma~\ref{new:prefix-elimination} at $a$, we have more than
\[
 \min\{11(35.50t)/12-t^{0.9},\,35.50t-3.06t\}-0.77t>58(p-1)
\]
colours, closing the induction for $c=58$.
\item Most vertices of the core keep long lists. A small exceptional
set $E$ loses many colours to the history, the transit paths or the
bans. Lemma~\ref{root} colours $E$ inside a core that is not adequate,
from only $\lceil23.4a\rceil$ colours, with no induction. Lemma~\ref{mixed}
then colours the rest from lists of two lengths. Its proof uses the
$34(h-1)$ bound of Theorem~\ref{list:main} inductively at a
smaller scale.
\item With the core no longer binding, the hub becomes the
bottleneck. The local estimate of Section~\ref{sec:local-estimate}
replaces twice the density by $1.9475$ times the density, as
explained in Section~\ref{subsec:strategy-constants}.
\end{itemize}
For ordinary colouring, a colour left unused on the history is
available at every remaining vertex. This common unused palette lets
us recolour the transit paths and exceptional vertices together by
rotation and Hall's theorem, avoiding the random reserves that force
$34$, and leads to $30$.

\section{How a dense graph joins prescribed sets}\label{sec:joins}

This section develops the joining and rooting tools used in the final assembly.

At the hub, the four paths for each label end at four distinct
terminals. We must join the terminals of each label by a tree, with
different labels using disjoint trees. Thus we have $4h$ terminals
but only $h$ trees to build.

More generally, suppose we have at most $m$ terminals and at most
$a$ nonsingleton parts in their prescribed partition. For $m\geq5$
and $4a\leq m$, Lemma~\ref{hx:mass} shows that a
$(3m+10)$-massed pair $(G,R)$ suffices when $R$ is the set of terminals.
The restriction on the number of parts matters. Knittedness would
allow $\lfloor m/2\rfloor$ pairs. We need only $a=h$ nonsingleton
parts, both when $m=4h$ and when $m=5h+\lfloor9h/16\rfloor$.

We reduce a minimal counterexample to a closed neighbourhood with high
minimum degree after compensating for missing edges between roots
(Subsection~\ref{subsec:joins-minimal}). Inside this neighbourhood
we connect terminals by a forest, minimising first its number of
components and then its order subject to a size bound
(Subsection~\ref{subsec:joins-forests}). The vertices left unused by
such forests give a knitted subgraph by the theorem of Liu, Rolek and
Yu~\cite{refLRy2019}. The key is to take the union of the unused sets
over several optimal forests to reach the required minimum degree
(Subsection~\ref{subsec:joins-massed}). Subsection~\ref{subsec:joins-rooted}
independently proves the rooted-model theorem used in the non-hub regions.

\subsection{Minimal rooted-pair reduction}\label{subsec:joins-minimal}
We adapt Wollan's minimal rooted-pair and rigid-separation
reductions~\cite[Theorems~2.1--2.2]{ref54} to restricted partitions.
Let $G$ be a graph and let $(S_i:i\in I)$ be a family
of pairwise disjoint nonempty vertex sets of $G$.
Recall that a realisation of these groups consists of pairwise
disjoint connected vertex sets $(T_i:i\in I)$ with $S_i\subseteq T_i$.
For a nonnegative integer $a$, a partition is
\defn{$a$-admissible} if at most $a$ parts have size at
least $2$. A terminal set $X$ is
\defn{$a$-good} if every $a$-admissible partition of $X$ has a realisation.
Note that in an $m$-knitted graph every set of at most $m$ vertices is $a$-good, since a smaller terminal set can be padded to size $m$ with singleton parts whose realising sets are then discarded.

A separation $(A,B)$ of a graph $H$ is \defn{rigid}
for $a$ if $A\cap B$ is $a$-good in $H[B]$.
We use the same argument three times to move terminals along paths.

\begin{lemma}\label{crit48:open-transport}
Suppose $X$ is not $a$-good in $H$, and $B\subseteq V(H)$ with
$|B|\geq |X|$. Take a maximum family of disjoint $X$--$B$ paths,
stopped at first entry into $B$, with ends $Y$ in $B$.
If $Y$ is $a$-good in $H[B]$, then a minimum $X$--$B$ separator $Z$
has size less than $|X|$. Moreover, if $Q$ is the set reachable from
$X\setminus Z$ in $H-Z$, then $(Q\cup Z,V(H)\setminus Q)$ is a
non-trivial rigid separation.
\end{lemma}
\begin{proof}
By Menger's theorem~\cite{ref33}, each path meets $Z$ exactly once.
If $|Z|=|X|$, transport any $a$-admissible partition of $X$ along
the paths to $Y$, realise it in $H[B]$ and attach the paths.
This contradicts the choice of $X$.

Now $Q$ misses $B$, and the final segments from $Z$ to $Y$ avoid
$Q$, since otherwise we could reach $B$ without meeting $Z$.
The same transport along these segments makes $Z$ $a$-good in $H-Q$.
Both sides are non-trivial since $|Z|<|X|\leq|B|$.
\end{proof}

The next lemma finds a vertex whose closed neighbourhood has high
degree after compensating for missing edges between roots.

\begin{lemma}\label{crit48:minimal-pair}
Let $M$, $m$, $a$ be nonnegative integers with $1\leq m\leq M$.
Suppose that there is an $M$-massed pair $(H,X)$ with $|X|\leq m$ such that $X$ is not $a$-good in $H$.
Choose such a pair $(H,X)$, where $H$ is a graph and $X\subseteq V(H)$,
with minimum number of vertices and, subject to that, minimum
$\rho_H(V(H)\setminus X)$.
Then:
\begin{enumerate}
\item there is no non-trivial rigid separation $(A,B)$ with
$X\subseteq A$ and $|A\cap B|\leq|X|$.
\item some $v\notin X$ satisfies $M+1\leq d_H(v)\leq2M$.
\item for the vertex $v$ in~\textup{(2)}, put
$\defmath{J}:=H[N_H[v]]$. Every $u\in V(J)$ satisfies
\[
 M+1\leq d_J(u)+
 |\{w\in X\cap N_H[v]:w\ne u,\ uw\notin E(J)\}|,
\]
and $d_J(u)\geq M+1$ whenever $u\notin X$.
\end{enumerate}
\end{lemma}

\begin{proof}
We write $X$ for the roots, $\defmath{N}:=V(H)\setminus X$ for the non-roots, and
$\defmath{\rho(Y)}:=\rho_H(Y)$.
We first exclude non-trivial rigid separations of order at most $|X|$.
We then contract and delete non-root edges to determine $\rho(N)$ and bound common neighbourhoods.
Finally, averaging degrees over $N$ gives a vertex $v$ satisfying~(2), and the contraction bound gives~(3).
The set $N$ is nonempty by the strict first mass condition~(M1), and $X$
is nonempty because the empty terminal set is $a$-good.
Throughout this proof, ``good'' means $a$-good.

We first record two elementary tools that will be used repeatedly.

\paragraph{Completion and gluing.}
Suppose $(A,B)$ is a separation of $H$, $Z:=A\cap B$ is good in $H[B]$,
and $X\subseteq A$. Complete $Z$ to a clique in $H[A]$.
If $X$ is good in this completed graph, then $X$ is good in $H$.
Indeed, take a realisation of a prescribed partition of $X$ in the
completed graph on $A$, shrinking every branch for a singleton terminal
part to that singleton. For each branch meeting $Z$, collect its
vertices of $Z$ into one part, and add the unused vertices of $Z$ as
singleton parts. This partition of $Z$ has at most $a$ nonsingleton parts.
Only a branch for an original nonsingleton part can produce a nonsingleton part of $Z$. Realise this new partition in $H[B]$. Replacing all completed edges in each $A$-side branch by the corresponding $B$-side branches yields pairwise disjoint connected sets in $H$ containing the original parts,
since $A$ and $B$ intersect only in $Z$.

\paragraph{A smallest mass violation.}
In any rooted graph $(J_0,Y)$, call a non-trivial separation $(C,D)$
a \defn{violation} if $Y\subseteq C$, $|C\cap D|<|Y|$, and
\[
 \rho_{J_0}(D\setminus C)>M|D\setminus C|.
\]
Among violations choose one with $|D|$ minimum. Then
$(J_0[D],C\cap D)$ is $M$-massed. Its first condition~(M1) is the displayed
inequality. Any violation $(C',D')$ of~(M2) for $(J_0[D],C\cap D)$ lifts to a
violation $(C\cup C',D')$ in $J_0$, with $D'\setminus(C\cup C')=D'\setminus C'$ and $|D'|<|D|$.
The incident edge counts agree because no edge from $D'\setminus C'$ leaves $D$. This contradicts the
minimality of $|D|$. In our applications below, $|D|<v(H)$ and
$|C\cap D|\leq m$, so $C\cap D$ is $a$-good in $J_0[D]$ by
the minimality of $v(H)$.

\paragraph{Excluding rigid separations of order at most $|X|$.}
Suppose a non-trivial rigid separation of order at most $|X|$ exists. Choose $(A,B)$ with $X\subseteq A$, $\defmath{Z}:=A\cap B$ good in $H[B]$, $|Z|\leq|X|$, and $|A|$ minimum.

First suppose $|Z|=|X|$. Apply Lemma~\ref{crit48:open-transport}
to $X$ and $B$. The paths first enter $B$ in $Z$, so their ends
are $a$-good in $H[B]$ by adding singleton parts for unused vertices
of $Z$. The new separator lies in $A$ since each of its vertices
lies on a stopped path. Its size is less than $|Z|$, so the new first
side omits some vertex of $Z$ and is properly contained in $A$,
contradicting minimality.

It remains to exclude $|Z|<|X|$. Complete $Z$ to a clique in $H[A]$,
obtaining a graph $J_0$ on $A$ with roots $X$. Since $(A,B)$ is non-trivial, $|A|<v(H)$. By completion and gluing, $X$ is not $a$-good in $J_0$. The edges of $H$ meeting $N$ partition into those meeting $B\setminus A$ and those inside $H[A]$ meeting $A\setminus X$, so
\[
 \rho_H(N)=\rho_H(B\setminus A)+\rho_{H[A]}(A\setminus X).
\]
By~(M2) for $(H,X)$, the first term is at most $M|B\setminus A|$, whereas~(M1) gives $\rho_H(N)>M|N|=M|B\setminus A|+M|A\setminus X|$. Hence $\rho_{H[A]}(A\setminus X)>M|A\setminus X|$, and completing $Z$ can only increase this count.
Thus $(J_0,X)$ satisfies~(M1).
The graph $J_0$ has fewer vertices than $H$, and $X$ is not $a$-good in $J_0$.
By minimality, $(J_0,X)$ cannot be $M$-massed.
Choose a violation $(C,D)$ with $|D|$ minimum, and write $Y:=C\cap D$.
By the smallest-violation observation, $Y$ is good in $J_0[D]$.
Because $Z$ is a clique in $J_0$, $Z\subseteq C$ or $Z\subseteq D$.
If $Z\subseteq C$, then $(C\cup B,D)$ is a separation of $H$ with separator $Y$, where $|Y|<|X|$.
The set $D\setminus C$ avoids $Z$.
Completing $Z$ therefore did not change the number of edges incident with $D\setminus C$.
Thus $\rho_H(D\setminus C)>M|D\setminus C|$, contrary to~(M2) for $(H,X)$.
If $Z\subseteq D$, completion and gluing applied to $J_0[D]$ and
$H[B]$ makes $Y$ good in $H[D\cup B]$.
Thus $(C,D\cup B)$
is a non-trivial rooted rigid separation of order $|Y|<|X|$ with
$|C|<|A|$, again contradicting the choice of $A$. This proves~(1).

From part~(1) of the lemma we deduce that for every non-trivial rooted
separation $(A,B)$ of $H$ with $|A\cap B|\leq|X|$,
\begin{equation}\label{crit48:far-obstruction}
 \rho_H(B\setminus A)\leq M|B\setminus A|.
\end{equation}
Otherwise $(H[B],A\cap B)$ satisfies~(M1).
If this pair is $M$-massed, minimality of $v(H)$ makes $A\cap B$ good in $H[B]$, contrary to~(1).
If the pair is not $M$-massed, choose a violation $(C,D)$ with $|D|$ minimum.
By the smallest-violation observation and minimality of $v(H)$, $C\cap D$ is $a$-good in $H[D]$.
Lifting $(C,D)$ across $A$ then gives a non-trivial rooted rigid separation of $H$ of order less than $|A\cap B|\leq|X|$.
This again contradicts~(1).

\paragraph{Contracting and deleting a non-root edge.}
Let $uv\in E(H)$ be any edge with $v\notin X$.
Contract $uv$ into a vertex named $u$, leaving the root set $X$ intact.
We claim that the contracted pair satisfies~(M2). If not, choose a violation $(C,D)$ in the contracted graph with $|D|$ minimum.
Then $Y:=C\cap D$ is good in the subgraph induced by $D$ in the contracted graph. Expand the contracted vertex back to $\{u,v\}$ to lift $(C,D)$ to a separation of $H$. If $u\notin Y$, the lifted separator is still $Y$, of order less than $|X|$.
A realisation on the far side lifts through the edge contraction, so this separator is rigid, contrary to~(1).
If $u\in Y$, the lifted separator has order $|Y|+1\leq|X|$.
The far-side set $D\setminus C$ is unchanged, and uncontracting cannot decrease the number of edges incident with this set.
The lifted separation therefore contradicts~\eqref{crit48:far-obstruction}.
This proves the claim.

If $X$ were $a$-good in the contracted graph, then lifting realisations
through the contraction would make $X$ $a$-good in $H$, since $v\notin X$.
Thus $X$ is not $a$-good in the contracted graph. Minimality of $v(H)$
and~(M2) force~(M1) to fail in the contracted pair. Put
\[
 \defmath{c(u,v)}:=\begin{cases}
  |\{w\in X\cap N_H(v):w\ne u,\ uw\notin E(H)\}|&u\in X,\\
  0&u\notin X.
 \end{cases}
\]
Contracting $uv$ reduces $|N|$ by $1$ and decreases $\rho(N)$ by exactly
$1+|N_H(u)\cap N_H(v)|+c(u,v)$, where the terms count the contracted edge, merged edges to common neighbours, and newly formed root--root edges (when $u\in X$) that no longer meet $N$. Since $\rho(N)\geq M|N|+1$ before contraction and $\rho\leq M(|N|-1)$ afterwards, integrality gives
\begin{equation}\label{crit48:contraction-loss}
 |N_H(u)\cap N_H(v)|+c(u,v)\geq M.
\end{equation}
In particular, $d_H(v)\geq 1+|N_H(u)\cap N_H(v)|+c(u,v)\geq M+1$ whenever $v\notin X$ has at least one neighbour $u$. If $v\in N$ were isolated, then $X$ would not be $a$-good in $H-v$, and $(H-v,X)$ would satisfy both mass conditions. This would contradict the minimality of $v(H)$. Hence every $v\in N$ has $d_H(v)\geq M+1$. Since $|X|\leq m\leq M$, every $v\in N$ has a neighbour in $N$, so $|N|\geq2$ and a non-root--non-root edge $uv$ exists.

For any edge $uv$ with $u,v\in N$, \eqref{crit48:contraction-loss} gives
$|N_H(u)\cap N_H(v)|\geq M\geq|X|$. Deleting $uv$ cannot create a
new rooted separation of order less than $|X|$.
Indeed, if $u\in A\setminus B$ and $v\in B\setminus A$ for a new separation $(A,B)$, all $|N_H(u)\cap N_H(v)|$ common neighbours would lie in the separator. Deleting $uv$ therefore preserves~(M2) and $|V(H)|$, while reducing $\rho(N)$ by $1$. The set $X$ is not $a$-good in $H-uv$, since deleting an edge cannot create a realisation of a partition. By the choice of $(H,X)$ with minimum $\rho(N)$ among pairs with the fewest vertices, $(H-uv,X)$ fails~(M1), which forces
\[
 \rho_H(N)=M|N|+1.
\]

\paragraph{Degree bounds in the closed neighbourhood.}
There is at least one edge between $X$ and $N$, as otherwise $(X,N)$ would be a non-trivial rooted rigid separation with empty separator, contradicting~(1). Thus $e_H(X,N)\geq1$, and
\[
 \sum_{w\in N}d_H(w)=2\rho_H(N)-e_H(X,N)\leq2M|N|+1.
\]
Since $|N|\geq2$, some $v\in N$ satisfies $M+1\leq d_H(v)\leq2M$, proving~(2).

Finally, set $J:=H[N_H[v]]$. For any $u\in V(J)\setminus\{v\}$, we have
$d_J(u)=1+|N_H(u)\cap N_H(v)|$. Applying~\eqref{crit48:contraction-loss} to the edge $uv$ gives $d_J(u)\geq M+1$ if $u\notin X$, and $d_J(u)+c(u,v)\geq M+1$ if $u\in X$, where $c(u,v)$ counts precisely the roots in $N_H[v]\setminus\{u\}$ nonadjacent to $u$ in $J$. Since $d_J(v)=d_H(v)\geq M+1$, this establishes~(3).
\end{proof}

\subsection{Terminal forests and exchange bounds}\label{subsec:joins-forests}

We now develop the optimal-forest exchange arguments, adapting the method of Liu, Rolek and Yu~\cite{refLRy2019}.
Let $(S_i:i\in I)$ be a family of pairwise disjoint nonempty sets of terminal vertices in a graph $G$. We wish to connect each $S_i$ into a single connected subgraph while keeping different indices disjoint.
At an intermediate stage, each $S_i$ may still be split among several connected pieces.
\begin{itemize}
\item A \defn{partial terminal forest} for $(S_i:i\in I)$ is constructed as follows.
For each \defn{owner} $i\in I$, partition $S_i$ into nonempty sets $S_{i,1},\ldots,S_{i,r_i}$.
For each part, choose a connected vertex set $C_{i,j}\subseteq V(G)$ that is inclusion-minimal subject to containing $S_{i,j}$.
All the sets $C_{i,j}$ must be pairwise disjoint.
These sets are the \defn{components} of the partial terminal forest.
Every leaf of a spanning tree of $G[C_{i,j}]$ belongs to $S_{i,j}$.
The forest is a full realisation precisely when every owner has $r_i=1$.
\item Given an integer vertex bound $b\geq0$, an \defn{optimal forest} is a partial terminal forest with at most $b$ vertices in total that minimises the total number of components $\sum_{i\in I} r_i$ and, subject to that, minimises the total number of vertices.
\item An owner $i$ is \defn{complete} if $r_i=1$ and $|S_i|\geq2$.
Every other owner is \defn{incomplete}, including an owner with one terminal.
\end{itemize}

\begin{lemma}\label{crit48:forest-exchange}
Let $G$ be a graph, let $(S_i:i\in I)$ be a family of pairwise
disjoint nonempty terminal sets, and let $b\geq0$ be an integer.
Suppose a partial terminal forest with at most $b$ vertices exists.
Choose an optimal forest with at most $b$ vertices, let $F$ be its vertex set, and let $F_i$ be the
union of its components owned by $i$. Then
every $u\notin F$ satisfies
\[
 |N_G(u)\cap F_i|\leq |S_i|+
 \begin{cases}
 1&\text{if $i$ is complete},\\
 0&\text{otherwise}.
 \end{cases}
\]
If equality holds for a complete owner $i$, one can replace a
nonterminal neighbour of $u$ in $F_i$ by $u$ and obtain another optimal
forest without changing the other components.
If a path of length $\ell$ joins two distinct components of the same
owner and has all its internal vertices outside $F$, then
\[
 b+2\leq |F|+\ell.
\]
\end{lemma}

\begin{proof}
Fix $u\notin F$ and an owner $i$. A component of owner $i$ is \defn{active} if the component meets $N_G(u)$. Let $A$ be the union
of the active components, let $Z$ be their terminals, and put
$q:=|N_G(u)\cap A|$. If there are no active components, $q=0$.
Otherwise, for each $z\in Z$, choose inside its component a path from
$z$ to $N_G(u)$, stopping at its first vertex of $N_G(u)$, and let $C$
be the union of these paths. Then $C\cup\{u\}$ is connected
and contains $Z$. Each of the $|Z|$ paths contains exactly one
vertex of $N_G(u)$, so $|C\cap N_G(u)|\leq|Z|$, leaving at least $q-|Z|$ vertices of $N_G(u)\cap A$ outside $C$. Hence $|C|\leq |A|-q+|Z|$, and pruning $C\cup\{u\}$ to an inclusion-minimal connected
set $T$ containing $Z$ gives
\[
 |T|\leq |C\cup\{u\}|\leq|A|-q+|Z|+1,
 \qquad\text{or equivalently}\qquad |T|+q\leq|A|+|Z|+1.
\]
Moreover, $T$ is disjoint from every inactive component and from
every other owner's components.

If at least two components are active and $q>|Z|$, replacing the
active components by $T$ uses at most $|A|$ vertices and reduces the component count, a contradiction. Thus
$q\leq|Z|$ in this case. If just one component is active and
$q>|Z|+1$, the replacement preserves the component count and reduces
the vertex count, again a contradiction. Hence $q\leq|Z|+1$ always, with $q\leq|Z|$ when at least two components are active. If $r_i\geq2$ and only one component is active, then $Z\subsetneq S_i$, so $q\leq|Z|+1\leq|S_i|$. If owner $i$ is complete, the bound is $|S_i|+1$. For a singleton owner, inclusion-minimality forces its only component to be that terminal, giving $q\leq1=|S_i|$ directly.

When $i$ is complete and $q=|S_i|+1$, the set $C$ omits at least
one neighbour of $u$ in $A=F_i$. Since $T\subseteq C\cup\{u\}$ and
optimality forces $|T|=|A|$, exactly one vertex of $A$ is omitted and
$u$ enters. The omitted neighbour is a nonterminal since $S_i\subseteq T$.

Finally, joining the two components by the path and pruning their union to an inclusion-minimal connected set containing their terminals replaces two components by one using at most $|F|+\ell-1$ vertices. Minimality of the component count therefore forces $|F|+\ell-1>b$, giving $b+2\leq|F|+\ell$.
\end{proof}

We use the following minimum-degree theorem for the unused vertices.

\begin{theorem}[Liu, Rolek and Yu~{\cite[Theorem~2]{refLRy2019}}]\label{pre:lry}
Let $m\geq5$ be an integer. Every graph $H$ with $v(H)\geq2m+3$ and
$\delta(H)\geq\frac{v(H)+m}{2}-1$ is $m$-knitted.
\end{theorem}

\subsection{Main massed joining lemma and density variants}\label{subsec:joins-massed}
\begin{figure}[htbp]
\centering
\begin{tikzpicture}[
  box/.style={draw,rounded corners=3pt,line width=0.6pt},
  term/.style={circle,draw=black,fill=black,inner sep=1.5pt},
  vert/.style={circle,draw=black,fill=white,inner sep=1.6pt},
  mvert/.style={circle,draw=Maroon,fill=Maroon!15,line width=0.7pt,inner sep=1.6pt},
  font=\small,>=latex]
\draw[box,fill=gray!5] (-4.4,-2.05) rectangle (0.9,2.35);
\node[below right] at (-4.3,2.28) {$V(F)$ ($F\in\mathcal F_0$)};

\draw[rounded corners=2pt,draw=gray!70,dashed] (-4.1,0.55) rectangle (-0.8,1.65);
\node[font=\footnotesize,gray!80!black] at (-2.45,1.45) {split part};
\node[term,label=below:{$x$}] (x) at (-3.5,0.92) {};
\node[term,label=below:{$y$}] (y) at (-1.4,0.92) {};
\draw[line width=0.7pt] (x)--(-3.0,1.12);
\draw[line width=0.7pt] (y)--(-1.9,1.12);

\draw[rounded corners=4pt,draw=Navy!70,fill=Navy!5] (-4.1,-1.85) rectangle (0.6,0.25);
\node[below right,Navy,font=\footnotesize] at (-4.0,0.18) {component $T$ ($s$ terminals)};
\node[term] (s1) at (-3.5,-1.5) {};
\node[term] (s2) at (-2.1,-1.6) {};
\node[term] (s3) at (-0.22,-1.67) {};
\node[mvert,label={[font=\small]above left:{$w'$}}] (wp) at (-1.75,-0.85) {};
\node[vert] (n1) at (-3.0,-1.0) {};
\node[vert] (n2) at (-0.5,-1.0) {};
\draw[line width=0.8pt] (s1)--(n1)--(wp)--(s2) (wp)--(n2)--(s3);

\draw[box,fill=gray!12] (1.6,1.56) rectangle (6.45,2.35);
\node[font=\footnotesize,align=center] at (4.025,1.955) {excluded from $U$:\\$Z$ ($|Z|\leq1$) and $N_J(z)\setminus S$};

\draw[box,draw=Maroon,fill=Maroon!6] (1.6,-2.05) rectangle (6.45,1.38);
\node[below right,Maroon] at (1.7,1.30) {$U=\bigcup_{F\in\mathcal F_0}(W_F\setminus Z)$};
\draw[dashed,draw=black!60,rounded corners=3pt] (1.85,-1.75) rectangle (4.05,0.75);
\node[font=\footnotesize,below right] at (1.92,0.68) {$W_F\setminus Z$};
\node[mvert,label=right:{$u$}] (u) at (2.8,-0.35) {};
\node[mvert,dashed,label={[font=\footnotesize,yshift=2pt]above:{$w'\in W_{F'}\setminus Z$}}] (wp2) at (5.2,-0.9) {};

\draw[Navy,line width=0.65pt] (u) .. controls (0.95,-2.65) and (-2.8,-2.62) .. (n1);
\draw[Navy,line width=0.65pt] (u) to[bend right=6] (wp);
\draw[Navy,line width=0.65pt] (u) to[bend left=3] (n2);
\draw[Navy,line width=0.65pt] (u) to[bend left=8] (s2);

\draw[->,Maroon,line width=1.0pt,dashed] (wp) to[out=-60,in=-155] node[below,font=\footnotesize] {swap $w'\leftrightarrow u$ moves $w'$ into $U$} (wp2);
\end{tikzpicture}
\caption{The exchange in Lemma~\ref{hx:mass}, shown for $s=3$.
Black vertices are terminals.
The two marks labelled $w'$ denote the same vertex, which belongs to both $V(F)$ and $U$.}
\label{fig:exact-tree-exchange}
\end{figure}
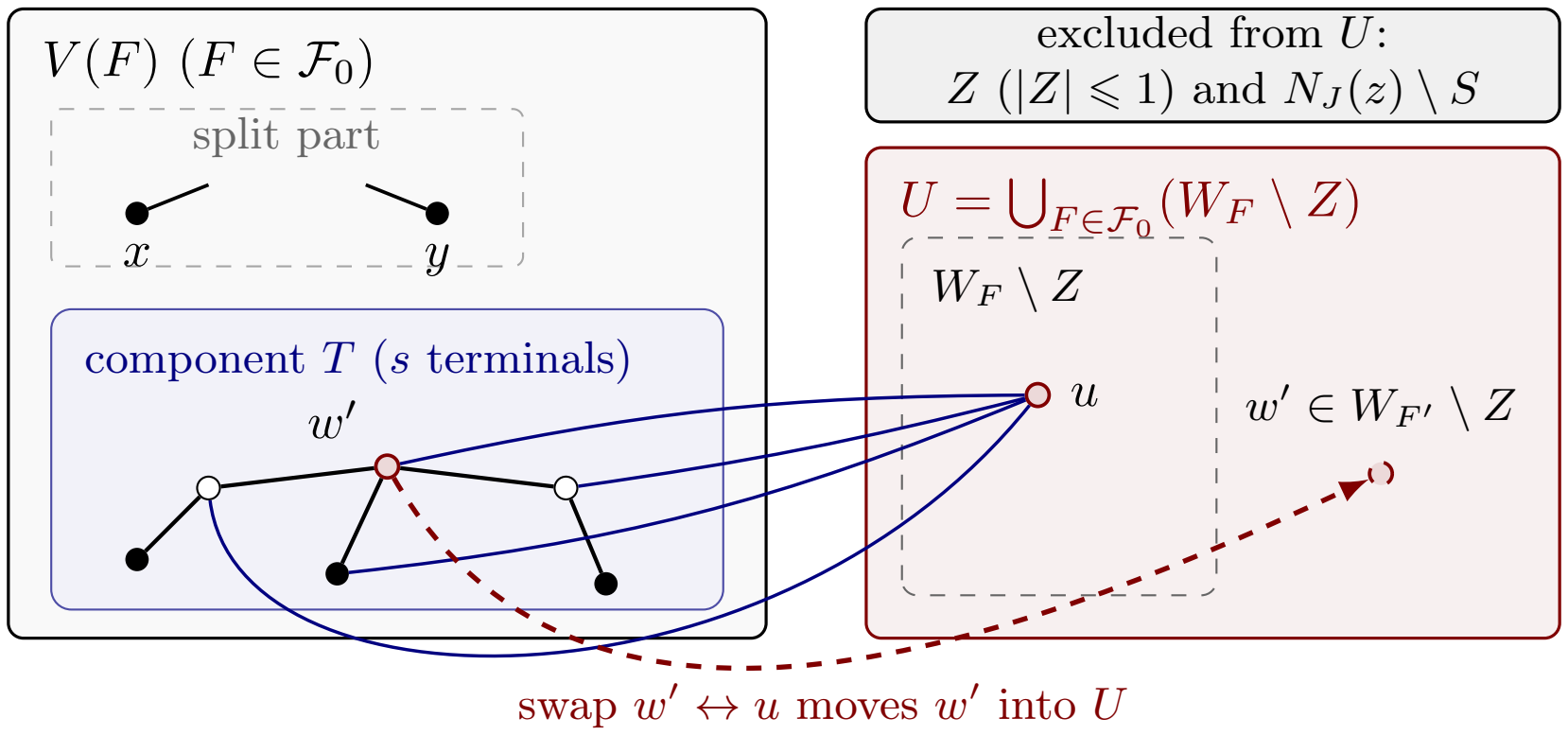

We now combine the minimal-pair reduction with the forest exchange argument to prove Lemma~\ref{hx:mass}.
For a single optimal forest, a component containing all $s$ terminals of one owner may contain $s+1$ neighbours of an unused vertex $u$.
An exchange replaces a nonterminal neighbour $w'$ by $u$, leaving $w'$ unused in another optimal forest.
We take a union $U$ of unused sets from suitable optimal forests.
The exchanged vertex $w'$ belongs to $U$, so at most $s$ neighbours from that component remain outside $U$.
This removes the degree loss of $a$ and lets Theorem~\ref{pre:lry} apply to the induced subgraph on $U$ (Figure~\ref{fig:exact-tree-exchange}).

\begin{lemma}\label{hx:mass}
Let $m\geq5$ and $a\geq1$ be integers with $4a\leq m$.
Let $G$ be a graph, let $R\subseteq V(G)$ with $|R|\leq m$,
and put $\lambda:=3m+10$.
If $(G,R)$ is $\lambda$-massed, then $G$ realises every partition
of $R$ with at most $a$ nonsingleton parts.
\end{lemma}
\begin{proof}
Recall that a partition is $a$-admissible when at most $a$ parts are nonsingletons.
A terminal set is $a$-good when every $a$-admissible partition of that set has a realisation. Suppose the lemma fails, and choose a counterexample $(G,R)$ with $M=\lambda$ as in Lemma~\ref{crit48:minimal-pair} (valid since $1\leq m\leq\lambda$). Thus some $a$-admissible partition of $R$ is not realised in $G$, and conclusions~(1)--(3) of Lemma~\ref{crit48:minimal-pair} hold.

\medskip\noindent\textbf{Claim 1.} \emph{No subgraph $D$ of $G$ with
$v(D)\geq m$ realises every $a$-admissible partition of every set of at
most $m$ of its vertices.}

\noindent Otherwise Lemma~\ref{crit48:open-transport} with $X=R$
and $B=V(D)$ gives a non-trivial rigid separation of order less
than $|R|$, contrary to Lemma~\ref{crit48:minimal-pair}(1).

\paragraph{Reduction to a closed neighbourhood.}
By Lemma~\ref{crit48:minimal-pair}(2)--(3), some $v\notin R$ satisfies $\lambda+1\leq d_G(v)\leq2\lambda$. Put $\defmath{n}:=|N_G[v]|$, so $\lambda+2\leq n\leq2\lambda+1$. Set $J:=G[N_G[v]]$. We claim that
\begin{quote}
$(\ast)$\quad \emph{for every $S\subseteq N_G(v)$ with $R\cap N_G(v)\subseteq S$ and $|S|\leq m$, every $a$-admissible partition of $S$ is realised in $J$.}
\end{quote}
Indeed, apply Lemma~\ref{crit48:open-transport} with $X=R$ and
$B=N_G[v]$. First entry cannot be at $v$, since a predecessor
would already lie in $B$. The ends include $R\cap B$, since any
omitted vertex there could be added as a trivial path. Thus $(\ast)$
would give a non-trivial rigid separation of order less than $|R|$,
contrary to Lemma~\ref{crit48:minimal-pair}(1).

To prove $(\ast)$, fix such a nonempty $S$, put $\defmath{k}:=|S|\leq m$, and fix an $a$-admissible partition of $S$ that we assume for contradiction is not realised in $J$. By Claim~1, no subgraph of $J-S$ with at least $m$ vertices realises every $a$-admissible partition of every set of at most $m$ of its vertices.

By Lemma~\ref{crit48:minimal-pair}(3),
\begin{equation}\label{hx:deg}
 d_J(u)\geq\lambda+1\quad (u\notin S),\qquad
 |N_J(z)\setminus S|\geq\lambda+2-k\quad (z\in S).
\end{equation}
For the first inequality, every $u\in V(J)\setminus S$ lies outside $R$, because $v\notin R$ and $R\cap N_G(v)\subseteq S$.
For the second inequality, let $c_z$ count the roots in $N_G[v]\setminus\{z\}$ nonadjacent to $z$ in $J$.
Then $d_J(z)+c_z\geq\lambda+1$.
Every root counted by $c_z$ lies in $S$, so $c_z+|N_J(z)\cap S|\leq k-1$.
Subtracting gives $|N_J(z)\setminus S|\geq\lambda+2-k$.

\paragraph{Optimal forests and unused sets.}
Put $B:=3m+2a+6$.
Forests on at least $B-5$ vertices will leave too few unused vertices for the degree bounds below.
A forest on at most $B-6$ vertices has room to add a merging path with at most six internal vertices. Among partial terminal forests for the parts of $S$ in $J$ on at most $B$ vertices, recall that an optimal forest minimises the number of trees and then the number $f$ of vertices. The singleton forest is eligible, and every leaf of an optimal forest is a terminal. Since the partition is not realised in $J$, fix terminals $x,y$ in the same part that lie in distinct trees of an optimal forest. Let $\mathcal F$ be the set of all optimal forests in which $x$ and $y$ lie in distinct trees, and for $F\in\mathcal F$ write $W_F:=V(J)\setminus V(F)$.

For $F\in\mathcal F$, let $F_i$ be the union of the components owned by part $i$.
By Lemma~\ref{crit48:forest-exchange} with vertex bound $B$, every $F\in\mathcal F$ and $u\in W_F$ satisfy $|N_J(u)\cap F_i|\leq |S_i|+1$ (with $+1$ only when $i$ is complete). Summing over the parts of $S$ yields
\begin{equation}\label{hx:outside}
 \delta(J[W_F])\geq d:=\lambda+1-k-a\qquad(W_F\ne\varnothing).
\end{equation}
If equality holds in the bound $|N_J(u)\cap F_i|\leq|S_i|+1$
for a complete part, the same lemma lets us exchange a nonterminal
neighbour of $u$ in $F_i$ for $u$. The vertices $x$ and $y$ belong to an incomplete owner, so their components are unchanged by this exchange.
The new forest therefore still lies in $\mathcal F$.

Suppose $W_F=\varnothing$, so $n=f\leq B$.
By~\eqref{hx:deg}, any two terminals have at least $2(\lambda+2-k)-(n-k)=2\lambda+4-k-n>m$ common neighbours outside $S$.
Choose one terminal in each nonsingleton part and join that terminal to the others in its part through distinct common neighbours.
Fewer than $m$ such neighbours are needed, so greedy choices give a realisation.
This contradiction shows that $W_F\ne\varnothing$ for all $F\in\mathcal F$.

Let $D$ be $J[W_F]$ or any of its components, and put $w:=v(D)$.
We show that $w>2d-m+2$. Otherwise
\[
 \delta(D)\geq d=\lambda+1-k-a\geq7m/4+11,\qquad
 2\delta(D)\geq w+m-2.
\]
If $w\geq2m+3$, Theorem~\ref{pre:lry} contradicts Claim~1.
For $w\leq2m+2$, pad any $a$-admissible partition of at most $m$
terminals in $D$ to $m$ terminals by singletons. Choose an optimal
forest in $D$ with vertex bound $w-1$, possible since $w\geq d+1>m$.
The forest leaves a nonempty unused set $W$.
Lemma~\ref{crit48:forest-exchange} gives
\[
 \delta(D[W])\geq d-m-a\geq m/2+11,\qquad
 m/2+12\leq |W|\leq w-m\leq m+2.
\]
The minimum-degree and order bounds give diameter at most two in $D[W]$.
Every terminal has a neighbour in $W$, since $w-|W|\leq3m/2-10<d$.
Thus two components of one owner could be joined using at most three vertices of $W$.
The lower bound on $|W|$ leaves at least one vertex unused after this merge, contrary to optimality. Hence $D$ realises
every such partition, again contradicting Claim~1.

Since $|W_F|=n-f\leq 2\lambda+1-f$ (and in particular $|W_F|\leq 2\lambda+1-k$, as $f\geq k$), this rules out both:
\begin{itemize}
\item $J[W_F]$ being disconnected (its smallest component has at most $(2\lambda+1-k)/2$ vertices, and $2d-(m-2)-(2\lambda+1-k)/2=\lambda+7/2-3k/2-2a-m>0$), and
\item $f\geq B-5$ (which gives $|W_F|\leq 2\lambda+6-B=2(\lambda+1)-3m-2a-2\leq 2d-m-2<2d-m+2$).
\end{itemize}
Thus $f\leq B-6$.
Also, $J[W_F]$ is connected for every $F\in\mathcal F$. The diameter of $J[W_F]$ is at most $5$.
Otherwise, three vertices at distances $0$, $3$, $6$ along a shortest path would have disjoint closed neighbourhoods in $J[W_F]$.
This would give $3(d+1)\leq |W_F|\leq 2\lambda+1-k$, contrary to $3(d+1)-(2\lambda+1-k)=\lambda+5-2k-3a>0$. Hence $x$ and $y$ cannot both have neighbours in $W_F$, as a shortest path of at most six vertices in $W_F$ would merge their trees within the bound $B$, contradicting optimality.

\paragraph{The union $U$ and completion of $(\ast)$.}
Suppose first that no $F\in\mathcal F$ leaves a neighbour of $x$ unused.
Set $z:=x$, $Z:=\varnothing$, and $\mathcal F_0:=\mathcal F$.
Otherwise, fix a neighbour $w_0$ of $x$ that is unused in some forest of $\mathcal F$.
Set $z:=y$, $Z:=\{w_0\}$, and $\mathcal F_0:=\{F\in\mathcal F:w_0\in W_F\}$.
In this second case, every $W_F$ with $F\in\mathcal F_0$ contains a neighbour of $x$ and therefore no neighbour of $y$.
Thus in either case $\mathcal F_0\ne\varnothing$, and no $W_F$ with $F\in\mathcal F_0$ contains a neighbour of $z$.
Put
\[
 U:=\bigcup_{F\in\mathcal F_0}(W_F\setminus Z).
\]
By~\eqref{hx:outside}, $|W_F|\geq d+1\geq 2$, so $|Z|\leq1$ gives $U\ne\varnothing$. Since $U$ avoids $S$ and $N_J(z)\setminus S$, \eqref{hx:deg} gives $|U|\leq n-(\lambda+2)\leq\lambda-1$.

Fix $u\in U$, and choose $F\in\mathcal F_0$ with $u\in W_F\setminus Z$ (in particular $u\notin Z$). For any complete part $i$ whose tree $T$ contains $|S_i|+1$ neighbours of $u$, exchanging one nonterminal neighbour $w'\in V(T)\setminus S_i$ for $u$ yields an optimal forest $F'\in\mathcal F$ with $W_{F'}=(W_F\setminus\{u\})\cup\{w'\}$ (as pruning removes no vertex). In the case $Z=\{w_0\}$, we have $u\ne w_0$, so $w_0$ remains unused in $F'$.
Thus $F'\in\mathcal F_0$ in both cases.
Moreover, $w'\notin Z$ because $w'\in V(F)$ and $Z\subseteq W_F$.
Thus $w'\in W_{F'}\setminus Z\subseteq U$. Consequently, each part $i$ (whether complete or not) contributes at most $|S_i|$ neighbours of $u$ to $V(F)\setminus U$. Since $W_F\setminus Z\subseteq U$, the only neighbours of $u$ outside $U$ lie in $Z$ (at most $1$) or in $V(F)\setminus U$ (at most $\sum_i|S_i|=k$), so $u$ has at most $k+1$ neighbours outside $U$. Together with~\eqref{hx:deg}, this gives
\[
 \delta(J[U])\geq (\lambda+1)-(k+1)=\lambda-k\geq 2m+10.
\]
Therefore $|U|\geq 2m+11\geq 2m+3$ and
\[
 2\delta(J[U])\geq 2(\lambda-k)\geq (\lambda-1)+m-2\geq |U|+m-2.
\]
By Theorem~\ref{pre:lry}, $J[U]$ is an $m$-knitted subgraph of $J-S$, contradicting Claim~1 and proving $(\ast)$.
\end{proof}

In a highly connected graph the second mass condition is vacuous, so an
edge count suffices.

\begin{corollary}\label{hub:dense-connected}
Let $m\geq5$ and $a\geq1$ be integers with $4a\leq m$, and
put $\lambda:=3m+10$. Let $G$ be an $m$-connected graph with $v(G)>m$ and
\[
 e(G)>\binom m2+\lambda\bigl(v(G)-m\bigr).
\]
Then $G$ realises every partition of at most $m$ terminals with at most
$a$ nonsingleton parts.
\end{corollary}
\begin{proof}
Add singleton parts to obtain a partition of a set $R$ of exactly $m$
terminals. Then
$\rho_G(V(G)\setminus R)=e(G)-e(G[R])\geq e(G)-\binom m2
>\lambda|V(G)\setminus R|$, which is~(M1).
A non-trivial separation of order less than $m$ is impossible by
connectivity, so~(M2) is vacuous. Thus $(G,R)$ is $\lambda$-massed, and
Lemma~\ref{hx:mass} realises the padded partition, and hence the
original one.
\end{proof}

A dense graph with moderately many vertices contains a knitted subgraph by the
theorem of Liu, Rolek and Yu.

\begin{lemma}\label{hub:small-dense}
Let $m\geq5$ be an integer and put $q:=\lceil m/2\rceil+2$. If a graph
$J$ has at least $4q$ vertices and $e(J)>v(J)^2/4+q\,v(J)$, then $J$ has
an $m$-knitted induced subgraph on more than $4q$ vertices.
\end{lemma}
\begin{proof}
Choose a smallest induced subgraph $K$ of $J$ on $w\geq4q$ vertices with
$e(K)>w^2/4+qw$. The complete-graph bound $e(K)\leq w(w-1)/2$
excludes $w=4q$. Deleting a vertex of minimum degree and using the
minimality of $K$ gives $2\delta(K)>w+2q-1/2$, hence
$2\delta(K)\geq w+2q\geq w+m+4$ by integrality.
Since $w>4q\geq2m+8$, Theorem~\ref{pre:lry} makes $K$ $m$-knitted.
\end{proof}

The two density criteria give one threshold for all our hubs.

\begin{corollary}\label{research:sdependent-prescribed-hub}
Let $M,h$ be positive integers with $M\geq4h$ and
$M\geq6\cdot10^7$, and put $c:=3.06352$.
Every graph of density at least $cM$ has an induced subgraph on at least
$M$ vertices that realises every partition of at most $M$ of its
vertices with at most $h$ nonsingleton parts. Moreover, every
$M$-connected graph containing a subgraph of density at least $cM$
realises every such partition of its vertices.
\end{corollary}
\begin{proof}
By Lemma~\ref{dist:mader} with $k=M-1$, a graph of density at least
$cM$ contains an $M$-connected induced subgraph $J$ on $n\geq2M$
vertices with $\delta(J)>cM$ and $e(J)>cM(n-M+1)$.
Put $b:=8.873$ and $x:=n/M$.

For $2\leq x\leq b$, the concave function
$f(x):=c(x-1)-x^2/4-x/2$ has endpoint values $c-2$ and $0.00006071$,
both greater than $2.5b/M$. Thus for $q:=\lceil M/2\rceil+2\leq M/2+2.5$
we have
\[
 e(J)>cM(n-M)>n^2/4+qn.
\]
Since $n>cM>4q$, Lemma~\ref{hub:small-dense} supplies an $M$-knitted
induced subgraph of order greater than $M$.

For $x>b$, put $\lambda:=3M+10<cM$. Then
\[
 (cM-\lambda)(n-M)-M^2/2
 >\bigl((c-3)(b-1)-1/2\bigr)M^2-10(b-1)M>0,
\]
since $(c-3)(b-1)-1/2=0.00009296$. Hence
$e(J)>\binom M2+\lambda(n-M)$, and
Corollary~\ref{hub:dense-connected} applies to $J$ with $m=M$ and $a=h$.

Finally, inside the dense subgraph of an $M$-connected graph, choose
a subgraph $U$ as above. Pad the terminal set to $M$ vertices by
singletons. Menger's theorem gives $M$ disjoint paths from these terminals
to $U$, stopped at first entry. Realise the transported partition in
$U$ and attach the paths.
\end{proof}

\subsection{Rooted models with a choice of labels}\label{subsec:joins-rooted}

The plane label assignments of Section~\ref{sec:affine-routing}, used in the final assemblies of Sections~\ref{sec:mixed}, \ref{sec:list34} and~\ref{sec:colouring-theorem}, root each non-hub target graph $D_i$ at a specified set of vertices. The assignment of labels to these roots is not fixed in advance. For a target $H$ on $n$ vertices, keeping the bijection free improves the required minor order to $\max\{\lfloor3n/2\rfloor,2n-\alpha(H)\}$ in Theorem~\ref{hx:root}. Section~\ref{sec:rooted} also uses this theorem.

\begin{theorem}[Free-rooting lemma]\label{hx:root}
Let $H$ be a graph on $n\geq1$ vertices with an independent set of size $\alpha$.
Let $G$ be an $n$-connected graph containing a $K_p$ minor, where
\[
 p:=\max\bigl\{\lfloor 3n/2\rfloor,\,2n-\alpha\bigr\}.
\]
For any set $R\subseteq V(G)$ of $n$ vertices, there exists a bijection
from $V(H)$ to $R$ for which $G$ contains a rooted $H$-model.
\end{theorem}
\begin{proof}
Let $\defmath{G^{+R}}$ be obtained from $G$ by making $R$ a clique, and fix an independent set $I\subseteq V(H)$ of size $\alpha$.
Following the separator argument of Dujmovi\'c et al.~\cite[Lemma~12]{hxGrid} (building on Kawarabayashi~\cite{refKawarabayashiRooted2004}), we prove the following stronger statement by induction on $v(G)$.
The bijection remains free throughout the induction.
\begin{quote}
\emph{If $G^{+R}$ contains a $K_p$-model such that no separation $(A,B)$ of $G$ of order less than $n$ has $R\subseteq A$ and an entire branch of the model in $B\setminus A$, then for some bijection from $V(H)$ to $R$, $G$ contains a rooted $H$-model.}
\end{quote}
The hypothesis holds under the theorem's assumptions because the $K_p$-model survives in $G^{+R}$ and $G$ is $n$-connected.

\paragraph{Contracting a non-root edge.}
Suppose some branch of the $K_p$-model has at least two vertices and contains a non-root.
The branch is connected, so some edge~$e$ in the branch is incident with a non-root.
The edge $e$ belongs to $G$, because $G^{+R}$ adds only edges between roots. Contract $e$ (keeping all vertices of $R$ distinct).
If the contracted model still satisfies the separation hypothesis, induction and expanding $e$ give a rooted $H$-model in~$G$ for the resulting bijection to $R$.

Otherwise, lift a violating separation from the contracted graph to a separation $(A,B)$ of $G$.
The order increases by at most $1$.
The separation hypothesis in $G$ prevents the lifted order from being less than $n$.
Thus $\defmath{S}:=A\cap B$ has order exactly $n$ and contains both ends of $e$, and an entire branch lies in $B\setminus A$.
By Menger's theorem, $G[A]$ has $n$ pairwise disjoint $R$--$S$ paths.
A smaller separator in $G[A]$ would separate $R$ from the branch in $B\setminus A$, contrary to the separation hypothesis.
Stop these paths at first entry to $S$, so their internal vertices avoid $B$.

Since $R\subseteq A$, the pair $(A,B)$ is also a separation of $G^{+R}$. Every branch of the $K_p$-model meets $B$, as a branch inside $A\setminus B$ could not be adjacent to the branch in $B\setminus A$.
Restrict the branches to $B$ and complete $S$ to a clique.
An excursion of a branch through $A\setminus B$ has both ends in $S$, so clique edges reconnect the restricted branch.
If an adjacency is lost outside $B$, both corresponding branches meet $S$.
A clique edge between their restricted branches preserves that adjacency.
Thus the restrictions form a $K_p$-model in $G[B]^{+S}$.
Any separation of $G[B]$ violating the hypothesis for this restricted model would extend over $A$ (with the same separator of order $<n$) to a violating separation of $G$, because a branch in $B\setminus S$ is an entire original branch.
Since $S$ contains a non-root end of $e$ while $|S|=|R|=n$ and $R\subseteq A$, we have $R\setminus B\ne\varnothing$, so $v(G[B])<v(G)$.
Induction applied to $G[B]$ with root set $S$ gives a bijection from $V(H)$ to $S$ and an $H$-model rooted at $S$.
Pull the bijection back along the disjoint $R$--$S$ paths and append the paths to their corresponding branch sets.
Their internal vertices avoid $B$, so the enlarged branch sets remain disjoint.
This gives the required rooted $H$-model in $G$.

\paragraph{Branches contained in $R$ or singletons.}
It remains to consider a $K_p$-model in $G^{+R}$ whose every branch is either contained in $R$ or a singleton outside $R$.
Let $\defmath{D}$ be the set of singleton model vertices outside $R$.
No edges within $D$ or between $D$ and $R$ were added in $G^{+R}$.
Thus $D$ induces a clique in $G$.
Let $u$ and $b$ count the singleton and nonsingleton branches
contained in $R$, respectively. Then $u+2b\leq n$.

Choose $\min\{u,\alpha\}$ singleton roots as $S_0\subseteq R$ and assign them distinct labels from the independent set $I$. Assign the remaining vertices of $V(H)$ arbitrarily to $R\setminus S_0$.
Since $b\leq\lfloor n/2\rfloor$ and $u+b\leq n$,
the two lower bounds on $p$ give
\[
 |D|=p-u-b\geq\max\{n-u,n-\alpha\}=n-|S_0|.
\]
Every root in $S_0$ is adjacent in $G$ to every vertex of $D$ (those edges belong to $G$, as $D\cap R=\varnothing$).
If $S_0=R$, then $H$ is edgeless and the singleton roots form the model.
Otherwise $n>|S_0|$, and by Menger's theorem $G-S_0$ contains $n-|S_0|$ pairwise disjoint paths from $R\setminus S_0$ to $D$ (a smaller separator together with $S_0$ would separate $R$ from an entire singleton branch in $D$).
Stop each path at its first vertex in $D$.
The ends in $D$ are pairwise adjacent.
Every root in $S_0$ is adjacent to the $D$-end of every path.
The labels assigned to $S_0$ lie in the independent set $I$, so no edges are required between those labels.
The paths and the singleton roots in $S_0$ therefore form a rooted $H$-model in~$G$ for the chosen bijection.
\end{proof}

\section{Colouring graphs with few vertices}\label{sec:smallgraphs}

This section colours graphs with few vertices by sampling independent sets.
A fractional colouring gives a distribution on independent sets.
We draw one independent set for each colour.
A vertex may take that colour when the vertex belongs to the sampled
set and its list contains the colour.
Some vertices may remain uncoloured after this sampling.
We show that their induced graph has a smaller fractional chromatic
number, which permits a cheaper subsequent round.

Throughout this section we assume $\log h\geq598$ and work with the order bound $h^{1.40}$.

Following Liu and Luo~\cite{ref28} and Gu and Xu~\cite{ref16}, we offer
each sampled independent set only to vertices whose lists contain its
colour.
The union of the lists may contain many colours.
Our variance bound depends only on the number of colours in each list.
We use the localisation and matching tests of
OpenAI~\cite[Sections~2--3]{ref40}.
If a thinning stage fails, a fixed $k$-connected induced subgraph $H$
retains large expected fractional chromatic number.
We run the sampling independently $q$ times and allocate the surviving
vertices of $H$ to disjoint \defn{private sets}.
These sets support \defn{private clique minors}, one for each line of
a projective plane.
We join equally labelled branch sets through the complement of the
private sets to obtain a forbidden $K_h$ minor.

\subsection{Shared thinning tools}\label{subsec:sg-tools}

We begin with three ingredients used throughout the thinning stages.
The first parameterises the splitting argument of Liu and
Luo~\cite[Lemma~4.1]{ref28}.

\begin{lemma}\label{sg:sampling}
Let $n,r,K\geq1$ be real, and let $G$ be a graph with at most $n$
vertices and $\chi_f(G)\leq r$. Then there is a probability distribution on
independent sets $I$ of $G$ such that every $I$ in its support
satisfies $|I|\leq\lceil Kn/r\rceil$, and
\[
 \mathbb P(v\in I)=\frac{1}{(1+1/K)r}\quad\text{for every }v\in V(G).
\]
\end{lemma}
\begin{proof}
Since $\chi_f(G)\leq r$, there is a distribution on independent
sets that includes each vertex with probability at least $1/r$.
To make these probabilities exact, delete each vertex of each sampled set
independently with a vertex-dependent probability so that every vertex has
inclusion probability exactly $1/r$.
Put $\defmath{s}:=\lceil Kn/r\rceil$.
For each nonempty sampled set $I$, partition $I$ into at most
$1+|I|/s$ groups of size at most $s$, and replace the probability mass
on $I$ by the same mass on each group of this partition.
Retain the original mass on $\varnothing$.
The expected size of the sampled set is $v(G)/r$, so the resulting
measure has total mass at most
\[
 1+\frac{v(G)}{rs}\leq1+\frac{1}{K},
\]
and the total mass of sets containing any fixed vertex is $1/r$.
Add mass on $\varnothing$ to bring the total mass to $1+1/K$, and normalise.
\end{proof}

The next lemma localises a failed stage.
We derive this fractional-colouring consequence of Nguyen's theorem
(Theorem~\ref{pre:nguyen}) using the blow-up argument of
OpenAI~\cite[Lemma~3.4]{ref40}.

\begin{lemma}\label{hx:fractional-glue}
Starting from a graph $F$, repeatedly split an induced subgraph
along a separation $(A,B)$ and keep both induced subgraphs on $A$ and $B$. Call the graphs at which no
further split is made the \defn{terminal graphs}. Suppose the splitting
procedure terminates, each separator has at most $a$ vertices, and
every terminal graph has fractional chromatic number at most $c$,
where $a,c\geq0$ are real numbers. Then
\[
 \chi_f(F)\leq\max\{49a/16,\ c+2a\}.
\]
\end{lemma}
\begin{proof}
Suppose the inequality fails. For any positive integer $\lambda$, form
$F_\lambda$ with vertices $(v,j)$ ($v\in V(F)$, $1\leq j\leq\lambda$),
joining $(v,j)$ and $(w,k)$ if $v=w$ or $vw\in E(F)$.
A proper $q$-colouring of $F_\lambda$ gives a fractional colouring of
$F$ of weight $q/\lambda$.
For each colour, give weight $1/\lambda$ to the independent set of
original vertices where that colour occurs.
Choose an optimal rational fractional colouring of each terminal graph.
Such a colouring exists because the corresponding linear program has
rational coefficients.
Take $\lambda$ divisible by all the denominators of these colourings.
For a terminal graph $H$, assign $\lambda y_I$ distinct colour names
to each independent set $I$ of fractional weight $y_I$.
At every vertex of $H$, choose $\lambda$ available names for its
replacement clique.
This gives $\chi(H_\lambda)\leq\lambda\chi_f(H)\leq\lambda c$.

Set $k:=\max\{1,\lceil\lambda a\rceil\}$. Since $\chi_f(F)>49a/16$,
choosing $\lambda$ sufficiently large ensures
$\chi(F_\lambda)\geq\lambda\chi_f(F)\geq49k/16$. Theorem~\ref{pre:nguyen} yields a $(k+1)$-connected subgraph $J$ of $F_\lambda$ with
\[
 \chi(J)\geq\chi(F_\lambda)-2k+2
           \geq\lambda\chi_f(F)-2\lambda a>\lambda c .
\]
At each split $(A,B)$, the two sides in $F_\lambda$ intersect in at most
$\lambda a\leq k$ vertices, so $J$ cannot meet both $A\setminus B$ and $B\setminus A$ (lifted to $F_\lambda$) and must lie wholly in one side.
Repeating down the splits places $J$ inside $H_\lambda$ for some terminal
graph $H$, contradicting $\chi(H_\lambda)\leq\lambda c$.
\end{proof}

The third ingredient preserves connectivity after the private sets
have been removed.
Write $U$ for their union inside the $k$-connected induced subgraph $H$.
We must join equally labelled branch sets through $H-U$.
At every stage we retain a dense induced subgraph in $H-U$.
To apply Corollary~\ref{research:sdependent-prescribed-hub}, we also
need a lower bound on the connectivity of $H-U$.
The next lemma certifies that bound using a small predetermined
family of matchings.
This parameterised form of the cut-test lemma of
OpenAI~\cite[Lemma~2.6]{ref40} uses K\H{o}nig's matching--cover
theorem~\cite{refKonig1931}.

\begin{lemma}\label{koenig91:cut-tests}
Let $n>0$ be real, and let $H$ be a $k$-connected graph with at most $n$ vertices, where
$k,j,m$ are positive integers with $j\leq k$, and let $L>m$ be real.
Put $\defmath{s_*}:=\lceil10n\log(2n)/(L-m)\rceil$.
There is a family $\mathcal M$ of at most $(n+1)^{s_*+1}$ matchings,
each with $j$ edges, with the following property.
If $U\subseteq V(H)$ satisfies $v(H-U)>2j+m$, every vertex of $H$
has at least $L$ neighbours outside $U$, and every matching in
$\mathcal M$ has at least $m$ edges with both endpoints outside $U$,
then $H-U$ is $m$-connected.
\end{lemma}
\begin{proof}
For each $Z\subseteq V(H)$ of size at most $s_*$, put
$\defmath{A_Z}:=\bigcup_{z\in Z}N_H(z)$.
Whenever $|A_Z|\geq j$ and $|V(H)\setminus A_Z|\geq j$, fix a matching of $j$
edges crossing this partition.
Such a matching exists by K\H{o}nig's theorem~\cite{refKonig1931}.
Otherwise a minimum vertex cover of the crossing edges would have
fewer than $j\leq k$ vertices.
Both sides of the partition have at least $j$ vertices, so deleting
that cover would disconnect $H$.
The number of possible~$Z$ is at most $(n+1)^{s_*+1}$.

Suppose $H-U$ has a non-trivial separation with separator $C$ of
size less than $m$.
Let $A$ be a smallest component of $(H-U)-C$, and let $A'$ be the
union of the other components.
Then $|A'|\geq(v(H-U)-|C|)/2>j$.
Every vertex of $A$ has more than $L-m$ neighbours in $A$.
Choosing $s_*$ vertices independently and uniformly from $A$, any fixed $v\in A$ has no chosen neighbour with probability at most $\exp(-(L-m)s_*/n)\leq(2n)^{-10}$.
Since $n(2n)^{-10}<1$, some nonempty $Z\subseteq A$ of size at most $s_*$ satisfies $A\subseteq A_Z$, while $A'\cap A_Z=\varnothing$.
Then $|A_Z|\geq\delta(H)\geq k\geq j$ and $|V(H)\setminus A_Z|\geq|A'|>j$, so the matching for $Z$ belongs to $\mathcal M$. Every edge of that matching with both endpoints outside $U$ meets~$C$, leaving at most $|C|<m$ such edges, a contradiction.
\end{proof}

\subsection{Unified stage thinning and the first five stages}\label{subsec:sg-first-five}

One step reduces the bound on $\chi_f/h$ from $\rho$ to $\tau$ using
$\lceil\beta\rho Ph\rceil$ colours per list. The set $A_i$ consists of
vertices eligible for colour $i$. A projective plane of order $d$ has
$q=d^2+d+1$ lines with $m=d+1$ points on each line. The parameter $p$
bounds the survival probability in a single round, and $\eta$ bounds
from below the probability of being outside all $q$ surviving sets.

\begin{lemma}\label{sg:stage-core}
Let $h$ be an integer with $\defmath{u}:=\log h\geq598$, put $\defmath{h_0}:=10^{28}$
and $\defmath{\beta}:=1+10^{-6}$, let $z_0\in\{0,1\}$, and let $G$ be a graph with at most $h^{1.40}$ vertices.
Let $\frac{1}{2000u}\leq\rho\leq3.6$ be real, put $\defmath{y}:=1/\rho$, and suppose
$\chi_f(G)\leq\rho h$.
Let $q\geq1$ be an integer with $q\leq1300y^2$, let $m\geq4$ and $0<P\leq10+2\log(2y)$ be real,
and let $p,\eta,\omega,R_0,R,k_0,j_0,L_0,\xi,\tau,\epsilon_*$
be positive real numbers. Assume $j_0\leq100y$,
$k_0\leq490y$, $R_0-R\geq10^{-6}$ and
\[
 \begin{aligned}
  &\text{\textup{(bounds)}}&
  &p<1/2,\quad 2/3<\eta<1,\quad 0<\omega<1,\quad 0<R<R_0<1,\\
  &&&2\cdot10^{-9}\rho\leq\epsilon_*\leq10^{-5},\quad L_0-m\geq1.24,\\
  &\text{\textup{(survival)}}&
  &e^{-P}<p,\quad (1-p)^q>\eta,\quad \frac{1-(1-p)^q}{qp}>\omega,\\
  &&&(1-p)^{2q}-10^{-12}>R_0,\\
  &\text{\textup{(localisation)}}&
  &j_0+h_0^{-1}<k_0,\quad k_0p+\epsilon_*<\xi,\\
  &&&\frac{49}{16}(k_0p+3\epsilon_*)<\tau,\quad \xi+5\epsilon_*<\tau-2k_0p,\\
  &\text{\textup{(cut tests)}}&
  &\eta k_0>L_0+\epsilon_*,\quad R(j_0-h_0^{-1})>m+\epsilon_*,\\
  &&&(R_0-R)(j_0-h_0^{-1})>\max\{\epsilon_*,10^{-6}y\}.
 \end{aligned}
\]
Suppose also that there are real numbers
$1\leq D\leq245y$ and $\mu>3.06352(m+h_0^{-1})$ satisfying
\[
 (2D+h_0^{-1})p+10\epsilon_*<\xi,\qquad
 2D\eta-\epsilon_*>\max\{2\mu,2j_0+m+h_0^{-1}\}.
\]
Put $\defmath{\phi}:=10^6$, $\defmath{b}:=\lceil\beta\rho Ph\rceil$, and let $N$ be any positive integer.
Let $A_1,\ldots,A_N\subseteq V(G)$ be a fixed family in which each
vertex belongs to at least $b$ members.
Draw independent samples $I_1,\ldots,I_N$ from
Lemma~\ref{sg:sampling} with $n=\max\{1,v(G)\}$, $r=\rho h$ and $K=\phi$, and set
$\defmath{W}:=V(G)\setminus\bigcup_{i=1}^N(A_i\cap I_i)$.
If $\mathbb P\bigl(\chi_f(G[W])\leq\tau h\bigr)<0.9$, then there exists a fixed $k$-connected subgraph $J\subseteq G$ ($k:=\lceil k_0h\rceil$) such that for every fixed subset $Z\subseteq V(J)$ with $|Z|\leq z_0h$, there exist $q$ pairwise disjoint sets $T_1,\ldots,T_q\subseteq V(J)\setminus Z$ with union $U:=\bigcup_{i=1}^q T_i$ satisfying:
\begin{enumerate}[label=\textup{(\roman*)}]
\item $J-U$ realises every partition of at most $m_*:=\lceil mh\rceil$ vertices with at most $h$ nonsingleton parts;
\item every vertex of $J$ has more than $L_0h$ neighbours in $J-U$; and
\item $\chi_f(J[T_i])>\bigl(\omega(\xi-z_0(p+\epsilon_*)-\epsilon_*)-\epsilon_*\bigr)h$ for every $1\leq i\leq q$.
\end{enumerate}
\end{lemma}
\begin{proof}
If $G$ is empty the probability in the hypothesis is one.
Hence we may assume $v(G)\geq1$.
Put $\defmath{r}:=\rho h$, $\defmath{n}:=h^{1.40}$,
$\defmath{\pi_0}:=1/(\beta r)$, $\defmath{k}:=\lceil k_0h\rceil$,
$\defmath{j}:=\lfloor j_0h\rfloor$ and $\defmath{m_*}:=\lceil mh\rceil$.
Since $u\geq598$, we have $h=e^u\geq e^{598}>10^{40}>h_0$.
Lemma~\ref{sg:sampling}, with $K=\phi$, supplies independent-set
samples with marginal probability $\pi_0$ and size at most
\[
 \defmath{s}:=\lceil\phi\,v(G)/r\rceil\leq\lceil\phi n/r\rceil\leq(\phi+1)h^{0.40}y
\]
because $h^{0.40}y\geq e^{0.40\cdot598}/3.6>1$.
Discard excess memberships until every vertex belongs to exactly $b$
sets $A_i$.
This can only enlarge the surviving set, so a fractional chromatic
bound for the enlarged set will suffice.
Write $\defmath{\mathcal E(v)}:=\{i:v\in A_i\}$, so
$|\mathcal E(v)|=b$.
Draw $N$ independent samples $I_i$, giving each vertex survival probability
$\defmath{p_h}:=(1-\pi_0)^b<e^{-P}<p$.
The inequality $e^{10/17}<2$ is checked in
Appendix~\ref{sec:verification}.
Putting $\defmath{\ell}:=\max\{1,\log(4y)\}$, we have $P\leq10<17\ell$ when $1/3.6\leq y\leq 1/2$, and $P\leq10+2\log(2y)<17\log(4y)\leq17\ell$ when $y>1/2$; hence
$b<18(h/y)\ell$ in all cases.
Since $u\geq598$, we have $4y\leq8000u<e^{u/25}$, so $\ell<u/25$.

\paragraph{Concentration estimates.}
Take up to $q$ independent copies of $W$. We test the size of one copy
or their union inside a fixed set, the fractional chromatic number of
the surviving graph on a fixed set, and the number of edges of a fixed
matching disjoint from the union. For the private-set test, fix $Z\subseteq V(J)$ and independently order the copies at each vertex.
Assign a vertex in $U$ to the first copy in its ordering that
contains the vertex.
Fix one copy $W_i$ and a $[0,1]$-weighting determined by $(W_i\cap V(J))\setminus Z$ alone.
Condition on $W_i$ (still leaving the other $q-1$ copies and the vertex orderings random) and measure the total weight assigned to the
fixed copy.

To apply Lemma~\ref{pre:concentration}, expose the independent samples
and then the vertex orderings. Give each vertex a weight
$w_v\in[0,1]$ and write $M:=\sum_v w_v$. For counts and for
$\chi_f$ on a fixed set, give weight one to that set and zero
elsewhere. For the private-set test, first fix the copy $W_i$ in question.
Use optimal dual weights on $J[(W_i\cap V(J))\setminus Z]$ in~\eqref{pre:fractionaldual}, extended by zero.
Their sum is $M=\chi_f(J[(W_i\cap V(J))\setminus Z])\leq\chi_f(G)\leq\rho h\leq3.6h<500yh$, since $y=1/\rho\geq1/3.6$.
Write $\nu$ for the number of copies being exposed. For a matching,
give weight one to its endpoints. Changing membership of one vertex
changes at most one matching edge.
Adding or deleting one vertex also changes fractional chromatic
number by at most one, since one additional colour covers that vertex. The independent orderings affect only the private-set test,
one vertex at a time, contributing at most $n$ to the variance.
Resampling $I_c$ in one copy can change the test only at vertices in
$(I_c\cup I'_c)\cap A_c$, where $I'_c$ is the new sample. Thus the
absolute change in the statistic is at most $Z_c+Z'_c$, where
\[
 Z_c:=\sum_{v\in I_c\cap A_c}w_v\leq s\leq(10^6+1)h^{0.40}y
\]
and $Z'_c$ is defined similarly. Averaging over the same future
trials preserves this bound on the difference of conditional
expectations. Thus the change has absolute value at most $2s$,
and its conditional second moment is at most
$\mathbb E[(Z_c+Z'_c)^2]\leq4s\,\mathbb E Z_c$.
Each vertex is eligible for exactly $b$ sample indices, so in each copy
$\sum_c\mathbb E Z_c=\pi_0 bM\leq18M\ell$. Summing gives
$V\leq72s\nu M\ell+n$.
For single-copy tests ($\nu=1$, $M\leq n=h^{1.40}$) at deviation $t=\epsilon_*h\geq2\cdot10^{-9}h/y$, we have $V+2st/3\leq 10^8 h^{1.80}y\ell$.
For multi-copy tests ($\nu\leq q\leq1300y^2$, with $M\leq 500yh$ covering $2j\leq200yh$ for matchings, $k\leq 500yh$ for fixed neighbourhoods, $\lceil 2Dh\rceil\leq 500yh$ for the dense subgraph, and the private-set test), we have $V+2st/3\leq 6\cdot10^{13}h^{1.40}y^4\ell$ at $t=\epsilon_*h$ and at $t=10^{-6}yh<(R_0-R)j$ (using $y\geq1/3.6$).
A computation at $u=598$ (see Appendix~\ref{sec:verification})
gives $6\cdot10^{15}u^2<h$,
$qb\pi_0^2\leq23400(2000u)^3(u/25)e^{-u}<10^{-12}$ and
$4y\leq8000u<e^{u/25}$ for all $u\geq598$.
The exponents in Lemma~\ref{pre:concentration} satisfy
\[
 \frac{t^2}{2(V+2st/3)}\geq
 \begin{cases}
  \dfrac{h^{0.20}}{5\cdot10^{25}y^3\ell}>100u &\text{(single-copy tests, $t=\epsilon_*h$)},\\[1.1ex]
  \dfrac{h^{0.60}}{3\cdot10^{31}y^6\ell}>100u &\text{(multi-copy tests, $t=\epsilon_*h$)},\\[1.1ex]
  \dfrac{h^{0.60}}{12\cdot10^{25}y^2\ell}>20u^2h^{0.40} &\text{(matching test, $t=10^{-6}yh$)},
 \end{cases}
\]
To obtain these bounds, substitute $y\leq2000u$ and $\ell<u/25$.
At $u=598$ the logarithms of the three polynomial factors (including
$100u,100u,20u^2$) are less than $116,171,107$, while $0.20u=119.6$ and $0.60u=358.8$.
The ratios improve thereafter by differentiation. Thus every vertex, degree, tree-node, and private-set test fails with probability at most $2e^{-100u}$, and every matching test fails with probability at most $2e^{-20u^2h^{0.40}}$.

\paragraph{A connected leaf.}
Split $G$ along fixed non-trivial separations of order less than $k$.
Stop at pieces with at most $k$ vertices and at $k$-connected pieces.
The potential $(v(F)-k)^+$ bounds the number of nodes in this split
tree by $2n^2+1$.
A leaf of at most $k$ vertices or a separator meets $W$ in expected size
at most $kp<(k_0p+\epsilon_*)h<\xi h$, since $p<1/2$ and $\epsilon_*h>1$.
If no $k$-connected leaf $J$ satisfies
$\mathbb E\chi_f(J[W\cap V(J)])>\xi h$, then concentration over the at most $2n^2+1$ tree nodes fails with
probability at most $2(2n^2+1)e^{-100u}<0.1$.
On success, every restricted separator has fewer than
$(k_0p+2\epsilon_*)h$ vertices, and every restricted leaf has
fractional chromatic number less than $(\xi+\epsilon_*)h$, so Lemma~\ref{hx:fractional-glue} with $a=(k_0p+2\epsilon_*)h$ and $c=(\xi+\epsilon_*)h$ gives $\chi_f(G[W])<\tau h$, contradicting $\mathbb P(\chi_f(G[W])\leq\tau h)<0.9$.
Hence there exists a fixed $k$-connected leaf $J\subseteq G$ with
$\mathbb E\chi_f(J[W\cap V(J)])>\xi h$.

We claim that $J$ contains a fixed nonempty induced subgraph
$D'$ of minimum degree at least $2Dh$.
Suppose otherwise.
A degeneracy ordering of $J$ has at most $\lceil2Dh\rceil$ later
neighbours at each vertex.
The expected number of surviving later neighbours is at most
$(2D+h_0^{-1})ph<(\xi-10\epsilon_*)h$.
Apply concentration to the fractional chromatic number of
$J[W\cap V(J)]$ and to these at most $n$ later-neighbour sets.
There is an outcome with fractional chromatic number greater than
$(\xi-\epsilon_*)h$ and fewer than $(\xi-9\epsilon_*)h$ surviving
later neighbours at each vertex.
Since $1/h<\epsilon_*$, reverse greedy colouring uses fewer than
$(\xi-8\epsilon_*)h$ colours, contradicting the fractional chromatic lower bound.

\paragraph{Fresh samples, complement connectivity, and private sets.}
Draw $q$ fresh copies $W_1,\ldots,W_q$, and put $\defmath{U_{\mathrm{raw}}}:=V(J)\cap\bigcup_{i=1}^q W_i$ and $\defmath{\eta_h}:=(1-p_h)^q>\eta$.
For an edge $xy\in E(J)$, put
$\defmath{t_{xy}}:=|\mathcal E(x)\cap\mathcal E(y)|\leq b$.
Adjacent vertices cannot belong to the same sampled independent set.
Independence between the samples therefore gives
$\mathbb P(x,y\in W_i)=(1-2\pi_0)^{t_{xy}}(1-\pi_0)^{2(b-t_{xy})}$.
Telescoping gives
$(1-\pi_0)^{2t_{xy}}-(1-2\pi_0)^{t_{xy}}\leq t_{xy}\pi_0^2\leq b\pi_0^2$.
Hence $0\leq p_h^2-\mathbb P(x,y\in W_i)\leq b\pi_0^2$.
Using $|x^q-y^q|\leq q|x-y|$ on $[0,1]$, we obtain
\[
 \mathbb P(xy\in E(J-U_{\mathrm{raw}}))\geq\bigl((1-p_h)^2-b\pi_0^2\bigr)^q\geq\eta_h^2-qb\pi_0^2>R_0,
\]
since $qb\pi_0^2<(1300y^2/h)\cdot18y\ell\leq23400(2000u)^3(u/25)/e^u<10^{-12}$ for $u\geq598$.
Fix the matching family $\mathcal M$ from
Lemma~\ref{koenig91:cut-tests} on $J$, with parameters
$j=\lfloor j_0h\rfloor$, $m_*=\lceil mh\rceil$, and $\defmath{L}:=L_0h$.
Here $R(j_0-h_0^{-1})h>(m+\epsilon_*)h>mh+1>m_*$ (as $\epsilon_*h>1$), and $L-m_*> (L_0-m)h-1\geq1.24h-1$.
At each vertex of $J$ fix $k$ neighbours and count how many lie
outside $U_{\mathrm{raw}}$. The expected count is
$k\eta_h>(L_0+\epsilon_*)h$, so a deviation of at most
$\epsilon_*h$ leaves more than $L$ such neighbours.
Similarly, fix $\lceil2Dh\rceil$ neighbours in $D'$ and test how many lie outside $U_{\mathrm{raw}}$ at every vertex of $D'$, including vertices in $U_{\mathrm{raw}}$; each expectation is at least $2Dh\eta_h$.

Also independently order the $q$ copies at each vertex of $U_{\mathrm{raw}}$.
Fix any $Z\subseteq V(J)$ with $|Z|\leq z_0h$, and assign each vertex of $U_{\mathrm{raw}}\setminus Z$ to the first copy in its ordering that contains it, forming pairwise disjoint sets $T_1,\ldots,T_q\subseteq V(J)\setminus Z$ with union $U:=\bigcup_{i=1}^q T_i=U_{\mathrm{raw}}\setminus Z$.
Call $W_i$ \defn{typical} if
$\chi_f(J[W_i\cap V(J)])>(\xi-\epsilon_*)h$ and (when $z_0=1$) $|W_i\cap Z|<(p+\epsilon_*)h$; when $z_0=1$, single-copy concentration covers the extra $q$ vertex-set tests on $Z$.
Thus $W_i$ fails to be typical with probability at most $4e^{-100u}$.
Condition on a typical $W_i$, so $\chi_f(J[(W_i\cap V(J))\setminus Z])>(\xi-z_0(p+\epsilon_*)-\epsilon_*)h$.
Choose an optimal dual weighting for $J[(W_i\cap V(J))\setminus Z]$ in~\eqref{pre:fractionaldual}.
Each vertex of $(W_i\cap V(J))\setminus Z$ enters $T_i$ with probability
$g(p_h):=(1-(1-p_h)^q)/(qp_h)>\omega$, since $g(z)=\mathbb E[1/(1+N_z)]$ decreases with $z$ for $N_z\sim\operatorname{Bin}(q-1,z)$.
The conditional concentration estimate gives
$\chi_f(J[T_i])>\bigl(\omega(\xi-z_0(p+\epsilon_*)-\epsilon_*)-\epsilon_*\bigr)h$.
Including the probability that $W_i$ is not typical, the failure probability per copy is at most $6e^{-100u}$ (at most $4e^{-100u}$ when $z_0=0$).

Since $L_0-m\geq1.24$, the cut-test parameter satisfies
$\defmath{s_*}:=\lceil10n\log(2n)/(L-m_*)\rceil<11.4uh^{0.40}$, and $\log(2(n+1)^{s_*+2})<16.5u^2h^{0.40}$.
The total failure probability over the $n$ vertex degree tests on $J$, $n$ degree tests on $D'$, $|\mathcal M|\leq(n+1)^{s_*+1}$ matching tests on $J-U_{\mathrm{raw}}$, and $q$ private-set tests is at most
$10(n^2+q+1)\cdot2e^{-100u}+2(n+1)^{s_*+2}e^{-20u^2h^{0.40}}<60e^{-97u}+e^{-3.5u^2h^{0.40}}<1/10$
(checked at $u=598$ in Appendix~\ref{sec:verification}).
Fix a successful outcome of the fresh samples and orderings for $Z$. Since $U\subseteq U_{\mathrm{raw}}$, every vertex of $J$ has more than $L_0h$ neighbours in $J-U$, every matching in $\mathcal M$ retains more than $m_*$ edges in $J-U$, and $D'-U$ is nonempty with minimum degree greater than $(2D\eta-\epsilon_*)h>\max\{2\mu,2j_0+m+h_0^{-1}\}h>2j+m_*$.
Hence $v(J-U)>2j+m_*$, so Lemma~\ref{koenig91:cut-tests} makes $J-U$ $m_*$-connected. Since $D'-U$ has density greater than $\mu h>3.06352(m+h_0^{-1})h\geq3.06352m_*$ and $m_*\geq4h>6\cdot10^7$, Corollary~\ref{research:sdependent-prescribed-hub} realises every partition of at most $m_*$ vertices of $J-U$ with at most $h$ nonsingleton parts.
\end{proof}

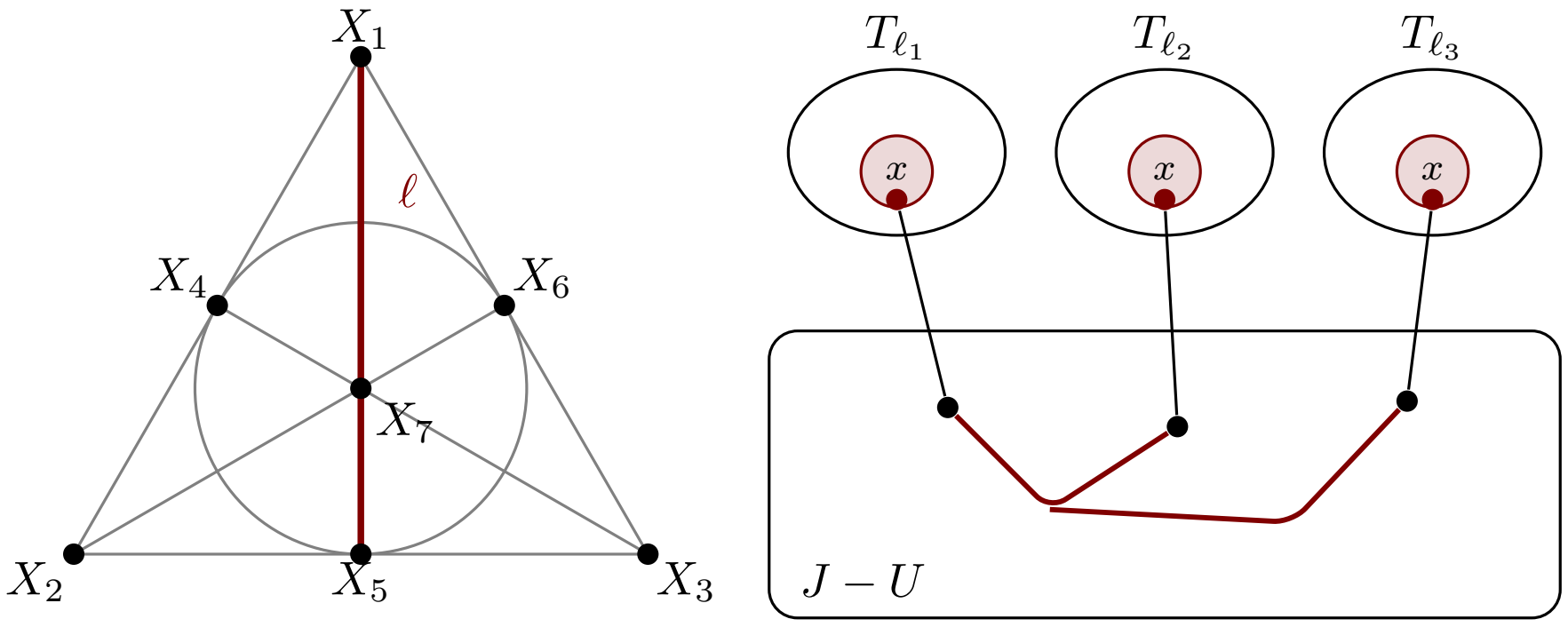
\begin{figure}[htbp]
\centering
\begin{tikzpicture}[scale=0.95,
 pt/.style={circle,fill=black,inner sep=1.6pt},
 lab/.style={font=\small,inner sep=1.5pt}]
\begin{scope}
\coordinate (A) at (0,2.6);
\coordinate (B) at (-2.25,-1.3);
\coordinate (C) at (2.25,-1.3);
\coordinate (D) at (-1.125,0.65);
\coordinate (E) at (0,-1.3);
\coordinate (F) at (1.125,0.65);
\coordinate (O) at (0,0);
\draw[gray,line width=0.6pt] (A)--(B)--(C)--cycle (B)--(F) (C)--(D);
\draw[gray,line width=0.6pt] (O) circle (1.3);
\draw[Maroon,line width=1.4pt] (A)--(E);
\foreach \p/\n/\pos in {A/1/above,B/2/below left,C/3/below right,
   D/4/above left,E/5/below,F/6/above right}{
 \node[pt] at (\p) {};
 \node[lab,\pos] at (\p) {$X_\n$};
}
\node[pt] at (O) {};
\node[lab,anchor=north west] at (0.05,-0.05) {$X_7$};
\node[font=\small,text=Maroon,anchor=west] at (0.15,1.55) {$\ell$};
\end{scope}
\begin{scope}[xshift=6.3cm,yshift=0.1cm]
\foreach \x/\nm in {-2.1/1,0/2,2.1/3}{
 \draw[line width=0.6pt] (\x,1.75) ellipse (0.85 and 0.65);
 \node[font=\small] at (\x,2.65) {$T_{\ell_\nm}$};
 \draw[Maroon,fill=Maroon!15,line width=0.6pt] (\x,1.6) circle (0.28);
 \node[font=\scriptsize] at (\x,1.6) {$x$};
 \node[pt,fill=Maroon] (a\nm) at (\x,1.38) {};
}
\draw[rounded corners=6pt,line width=0.6pt] (-3.1,-1.9) rectangle (3.1,0.35);
\node[font=\small,anchor=west] at (-3.0,-1.62) {$J-U$};
\node[pt] (n1) at (-1.7,-0.25) {};
\node[pt] (n2) at (0.1,-0.4) {};
\node[pt] (n3) at (1.9,-0.2) {};
\draw[line width=0.6pt] (a1)--(n1) (a2)--(n2) (a3)--(n3);
\draw[Maroon,line width=1.1pt,rounded corners=4pt]
 (n1)--(-0.9,-1.05)--(n2) (-0.9,-1.05)--(1.0,-1.15)--(n3);
\end{scope}
\end{tikzpicture}
\caption{Projective-plane assembly in Corollary~\ref{rooted:generic-five-eligible-stage},
illustrated with the Fano plane. Each $X_i$ is a block of labels assigned to one point.
On the right, the three branch sets for $x\in X_1$ are joined through $J-U$.}
\label{fig:projective-plane}
\end{figure}

\begin{corollary}\label{rooted:generic-five-eligible-stage}
Assume the hypotheses of Lemma~\ref{sg:stage-core} with $z_0=0$, together with $\had(G)<h$, a prime power $d\geq2$ with $q=d^2+d+1$ and $m=d+1$, and
\[
 \text{\textup{(private)}}\qquad \frac{\omega(\xi-\epsilon_*)-\epsilon_*}{2}>\frac mq+3\epsilon_*,\qquad 3\epsilon_*h>m.
\]
Then with probability at least $0.9$, the graph $G[W]$ has fractional chromatic number at most $\tau h$.
\end{corollary}
\begin{proof}
Suppose $\mathbb P(\chi_f(G[W])\leq\tau h)<0.9$. Apply Lemma~\ref{sg:stage-core} with $z_0=0$ and $Z=\varnothing$ to obtain $J$ and pairwise disjoint sets $T_1,\ldots,T_q\subseteq V(J)$ with union $U$. Since $3\epsilon_*h>m$, we have $m\lceil h/q\rceil\leq(m/q+3\epsilon_*)h$.
Condition~\textup{(private)} and Theorem~\ref{pre:fractional} therefore give a $K_{m\lceil h/q\rceil}$ minor in every $J[T_i]$.

Distribute the $h$ labels over the $q$ points of the projective plane of order $d$, with at most $\lceil h/q\rceil$ labels per point (Figure~\ref{fig:projective-plane}).
Assign one private clique model to each line, retaining one branch set for every label assigned to a point on that line.
Each label then has $m$ retained branch sets, and every pair of labels shares a line.
Choose one vertex in each retained branch set.
Each chosen vertex is the \defn{anchor} of the corresponding branch set.
By Lemma~\ref{sg:stage-core}(ii), each anchor has more than $L_0h>mh$ neighbours in $J-U$, so we can choose distinct neighbours for all $mh$ anchors greedily.
By Lemma~\ref{sg:stage-core}(i) (with $m_*=mh$), $J-U$ realises the $h$ label groups of size $m$ by disjoint connected sets.
Attaching their anchors and retained branch sets gives a $K_h$-model in $G$, contradicting $\had(G)<h$.
\end{proof}

Both main arguments use the five parameter choices in
Table~\ref{tab:koenig-five-stages}, with $\defmath{\beta}:=1+10^{-6}$.
In every column, $q=d^2+d+1$ and $m=d+1$.
The plane orders are the prime power $8=2^3$ and the primes
$53,499,5737,51631$.
Trial division up to $7,22,75,227$, respectively, checks primality.
Appendix~\ref{sec:verification} verifies every numerical inequality
in Corollary~\ref{rooted:generic-five-eligible-stage} for these five columns.
In the first column, Theorem~\ref{pre:fractional} gives
$\chi_f(G)<2h$, and $\beta\rho P=11.19$.

\begin{table}[htbp]
\centering
\small
\setlength{\tabcolsep}{3.5pt}
\caption{The five initial thinning stages. Each column is a parameter
choice for Corollary~\ref{rooted:generic-five-eligible-stage}, with
$h_0=10^{28}$ and $\beta=1+10^{-6}$.}
\label{tab:koenig-five-stages}
\begin{tabular}{@{}c*{5}{r}@{}}
\toprule
Stage $i$&$1$&$2$&$3$&$4$&$5$\\
\midrule
$\defmath{\rho}$&$2$&$0.39632$&$0.05836$&$0.00624$&$0.043966/81$\\
$\defmath{P}$&$11.19/(2\beta)$&$9.34$&$13.795$&$18.68$&$23.08$\\
$\defmath{d}$&$8$&$53$&$499$&$5737$&$51631$\\
$\defmath{q}$&$73$&$2863$&$249501$&$32918907$&$2665811793$\\
$\defmath{m}$&$9$&$54$&$500$&$5738$&$51632$\\
$\defmath{p}$&$0.00371643$&$0.00008784$&$0.00000102073$&$0.0000000077158$&$0.0000000000954$\\
$\defmath{\eta}$&$0.76200$&$0.77763$&$0.77516$&$0.77569$&$0.77544$\\
$\defmath{\omega}$&$0.87724$&$0.88419$&$0.88281$&$0.88310$&$0.88296$\\
$\defmath{R_0}$&$0.58064$&$0.60470$&$0.60087$&$0.60169$&$0.60130$\\
$\defmath{R}$&$0.58063$&$0.60469$&$0.60086$&$0.60168$&$0.60129$\\
$\defmath{k_0}$&$15.502$&$89.305$&$832.16$&$9536.8$&$85872$\\
$\defmath{j_0}$&$15.501$&$89.303$&$832.15$&$9536.7$&$85871$\\
$\defmath{L_0}$&$11.8125$&$69.44$&$645.05$&$7397.5$&$66587$\\
$\defmath{D}$&$36.7$&$212.8$&$1976.3$&$22663$&$204000$\\
$\defmath{\xi}$&$0.281082$&$0.042664$&$0.0045402$&$0.00039477$&$0.000043878$\\
$\defmath{\tau}$&$0.39632$&$0.05836$&$0.00624$&$0.043966/81$&$0.043966/729$\\
$\defmath{\epsilon_*}$&$10^{-8}$&$10^{-8}$&$10^{-9}$&$10^{-10}$&$10^{-11}$\\
$\defmath{\mu}$&$27.961$&$165.44$&$1531.8$&$17578.94$&$158177$\\
\bottomrule
\end{tabular}
\end{table}

\subsection{Thinning in the later stages}\label{subsec:sg-later}

After the fifth stage, the fractional bound is $(\sigma/729)h$.
Each later stage reduces the fractional bound by a factor of $9$.
Fix the exact rational constants
\begin{equation}\label{sg:constants}
 \defmath{\sigma}:=0.043966,\qquad \defmath{\phi}:=1000000,\qquad
 \defmath{\beta}:=1+\frac{1}{\phi},\qquad \defmath{\delta_*}:=10^{-7},\qquad
 \defmath{c_2}:=9.158144,
\end{equation}
together with $\defmath{\bar p_2}:=105358262\cdot10^{-12}>e^{-c_2}$. For each integer $j\geq5$, define
\begin{equation}\label{sg:stage-sequences}
 \defmath{r_j}:=\frac{\sigma h}{9^{j-2}},\qquad
 \defmath{y_j}:=\frac{h}{r_j},\qquad
 \defmath{d_j}:=9^{j+1},\qquad
 \defmath{q_j}:=d_j^2+d_j+1.
\end{equation}
Fix also
\[
 \defmath{D_{\mathrm{sg}}}:=214.81821,\quad \defmath{\eta_{\mathrm{sg}}}:=0.89725614,\quad
 \defmath{\omega_{\mathrm{sg}}}:=0.94770013,\quad \defmath{\xi_{\mathrm{sg}}}:=0.06584477,
\]
together with $\defmath{\theta}:=(D_{\mathrm{sg}}+\delta_*)\bar p_2$ and $\defmath{\bar\mu}:=1/(729\sigma)$.
The calculations in Appendix~\ref{sec:verification} give
\begin{align}
 \exp\left(-\frac{1029\bar p_2}{1-\sigma^2\bar p_2}\right)&>\eta_{\mathrm{sg}}+\delta_*,
 &\frac{1-e^{-1029\bar p_2}}{1029\bar p_2}&>\omega_{\mathrm{sg}},\label{sg:allocation-rates}\\
 \theta&<\xi_{\mathrm{sg}},
 &\frac{49}{16}(\theta+3\delta_*)<\frac19,\qquad \xi_{\mathrm{sg}}+5\delta_*&<\frac19-2\theta,\label{sg:local-rates}\\
 \frac{\omega_{\mathrm{sg}}(\xi_{\mathrm{sg}}-\delta_*)-\delta_*}{2}&>\bar\mu+3\delta_*,
 &\eta_{\mathrm{sg}} D_{\mathrm{sg}}-730\sigma&>160.\label{sg:initial-private}
\end{align}

\begin{lemma}\label{sg:thinning}
Use the constants in~\eqref{sg:constants} and the stage sequences in~\eqref{sg:stage-sequences}. Let $h$ be an integer with $\log h\geq598$, let $n$ be a real number with
$1\leq n\leq h^{1.40}$, and let
$j\geq5$ be an integer such that $\defmath{r}:=r_j\geq h/(2000\log h)$.
Let $G$ be a graph with at most $n$ vertices such that
$\had(G)<h$ and $\chi_f(G)\leq r$, and put $\defmath{y}:=y_j$.
Let
\[
 \defmath{b}:=\lceil\beta r(c_2+2\log y)\rceil.
\]
For any finite family $A_1,\ldots,A_N\subseteq V(G)$ in which each vertex belongs to at least $b$ members, there are independent sets
$I_1,\ldots,I_N$, each of size at most $\lceil\phi n/r\rceil$, such that
\[
 \chi_f\left(G-\bigcup_{i=1}^N(I_i\cap A_i)\right)\leq r_{j+1}.
\]
\end{lemma}
\begin{proof}
Put $\rho:=1/y\geq1/(2000\log h)$ and $d:=d_j=729\sigma y$.
Since $y\geq729/\sigma>16580$, we have
$4\leq m:=d+1\leq730\sigma y$.
Also put $q:=q_j<1029y^2$ and
$P:=c_2+2\log y<10+2\log(2y)$.
Set $p:=\bar p_2y^{-2}>e^{-P}$, $\epsilon_*:=\delta_*\rho$, $k_0:=D_{\mathrm{sg}}y$, $j_0:=k_0/3-10^{-10}$, $L_0:=\eta_{\mathrm{sg}}k_0-2\epsilon_*$, $\xi:=\xi_{\mathrm{sg}}\rho$, $\tau:=\rho/9$, $R_0:=\eta_{\mathrm{sg}}^2-10^{-10}$, and $R:=R_0-10^{-6}$.
Take $\eta=\eta_{\mathrm{sg}}$ and $\omega=\omega_{\mathrm{sg}}$. For localisation we use
\[
 k_0p+\epsilon_*=(D_{\mathrm{sg}}\bar p_2+\delta_*)\rho
 <0.0227\rho<\xi,\qquad k_0p\leq\theta\rho.
\]
We have $qp<1029\bar p_2$, $p<\sigma^2\bar p_2$ and
$m/q<1/d=\bar\mu\rho$.
These inequalities and
\eqref{sg:allocation-rates}--\eqref{sg:initial-private} verify the
survival, localisation and private-model conditions.
For the rounding condition, use
$m/(3\epsilon_*)\leq33y^2/(3\delta_*)
<6\cdot10^{15}(\log h)^2<h$.
The last comparison holds at $\log h=598$, since
$6\cdot10^{15}\cdot598^2<10^{28}<e^{598}$, and improves thereafter.
For the cut tests, $L_0-m>160y-2\epsilon_*>1.24$,
$j_0-h_0^{-1}>71y$, $R>0.8$ and $m<33y$.
Finally take $D:=112y$ and $\mu:=99y$. Then
\[
 (2D+h_0^{-1})p+10\epsilon_*<0.023602\rho<\xi,\qquad
 3.06352(m+h_0^{-1})\leq98.324226y<\mu,
\]
and $2j_0+m+h_0^{-1}<176y<2\mu=198y<200y<2D\eta-\epsilon_*$.
Corollary~\ref{rooted:generic-five-eligible-stage} therefore gives
$\chi_f\leq\tau h=r_{j+1}$.
\end{proof}

\subsection{The colouring bounds}\label{subsec:sg-palettes}

The first five batches have different sizes.
Each later batch reduces the fractional bound by a factor of $9$.
We finish by making the expected number of missed vertices less than $1$.
\begin{proposition}\label{koenig-five:small-list}
Let $h$ be an integer with $\log h\geq598$.
Every $K_h$-minor-free graph $G$ with at most $h^{1.40}$ vertices
is $\lceil15.83h\rceil$-choosable.
\end{proposition}
\begin{proof}
Put
\[
 \defmath{\beta}:=1+10^{-6},\quad\defmath{\sigma}:=0.043966,
 \quad \defmath{c_2}:=9.158144,\quad \defmath{u}:=\log h.
\]
Let $J$ be the largest integer $j\geq5$ such that
$r_j=\sigma h/9^{j-2}\geq r_*:=h/(2000u)$.
The inequality $(\sigma/729)(2000)(598)>1$ gives $J\geq5$.
For $u\geq598$,
$9^{J-2}\leq2000\sigma u<2(u-2)^2<e^{2(u-2)}<9^{u-2}$,
so $J\leq u$.

We require $J+2$ batches of colours. The quotas per list are
$b=\lceil\beta\rho Ph\rceil$ for each of the five stages in
Table~\ref{tab:koenig-five-stages}, $\lceil\beta r_j(c_2+2\log y_j)\rceil$
for $5\leq j\leq J$, and $\lceil h/1400\rceil$ for cleanup.
Write $B$ for the sum of the quotas, each of which is at least $r_*$.
Put $\defmath{\rho_5}:=\sigma/729$.
The geometric sums $\sum_{i\geq0}9^{-i}=9/8$ and
$\sum_{i\geq0}i9^{-i}=9/64$ bound the unrounded cost of the stages
$j\geq5$ by $\beta A_{\rm tail}h$, where
\[
 \defmath{A_{\rm tail}}:=\rho_5\left[
 \frac98\left(c_2+2\log\frac1{\rho_5}\right)
 +\frac{18\log9}{64}\right]<0.0019771
\]
(see Appendix~\ref{sec:verification}).
Together with $2u+4<10^{-6}h$ for the ceilings,
\[
 \begin{split}
 B<&\bigl[11.19+\beta\bigl(0.39632(9.34)+0.05836(13.795)\\
 &\quad+0.00624(18.68)+(\sigma/81)(23.08)+0.0019771\bigr)\\
 &\quad+1/1400+10^{-6}\bigr]h
 <15.829h,
 \end{split}
\]
where the last inequality is rational.

Give every vertex a list of $\lceil15.83h\rceil$ colours. Assign
each distinct colour independently to a single batch, choosing a batch
of quota $b$ with probability $b/B$.
The expected number of colours from that batch in each list
is at least $(1+6\cdot10^{-6})b>b+h^{9/10}$, since
$6\cdot10^{-6}e^{u/10}>2000u$ for $u\geq598$ by the degree-$13$ term of the exponential series.
There are at most $(J+2)h^{1.40}<h^3$ counts, all of mean below $16h$.
Lemma~\ref{pre:simultaneous-reservation} gives an assignment meeting every quota.

Start with $\chi_f(G)<2h$ by Theorem~\ref{pre:fractional}. Apply
Corollary~\ref{rooted:generic-five-eligible-stage} successively to the first
five batches and Lemma~\ref{sg:thinning} to the next batches in order.
For each colour $i$ of the current batch, let $A_i$ consist of the
remaining vertices whose lists contain $i$.
Give each vertex in $\bigcup_i(A_i\cap I_i)$ one colour $i$ for
which the vertex belongs to $A_i\cap I_i$, and then remove the vertex.
The colouring within a batch is proper because each $I_i$ is independent.
Colours in different batches are distinct, so the partial colourings
combine properly.

The remaining graph has fractional chromatic number less than $r_*$.
For each cleanup colour independently sample an independent set from
a fractional colouring of this graph, including each vertex with
probability greater than $1/r_*$. The expected number of vertices
missed by all their available cleanup colours is at most
\[
 h^{1.40}\exp\left(-\frac h{1400r_*}\right)=h^{1.40}h^{-2000/1400}<1
\]
(as $2000/1400>1.40$).
Some outcome therefore colours every remaining vertex.
\end{proof}

In Section~\ref{sec:mixed} we will need to colour a small graph
and later a history in a larger graph. In both applications
a few vertices may have shorter lists.

\begin{corollary}\label{koenig-five:short-lists}
Let $h$ be an integer with $\log h\geq598$, and let $G$ be a $K_h$-minor-free graph with at most $h^{1.40}$ vertices. Let $\mathcal L$ be
a list assignment on $V(G)$ such that $|\mathcal L(v)|\geq16.06h$ for
all but at most $7.1h$ \defn{exceptional vertices}, and
$|\mathcal L(v)|\geq11.30h$ at every exceptional vertex. Then $G$ is
$\mathcal L$-colourable.
\end{corollary}
\begin{proof}
Trim the lists to exact sizes $\lceil16.06h\rceil$ on nonexceptional vertices
and $\lceil11.30h\rceil$ on exceptional vertices. Assign each colour
independently to one of the batches of
Proposition~\ref{koenig-five:small-list} or to one additional batch of
quota $\lceil0.225h\rceil$, proportionally to the quotas. The total quota
sum $B'$ is below $16.055h$. Since $11.30(11.19)/16.055>7.87$ and
$11.30(0.225)/16.055>0.158$ (and nonexceptional lists exceed $B'$ by at least $0.005h$),
Lemma~\ref{pre:simultaneous-reservation} (at most $(J+3)h^{1.40}<h^3$ counts
of mean below $17h$) supplies a partition into disjoint colour classes where
every nonexceptional vertex receives every quota of Proposition~\ref{koenig-five:small-list},
and every exceptional vertex receives at least $\lceil7.87h\rceil$ real Stage-$1$ colours and $\lceil0.158h\rceil$ additional colours.

Make every Stage-$1$ list have exactly $\lceil11.19h\rceil$ colours,
discarding any surplus and filling any deficit with private dummy colours.
Run Stage~$1$ of Corollary~\ref{rooted:generic-five-eligible-stage}.
With probability at least $0.9$, the surviving graph $G_1$ satisfies
its fractional bound.
Count an exceptional vertex as missed whenever no real Stage-$1$
colour covers that vertex, even if a dummy colour does.
The expected number of missed exceptional vertices is at most
$7.1h\exp(-7.87/(2\beta))<0.139h$.
Since $0.139/0.158<0.9$, Markov's inequality (Lemma~\ref{pre:markov}) and the stage success
probability give an outcome satisfying the fractional bound and
missing fewer than $0.158h$ exceptional vertices.
These numerical comparisons are checked in
Appendix~\ref{sec:verification}.
Colour every missed exceptional vertex greedily from its additional batch.
Those lists have at least $\lceil0.158h\rceil$ colours, so the chosen
colours can be distinct.
All uncoloured vertices now belong to $G_1$ and retain every quota
for the later stages and cleanup.
The remaining stages and cleanup step of Proposition~\ref{koenig-five:small-list} therefore finish the colouring.
\end{proof}

\subsection{Prescribing the starts of a model}\label{sec:rooted}
We need a variant of the first two stages. A failed colouring will
now have to supply a model through specified vertices. This costs
one extra terminal per label.

Partition the $a$ vertices of a graph $H$ into four groups whose sizes
differ by at most one.
Include every edge between distinct groups and every edge within
one distinguished group.
Call a graph $C$ \defn{adequate} for $H$ if every set of $a$ vertices
of $C$ can root an $H$-model in $C$, in some order.
Any one of the other three groups is independent and has at least
$\lfloor a/4\rfloor$ vertices.
Theorem~\ref{hx:root} therefore implies that an $a$-connected graph
that is not adequate for $H$ has no $K_{t_0}$ minor, where
$\defmath{t_0}:=\lceil7a/4\rceil+10$.
\begin{lemma}\label{root}
Let $a$ be a positive integer with $\defmath{v}:=\log a\geq598$.
Let $H$ be the graph obtained by partitioning $a$ vertices as evenly
as possible into four groups, adding all edges between distinct
groups and all edges within one distinguished group.
If a graph $C$ is $a$-connected and not adequate for $H$, then every
induced subgraph of $C$ on at most $a^{1.25}$ vertices is
$\lceil23.4a\rceil$-choosable.
\end{lemma}
\begin{proof}
Let $G$ be an induced subgraph of $C$ on at most $a^{1.25}<a^{1.40}$ vertices.
We apply Lemma~\ref{sg:stage-core} with $z_0=1$ and scale $a$ in place of $h$.
The first fractional bound is $\chi_f(G)\leq2(t_0-1)<3.501a$
by Theorem~\ref{pre:fractional}. Put $\rho=3.501$ for the first row. The two rows below
replace the first two stages. The variable $m$ now bounds the number
of terminals divided by $a$, including the prescribed roots, and
$\lambda$ is the largest required private model order divided by $a$
before rounding. Use $\epsilon_*=10^{-8}$.
\[
\begin{gathered}
\begin{array}{c|rrrrrrrrr}
 &P&q&m&p&\eta&\omega&R_0&R&\lambda\\\hline
 1&4.31&17&5.251&0.0135&0.793&0.898&0.629&0.6285&1/4\\
 2&8.30&993&33&0.00025&0.780&0.885&0.608&0.6075&32/993
\end{array}
\\[6pt]
\begin{array}{c|rrrrrrr}
 &k_0&j_0&L_0&D&\xi&\tau&\mu\\\hline
 1&8.37&8.36&6.5&20.4&0.571&0.798&16.1\\
 2&54.5&54.4&42&130&0.0734&0.101&101.2
\end{array}
\end{gathered}
\]
In the second row, start with $\rho=0.798$.
For both rows, the inequalities of Lemma~\ref{sg:stage-core} hold, together with
\[
 [\omega(\xi-p-2\epsilon_*)-\epsilon_*]/2>\lambda+3\epsilon_*,\qquad 3\epsilon_*a>32.
\]

In either row, suppose the probability of attaining fractional chromatic number at most $\tau a$ after sampling $b=\lceil\beta\rho Pa\rceil$ colours is below $0.9$.
Lemma~\ref{sg:stage-core} (with $z_0=1$ and $h=a$) supplies a fixed $k$-connected subgraph $J\subseteq G$.
Since $C$ is not adequate, fix $a$ roots in $C$ that admit no rooted
$H$-model, in any order.
Use $a$-connectivity of $C$ to link those roots disjointly to $J$, stopping
each path at its first contact with $J$, and write $Z\subseteq V(J)$ for the endpoints in $J$ ($|Z|=a$).
Applying Lemma~\ref{sg:stage-core} to $Z$ yields pairwise disjoint sets $T_1,\ldots,T_q\subseteq V(J)\setminus Z$ with union $U$ satisfying conditions~(i)--(iii).
By~(iii), the private-model inequality, $3\epsilon_*a>32$, and Theorem~\ref{pre:fractional}, every $J[T_i]$ contains a clique minor of order at least $\lceil\lambda a\rceil+32$.

For row~$1$, use the affine plane of order $4$.
The lines of this affine plane form five \defn{parallel classes}, each consisting of four
disjoint lines that partition the sixteen points.
Lines in distinct parallel classes meet in exactly one point.
Assign the four vertex groups of $H$ to distinct parallel classes.
Divide the labels of each group evenly among the four lines of
its assigned class.
At each of the sixteen points, use one private model for all labels
on lines through that point.
This covers every pair of labels in distinct groups.
Use the seventeenth model for the distinguished clique group.
Each model needs at most $a/4+10$ branch sets.
The total number of occurrences is at most $4a+a/4+1$.
For row~$2$, use the projective plane of order $31$, with $993$ points
and $32$ points on each line.
Distribute the labels evenly among its points.
Each line then needs at most $32\lceil a/993\rceil$ branch sets, and
each label occurs $32$ times.

In either row choose distinct neighbours of the retained branch set
anchors in $J-U$ (avoiding $Z$, which is already in $J-U$). By Lemma~\ref{sg:stage-core}(ii), each anchor has more than $L_0a>ma$ neighbours in $J-U$.
The chosen neighbours and $Z$ together form at most
$m_*=\lceil ma\rceil$ terminals.
By Lemma~\ref{sg:stage-core}(i), join the terminals by label, including one endpoint of $Z$ for each label.
Append the corresponding paths from the prescribed roots to $Z$.
This gives the forbidden rooted model in $C$, a contradiction.
Thus the stage attains fractional bound $\tau a$ with probability at least $0.9$.

After the second stage the fractional bound is $0.101a<0.05836t_0$.
Use stages 3 onward at $t_0$ as in Table~\ref{tab:koenig-five-stages} and Lemma~\ref{sg:thinning}, with cleanup
$\lceil t_0/1400\rceil$. The remaining quota is below $0.938t_0$
by the sum in Proposition~\ref{koenig-five:small-list}. With $\beta=1+10^{-6}$ the total is
at most
\[
 \lceil\beta(3.501)(4.31)a\rceil+\lceil\beta(0.798)(8.30)a\rceil
 +0.938t_0,
\]
below $23.4a$. Independent allocation in proportion to
quotas works as in Proposition~\ref{koenig-five:small-list}, since the relative slack exceeds
$10^{-4}$ and the smallest quota is at least $t_0/(2000\log t_0)$.
\end{proof}

\section{Small values of \texorpdfstring{$h$}{h}}\label{sec:finite-range}

This section proves two list-colouring bounds for small values of $h$ to settle the initial ranges of the main theorems: $h\leq e^{152}$ for $30(h-1)$-choosability and $h\leq e^{190}$ for $34(h-1)$-choosability.

Lemma~\ref{lem:finite-neighbourhood} turns a dense graph into a minor
$J$ on $n$ vertices with $k<n\leq2k$ and minimum degree at least $k$.
We partition vertices of $J$ into random blocks of a fixed size $b$.
We retain connected blocks and repair missing adjacencies with distinct
vertices outside those blocks.
Proposition~\ref{finite800:density} connects this criterion to the
interval tests in Appendix~\ref{sec:verification}.

We first establish this dichotomy between short routes and a dense core.
Fix a graph $J$, a nonnegative integer $S$, and distinct nonadjacent
vertices $u,v$ of $J$.
A \defn{routing system of size $S$} contains a set
$M\subseteq N_J(u)\cap N_J(v)$.
If $|M|<S$, the system also contains the following data, with
$\defmath{s}:=S-|M|>0$.
There is a set $A\subseteq N_J(u)\setminus M$ of size at least $s$.
For each $x\in A$, there is a set
$E_x\subseteq N_J(x)\cap N_J(v)$ of size at least $s$ disjoint
from $M\cup A$.
The vertices of $M$ give routes of length $2$.
Each $x\in A$ and $y\in E_x$ give a route $uxyv$ of length $3$.

\begin{lemma}\label{lem:finite-routes-shore}
Let $J$ be a graph, and let $k\geq1$ and $0\leq S\leq k$
be integers. Suppose $v(J)\leq2k$ and $\delta(J)\geq k$.
Either every pair of distinct nonadjacent vertices has a routing
system of size $S$, or there is a nonempty set $W$, called a
\defn{dense core}, such that
\[
 k-S<|W|\leq k,\qquad
 d_{J[W]}(x)\geq|W|-S\quad(x\in W).
\]
\end{lemma}
\begin{proof}
Suppose a pair $u,v$ has no routing system of size $S$. Write
$\defmath{N_u}:=N_J(u)$, $\defmath{N_v}:=N_J(v)$ and $\defmath{M}:=N_u\cap N_v$.
Then $\defmath{m}:=|M|<S$. Put $\defmath{s}:=S-m$, and let
\[
 \defmath{A}:=\{x\in N_u\setminus N_v:\ |N_J(x)\cap(N_v\setminus M)|\geq s\}.
\]
If $|A|\geq s$, these sets, with
$\defmath{E_x}:=N_J(x)\cap(N_v\setminus M)$, give a routing system. Thus
$|A|<s$. Put
$\defmath{W}:=(N_u\setminus N_v)\setminus A$ and
$\defmath{T}:=V(J)\setminus N_v$. Then $W\subseteq T$ and
\[
 k-S< k-m-|A|\leq |W|\leq |T|\leq k,
\]
so $W$ is nonempty. Each $x\in W$ has fewer than $s$ neighbours
in $N_v\setminus M$, hence at most $s+m=S$ in $N_v$.
Of its at least $k-S$ neighbours in $T$, at most $|T|-|W|$ lie
outside $W$. Therefore
\[
 d_{J[W]}(x)\geq k-S-(|T|-|W|)\geq |W|-S.
\]
\end{proof}

We next estimate the probability that a sampled block is disconnected using routing systems.
A \defn{uniform ordered sample} is a uniformly chosen sequence of
distinct vertices, obtained by sampling without replacement.
Suppose $t$ specified positions must all lie in a fixed set occupying
at most a proportion $\gamma$ of the population.
Their probability is a quotient of falling factorials whose factors
are at most $\gamma$, so the probability is at most $\gamma^t$.

\begin{lemma}\label{lem:finite-far}
Let $J$ be a graph on $n$ vertices with $\delta(J)\geq pn$, where $p\in(0,1]$.
Suppose every distinct nonadjacent pair has a routing system of integer size $S$ with $S+2\leq n$ and $s:=S/n<p$.
Let $b$ be an integer with $3\leq b\leq n$.
Then a uniform $b$-subset $B$ satisfies
\[
 \mathbb P(J[B]\text{ is disconnected})
 \leq \defmath{F_b(p,s)}
 :=\frac{2(1-p)}{p-s}(1-s)^{b-1}.
\]
In particular, if $0\leq s_-\leq s$ and $(b-1)(p-s)>1$, then $F_b(p,s)\leq F_b(p,s_-)$.
\end{lemma}
\begin{proof}
Consider the sum
\[
 W:=\sum_{\substack{(x,y)\in B\times B\\ x,y\text{ in different components of }J[B]}}
 \frac{1}{b\bigl(1+d_{J[B]}(y)\bigr)}.
\]
Suppose $J[B]$ is disconnected.
For each $x\in B$, choose a component $C$ of $J[B]$ not containing $x$.
Every $y\in C$ satisfies $1+d_{J[B]}(y)\leq|C|$.
Summing the terms with this fixed $x$ over $y\in C$ contributes at
least $1/b$ to $W$.
Thus $W\geq1$ whenever $J[B]$ is disconnected, and
$\mathbb P(J[B]\text{ is disconnected})\leq\mathbb EW$.

Fix two ordered positions of a uniform ordered $b$-sample, with values $x,y$. They are nonadjacent with probability at most $1-p$. Conditional on nonadjacent $x,y$, consider the remaining $t:=b-2$ sampled positions in $V(J)\setminus\{x,y\}$ (size $n-2$).
If the routing system for $(x,y)$ has $|M|\geq S$ common neighbours, every sample separating $x$ and $y$ avoids a fixed $S$-subset of $M$.
Otherwise put $m:=|M|<S$ and $s':=S-m$.
Trim $A$ and each $E_z$ ($z\in A$) to size $s'$.
A sample separating $x$ and $y$ avoids $M$.
Such samples fall into two classes.
A sample of the first kind also avoids $A$, and therefore avoids
the fixed $S$-set $M\cup A$.
For samples of the second kind, fix $z_0\in A$.
For every $z\in A$, choose a permutation $\sigma_z$ of
$V(J)\setminus\{x,y\}$ supported on $E_z\cup E_{z_0}$ that maps
$E_z$ onto $E_{z_0}$.
For a sample of the second kind, let $z$ be its first sampled value in $A$.
Apply $\sigma_z$ to all $t$ remaining sampled values.
The original sample avoids $E_z$, since otherwise $x$ and $y$ would
be connected through $z$.
Its image therefore avoids the fixed $S$-set $M\cup E_{z_0}$.
Every $\sigma_z$ fixes $A$ pointwise, so the image still identifies
$z$ as the first sampled value in $A$.
Applying $\sigma_z^{-1}$ recovers the original sample, proving injectivity.
Also $E_z\cup E_{z_0}\subseteq N_J(y)$, so the permutation preserves
$N_J(y)$ setwise and hence preserves $d_{J[B]}(y)$.

For a fixed $S$-subset $U\subseteq V(J)\setminus\{x,y\}$, avoiding $U$ has probability at most $(1-S/(n-2))^{b-2}\leq(1-s)^{b-2}$. If $b-2>n-2-S$, avoidance is impossible and the contribution is zero.
Otherwise, conditional on avoiding $U$, the degree $Z:=d_{J[B]}(y)$ counts successes in $b-2$ draws without replacement from $N:=n-2-S$ vertices containing $K\geq pn-S$ neighbours of $y$. By Vandermonde's identity,
\[
 \mathbb E\left[\frac{1}{1+Z}\right]
 =\frac{\binom{N+1}{b-1}-\binom{N-K}{b-1}}{(K+1)\binom{N}{b-2}}
 \leq\frac{N+1}{(b-1)(K+1)}
 <\frac{1-s}{(b-1)(p-s)},
\]
using $N+1<n(1-s)$ and $K+1>n(p-s)$. Summing over the at most two classes and all $b(b-1)$ ordered pairs of positions yields
\[
 \mathbb EW\leq b(b-1)\cdot\frac1b\cdot(1-p)\cdot2(1-s)^{b-2}\frac{1-s}{(b-1)(p-s)}
 =F_b(p,s).
\]
The logarithmic derivative of $F_b(p,r)$ with respect to $r$ is
$\frac{1-r-(b-1)(p-r)}{(1-r)(p-r)}$.
This is negative whenever $(b-1)(p-r)>1$.
The hypothesis $(b-1)(p-s)>1$ ensures that condition throughout
$[s_-,s]$.
Therefore $F_b(p,s)\leq F_b(p,s_-)$.
\end{proof}
The idea of using small connected sets that each dominate almost every
vertex goes back to Thomason~\cite{ref48}.
A random block may be discarded because the induced graph is disconnected
or because too many vertices have no neighbour in the block. The following random-block criterion uses the non-neighbour count of good blocks to bound the missing adjacencies between them.

\begin{lemma}\label{lem:finite-block-criterion}
Let $h>40000$ be an integer, and let $J$ be a graph on $n$ vertices with
$\delta(J)\geq pn$, where $0\leq p\leq1$.
Let $b$ be an integer with $8\leq b\leq50$, and suppose
$n\geq8h$. Let $D$ be a real upper bound on the probability that
a uniform $b$-subset induces a disconnected graph.
Put $q:=\lfloor n/b\rfloor$. If a real number $a>0$ satisfies
\begin{align}
 \frac{101q}{200a^b}&\leq b,\label{eq:finite-pair-criterion}\\
 q\bigl(D+a(1-p)^b\bigr)+\frac{2n}{ab}&<q-h,
 \label{eq:finite-loss-criterion}
\end{align}
then $J$ has a $K_h$ minor.
\end{lemma}
\begin{proof}
Choose $q$ pairwise disjoint $b$-sets $B_1,\ldots,B_q$ uniformly, by
using the first $qb$ positions of a uniform random ordering. Each
block is marginally a uniform $b$-subset. For a block $B$, let $U(B)$
be the number of vertices of $J$ having no neighbour in $B$.
For a fixed vertex, the probability that all $b$ vertices of $B$ are
non-neighbours is at most $(1-p)^b$. Hence
$\mathbb EU(B)\leq n(1-p)^b$.
Put $\mu:=n/a$. Call $B$ \defn{good} if $J[B]$ is connected and
$U(B)\leq\mu$. Call every other block \defn{rejected}.
Let $L$ count rejected blocks and $P$ unordered pairs of nonadjacent
good blocks. Charge each rejected block one unit, and each good block
$1/(2b)$ for each other good block not adjacent to it. The total
charge is $L+P/b$.

Condition on the exact block $B_i$. If it is good, each other block
is uniform outside it and can be nonadjacent only if all its vertices
have no neighbour in $B_i$. Writing $U=U(B_i)$, the conditional
expected charge to $B_i$ is therefore at most
\[
 \frac{q-1}{2b}\left(\frac U{n-b}\right)^b
 \leq\frac{101(q-1)}{200ba^b}\frac U\mu\leq\frac U\mu .
\]
Here we used $U\leq\mu$,~\eqref{eq:finite-pair-criterion} and
$(n/(n-b))^b\leq(320000/319950)^{50}<1.01$.
A connected rejected block has $U>\mu$. Thus in all cases the
conditional expected charge is at most
$\mathbf1_{J[B_i]\text{ disconnected}}+U/\mu$. Taking expectations
and summing gives
$\mathbb E(L+P/b)\leq q(D+a(1-p)^b)$.
By~\eqref{eq:finite-loss-criterion},
there is an outcome with $bL+P+2\mu<b(q-h)$.
In particular, $L<q-h$. Hence at least $h$ good blocks exist. Retain any
$h$ of them and let $R$ be all vertices outside the retained blocks.
Then $|R|=n-hb\geq b(q-h)>P+2\mu$.
For each nonadjacent pair of retained blocks, all but at most $2\mu$
vertices have a neighbour in both blocks. Thus at least $|R|-2\mu>P$
vertices of $R$ can repair that pair. Choose distinct repair vertices
greedily, one for every nonadjacent pair.
Add each repair vertex to the block with the smaller index in its pair.
The enlarged blocks remain pairwise
disjoint, connected, and pairwise adjacent, forming a $K_h$-model.
\end{proof}

We now apply the random-block criterion across the five density regimes.

\begin{proposition}\label{finite800:density}
For each row of the following table, if $40000<h\leq e^{v_0}$,
every graph of density at least $C_{\mathrm{eff}}(h-1)/2$ contains
a $K_h$ minor. The last column gives the number of intervals in
the calculation in Appendix~\ref{sec:verification}.
\[
\begin{array}{rrrr}
 C_{\mathrm{eff}}&v_0&S_0&\text{Intervals}\\\hline
 30&135&3.1&7\\30.75&152&3.035&15\\34&190&3&8\\
 45&600&2.98&13\\50&802&2.98&16
\end{array}
\]
\end{proposition}
\begin{proof}
Put $k:=\lfloor C_{\mathrm{eff}}(h-1)/2\rfloor$ and $S:=\lfloor S_0 h\rfloor$.
Lemma~\ref{lem:finite-neighbourhood} supplies a minor $J_0$ with
$k<v(J_0)\leq2k$ vertices and minimum degree at least $k$.
Lemma~\ref{lem:finite-routes-shore} gives two alternatives.
In case~$\mathrm{R}$, set $J:=J_0$.
Every distinct nonadjacent pair then has a routing system of size $S$.
In case~$\mathrm{S}$, take the dense core $J:=J_0[W]$.
Then $k-S<v(J)\leq k$ and $\delta(J)\geq v(J)-S$.
Write $n:=v(J)$. In either case $n>k-S>8h$, since
$k\geq14.99h$ and $S\leq3.1h$.
We also have $S+2\leq k$ and $h>40000$.

Set $k_0:=\lfloor5000C_{\mathrm{eff}}\rfloor-10$ and $s_0:=10^4S_0-10$.
Then $k_0\leq10^4k/h\leq5000C_{\mathrm{eff}}$ and $s_0\leq10^4S/h\leq s_0+10$.
Each interval in the cover generated in Appendix~\ref{sec:verification}
belongs to case $\mathrm{R}$ or $\mathrm{S}$, and uses one of two
disconnection bounds from Lemma~\ref{lem:finite-far}: either the
common-neighbour bound ($S_{\mathrm{near}}:=2\delta(J)-n$) or the bound using $S$.
The row gives an interval $l\leq10^4n/h\leq u$, a
minimum-degree numerator $z$, a block size $b_0$, a non-neighbour
threshold parameter $a$ and a disconnection probability bound $D$.
The $\mathrm{R}$ rows cover $[k_0,10^4C_{\mathrm{eff}}]$ with $z=k_0$,
so $\delta(J)/n\geq k/n\geq z/u$.
In case $\mathrm{S}$ a single row suffices for each regime. Take
\[
 l=k_0-10^4S_0,\qquad u=5000C_{\mathrm{eff}},\qquad
 z=\lfloor u(1-10^4S_0/l)\rfloor.
\]
Indeed $k-S<n\leq k$ gives $l\leq10^4n/h\leq u$, and
$\delta(J)/n\geq1-S/n\geq1-10^4S_0/l\geq z/u$.
Thus in both cases we may take $p:=z/u$.

Every row satisfies $8\leq b_0\leq50$, $10^4b_0<l$, $l\geq80000$, and
\begin{align*}
 1-\frac{10^4b_0}{l}-a(1-p)^{b_0}-D-\frac4a-\frac1{40000} &>0.001,\\
 (101/200)u(2.7183)^{v_0}&\leq10^4b_0^2a^{b_0}.
\end{align*}
For $\mathrm{N}$ rows, $p\geq1/2$ and $4(1-p)(2-2p)^{b_0-2}\leq D$.
Since $J$ is simple, $p':=\delta(J)/n\geq p\geq1/2$ and $S_{\mathrm{near}}:=2\delta(J)-n$ satisfies $0\leq S_{\mathrm{near}}\leq n-2$, while every distinct nonadjacent pair has at least $S_{\mathrm{near}}$ common neighbours and $s_{\mathrm{near}}:=2p'-1<p'$.
Lemma~\ref{lem:finite-far} therefore gives disconnection probability at most $F_{b_0}(p',2p'-1)=2(2-2p')^{b_0-1}\leq4(1-p)(2-2p)^{b_0-2}\leq D$.
For $\mathrm{F}$ rows, put $s_-:=s_0/u$.
These rows satisfy $(b_0-1)(p-10^4S_0/l)>1$ and
$F_{b_0}(p,s_-)\leq D$, so Lemma~\ref{lem:finite-far} again gives disconnection probability at most~$D$.
These inequalities are verified in Appendix~\ref{sec:verification}.

Put $x:=10^4b_0/l<1$ and $q:=\lfloor n/b_0\rfloor$.
Since $h\leq xn/b_0<x(q+1)$, we have $q\geq h>40000$.
Thus $n/b_0<q+1\leq2q$ and
\[
 \frac hq<x+\frac1q<x+\frac1{40000},
 \qquad \frac{2n}{ab_0q}\leq\frac4a,
\]
so the row tests supply~\eqref{eq:finite-pair-criterion} and~\eqref{eq:finite-loss-criterion} (using $h\leq e^{v_0}<(2.7183)^{v_0}$).
Lemma~\ref{lem:finite-block-criterion} now yields a $K_h$ minor.
\end{proof}

\begin{corollary}\label{research:list-finite800}
Let $h\geq1$ be an integer and let $G$ be a $K_h$-minor-free graph.
\begin{enumerate}[label=(\roman*)]
\item If $\log h\leq152$, then $G$ is $30(h-1)$-choosable.
\item If $\log h\leq190$, then $G$ is $34(h-1)$-choosable.
\end{enumerate}
\end{corollary}
\begin{proof}
The case $h=1$ is immediate.
For $2\leq h\leq40000$, Theorem~\ref{pre:kostochka} gives
$\chi_\ell(G)\leq9h\sqrt{\log h}+1$.
Put $t:=h-1$ and divide this bound by $t$.
For $2\leq h\leq10$, use $h/t\leq2$ and
$\log h\leq2.31$ to obtain $18\sqrt{2.31}+1<29$.
For $11\leq h\leq100$, use $h/t\leq1.1$ and
$\log h<5$ to obtain $9.9\sqrt5+0.1<23$.
For $101\leq h\leq40000$, use $h/t\leq1.01$ and
$\log h<10.6$ to obtain $9.09\sqrt{10.6}+0.01<30$.
Thus $G$ is $30(h-1)$-choosable throughout this range.

For $h>40000$, the first and third rows of
Proposition~\ref{finite800:density} give average degree less than
$30(h-1)$ for $\log h\leq135$ and less than $34(h-1)$ for
$\log h\leq190$, respectively. These bounds hold in every
non-null induced subgraph, so greedy colouring in reverse deletion
order gives the corresponding list bounds.

Finally, for the transition window $e^{135}<h\leq e^{152}$ with $C=30$ and $C_{\mathrm{eff}}=30.75$,
suppose $G$ is not $30(h-1)$-choosable.
Fix uncolourable lists of size $30(h-1)$ and choose a critical induced
subgraph $J$ for those lists.
Lemma~\ref{hx:boundary} is proved independently in
Section~\ref{sec:local-estimate} for $\log h\geq135$.
Apply that lemma with empty boundary and the present parameter $h$.
Its hypotheses hold because $30(h-1)<42h$ and
$\omega(J)\leq h$.
With $\epsilon=21/400$, the lemma and the numerical comparison in
Appendix~\ref{sec:verification} give
\[
 (2-\epsilon)d(J)>30(h-1)-1-1.01\epsilon h > (2-\epsilon)\frac{30.75h}{2}.
\]
Hence $d(J)>30.75(h-1)/2$, contradicting the second row of
Proposition~\ref{finite800:density}.
\end{proof}

\subsection{A short colouring argument for graphs of bounded order}
When an ordering with few later neighbours is available, the following
argument gives a shorter proof.
The sampling-and-greedy strategy follows Liu and
Luo~\cite[Section~4]{ref28}.
Split the colours into two batches.
For each colour $c$ in the first batch, independently sample an
independent set $I_c$. Give each vertex $v$ any first-batch colour $c$
from its list for which $v\in I_c$, if such a colour exists.
Vertices given the same colour belong to one independent set, so this
partial colouring is proper. We then colour the remaining vertices
greedily from the second batch, in reverse order.
The proof shows that each remaining vertex has fewer uncoloured later
neighbours than colours available in its second-batch list.
There is no further independent-set sampling after the first batch.
\begin{lemma}\label{small}
Let $t$ be a positive integer with $\defmath{v}:=\log t\geq151$.
Let $G$ be a $K_t$-minor-free graph on at most $t^{1.925}$ vertices.
If $G$ has an ordering with at most $50t$ later neighbours per vertex,
then $G$ is $\lceil9.15t\rceil$-choosable.
\end{lemma}
\begin{proof}
Trim each list to $\lceil9.15t\rceil$ colours. Split the colours independently in the ratio $3:1$. Lemma~\ref{pre:simultaneous-reservation} gives $\lceil6.86t\rceil$ colours in the first batch and
$\lceil2.28t\rceil$ colours in the second batch per vertex. Trim again to these quotas.
For each colour in the first batch independently sample an independent set as in Lemma~\ref{sg:sampling} with
$r=2t$ and $K=24$, using Theorem~\ref{pre:fractional}. Its size is at most
$S=\lceil12t^{0.925}\rceil$ and its marginals are $s=0.48/t$.
A sample covers only vertices eligible for its colour.

For a fixed set of at most $50t$ later neighbours, let $F$ count those
missed. For $\theta>0$,
\[
 \mathbb E e^{\theta F/S}\leq
 \exp\bigl(50t(e^\theta-1)e^{-3.2928}/S\bigr).
\]
Indeed give each missed vertex a factor $f^{1/S}$, initially
$f=e^\theta$. Integrate one sample at a time, conditioning on the
others. For the eligible vertices missed by the others, with current
factors $f_x^{1/S}$, the expected multiplier from covering some of them
is at most
\[
 1-\frac{s}{S}\sum_x(1-f_x^{-1})
 \leq\prod_x\bigl(f_x^{-1}+(1-f_x^{-1})e^{-s}\bigr)^{1/S}.
\]
The first bound follows by applying AM--GM to the sampled reciprocals,
padded with ones to give $S$ entries.
The second uses $1-z\leq e^{-z}$ and convexity of the exponential.
After multiplying by the original vertex factors, each eligible
$f_x$ can therefore be replaced by $1+(f_x-1)e^{-s}$.
Each vertex is eligible for at least $6.86t$ first-batch colours.
Iterating the replacement bounds its final factor by
$1+(e^\theta-1)e^{-3.2928}$.
Taking the product over at most $50t$ vertices and using
$1+z\leq e^z$ proves the displayed moment bound.

By Markov's inequality (Lemma~\ref{pre:markov}) applied to $e^{\theta F/S}$ with $\theta=0.2$,
we have $\mathbb P(F\geq2.28t)\leq e^{-b}$, where
\[
 b=(0.456-50(e^{0.2}-1)e^{-3.2928})e^{0.075v}/12.01>2v,
\]
since $b>307$ at $v=151$, and $e^{0.075v}/v$ increases for $v\geq151$.
Thus each fixed later-neighbour set fails with probability less than
$e^{-2v}=t^{-2}$.
There are at most $t^{1.925}$ such sets, so a union bound gives an
outcome in which all have fewer than $2.28t$ missed vertices.
Colour every covered vertex with one covering colour.
Then colour the remaining vertices greedily in reverse order from
their second-batch lists.
\end{proof}

For $151\leq\log t\leq802$ the ordering in
Lemma~\ref{small} is automatic. By the $50$ row of
Proposition~\ref{finite800:density}, every non-null induced subgraph has average
degree less than $50t$, so repeatedly deleting a vertex of minimum
degree gives the required ordering.

\section{Minimum linkages and weighted augmentations}\label{sec:paths}

This section bounds the cost of the history and transit paths in
Sections~\ref{subsec:strategy-palettes} and~\ref{subsec:strategy-routing}, even when their total length is
unbounded. A vertex outside a minimum linkage has few neighbours on
each path. For weighted augmentations we need a related bound
only on the new vertices of each path, as specified in
Lemma~\ref{path:weighted}(ii).

For vertex sets $A,B$, a \defn{path system from $A$ to $B$} is a family
of pairwise vertex-disjoint oriented paths, each with its first vertex
in $A$ and its last vertex in $B$. The internal vertices are initially
unrestricted. In particular, a one-vertex path at a vertex of $A\cap B$
is permitted.
Throughout, minimum length is taken over systems with a fixed number of paths
and fixed sets of allowed starts and ends. However, the pairing of the starts
with the ends is not prescribed. Some applications require every
allowed start to be used, in which case the number of paths equals the number of allowed starts.
In a minimum-length system every path is an $A$--$B$ path in the
sense of Section~\ref{sec:preliminaries}. If it met $A$ after its
start or $B$ before its end, we could shorten it by keeping just
the corresponding suffix or prefix. In particular a path starting
in $A\cap B$ has length zero.

We next collect the properties of paths of minimum total length.
For disjoint $A$ and $B$, Postle~\cite[Lemma~4.14]{ref42} showed that
every vertex outside such a system has at most three neighbours on each
path, and that the vertices of the system induce a $(2q-1)$-degenerate
graph.
See also OpenAI~\cite[Lemma~6.8]{ref40}.
The next lemma records the first easy part, which extends at once to
overlapping $A$ and $B$.

\begin{lemma}\label{path:geodesic}
Let $G$ be a graph, let $A,B\subseteq V(G)$, and let $q\geq0$
be an integer. Let $\mathcal Q$ be a path system from $A$ to $B$
consisting of $q$ paths, with minimum total length among all such systems.
Put $\defmath{U}:=V(\mathcal Q)$. Then:
\begin{enumerate}[label=(\roman*)]
\item No path of $\mathcal Q$ has an internal vertex in $A\cup B$.
\item Every vertex outside $U$ has at most three neighbours on each
path of $\mathcal Q$.
\end{enumerate}
\end{lemma}
\begin{proof}
An internal vertex in $A$ lets us discard the path segment before
that vertex.
An internal vertex in $B$ lets us discard the path segment after
that vertex.
Either operation shortens the system, proving (i).

For (ii), suppose $v\notin U$ has four neighbours on one path.
The subpath between its first and last neighbours has at least three
edges.
Replace that subpath by the two edges through $v$.
The new path has the
same ends and misses every other path. This is allowed even if $v$
belongs to $A\cup B$, since the definition puts no restriction on
internal vertices. Again we contradict minimality.
\end{proof}

The next lemma strengthens the edge bound supplied by Postle's
degeneracy conclusion.
A minimum-cost flow gives intervals for the vertices of the path system.
These intervals control both the number of edges and the cost of
colouring small groups of vertices in sequence.

\begin{lemma}\label{path:density}
Let $G$ be a graph, let $A,B\subseteq V(G)$, and let $q\geq1$
be an integer. Let $\mathcal Q$ be a path system from $A$ to $B$
consisting of $q$ paths, with minimum total length among all such systems.
For every $S\subseteq V(\mathcal Q)$,
\[
 e(G[S])\leq\frac{3q-1}{2}|S|.
\]
Moreover, if $k\geq1$ is an integer and every induced subgraph of
$G[V(\mathcal Q)]$ on at most $q$ vertices is $k$-choosable, then
$G[V(\mathcal Q)]$ is $(q+k)$-choosable.
\end{lemma}
\begin{proof}
We use the standard minimum-cost flow framework described by
Schrijver~\cite[Chapters~10--12]{refSchrijver}.

\paragraph{Minimum-cost flow.}
Split each vertex $v$ into an arc $v^-v^+$ of capacity $1$ and cost
$1$. Replace each graph edge $uv$ by arcs $u^+v^-$ and $v^+u^-$
of cost~$0$. Add a source $\sigma$, a sink $\tau$, arcs
$\sigma a^-$ for $a\in A$, and arcs $b^+\tau$ for $b\in B$.
Every arc other than a vertex arc has capacity $q+1$ and cost~$0$.
In particular, a zero-length path at $v\in A\cap B$ is represented by
$\sigma v^-v^+\tau$ of cost $1$, so the cost identity below holds even when $A$ and $B$ overlap.
Routing one unit along each path of $\mathcal Q$ gives an integral
flow of value $q$ whose cost is the length of~$\mathcal Q$ plus~$q$.
Conversely, decompose any integral flow of value $q$ into paths
and cycles. The unit vertex capacities give $q$ disjoint paths from
$A$ to $B$, and the cycles have nonnegative cost. Since $\mathcal Q$
has minimum length, its flow therefore has minimum cost.

\paragraph{Residual potentials and intervals.}
The \defn{residual network} of a flow contains the forward arc $xy$
whenever the flow on $xy$ is below its capacity.
This forward arc has the original cost.
The residual network also contains the reverse arc $yx$ whenever
$xy$ carries positive flow.
The reverse arc has the negated original cost.
The arcs of this network are called \defn{residual}.
The residual network of the flow for $\mathcal Q$ has no negative-cost
directed cycle, since pushing one unit around it would lower the cost.
Add a new node with zero-cost arcs to every other node, and let $\pi$ be the
shortest-path distances from this node. Then every residual arc $xy$ of
cost $c$ satisfies $\pi(y)\leq\pi(x)+c$. The reverse of a used
vertex arc is residual, so
\[
 \defmath{I_v}:=[\pi(v^-),\pi(v^+)]
\]
has length at least $1$ for each $v\in V(\mathcal Q)$.
For each edge $uv$ of $G[V(\mathcal Q)]$, both graph arcs remain
forward residual since their capacity $q+1$ exceeds the flow value.
Thus $\pi(v^-)\leq\pi(u^+)$ and $\pi(u^-)\leq\pi(v^+)$,
so $I_u$ and $I_v$ intersect.

\paragraph{Counting intervals at a level.}
We give the cut argument in a form that also applies to
Lemma~\ref{path:weighted}. Let $f$ be the minimum-cost flow and let
$f_0$ be a flow respecting the same capacities and using only arcs of
cost zero. Suppose $f-f_0$ has supply $q$ at $\sigma$, demand $q$ at
$\tau$ and balance zero elsewhere. Here we take $f_0=0$.

Orient positive differences forwards and negative differences backwards,
with multiplicities given by their absolute values. On a positive
difference the reverse arc is residual at $f$, so the potential rises
by at least the original cost, which is nonnegative. On a negative
difference the original arc is forward residual and has cost zero
since $f_0$ uses it. Thus the potential never decreases.
No difference enters $\{z:\pi(z)<x\}$, so by conservation at most
$q$ units leave this set, and none leave if $x\leq\pi(\sigma)$.
Each used unit-cost vertex arc contributes one forward unit. Thus at
most $q$ such vertices satisfy
\[
 \pi(v^-)<x\leq\pi(v^+).
\]
We say their intervals cross level $x$.

\paragraph{Edge charging and batch colouring.}
Group the vertices of $S$ by increasing left endpoint.
For a group of size $r$ starting at $x$, all its intervals cross
$x+1$, so $r\leq q$. Every earlier neighbour of the group has
an interval starting before $x$ and ending at or after $x$, by
intersection. All these intervals cross $x$, so there are at most
$q$ such neighbours.
Charge each edge joining different groups to the later group, and charge
each edge with both ends in one group to that group. Hence a group of size $r$ receives at most
\[
 qr+\binom r2\leq\frac{3q-1}{2}r
\]
edges. Summing over the groups proves the density bound.

For choosability, take $S=V(\mathcal Q)$ and lists of size at least
$q+k$. Colour the groups in order. Removing the colours of all earlier
neighbours of a group leaves at least $k$ colours in each of its lists.
Since the group has at most $q$ vertices, its induced subgraph is
$k$-choosable, so the colouring extends.
\end{proof}

Both Section~\ref{sec:marked-packing} (transferring a partial model between disjoint regions) and Sections~\ref{sec:mixed} and~\ref{sec:four} (building mixed core systems inside a region) augment a saved linkage by adding freely chosen starts. The next lemma accommodates both settings: the new start set either overlaps $V(H)$ or sends $z+a$ disjoint paths into $V(H)$. The target set may meet the sets of starts, and a path of length $0$ is permitted when a start is also a target.

\begin{lemma}\label{path:relative-augmentation}
Let $G$ be a graph, let $Z,C,T\subseteq V(G)$ with $Z\cap C=\varnothing$,
put $\defmath{z}:=|Z|$, and let $a\geq1$ be an integer. Suppose $G$ has a
subgraph $H$ such that
\[
 Z\cup T\subseteq V(H),\qquad \kappa(H)\geq z+a,
 \qquad |T|\geq z+a,
\]
and either $|C\cap V(H)|\geq a$ or $G$ contains $z+a$ pairwise disjoint $C$--$V(H)$ paths (possibly of length $0$).
Suppose also that $G-C$ contains $z$ pairwise disjoint $Z$--$T$ paths.
Then $G$ contains $z+a$ pairwise disjoint paths to distinct vertices
of $T$, with one path starting at every vertex of $Z$ and the other
$a$ paths starting at distinct vertices of $C$. Every path meets $Z\cup C$ only at its start and $T$ only at its end.
A path whose start lies in $T$ has length $0$.
\end{lemma}
\begin{proof}
Replace each edge of $G$ by both orientations and delete all arcs
entering $C$. Add a set $A$ of $a$ new sources, each with arcs to all
vertices of $C$. Suppose a set $D$ of fewer than $z+a$ vertices meets
every directed path from $Z\cup A$ to $T$, allowing endpoints in $D$
and paths of length zero.
The saved paths are disjoint and avoid $A\cup C$, so
$|D\setminus(A\cup C)|\geq z$.
Fewer than $a$ vertices of $D$ therefore lie in $A\cup C$.
Some source in $A$ survives, and some $t\in T$ survives because $|T|\geq z+a>|D|$.
If $|C\cap V(H)|\geq a$, some vertex $c\in(C\cap V(H))\setminus D$ survives, and a $c$--$t$ path in the connected graph $H-D$ gives a walk in $G-D$ from $C\setminus D$ to $t$.
Otherwise $G$ contains $z+a$ pairwise disjoint $C$--$V(H)$ paths, so one of them avoids $D$ and reaches $v\in V(H)\setminus D$; appending a $v$--$t$ path in $H-D$ again gives a walk in $G-D$ from $C\setminus D$ to $t$.
Follow the arc from the surviving source in $A$ to the last vertex of this
walk in $C$, then follow the suffix to $t$. Erasing cycles from
this directed walk gives a directed path avoiding $D$, a contradiction.

By the directed vertex form of Menger's theorem there are $z+a$
disjoint paths from $Z\cup A$ to $T$, using every start. Delete the
new sources and truncate each path at its first target. No graph arc
enters $C$, and every vertex of $Z$ starts its own path, so the
resulting paths have the required contacts.
\end{proof}

The next lemma counts only vertices outside the previously saved set $K$.
These are the vertices added by an augmentation.
In Section~\ref{sec:marked-packing}, we absorb the small exception set
$X_{\mathcal P}$ into the seed.
Unused vertices of $C$ then have no neighbours among the remaining
new vertices outside $C$.

For disjoint sets $W,C$ and a target set $T$, a \defn{mixed system}
with $a$ additional starts consists of $|W|+a$ pairwise disjoint
paths to distinct vertices of $T$. One starts at each vertex of
$W$, and the others start at distinct vertices of $C$. Each path
meets $W\cup C$ only at its start and $T$ only at its end.
In particular a path starting in $T$ has length zero.

For the weighted problem we take $|W|=a\geq1$ and $T$ disjoint
from $W\cup C$.
Given $a$ disjoint $W$--$T$ paths $\mathcal Q$ in $G-C$ with $\defmath{K}:=T\cup V(\mathcal Q)$, the \defn{weight} of a mixed system $\mathcal P$ is $|V(\mathcal P)\setminus K|$.

\begin{lemma}\label{path:weighted}
Let $a\geq1$ be an integer, let $W,C,T$ be pairwise disjoint
vertex sets of a graph $G$ with $|W|=a$, and let $\mathcal Q$ be $a$ disjoint $W$--$T$ paths in
$G-C$, with $K:=T\cup V(\mathcal Q)$. Suppose that $G$ has a mixed system for $W,C,T$ with $a$ additional starts.
Then there exist a minimum-weight mixed system $\mathcal P$ and, setting $\defmath{U}:=V(\mathcal P)\setminus K$, a
set $X_{\mathcal P}\subseteq U\setminus C$ with
$|X_{\mathcal P}|\leq a$ such that:
\begin{enumerate}[label=(\roman*)]
\item Every vertex of $C\setminus V(\mathcal P)$ has no neighbour in
      $U\setminus(C\cup X_{\mathcal P})$.
\item Every vertex outside $K\cup C\cup V(\mathcal P)$ has at
      most three neighbours in $U$ on each path of $\mathcal P$.
\item For every $S\subseteq U\setminus C$,
      $e(G[S])\leq\frac{3a-1}{2}|S|$.
\end{enumerate}
\end{lemma}
\begin{proof}
Subtracting the saved flow cancels the supplies at $W$. This lets
us bound the number of intervals crossing each level by $a$ even
though the mixed system has $2a$ paths.

\paragraph{Network setup.}
Split each graph vertex $v$ into an arc $v^-v^+$ of capacity $1$,
with cost $0$ on $K$ and $1$ outside $K$. Every graph arc has cost
$0$ and capacity $4a+1$. For each edge $xy$ use $x^+y^-$ and $y^+x^-$,
omitting arcs entering $W\cup C$ or leaving $T$.
Add an auxiliary supply node $\gamma$ with an arc $\gamma c^-$ for each $c\in C$,
and a sink $\tau$ with an arc $y^+\tau$ for each $y\in T$.
Give every arc out of $\gamma$ and into $\tau$ capacity $4a+1$ and cost $0$. Each $w^-$ for $w\in W$ supplies one unit, $\gamma$ supplies
$a$ units and $\tau$ demands $2a$ units. A mixed system gives an
integral flow of cost equal to its weight.
Choose a minimum-cost integral flow $f$.
Any positive-cost directed cycle would contradict minimality.
Delete all zero-cost directed cycles in the support of $f$.
This preserves the cost and every supply.
The unit vertex capacities give disjoint paths in a decomposition of $f$.
The supplies retain every start in $W$, and the omitted arcs enforce
the endpoint restrictions.
Thus the decomposition gives a minimum-weight mixed system $\mathcal P$.

\paragraph{Counting the new vertices.}
Let $f_0$ route the saved paths $\mathcal Q$ up to their first contact
with $T$, keeping the original zero-cost set $K$. This flow uses only
zero-cost arcs. The difference $f-f_0$ has supply $a$ at $\gamma$,
demand $a$ at $\tau$ and balance zero elsewhere.
Take residual potentials $\pi$ for $f$ and put $g:=\pi(\gamma)$.
By the cut argument of Lemma~\ref{path:density}, the intervals
$I_v:=[\pi(v^-),\pi(v^+)]$ for $v\in U$ have length at least one,
at most $a$ cross each level, and none cross a level at or below $g$.
In particular all start at or above $g$.

For~(i), the $a$ chosen starts $c\in C$ belong to $U$ since
$C\cap K=\varnothing$. Each used arc $\gamma c^-$ is residual in both
directions, so $\pi(c^-)=g$. These $a$ intervals exhaust every level
$g<x\leq g+1$. Thus every interval for $u\in U\setminus C$
starts at or above $g+1$. Put
\[
 X_{\mathcal P}:=\{u\in U\setminus C:\pi(u^-)=g+1\}.
\]
Its intervals cross $g+2$, so $|X_{\mathcal P}|\leq a$.
If $v\in C\setminus V(\mathcal P)$ is adjacent to $u\in U\setminus C$,
then $\gamma,v^-,v^+,u^-$ is a residual path of cost one.
Hence $\pi(u^-)\leq g+1$, giving $u\in X_{\mathcal P}$.

For~(ii), suppose $v\notin K\cup C\cup V(\mathcal P)$ has four
neighbours in $U$ on one path of $\mathcal P$.
Replace the segment between its first and last such neighbours by
the two-edge path through $v$.
This removes at least two positive-cost internal vertices and adds only one.
The replacement preserves starts, ends, endpoint restrictions and
disjointness.
The weight decreases, contradicting the choice of $\mathcal P$.

For~(iii), both graph arcs between adjacent vertices of $U\setminus C$
remain forward residual since $f$ is acyclic of value $2a<4a+1$.
Thus their intervals intersect. Grouping the vertices of any
$S\subseteq U\setminus C$ by left endpoint and charging edges as in
Lemma~\ref{path:density} with $q=a$ gives
$e(G[S])\leq\frac{3a-1}{2}|S|$.
\end{proof}

\section{Non-extendable sets for fixed lists}\label{sec:fixed-lists}

This section extracts connectivity and density from colouring constraints
while keeping the base lists fixed.
Suppose some vertices have already been coloured.
At an uncoloured vertex, colours used on its neighbours cannot be chosen.
We record the partial colouring and any additional forbidden colours
while keeping the base lists $\mathcal L$ fixed.
Minimising a set on which these constraints cannot be extended forces
high connectivity and a degree bound.
This adapts the template method of Gir\~ao and
Narayanan~\cite{ref14}.

Nguyen~\cite[Section~5]{ref35} sketches this method for fixed lists.
His definition allows $|B(v)|\leq k$.
For sufficiently long lists, precolouring vertices with $k$ bans reduces
that bound to $|B(v)|<k$.
We require the latter bound from the start.
When every list has size at least $3k-1$, the proof of his
Proposition~5.1~\cite{ref35} gives $(k+1)$-connectivity for the graph
induced by a minimal non-extendable set and list chromatic number at
least the minimum list size minus $3k-3$.
Lemma~\ref{new:list-minimal-density} gives the connectivity and degree
bounds needed here.
Lemma~\ref{new:prefix-elimination} first precolours a small set
of vertices with many forbidden colours.
This keeps the loss below $\frac52k$ colours.

Let $G$ be a graph, let $k\geq1$ be an integer, let
$U\subseteq V(G)$, and fix a list assignment $\mathcal L$ on $U$.
\begin{itemize}
\item A \defn{template} on $U$ for $\mathcal L$ is a triple $(P,f,B)$.
The \defn{precoloured set} of $(P,f,B)$ is $P\subseteq U$.
The map $f$ is a proper $\mathcal L$-colouring of $G[P]$.
For each $v\in U\setminus P$, the set $B(v)$ is a finite set of
\defn{forbidden colours}.
The \defn{$k$-cost} of the template is
$k|P|+\sum_{v\in U\setminus P}|B(v)|$.
An $\mathcal L$-colouring $c$ of $G[U]$ \defn{respects} $(P,f,B)$ if
$c|_P=f$ and $c(v)\notin B(v)$ for every $v\in U\setminus P$.
\item The set $U$ is \defn{$k$-non-extendable} for $\mathcal L$ if some template $(P,f,B)$ on $U$ for $\mathcal L$ satisfies
\begin{equation}\label{pre:template-cost}
 k|P|+\sum_{v\in U\setminus P}|B(v)|<2k^2,
 \qquad |B(v)|<k\quad(v\in U\setminus P),
\end{equation}
and no $\mathcal L$-colouring of $G[U]$ respects $(P,f,B)$.
Such a template \defn{witnesses} the $k$-non-extendability of $U$.
The cost bound implies $|P|<2k$.
The weight $k$ permits us to exchange bans for a prescribed colour.
Across a separator of order less than $k$, an omitted precoloured
vertex may forbid its colour at every separator vertex.
These additional bans cost less than the weight of the omitted vertex.
If a vertex has at least $k$ bans, precolouring that vertex does not
increase the cost.
\item The set $U$ is \defn{minimally $k$-non-extendable} for $\mathcal L$
if $U$ is $k$-non-extendable for $\mathcal L$ and no proper subset of
$U$ is $k$-non-extendable for the same base lists.
The witnessing template may change on a smaller subset.
Every finite $k$-non-extendable set contains a minimally
$k$-non-extendable subset.
We call choosing such a subset for the current lists
\defn{minimising at $k$}.
If $G[U]$ has no $\mathcal L$-colouring, then $U$ is $k$-non-extendable
for $\mathcal L$, witnessed by the empty precolouring with no forbidden
colours.
\item A \defn{common palette} on $U$ is a colour set
$K\subseteq\bigcap_{v\in U}\mathcal L(v)$.
\end{itemize}

We next select a small set of vertices with many forbidden colours.

\begin{lemma}\label{weighted-prefix}
Let $S$ be a finite set of vertices with nonnegative weights $w(v)$
of sum at most $s^2/2$, where $s>0$. There is a set $Q\subseteq S$
with $|Q|<s$ and $|Q|+w(v)<s$ for every $v\in S\setminus Q$.
\end{lemma}
\begin{proof}
If all weights are below $s$, take $Q=\varnothing$.
Otherwise remove a vertex of weight at least $s$.
Then $s\leq s^2/2$, so $s-1>0$, and the remaining weight is
at most $s^2/2-s<(s-1)^2/2$. Apply induction with $s-1$ and
add the removed vertex to the resulting set.
\end{proof}

We call the vertices removed this way a \defn{prefix}.
We colour the prefix first to limit the combined loss from bans
and colours used on the prefix at every remaining vertex.

\begin{lemma}\label{new:prefix-elimination}
Let $(P,f,B)$ witness $k$-non-extendability of $U$, with all lists
of size at least $4k$. We can extend $f$ to a proper list colouring
of a set $P^*\supseteq P$ in $U$, respecting the bans, so that
\[
 |P^*|<\tfrac52k,\qquad |P^*|+|B(v)|<\tfrac52k
 \quad(v\in U\setminus P^*).
\]
On $U\setminus P^*$ delete the bans and the colours of neighbours
in $P^*$ from each list. The resulting lists admit no colouring.
\end{lemma}
\begin{proof}
Put $\ell:=2k-|P|>0$. The bans have total size less than
$k\ell\leq(\ell+k/2)^2/2$, since $(\ell-k/2)^2\geq0$.
Apply Lemma~\ref{weighted-prefix} to $U\setminus P$ with weights
$|B(v)|$ and $s=\ell+k/2$. Adding the resulting prefix to $P$
gives a set $P^*$ satisfying both inequalities.
Colour the prefix greedily, since bans and earlier vertices
exclude fewer than $k+|P^*|<4k$ colours at each step.
A colouring of the remaining lists would extend the original
template, a contradiction.
\end{proof}

We now show how minimality forces high connectivity and density.

\begin{lemma}\label{new:list-minimal-density}
Let $G$ be a graph and let $k\geq1$ and $q\geq4k$ be integers.
Let $\mathcal L$ be a list assignment, and let $U\subseteq V(G)$
be minimally $k$-non-extendable for these lists.
Fix a template $(P,f,B)$ witnessing this, and suppose $|\mathcal L(v)|\geq q$
for every $v\in U$.
Then $G[U]$ is $k$-connected, $d_{G[U]}(v)\geq|\mathcal L(v)|-|B(v)|$ for every $v\in U\setminus P$, and $2e(G[U])>q(|U|-2k)$.
\end{lemma}
\begin{proof}
If $|U|\leq k$, greedy extension would suffice. If $G[U]$ is
not $k$-connected, take a separation with nonempty sides $L,R$ and separator $Z$,
where $|Z|<k$. Thus $U=L\cup Z\cup R$, these sets are disjoint, and
there are no edges between $L$ and $R$. Give a precoloured vertex
weight $k$ and an unprecoloured vertex weight $|B(v)|$.
Interchange $L$ and $R$ if necessary so that the total weight in $R$
is at most $k^2$.

First consider $F:=L\cup Z$.
Since $R\ne\varnothing$, we have $|F|<|U|$.
Preserve the precolouring on $P\cap F$.
At each vertex of $Z\setminus P$, add to its bans the colours of the
precoloured vertices in $P\cap R$.
The new cost on $F$ is no larger than the original cost.
Indeed, the extra bans cost at most
$|Z|\,|P\cap R|\leq k|P\cap R|$, which is paid by the
precoloured vertices omitted from $F$. The new bans have size at most
$2k-1$, since $k|P\cap R|\leq k^2$.

Promote every vertex with at least $k$ bans to the precoloured set.
A promotion replaces its ban cost by $k$, so the cost does not
increase and the resulting precoloured set has fewer than $2k$ vertices.
Choose colours for the promoted vertices greedily, avoiding their
bans and all colours already prescribed.
Fewer than $4k-1$ colours are excluded at each step, whereas
each list has size at least $4k$.
The remaining bans have size less than
$k$. Minimality therefore colours $F$, preserving all its precoloured
colours and avoiding the enlarged bans.

Now consider $T:=R\cup Z$.
Since $L\ne\varnothing$, we have $|T|<|U|$.
Precolour every vertex of $Z$ with its colour just obtained, and
preserve the original colouring on $P\cap R$.
The enlarged bans on $Z$ ensure that this precolouring is proper.
Its cost is at most
\[
 k|Z|+\sum_{v\in R}\operatorname{weight}(v)
 \leq k(k-1)+k^2<2k^2.
\]
Minimality colours $T$. The two colourings agree on $Z$, so together
they respect the original template on $U$, a contradiction.
Thus $G[U]$ is $k$-connected.

For $v\in U\setminus P$, the original template restricted to
$U\setminus\{v\}$ still has $k$-cost less than $2k^2$.
Minimality therefore gives a colouring of $U\setminus\{v\}$
respecting those constraints.
If $d_{G[U]}(v)+|B(v)|<|\mathcal L(v)|$, an available colour at $v$
would extend that colouring, a contradiction.
Put $n:=|U|$ and $a:=|P|<2k$.
Summing the degree bound and using the $k$-cost bound gives
\[
 2e(G[U])\geq q(n-a)-\sum_{v\in U\setminus P}|B(v)|
 >qn-(q-k)a-2k^2>q(n-2k),
\]
since $(q-k)(2k-a)>0$.
\end{proof}

\section{Forest packing outside a controlled history}\label{sec:marked-packing}

This section constructs the many pairwise disjoint regions needed
in both proofs. We first find regions with controlled intersections. We save $p$ regions and join two
by an edge whenever they intersect. The construction ensures that this
intersection graph is a forest. Colouring the forest with two colours
then gives at least $\lceil p/2\rceil$ pairwise disjoint regions in
one colour class. The two proofs ask for different properties of a
region, so we leave the property unspecified here.

\subsection{Path transitions and the forest-packing theorem}\label{subsec:pack-transitions}

We build a partial $K_h$-model in a $K_h$-minor-free graph $G$.
Each transition uses $2h$ vertex-disjoint paths to move the model to
a new region. If no qualifying region permits a transition, we save
the active region and restart. A small Menger separator separates
each saved region from every later saved region. Future regions
avoid these separators. This process forces $p$ regions whose
intersection graph is a forest. The ingredients of a step are as follows.
\begin{itemize}
\item A \defn{pair cover} is a sequence of nonempty label sets
$I_0,\ldots,I_{r-1}\subseteq[h]$ such that every pair of labels appears
together in at least one $I_q$. Starting from the empty graph $H_0$ on
$[h]$, step $q$ adds all edges inside $I_q$, setting
$H_{q+1}:=H_q\cup K_{I_q}$ so that $H_r=K_h$.
\item For a graph $G$ and an integer $h\geq1$, a \defn{state} at
step $q$ consists of a \defn{footprint} $F\subseteq V(G)$ of already-used
vertices, a set $W\subseteq F$ of $h$ current \defn{tips}, an \defn{active
region} $C\subseteq V(G)$ with $C\cap F=W$ such that $G[C]$ is
$2h$-connected, and an $H_q$-model $(B_i:i\in[h])$ in $G[F]$ rooted at
the labelled tips $W$.
\item Following Postle~\cite{refPostle2020}, building on Norin and
Song~\cite{refNorinSong}, we use the following definition. For integers
$s\geq1$ and $b\geq0$, a graph is \defn{$(s,b)$-woven} if
every set $R$ of $s$ distinct roots and every family of at most $b$
pairs $(x_i,y_i)$ with pairwise disjoint sets of ends admit a
$K_s$-model rooted at $R$ and disjoint paths joining the pairs.
Each path may meet the model only at those ends of the path that
belong to $R$. A pair with equal ends requires the one-vertex path.
A root may be an end of a prescribed pair. A \defn{district} for step $q$ is a vertex set $J\subseteq C\setminus F$ with $|J|\geq2h$ such that $G[J]$ is $(|I_q|,h)$-woven.
\end{itemize}

\begin{figure}[htbp]
\centering
\begin{tikzpicture}[scale=0.95,
 pt/.style={circle,fill=black,inner sep=1.4pt},
 lab/.style={font=\small}]
\fill[gray!20] (-4.6,-1.6) rectangle (-2.2,1.6);
\node[lab] at (-3.4,1.9) {footprint $F$};
\draw[line width=0.7pt] (0,0) ellipse (3.2 and 1.85);
\node[lab] at (-1.35,1.3) {$C$};
\draw[line width=0.7pt,dashed] (3.9,0) ellipse (2.2 and 1.55);
\node[lab] at (5.6,1.35) {$C'$};
\draw[Maroon,line width=0.7pt,fill=Maroon!12] (0.4,0.1) ellipse (0.75 and 0.55);
\node[lab,text=Maroon] at (0.4,0.1) {$J$};
\foreach \y/\i in {0.9/1,0.1/2,-0.7/3}{
 \node[pt] (w\i) at (-2.2,\y) {};
}
\node[lab] at (-3.4,-1.15) {tips $W$};
\draw[line width=0.8pt] (w1) to[out=0,in=150] (-0.25,0.35);
\draw[line width=0.8pt] (w2) to[out=0,in=180] (-0.35,0.1);
\draw[line width=0.8pt] (w3) to[out=0,in=210] (-0.25,-0.15);
\foreach \y/\i in {0.75/1,0.0/2,-0.75/3}{
 \node[pt,fill=Maroon] (c\i) at (2.8,\y) {};
}
\draw[Maroon,line width=0.8pt,dashed] (c1) to[out=180,in=20] (1.05,0.35);
\draw[Maroon,line width=0.8pt,dashed] (c2) to[out=180,in=0] (1.15,0.1);
\draw[Maroon,line width=0.8pt,dashed] (c3) to[out=180,in=-20] (1.05,-0.15);
\node[lab,text=Maroon,align=center] at (4.5,0) {new tips\\$W'\subseteq C'$};
\end{tikzpicture}
\caption{A transition in Lemma~\ref{pack:transition}.
Solid paths from the old tips $W$ and dashed paths from the new tips $W'\subseteq C'$ end in $J$.
Only the resulting mixed system is shown.}
\label{fig:transition-step}
\end{figure}
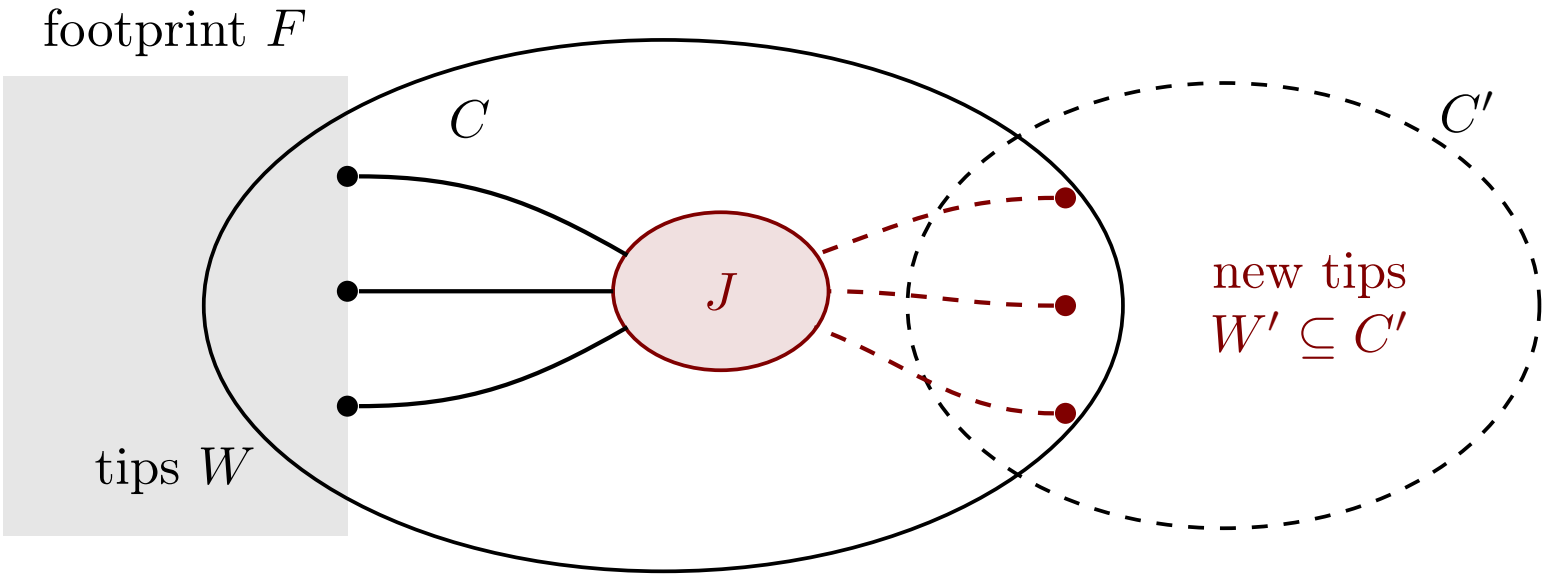

Connecting paths can have arbitrarily many internal vertices, so
we cannot bound the size of the footprint $F$ directly. Instead,
we record each step's additions in a small \defn{seed} and two
families of shortened paths. The first family comes from
minimum-length linkages, and the second comes from minimum-weight
mixed systems. Subsection~\ref{subsec:pack-history} controls the
exterior incidences and internal edge density of these paths.
Figure~\ref{fig:transition-step} illustrates one step.

\begin{lemma}\label{pack:transition}
Let $G$ be a graph, let $h\geq2$ be an integer, and let
$(I_0,\ldots,I_{r-1})$ be a pair cover on $[h]$. Suppose that at step
$q<r$ we have a state $(F,W,C,(B_i))$ and a district $J\subseteq C\setminus F$
for step~$q$. Set $\defmath{A}:=G-(F\setminus W)$, let $\mathcal P_1$ be
a minimum-length linkage of $h$ disjoint $W$--$J$ paths in $A$, and put
$\defmath{F^-}:=F\cup V(\mathcal P_1)\cup J$.
Suppose $C'\subseteq V(G)\setminus F^-$ has $G[C']$ $2h$-connected and
$A$ contains $2h$ pairwise disjoint paths (possibly of length~$0$) from $C'$ to $C$.
Then there exist a minimum-weight mixed system $\mathcal P_2$ of $2h$ paths
in $A$ (with new starts $W'\subseteq C'$ of size $h$, zero-cost set
$K:=V(\mathcal P_1)\cup J$, saved linkage $\mathcal P_1$, and target $J$)
together with $X_{\mathcal P_2}\subseteq V(\mathcal P_2)\setminus(K\cup C')$
of size at most $h$ satisfying~(i)--(iii) of Lemma~\ref{path:weighted}, and a new state $(F',W',C',(B'_i))$ at step $q+1$ with
$F'=F^-\cup V(\mathcal P_2)$ and $C'\cap F'=W'$, such that every vertex of
$F'\setminus(F\cup C')$ lies in $V(\mathcal P_1)\cup V(\mathcal P_2)\cup J$.
\end{lemma}
\begin{proof}
Since $G[C]$ is $2h$-connected and $|J|\geq2h$, Menger's
theorem supplies $h$ disjoint $W$--$J$ paths inside $G[C]\subseteq A$.
Thus the minimum-length linkage $\mathcal P_1$ exists.
Lemma~\ref{path:geodesic} gives its three-neighbour property.

Applying Lemma~\ref{path:relative-augmentation} in $A$ with $H=G[C]$, $Z=W$, $T=J$, $C'$ in place of $C$, $z=a=h$, saved linkage $\mathcal P_1$, and the $2h$ disjoint $C'$--$C$ paths yields a mixed system for $W,C',J$ in $A$ (since $W,C',J$ are pairwise disjoint, internal vertices avoid $W\cup C'\cup J$).
Lemma~\ref{path:weighted} therefore supplies a minimum-weight mixed system $\mathcal P_2$ of $2h$ paths in $A$ from $W$ and $h$ new starts $W'\subseteq C'$ onto $2h$ distinct vertices of $J$, together with $X_{\mathcal P_2}\subseteq(V(\mathcal P_2)\setminus K)\setminus C'$ of size at most $h$, satisfying properties~(i)--(iii) of Lemma~\ref{path:weighted}.
By definition of a mixed system, $V(\mathcal P_2)\cap C'=W'$.
Setting $F':=F^-\cup V(\mathcal P_2)$ therefore gives $C'\cap F'=W'$.
Finally, inside $J$, $(|I_q|,h)$-wovenness routes the $h$ pairs of endpoints coming from $W$ and $W'$ and adds a $K_{I_q}$-model rooted at the $W'$-paths while meeting them only at their roots. Merging these paths and $J$-sets into $(B_i)$ yields an $H_{q+1}$-model $(B'_i)$ in $G[F']$ rooted at $W'$.
\end{proof}

\paragraph{What a history records.}
Start with the initial tips in the seed. In each step record the
district and the first linkage, even if we have to restart.
Record a snapshot of the footprint after this addition. On a
successful move also record the mixed linkage, its new tips and
the exceptional set $X_{\mathcal P_2}$, then take another snapshot.
Here and below we use the system and exceptional set supplied by
Lemma~\ref{path:weighted}, so that properties~(i)--(iii) hold.
On restarting, keep the old footprint and record the new tips.
All districts, tips and exceptional sets belong to the seed.
In both families shorten each recorded path by deleting its first
vertex, omitting empty paths. A history may stop after the first
linkage. These rules describe possible histories independently of
the property we use to select the regions.
Applying transitions and Menger separators iteratively produces a forest of regions whose bipartition yields $\lceil p/2\rceil$ pairwise disjoint admissible regions.

\begin{theorem}[Forest-packing theorem]\label{pack:forest-packing}
Let $G$ be a $K_h$-minor-free graph ($h\geq2$), and let
$p\geq1$ and $r\geq1$ be integers. Let
$(I_0,\ldots,I_{r-1})$ be a pair cover on $[h]$, and let $\mathcal E(C)$ be a regional
property. A set $C\subseteq V(G)$ is \defn{qualifying} when this
property holds. Suppose every qualifying set has $G[C]$
$2h$-connected.
Set $N_{\max}:=p\cdot r$ and $D_{\mathrm{seed}}:=2h\binom{p-1}{2}$.
Fix a bound $D_{\mathrm{dist}}$ on the order of a district.
Assume the following two hypotheses for every history of at most
$N_{\max}$ steps using districts of order at most $D_{\mathrm{dist}}$.
Include the empty history and histories ending in a partial transition.
The reserved set in (2) is added only for that application of (2).
\begin{enumerate}[label=(\arabic*)]
\item For every state $(F,W,C,(B_i))$ at step $q<r$ with $C$ qualifying, there is a district $J\subseteq C\setminus F$ for step~$q$ of bounded size $|J|\leq D_{\mathrm{dist}}$.
\item Whenever at most $D_{\mathrm{seed}}$ reserved vertices are adjoined to the seed of such a history (yielding seed size $|Z_0|\leq N_{\max}(D_{\mathrm{dist}}+3h)+D_{\mathrm{seed}}$ and at most $3N_{\max}h$ shortened paths), there exists a qualifying set $C'\subseteq V(G)$ disjoint from the footprint and reserved set.
\end{enumerate}
Then there exist $p$ qualifying regions $C_1,\ldots,C_p\subseteq V(G)$ whose intersection graph has no cycles. Consequently, a larger bipartition class of $\{C_1,\ldots,C_p\}$ consists of at least $\lceil p/2\rceil$ pairwise disjoint qualifying regions.
\end{theorem}
\begin{proof}
Start from the empty history. Hypothesis~(2) supplies an initial
qualifying set $C_{\mathrm{act}}$. Choose an arbitrary $h$-subset
$W_0\subseteq C_{\mathrm{act}}$. Start step $q=0$ with footprint
$F_0=W_0$, seed $Z_0=W_0$, and the singleton $H_0$-model.

Consider an active state $(F,W,C_{\mathrm{act}},(B_i))$ at step $q<r$.
Suppose $k$ regions $C_1,\ldots,C_k$ have been saved, with ambient
failure graphs $A_1,\ldots,A_k$ and Menger separators $Z_{ij}$ for
$1\leq i<j\leq k$. Hypothesis~(1) provides a district
$J\subseteq C_{\mathrm{act}}\setminus F$ of size at most
$D_{\mathrm{dist}}$. Inside $A:=G-(F\setminus W)$, choose a
minimum-length $W$--$J$ linkage $\mathcal P_1$ and put
$F^-:=F\cup V(\mathcal P_1)\cup J$. Record $F^-$, $W$, $J$, and
$Z_{\mathrm{res}}:=\bigcup_{1\leq i<j\leq k}Z_{ij}$.
\begin{itemize}
\item If some qualifying set $C'\subseteq V(G)\setminus(F^-\cup Z_{\mathrm{res}})$ has $2h$ pairwise disjoint paths to $C_{\mathrm{act}}$ in $A$, apply Lemma~\ref{pack:transition} to advance from step $q$ to $q+1$ with active region $C'$. Adjoin $W'\cup J\cup X_{\mathcal P_2}$ to the seed, adding at most
$2h+|J|$ new vertices. Add the shortened paths of $\mathcal P_1$
and $\mathcal P_2$ to the two path families. Reaching step $r$ from
$q<r$ would produce a forbidden $K_h$-model. Thus at most $r-1$
transitions occur between restarts, and the total number of steps
stays below $pr=N_{\max}$.
\item Otherwise, save $C_{k+1}:=C_{\mathrm{act}}$ and record $A_{k+1}:=A$. Because both the permanent footprint and $Z_{\mathrm{res}}$ only grow, every future saved region $C_m$ ($m>k+1$) is disjoint from the failure footprint $F^-$ of $C_{k+1}$ and lies in $A_{k+1}$. For each $i\leq k$, $C_{k+1}\subseteq V(A_i)$ had fewer than $2h$ disjoint paths to $C_i$ in $A_i$, so Menger's theorem supplies a separator $Z_{i,k+1}\subseteq V(A_i)$ of size $|Z_{i,k+1}|<2h$ separating $C_i$ from $C_{k+1}$ in $A_i$ (allowing endpoint deletions). Adjoin all $Z_{i,k+1}$ ($1\leq i\leq k$) to
$Z_{\mathrm{res}}$. After $k+1\leq p-1$ saves, we have
$|Z_{\mathrm{res}}|\leq 2h\binom{k+1}{2}\leq D_{\mathrm{seed}}$. Hypothesis~(2) now supplies a fresh qualifying set
$C_{\mathrm{act}}$ disjoint from $F^-\cup Z_{\mathrm{res}}$. Choose
$h$ new tips in this region and restart at step $q=0$. Retain $F^-$
permanently, and keep $Z_{\mathrm{res}}$ separately for later
applications of (2).
\end{itemize}
The initial tips cost $h$. Each of at most $N_{\max}$ steps adds
at most $D_{\mathrm{dist}}+2h$ seed vertices. There are therefore
at most $3N_{\max}h$ paths, and the seed has size at most
$N_{\max}(D_{\mathrm{dist}}+3h)+D_{\mathrm{seed}}$.
After $p-1$ saves ($k=p-1$), set $C_p:=C_{\mathrm{act}}$.
The region $C_p$ was chosen outside the $(p-1)$-save footprint and
$Z_{\mathrm{res}}$. Hence every $C_j$ with $j>i$, including $j=p$,
lies in $A_i$ and has fewer than $2h$ disjoint paths to $C_i$ there.

Each $C_m$ meets at most one earlier region. Indeed, if it met
$C_i$ and $C_j$ with $i<j<m$, then $C_m$ would be a connected
set in $A_i-Z_{ij}$ meeting both sides of the separation, since
$Z_{ij}$ was reserved before $C_m$ was chosen. This is impossible.
Hence the intersection graph is a forest, as the last region on
any cycle would meet two earlier ones. A larger bipartition class
gives at least $\lceil p/2\rceil$ pairwise disjoint qualifying regions.
\end{proof}

\subsection{History incidences and density}\label{subsec:pack-history}

We count incidences with saved paths twice. At the final footprint
we bound the number of exterior vertices with neighbours on many
paths. At each vertex's arrival we count incidences with earlier
paths to bound the density of large subsets of the history.

For an integer $h\geq3$ and a real number $\epsilon>0$, set
\[
 \defmath{A_h(\epsilon)}:=\frac{C_{\mathrm{NP}}^2\log h}{\epsilon^2}+\frac2\epsilon,
\]
where $C_{\mathrm{NP}}=6400$ is the constant in the Norin--Postle
bound (Theorem~\ref{pre:np}).

\begin{lemma}\label{del:incidence}
Let $h\geq3$ be an integer, let $\epsilon>0$ be real, and let $G$ be a graph
with $\had(G)<h$. If $X,Z\subseteq V(G)$ are disjoint and
$e_G(X,Z)\geq(1+\epsilon)h|Z|$, then
\begin{equation}\label{pack:incidence}
 |Z|\leq A_h(\epsilon)|X|.
\end{equation}
\end{lemma}
\begin{proof}
Put $a:=|X|$ and $b:=|Z|$. The bipartite subgraph of $G$ formed by the edges between $X$ and $Z$ is $K_h$-minor-free, so Theorem~\ref{pre:np} gives
\[
 (1+\epsilon)hb\leq e_G(X,Z)\leq C_{\mathrm{NP}}h\sqrt{\log h}\sqrt{ab}+(h-2)(a+b).
\]
Dividing by $h$ and using $h-2<h$ gives $\epsilon b\leq C_{\mathrm{NP}}\sqrt{\log h}\sqrt{ab}+a$. Applying $C_{\mathrm{NP}}\sqrt{\log h}\sqrt{ab}\leq\frac{\epsilon b}{2}+\frac{C_{\mathrm{NP}}^2\log h}{2\epsilon}a$ yields $\frac{\epsilon b}{2}\leq\frac{C_{\mathrm{NP}}^2\log h}{2\epsilon}a+a$, which is~\eqref{pack:incidence}.
\end{proof}

\paragraph{Counting incidences.}
In a $K_h$-minor-free graph with $h\geq3$, put $u=\log h$.
Take $N$ disjoint connected sets and $n>0$ test vertices. Fix
$0<r<1$. For each test
vertex count some of the sets joined to that vertex by an edge.
Do not count a set containing the test vertex. Write $H$ for the total. Independently contract each
set with probability $r$, and keep test vertices outside contracted
sets (independently with probability $1-r$ for those in no set).
Every counted incidence survives with probability $r(1-r)$.
Apply Theorem~\ref{pre:np} to the bipartite minor and use Cauchy--Schwarz
on its two random orders. This gives
\begin{equation}\label{count}
 H/(hn)\leq 1/r+N/((1-r)n)+6400\sqrt{uN/(r(1-r)n)}.
\end{equation}

Each history has two path families. One consists of the shortened
first systems, and the other consists of the shortened mixed
systems. Paths within one family are disjoint, although paths from
different families may intersect. We next bound exterior
neighbours on the first family and on the part of the second
family outside the first.

\begin{lemma}\label{pack:history-three-neighbours}
Let $G$ be a graph, let $h\geq1$ and $n\geq0$ be
integers, and consider a history of at most $n$ steps with footprint $F$, seed $Z_0$, and shortened path families $\mathcal P_1,\mathcal P_2$ (possibly including a partial last step or a temporary reserved set adjoined to $Z_0$ and $F$). Put $\defmath{N}:=|\mathcal P_1|+|\mathcal P_2|$, let $X\subseteq V(G)$ contain $Z_0$, and put $\defmath{Y}:=F\setminus X$. Then:
\begin{enumerate}[label=\textup{(\roman*)}]
\item Within each of $\mathcal P_1$ and $\mathcal P_2$ the paths are pairwise disjoint, every path lies in $G[F]$, and $N\leq3nh$.
\item $F\subseteq Z_0\cup V(\mathcal P_1)\cup V(\mathcal P_2)$.
\item Every vertex $v\notin F\cup X$ satisfies
\begin{equation}\label{pack:three-neighbours}
\begin{aligned}
 |N_G(v)\cap Y\cap V(P)|&\leq3
       &&(P\in\mathcal P_1),\\
 |N_G(v)\cap(Y\setminus V(\mathcal P_1))\cap V(P)|&\leq3
       &&(P\in\mathcal P_2).
\end{aligned}
\end{equation}
\end{enumerate}
\end{lemma}
\begin{proof}
Each first system has $h$ paths, and each mixed system has $2h$
paths. A restart has no mixed system. This proves $N\leq3nh$,
including a last partial step. All initial vertices that are deleted
from the paths are tips and belong to the seed. Every district and
all additional vertices inserted into the footprint are also in the
seed. The covering assertion follows by induction through the history.

At a step with old footprint $F_0$, all old-footprint vertices present
in $A=G-(F_0\setminus W)$ are the $h$ tips of $W$. Each first or mixed
system uses every tip as a start. Disjointness therefore forbids any
other contact with the old footprint. Deleting the initial vertices
makes the new shortened paths disjoint from $F_0$. Earlier paths
already lie in $F_0$, so different first systems are disjoint from
one another, and different mixed systems are disjoint from one
another. Disjointness within a single system is preserved by shortening.

Fix $v\notin F\cup X$. For any first system $\mathcal Q$, $v$ belongs to its
ambient graph $A$ and lies off every path of $\mathcal Q$. The system $\mathcal Q$
has minimum total length in $A$, with free pairing of its allowed
ends. Lemma~\ref{path:geodesic} gives at most three neighbours of $v$
on each path. The bound remains true on every shortened subpath,
which proves the first line of~\eqref{pack:three-neighbours}.

Now consider a mixed system $\mathcal P$ chosen at a particular step by Lemma~\ref{path:weighted}, and write
$C'$ for that step's new region, $J$ for its district, and
$K=J\cup V(\mathcal Q)$ for its zero-cost set (where $\mathcal Q$ is that step's saved first system). Every vertex of $J$
is in the seed, and every vertex of $\mathcal Q$ is either an initial
tip in the seed or belongs to a shortened first path. Consequently,
any vertex of $Y\setminus V(\mathcal P_1)$ on a path of $\mathcal P$ lies
outside $K$. The mixed system meets $C'$ only at its new starts,
which are in the seed, so this vertex also lies outside $C'$ and outside~$X_{\mathcal P}$.

If $v\notin C'$, then $v$ lies outside $K\cup C'\cup V(\mathcal P)$, so
Lemma~\ref{path:weighted}(ii) gives at most three neighbours on the
positive-cost part of each path of $\mathcal P$. If $v\in C'$, then
$v\notin V(\mathcal P)$ because $v$ lies outside the final footprint, so
Lemma~\ref{path:weighted}(i) gives no neighbour in the positive-cost part
outside $C'\cup X_{\mathcal P}$, whereas the vertices counted in the second
line of~\eqref{pack:three-neighbours} avoid both $C'$ and $X_{\mathcal P}$.
This proves the second line in both cases.

Finally, adjoining a reserved set to the seed and footprint adds no
path, removes vertices from the retained set, and reduces the set of
vertices exterior to the footprint. Every conclusion is preserved.
\end{proof}

We need the internal density bound only on sets large enough
to apply the incidence estimate.

\begin{lemma}\label{pack:history-decomposition}
Let $h\geq3$ be an integer and let $G$ be a $K_h$-minor-free graph.
Consider a history as in Lemma~\ref{pack:history-three-neighbours},
with footprint $F$, seed $Z_0$ and $N$ shortened paths in total. Put
\[
 \defmath{B_{\rm hist}}:=300A_h(0.006)N.
\]
Let $X$ consist of $Z_0$ and the vertices outside $F$ having neighbours
on at least $1.01h$ paths of one of the two families.
Put $Y:=F\setminus X=F\setminus Z_0$. Then
\begin{enumerate}[label=\textup{(\roman*)}]
\item The size bounds are
\begin{equation}\label{pack:discarded-size}
 |X|\leq |Z_0|+A_h(0.01)N,\qquad
 \max\{|X|,B_{\rm hist}\}\leq |Z_0|+B_{\rm hist}.
\end{equation}
\item For every $v\notin X\cup Y$,
\begin{equation}\label{pack:history-exterior}
 |N_G(v)\cap Y|<6.06h.
\end{equation}
\item For every $Q\subseteq Y$ with $|Q|>B_{\rm hist}$,
\begin{equation}\label{pack:history-density}
 e(G[Q])\leq7.56h|Q|.
\end{equation}
\end{enumerate}
\end{lemma}
\begin{proof}
Contract the paths of each family separately. Lemma~\ref{del:incidence}
bounds the number of exterior vertices added to $X$ for that family
by $A_h(0.01)$ times its number of paths. Summing gives
\eqref{pack:discarded-size}. For $v\notin X\cup Y$, count neighbours
in $Y$ first on the first family and then off it on the second.
Lemma~\ref{pack:history-three-neighbours} gives at most three per path.
This proves~\eqref{pack:history-exterior} since $6(1.01)=6.06$.

For~\eqref{pack:history-density}, put $n:=|Q|>B_{\rm hist}$.
Record the footprint after each addition, including $F^-$ between
the two systems of a mixed step. Charge each edge of $G[Q]$ whose
ends arrive at different times to its later end $v$.
For each family count one incidence at $v$ for every path already
present just before $v$ arrived on which $v$ has a neighbour.
These paths avoid $v$. Applying Lemma~\ref{pack:history-three-neighbours}
to this initial history with the final seed $Z_0$ in place of $X$
shows that the charge is at most three times the number of incidences
at $v$, counting neighbours in the same order as above.

Suppose one family contributes at least $1.01hn$ incidences.
Multiply~\eqref{count} by $rn$ with $r=299/300$. Since
$1.01r>1.006$ and this family has at most $N$ paths,
\[
 0.006n\leq299N+6400\sqrt{299Nn\log h}.
\]
The calculation in Lemma~\ref{del:incidence} with $a=299N$ and $b=n$
gives $n\leq299A_h(0.006)N$, a contradiction.
Thus edges with ends arriving at different times contribute
less than $6.06hn$.

For each arrival let $Q'$ consist of the vertices of $Q$ first
added then. At a first system Lemma~\ref{path:density} gives
$e(G[Q'])\leq3h|Q'|/2$. At a mixed system $Q'$ avoids $F^-$
and the new starts, so Lemma~\ref{path:weighted}(iii) gives the
same bound. All other additions lie in the seed. Summing gives
at most $1.5hn$ further edges, as required.
\end{proof}

In Section~\ref{sec:colouring-theorem}, $D_0:=X\cup Y$ is the
footprint of the history. In Section~\ref{sec:mixed} we enlarge
the footprint to include the exceptional vertices. A small set $T$ records
auxiliary precoloured or reserved vertices. A large candidate fresh
region $R$ avoids both sets. The next lemma bounds the average
number of neighbours of vertices of $R$ in $D_0\cup T$.

\begin{lemma}\label{pack:averaged-incidences}
Let $h\geq3$ be an integer, let $G$ be a $K_h$-minor-free graph, and let $X,Y\subseteq V(G)$ be disjoint. Put
$\defmath{D_0}:=X\cup Y$. Let $\mathcal P_1,\mathcal P_2$ be families of paths
in $G[D_0]$, pairwise disjoint within each family, such that
$Y\subseteq V(\mathcal P_1)\cup V(\mathcal P_2)$. Suppose that
\eqref{pack:three-neighbours} holds for every $v\notin D_0$, and put
$\defmath{N}:=|\mathcal P_1|+|\mathcal P_2|$.
Let $\eta>0$, and let $R,T\subseteq V(G)$ satisfy
\[
 R\cap D_0=\varnothing,\qquad
 T\cap(D_0\cup R)=\varnothing,\qquad
 A_h(\eta)(2|X|+|T|+N)<|R|.
\]
Then
\begin{equation}\label{pack:averaged-exposure}
 \sum_{v\in R}\bigl(|N_G(v)\cap D_0|+|N_G(v)\cap T|\bigr)
 <6(1+\eta)h|R|.
\end{equation}
\end{lemma}
\begin{proof}
Work separately with each family $\mathcal P_i$. Delete $X$ from
each path, keeping only path edges. Take the nonempty subpaths and
the singletons in $X\cup T$. These connected sets are disjoint and
avoid $R$. Each deletion creates at most one additional subpath,
so there are at most $|\mathcal P_i|+|X|+|X\cup T|\leq N+2|X|+|T|$
sets. Contract them and suppress parallel edges.
By Lemma~\ref{del:incidence} and the size hypothesis, there are
fewer than $(1+\eta)h|R|$ edges from $R$ to the contracted sets.

Count neighbours in $Y$ first on the first family, then on the
second family off the first. By~\eqref{pack:three-neighbours},
each edge to a contracted subpath accounts for at most three
neighbours. An edge to a singleton accounts for at most one.
Every neighbour in $D_0\cup T$ is covered, and counting the
singletons twice can only increase the bound. Multiplying the sum
of the two edge bounds by three gives~\eqref{pack:averaged-exposure}.
\end{proof}

\subsection{Pair covers and woven districts}\label{sec:schedules-districts}

We now construct the districts needed in Sections~\ref{sec:mixed},
\ref{sec:four} and~\ref{sec:colouring-theorem}. A pair cover bounds the number of
labels used at each step. Small dense subgraphs then supply the
linkedness and clique minors needed for wovenness.

\begin{lemma}\label{pack:pair-schedule}
Let $h$ and $B$ be integers with $2\leq B\leq h$. There is a
pair cover $I_0,\ldots,I_{r-1}$ on the label set $[h]$ with
$r=\binom B2$ and $1\leq|I_q|\leq2\lceil h/B\rceil$ for every $q$.
\end{lemma}
\begin{proof}
Partition $[h]$ as evenly as possible into $B$ nonempty classes, each of
size at most $\lceil h/B\rceil$, and take the union of each pair of
distinct classes. Two labels in distinct classes lie in the union of
those classes. Two labels in one class lie in its union with any other
class, which exists since $B\geq2$.
\end{proof}

To construct a small woven district inside a dense region, we first
extract a small subgraph of large minimum degree. The extraction
adapts Lin's weighted contraction method~\cite[Section~3]{ref27},
which builds on Delcourt and Postle~\cite[Section~4]{ref9}.
For a connected nonempty vertex set $A$ of a graph $J$, let $J/A$ denote the graph obtained from $J$ by contracting $A$ to one vertex, with loops and parallel edges suppressed, and put
\[
 \defmath{w_J(A)}:=\sum_{v\in A}d_J(v)\qquad\text{and}\qquad
 \defmath{L_J(A)}:=e(J)-e(J/A),
\]
called the \defn{degree weight} and \defn{contraction loss} of $A$.

\begin{lemma}\label{pack:linked-degree}
Let $j\geq2$ be an integer, and let $G$ be a graph.
If $G$ has density at least $26j/5$, then $G$ has an induced
$j$-linked subgraph $L$ such that
\[
 v(L)\geq2j,\qquad\delta(L)\geq2j,
\]
and either $5\delta(L)\geq26j$ or
$2\delta(L)\geq v(L)+2j-3$.
\end{lemma}
\begin{proof}
Mader's extraction argument (Lemma~\ref{dist:mader}), with
$\mu=26j/5$ and $k=2j-1$, gives a set $S$ such that $G[S]$ is
$2j$-connected and has minimum degree greater than $26j/5$. Hence
$n:=|S|>\delta(G[S])>5j>4j$. The same lemma gives
\[
 e(G[S])>\frac{26}{5}j(n-2j+1).
\]
If $n\geq12j$, the right side exceeds
$5j(n-2j)+2j^2+j>5j(n-2j)+\binom{2j}2$. The difference is
$j(n-12j)/5+21j/5>0$. The refined Thomas--Wollan bound
(Corollary~\ref{pre:tw-refined}) therefore makes $G[S]$ $j$-linked,
with the first degree alternative.

If $4j\leq n\leq12j$, a concave quadratic comparison gives
\[
 \frac{26}{5}j(n-2j+1)>n^2/4+jn,
\]
with endpoint differences $12j^2/5+26j/5$ and $4j^2+26j/5$.
Choose a smallest set $U$ of at least $4j$ vertices satisfying
$e(G[U])>|U|^2/4+j|U|$. The complete-graph bound gives $|U|>4j$.
Deleting a minimum-degree vertex would preserve the inequality unless
\[
 2\delta(G[U])\geq|U|+2j-3,
\]
since for $f(n)=n^2/4+jn$ we have $f(n)-f(n-1)=n/2+j-1/4$.
The theorem of Kawarabayashi, Kostochka and Yu
(Theorem~\ref{pre:kky}) makes $G[U]$ $j$-linked. Also
$\delta(G[U])\geq2j$, which gives the second alternative.
\end{proof}

To obtain a woven district, we use linkedness to attach prescribed roots
to a small clique model. We move roots that are also pair ends as in
Postle~\cite[proof of Lemma~4.5]{refPostle2020}.

\begin{lemma}\label{pack:linked-woven}
Let $s,h,j,m$ be positive integers with $2(s+h)+m+1\leq2j$, and let
$L$ be a $j$-linked graph with $\delta(L)\geq2j$. Suppose that for
every set $Z\subseteq V(L)$ of at most $s+2h$ vertices, there is a set
$S\subseteq V(L)\setminus Z$ of at most $m$ vertices such that $L[S]$ has
a $K_s$ minor. Then $L$ is $(s,h)$-woven.
\end{lemma}
\begin{proof}
Fix $s$ roots and at most $h$ prescribed pairs as in
Subsection~\ref{subsec:pack-transitions}. Replace each root that is a
pair end by a distinct neighbour outside all original roots, all
pair ends and all neighbours chosen earlier.
At each choice fewer than $2s+2h\leq\delta(L)$ vertices are
excluded. Let $Y$ consist of the resulting roots $x_1,\ldots,x_s$ and
all original pair ends, including those of trivial pairs. Choose $S$
as in the hypothesis with $Z=Y$, and choose a representative $d_i$
in each branch set $D_i$ of a $K_s$-model in $L[S]$.

Prescribe the pairs $(x_i,d_i)$ and the original nontrivial pairs.
Extend $Y\cup S$ to a set of $2j$ vertices, possible since
$|Y\cup S|\leq s+2h+m\leq2j<v(L)$, and pair the remaining
vertices arbitrarily. By $j$-linkedness we can join all these pairs
by disjoint paths. Discard the auxiliary paths and use the prescribed
one-vertex paths for trivial pairs. Each retained path avoids all
vertices of $Y\cup S$ except its own ends. Adjoin the $x_i$--$d_i$
path to $D_i$ and restore each replaced root by its chosen edge.
This gives a rooted clique model meeting the prescribed paths only
at original roots that are ends of those paths.
\end{proof}

\begin{lemma}\label{pack:woven-district}
Let $G$ be a $K_h$-minor-free graph with $u:=\log h\geq152$, and let $W$ be a set of at
most $h$ vertices. Suppose $G$ contains a subgraph of density at least
$12.27h$, and $1\leq s\leq2\lceil h/\lceil5.6\cdot10^{11}u^2\rceil\rceil$.
There is a set $J\subseteq V(G)\setminus W$ with $2h\leq|J|\leq
D:=4.2\cdot10^{10}hu$ such that $G[J]$ is $(s,h)$-woven.
\end{lemma}
\begin{proof}
Set $b:=5.6\cdot10^{11}$, $a:=10.6$, $j_0:=1.019$, $m_0:=0.037$, and $M:=4.2\cdot10^{10}$.
Our first goal is a subgraph of order at most $D$ and density at
least $26j/5$, with $j=\lfloor j_0h\rfloor$. Take a witness to
the density hypothesis on $n$ vertices. If $n\leq D$, deleting
$W$ costs at most $hn$ edges and leaves density at least $11.27h$,
which suffices.

Otherwise trim to $\lceil12.27hn\rceil$ edges and delete the vertices
of $W$ present, recording each as a singleton block. In the current
graph $F$, repeatedly delete a vertex of degree below $ah$ or delete
as a block a connected set $U$ with
\[
 w_F(U)\geq D,\qquad L_F(U)\leq ah(|U|-1).
\]
The degree sum before deletions bounds the number $N$ of recorded
blocks by $h+2\lceil12.27hn\rceil/D$. Hence $N/n<25.55/(Mu)$.
A block costs at most $ah(|U|-1)+|N_F(U)|$ edges. In~\eqref{count}
take $r=0.78$, the blocks and all $n$ vertices, counting a vertex
only when still present outside a block at its deletion.
The sum of the neighbourhood sizes is strictly less than $1.67hn$. Since $a+1.67=12.27$, not all edges were deleted.

Now take an inclusion-maximal connected $U$ with $w_F(U)<D$ and
$L_F(U)\leq ah(|U|-1)$. Singletons qualify by termination.
Each component has degree sum at least $ah(ah+1)>D$, so $U$
has a neighbour. Adding any neighbour $z$ violates the loss bound,
by maximality if the weight is small and by termination otherwise.
Thus after contracting $U$, contracting the edge to $z$ costs more
than $ah$ edges. This cost is one plus the number of neighbours of
$z$ in $N_F(U)$. Consequently $F[N_F(U)]$ has minimum degree greater
than $ah-1$ and order at most $w_F(U)<D$. Since $a/2>5.2j_0$,
this achieves our first goal.

Apply Lemma~\ref{pack:linked-degree} to the subgraph just found,
obtaining a $j$-linked graph $L$. Put $m=\lfloor m_0h\rfloor$.
After deleting at most $s+2h$ vertices from $L$, the remaining graph
$L'$ has order $n'>m$. Either $\delta(L')>3.29h$ or
$2\delta(L')>n'$, since $2j>s+2h+3$.
For $d_0=2.6\cdot10^{10}u$ we have $2n'/d_0\leq\delta(L')$
by $84/26<3.29$. A uniform $m$-set therefore induces expected density
at least $\delta(L')(m-1)/(2n')\geq(m-1)/d_0$.
Now $su^2<2.01h/b$ and
\[
 4.5s\sqrt{\log s}\,d_0
 \leq \frac{4.5(2.01)(2.6\cdot10^{10})}{b\sqrt u}h
 <0.036h<m-1.
\]
Theorem~\ref{pre:kostochka} gives an $m$-set supporting a $K_s$
minor (immediate for $s=1$). Since $2(s+h)+m+1\leq2j$,
Lemma~\ref{pack:linked-woven} gives the result with $J=V(L)$.
\end{proof}
\section{Plane routing through disjoint regions}\label{sec:affine-routing}

This section turns disjoint regions into a single model. First assign each
pair of labels to a region. Then choose a hub and send one path
there for each occurrence of a label. The starting vertices inside
each region will be chosen after the global flow is fixed.
\subsection{Plane label assignments}\label{subsec:aff31-affine}

For each non-hub region, let $A_i$ be the set of labels assigned
to that region and let $b_i=|A_i|$ be the \defn{load}. Let $D_i$
be the graph on $A_i$ whose edges are the pairs assigned to the region.
\begin{lemma}\label{plane:four}
Let $h\geq10^8$, $m=4h$, $d=\lceil2.154h\rceil$ and
$p=\lceil0.539h\rceil$. There are thirteen sets $A_i$ with each
label occurring four times, with every pair assigned once and with
each $D_i$ of the form in Section~\ref{sec:rooted}. We have
$|b_i-4h/13|<4$ and any six loads sum to more than $m-d$.
Every $b_i$-connected graph with a $K_p$ minor is adequate for $D_i$.
\end{lemma}
\begin{proof}
The points of $\mathrm{PG}(2,3)$ are the one-dimensional subspaces
of $\mathbb F_3^3$ and its lines are the two-dimensional subspaces.
A point has two nonzero vectors, so there are $(27-1)/2=13$ points.
There are as many lines by duality. Each line contains $(9-1)/2=4$
points and each point lies on four lines. Any two distinct points
span their unique common line.
Divide the labels as evenly as possible among the points. Hall's
theorem~\cite{refHall} gives a perfect matching in the regular
point--line incidence graph. Assign pairs at distinct points to
their joining line. Assign pairs within a point to the line matched
to that point.
Each label occurs four times. A line has load $a=b_i$ with
$|a-4h/13|<4$, and a point on that line matched elsewhere gives an
independent set of size at least $\lfloor h/13\rfloor$. Thus
$\max\{3a/2,2a-\lfloor h/13\rfloor\}<p$.

Now apply Theorem~\ref{hx:root}. For the load sum use
$6(4h/13-4)>4h-d$.
\end{proof}

For Lemma~\ref{mixed} we want the order of the required
minor below $0.402h$. We can afford more occurrences per label in
that proof. The following construction balances the loads by using
two different planes. Recall that the affine plane of order three
is the $3$ by $3$ array over $\mathbb F_3$, with the vertical lines
and the lines of slopes $0,1,2$. Each direction partitions the array.
\begin{lemma}[$\mathrm{AG}(2,3)\cup\mathrm{PG}(2,2)$ label assignment]\label{plane40:loads}
Let $h\geq10^8$ be an integer, and put
\[
 H_0:=\lfloor 9h/16\rfloor,\qquad m:=5h+H_0,\qquad
 d:=\lceil2.852h\rceil,\qquad p:=\lceil45h/112\rceil+100.
\]
There are $22$ sets $A_1,\ldots,A_{22}\subseteq[h]$ such that every label occurs five or six times and every pair of distinct labels is assigned to a common set. Writing $b_i:=|A_i|$ and $D_i$ for the graph on $A_i$ of its assigned pairs, we have
\[
 0.241h<b_i<0.268h,\qquad \sum_{i=1}^{22}b_i=m,\qquad
 \sum_{i\in I}b_i\geq m-d\quad(|I|=11).
\]
Moreover, every $b_i$-connected graph containing a $K_p$ minor has a $D_i$-model rooted at any set of $b_i$ vertices, for some bijection between $A_i$ and that vertex set.
\end{lemma}
\begin{proof}
Select $H_0=\lfloor 9h/16\rfloor$ \defn{heavy} labels and call
the remaining $h-H_0$ labels \defn{light}. Divide the light labels
as evenly as possible among the nine points of $\mathrm{AG}(2,3)$.
Partition the $H_0$ heavy labels into five groups in relative
proportions $37:37:37:37:41$, whose sum is $189$. Round each group
size up or down so that the total remains $H_0$. Associate the four
weight-$37$ groups with the four parallel classes of
$\mathrm{AG}(2,3)$. For each of the $12$ affine lines, take the
light labels of its three points together with the heavy group of its
parallel class. Form three additional \defn{repeated sets} from the
three lines of one parallel class. In these sets, replace the original
heavy group by the fifth heavy group, of weight $41$.
On these $15$ sets, assign every heavy--light pair (each occurs once since every parallel class partitions the nine points), assign pairs from distinct light points to their unique original joining line, and assign pairs internal to each light point to one chosen original line through it.

Independently distribute the $H_0$ heavy labels as evenly as
possible among the seven points of the Fano plane $\mathrm{PG}(2,2)$.
The seven lines of the Fano plane give the remaining seven sets, each carrying the heavy
labels of its three points. Assign pairs at distinct heavy points to
their unique joining line. Choose a perfect matching in the
$3$-regular bipartite incidence graph of $\mathrm{PG}(2,2)$, and
assign the pairs within each heavy point to its matched line.
Every light label occurs five times, and every heavy label occurs
six times. Hence $\sum_{i=1}^{22}b_i=5h+H_0=m$.

Let $\beta h$ denote the unrounded load and $\gamma h$ the unrounded independent-set size in $D_i$ (taking the heavy group on an original affine line, the light labels on a repeated affine line, and an unmatched point on a Fano line):
\[
 \begin{array}{lccc}
  \toprule
  &\text{number}&\beta&\gamma\\ \midrule
  \text{Original affine lines}&12&7/48+37/336=43/168&37/336\\
  \text{Repeated affine lines}&3&7/48+41/336=15/56&7/48\\
  \text{Fano lines}&7&27/112&9/112\\
  \bottomrule
 \end{array}
\]
Each point or group differs from its ideal size by less than $2$, so $|b_i-\beta h|<8$ and $\alpha(D_i)\geq\gamma h-8$. Since $27/112\leq\beta\leq15/56$ and $h\geq10^8$, we obtain
$0.241h<b_i<0.268h$. In every row of the table, $\max\{3\beta/2,\,2\beta-\gamma\}=45/112$. Hence
\[
 \max\bigl\{\lfloor 3b_i/2\rfloor,\,2b_i-\alpha(D_i)\bigr\}
 \leq \frac{45}{112}h+24 < p,
\]
and Theorem~\ref{hx:root} roots $D_i$ at any $b_i$ vertices for a suitable bijection. Finally, for any $11$-element subset $I\subseteq\{1,\ldots,22\}$, the smallest $11$ ideal loads consist of the $7$ Fano lines and $4$ original affine lines, giving (since $h\geq10^8$)
\[
 \sum_{i\in I}b_i\geq\left(7\cdot\frac{27}{112}+4\cdot\frac{43}{168}\right)h-88
 >(5.5625-2.852)h\geq m-d. \qedhere
\]
\end{proof}

\subsection{Central hub and capacitated routing}\label{subsec:aff31-routing}

We count a region as reachable from itself. We
choose a hub reachable from at least $r$ \emph{other} regions
after small vertex deletions and the loss of any one other region.
\begin{lemma}\label{aff31:central}
Let $N,r\geq1$, $z_{\mathrm{cut}}\geq1$, and $\kappa_{\mathrm{amb}}\geq 2z_{\mathrm{cut}}$ be integers with $N\geq 2r+1$.
Let $G$ be a $\kappa_{\mathrm{amb}}$-connected graph, and let $R_1,\ldots,R_N\subseteq V(G)$ be pairwise disjoint vertex sets, each of size at least $\kappa_{\mathrm{amb}}$.
For distinct indices $i,j\in\{1,\ldots,N\}$ and a set $Z\subseteq V(G)$ with $|Z|<z_{\mathrm{cut}}$, write $k\in S_i(j,Z)$ if $k\ne j$ and some walk from $R_k$ to $R_i$ in $G$ avoids $Z\cup R_j$ (allowing free jumps between any two vertices of the same region $R_\ell$).
Then there is an index $a\in\{1,\ldots,N\}$ such that $|S_a(j,Z)|\geq r+1$ for every $j\ne a$ and every $Z\subseteq V(G)$ with $|Z|<z_{\mathrm{cut}}$.
\end{lemma}
\begin{proof}
Define $j\prec i$ when $j\ne i$ and $|S_i(j,Z)|\leq r$
for some $Z\subseteq V(G)$ with $|Z|<z_{\mathrm{cut}}$.
The relation $\prec$ is irreflexive on $\{1,\ldots,N\}$.
It suffices to prove transitivity, namely
$j\prec i\prec\ell\implies j\prec\ell$. A $\prec$-minimal
element $a$ then satisfies $|S_a(j,Z)|\geq r+1$ for every
$j\ne a$ and $|Z|<z_{\mathrm{cut}}$.

Suppose $j\prec i$ via $Z$ ($|Z|<z_{\mathrm{cut}}$) and $i\prec\ell$ via $Z'$ ($|Z'|<z_{\mathrm{cut}}$). Put $D:=Z\cup Z'$, so $|D|\leq 2z_{\mathrm{cut}}-2<\kappa_{\mathrm{amb}}$. Note that $R_t\setminus D\ne\varnothing$ for every $t$.
Put $S:=S_i(j,Z)$. Every region indexed outside $S$ reaches $R_j$
in $G-(D\cup R_i)$. Indeed, follow a path in $G-D$ to $R_i$ until
it first meets $R_i\cup R_j$. Meeting $R_i$ first would put the
index in $S$. For $R_j$ itself the trivial path suffices.

If $\ell\notin S$, all $N-|S|>r$ outside indices would belong to
$S_\ell(i,Z')$, by jumping inside $R_j\setminus D$ and reversing
the path from $R_\ell$. Thus $\ell\in S$, so $\ell\ne j$.
Continuing from $R_\ell$ to $R_i$ gives $S_\ell(j,Z)\subseteq S$,
proving $j\prec\ell$.
\end{proof}

Fix parameters $(m,d,z_{\mathrm{cut}},\kappa_{\mathrm{amb}})$.
A \defn{routing configuration} is a tuple
$(G,(R_i)_{i=1}^{N},a,U,(Q_i),(b_i))$ satisfying the following
conditions for some positive integer $r$ with $N\geq2r+1$.
\begin{itemize}
\item $G$ is $\kappa_{\mathrm{amb}}$-connected, with
$\kappa_{\mathrm{amb}}\geq\max\{m,2z_{\mathrm{cut}}\}$.
The sets $R_1,\ldots,R_N\subseteq V(G)$ are pairwise disjoint.
Each has size at least $\kappa_{\mathrm{amb}}$ and induces a
$z_{\mathrm{cut}}$-connected graph.
\item $a\in\{1,\ldots,N\}$ is a central hub index satisfying
$|S_a(j,Z)|\geq r+1$ for every $j\ne a$ and
$|Z|<z_{\mathrm{cut}}$. The set $U\subseteq R_a$ has size at least $m$.
\item For each $i\ne a$, the set $Q_i\subseteq R_i$ has size at
least $m$, and $G[Q_i]$ is $d$-connected. The loads $b_i\geq 1$
are integers with $\sum_{i\ne a}b_i=m$. Every $r$-subset $I$ of
the $N-1$ non-hub indices satisfies $\sum_{i\in I}b_i\geq m-d$.
Moreover, $2d\geq m$ and $m-d\leq z_{\mathrm{cut}}$.
\end{itemize}

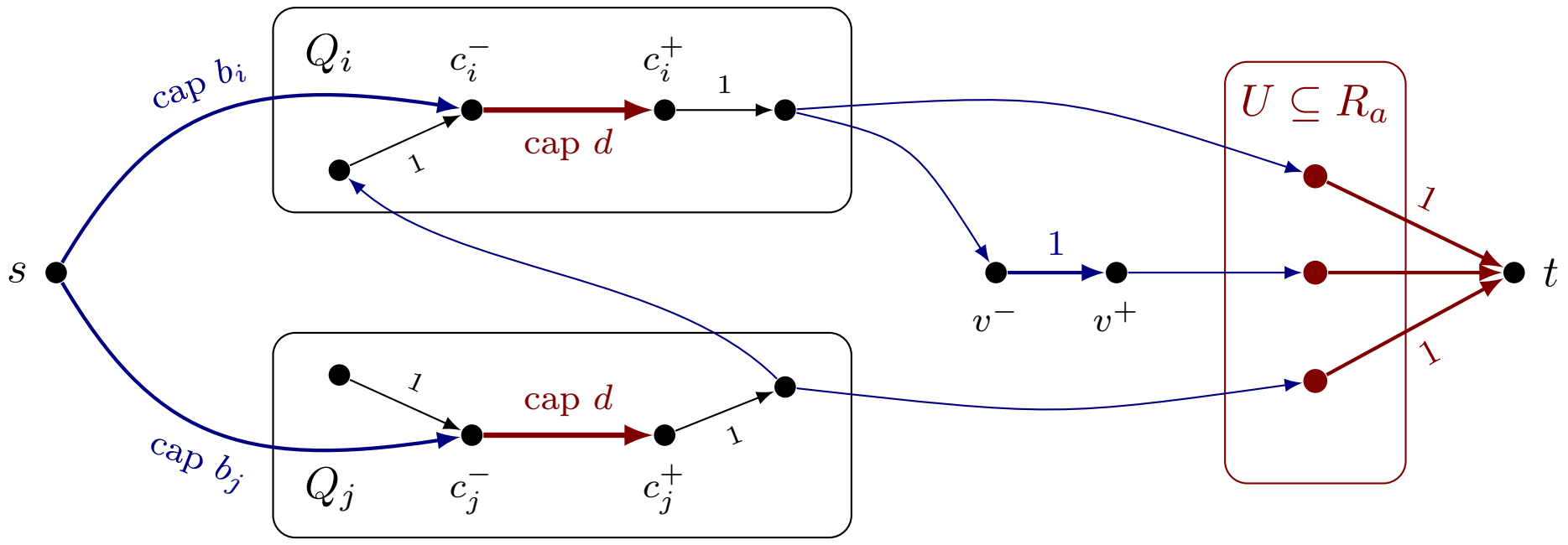
\begin{figure}[htbp]
\centering
\begin{tikzpicture}[scale=0.95,>=latex,
 every node/.style={font=\small},
 netnode/.style={circle,fill=black,inner sep=1.7pt},
 hubnode/.style={circle,fill=Maroon,inner sep=1.9pt}]
\node[netnode,label=left:{$s$}] (s) at (0,2.2) {};
\node[netnode,label=right:{$t$}] (t) at (12.1,2.2) {};

\draw[rounded corners=5pt] (1.8,2.7) rectangle (6.6,4.4);
\node[anchor=north west] at (1.92,4.32) {$Q_i$};
\node[netnode] (in1) at (2.35,3.05) {};
\node[netnode,label=above:{\scriptsize $c_i^-$}] (cim) at (3.45,3.55) {};
\node[netnode,label=above:{\scriptsize $c_i^+$}] (cip) at (5.05,3.55) {};
\node[netnode] (out1) at (6.05,3.55) {};
\draw[->,very thick,Maroon] (cim) -- node[below,Maroon] {\scriptsize cap $d$} (cip);
\draw[->] (in1) -- node[below,sloped] {\tiny $1$} (cim);
\draw[->] (cip) -- node[above] {\tiny $1$} (out1);

\draw[rounded corners=5pt] (1.8,0.0) rectangle (6.6,1.7);
\node[anchor=south west] at (1.92,0.08) {$Q_j$};
\node[netnode] (in2) at (2.35,1.35) {};
\node[netnode,label=below:{\scriptsize $c_j^-$}] (cjm) at (3.45,0.85) {};
\node[netnode,label=below:{\scriptsize $c_j^+$}] (cjp) at (5.05,0.85) {};
\node[netnode] (out2) at (6.05,1.25) {};
\draw[->,very thick,Maroon] (cjm) -- node[above,Maroon] {\scriptsize cap $d$} (cjp);
\draw[->] (in2) -- node[above,sloped] {\tiny $1$} (cjm);
\draw[->] (cjp) -- node[below,sloped] {\tiny $1$} (out2);

\node[netnode,label=below:{\scriptsize $v^-$}] (vm) at (7.8,2.2) {};
\node[netnode,label=below:{\scriptsize $v^+$}] (vp) at (8.8,2.2) {};
\draw[->,thick,Navy] (vm) -- node[above] {\scriptsize $1$} (vp);

\draw[rounded corners=5pt,Maroon] (9.7,0.45) rectangle (11.2,3.95);
\node[Maroon,anchor=north] at (10.45,3.9) {$U\subseteq R_a$};
\node[hubnode] (u1) at (10.45,3.0) {};
\node[hubnode] (u2) at (10.45,2.2) {};
\node[hubnode] (u3) at (10.45,1.3) {};

\draw[->,thick,Navy] (s) .. controls (0.8,3.55) and (1.5,3.85) .. node[above,sloped] {\scriptsize cap $b_i$} (cim);
\draw[->,thick,Navy] (s) .. controls (0.8,0.85) and (1.5,0.55) .. node[below,sloped] {\scriptsize cap $b_j$} (cjm);

\draw[->,Navy] (out1) .. controls (7.1,3.3) .. (vm);
\draw[->,Navy] (out1) .. controls (8.3,3.7) .. (u1);
\draw[->,Navy] (out2) .. controls (5.1,2.2) and (3.3,2.2) .. (in1);
\draw[->,Navy] (out2) .. controls (8.3,1.0) .. (u3);
\draw[->,Navy] (vp) -- (u2);

\draw[->,thick,Maroon] (u1) -- node[above,sloped] {\scriptsize $1$} (t);
\draw[->,thick,Maroon] (u2) -- (t);
\draw[->,thick,Maroon] (u3) -- node[below,sloped] {\scriptsize $1$} (t);
\end{tikzpicture}
\caption{The routing network of a configuration.}
\label{fig:global-routing}
\end{figure}

The \defn{routing network} of the configuration (illustrated in
Figure~\ref{fig:global-routing}) is the directed network with source $s$
and sink $t$ defined as follows, where every arc without an explicitly
stated capacity has capacity $m+1$:
\begin{itemize}
\item Each vertex $v\in V(G)$ has an entry node $v^-$ and an exit node
$v^+$. For every $v\notin\bigcup_{i\ne a}Q_i$, join these nodes
by a unit-capacity arc $v^-v^+$.
\item Each vertex $v\in Q_i$ ($i\ne a$) has a unit-capacity entry arc
$v^-c_i^-$ entering a centre node $c_i^-$, and a unit-capacity exit arc
$c_i^+v^+$ leaving a centre node $c_i^+$.
\item For each $i\ne a$, a \defn{regional arc} $c_i^-c_i^+$ of capacity
$d$ counts both transit and new flow, and a source arc $sc_i^-$ has
capacity $b_i$.
\item Each edge $uv\in E(G)$ yields arcs $u^+v^-$ and $v^+u^-$ from exit
nodes to entry nodes, except that targets $u\in U$ have no outgoing arc
from an edge of $G$ and instead have an arc $u^+t$ to the sink (drawn in
Figure~\ref{fig:global-routing} by contracting $u^-u^+t$ into a single
unit-capacity arc from $u$ to $t$).
\end{itemize}

\begin{lemma}\label{aff31:routing}
Let a routing configuration be given.
Then its routing network has an integral flow of value $m$ with acyclic
positive support that saturates every source arc. Its entry and exit sets
$X_i,Y_i\subseteq Q_i$ (the vertices of $Q_i$ at which positive-flow arcs
representing edges of $G$ enter or leave $Q_i$) satisfy
$|X_i|+b_i=|Y_i|\leq d$ for every $i\ne a$.\end{lemma}
\begin{proof}
Consider the routing network of the configuration.
For physical vertices $Z\subseteq V(G)$ and a set $B$ of blocked non-hub
centres, call a non-hub index $i\notin B$ \defn{visible} if there
is a walk from $Q_i\setminus Z$ to $U\setminus Z$ avoiding $Z$ and
all $Q_j$ with $j\in B$. We allow a jump between any two surviving
vertices of the same unblocked $Q_j$. Write
$\defmath{\operatorname{Vis}(Z,B)}$ for the set of visible indices.
We first prove
\begin{equation}\label{aff31:physical-cut}
 m\leq |Z|+|B|d+\sum_{i\in\operatorname{Vis}(Z,B)}b_i.
\end{equation}

If $|B|\geq2$ the regional arcs already cost $2d\geq m$.
If $B$ is empty and $|Z|<m$, connectivity makes every non-hub
region visible. If $B=\{j\}$ we need only consider $|Z|<m-d$.
Then $|Z|<z_{\mathrm{cut}}$, so the hub can be reached from at
least $r$ other regions while avoiding $Z\cup R_j$. Every jump
in one of these walks can be replaced by a path inside the
corresponding region minus $Z$, by its connectivity. At the ends
we can extend to a surviving vertex of $Q_i$ and of $U$ in the
same way. The visible loads sum to at least $m-d$, as required.
Now let $\mathcal C$ be an $s$--$t$ cut in the routing network of
capacity less than $m$.
No capacity-$(m+1)$ arc crosses $\mathcal C$. Put a physical vertex in
$Z$ if one of its unit arcs crosses $\mathcal C$, and put $i$ in $B$ if
its regional arc crosses $\mathcal C$. Counting a physical vertex only
once can only decrease this part of the cut cost.

Fix a visible index $i$ and stop a witnessing walk at its first visit
to $U$. Trace it in the network, starting at $c_i^-$. At each later
visit to a region $Q_j$, use the entry arc, the regional arc
$c_j^-c_j^+$ and the exit arc to go directly from the point of entry
to the point of departure. This also implements any jump in $Q_j$.
The walk avoids $Z$, and every region it visits is unblocked.
Thus we reach $t$ without crossing the cut. It follows that $c_i^-$
is on the sink side, so its source arc of capacity $b_i$ crosses
$\mathcal C$.
The unit arcs, centre arcs and these source arcs are distinct, giving
\[
 \operatorname{cap}(\mathcal C)\geq |Z|+|B|d+
                  \sum_{i\in \operatorname{Vis}(Z,B)}b_i\geq m,
\]
a contradiction. Integral max-flow--min-cut~\cite{refFordFulkerson,refEliasFeinsteinShannon}
gives a flow of value $m$. Choose such a flow minimising the sum
of arc flows. Its positive support is acyclic, since subtracting
one unit around a positive-flow directed cycle would lower that
sum. The source capacities sum to $m$, so every source arc supplies
$b_i$ units. Unit entry and exit capacities, together with
conservation across the capacity-$d$ regional arc, now give
$|Y_i|=|X_i|+b_i\leq d$.
\end{proof}

In a mixed path system inside a region, the additional starts in a
core are called \defn{ports}. The ports serve as roots of the local
model and as starts of connecting paths to the hub.

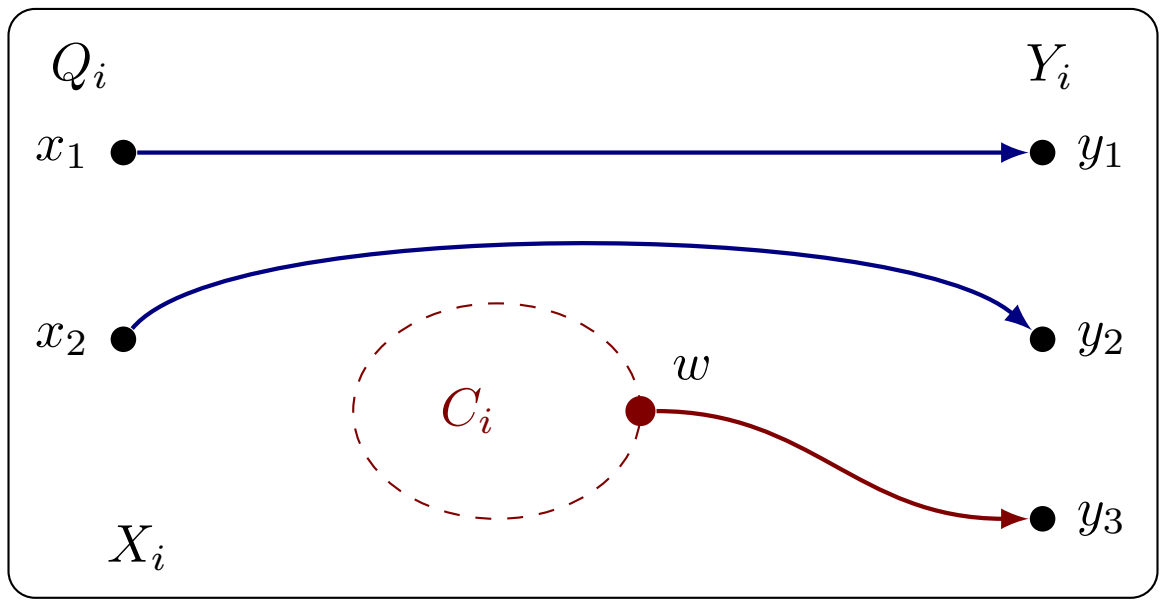
\begin{figure}[htbp]
\centering
\begin{tikzpicture}[scale=0.95,>=latex,
 every node/.style={font=\small},
 terminal/.style={circle,fill=black,inner sep=1.7pt},
 port/.style={circle,fill=Maroon,inner sep=2pt}]
\draw[rounded corners=5pt] (0,0) rectangle (8,4.1);
\node[anchor=north west] at (0.15,4.0) {$Q_i$};
\draw[dashed,Maroon] (3.4,1.3) ellipse (1.0 and 0.75);
\node[Maroon] at (3.2,1.3) {$C_i$};
\node[terminal,label=left:{$x_1$}] (x1) at (0.8,3.1) {};
\node[terminal,label=left:{$x_2$}] (x2) at (0.8,1.8) {};
\node[terminal,label=right:{$y_1$}] (y1) at (7.2,3.1) {};
\node[terminal,label=right:{$y_2$}] (y2) at (7.2,1.8) {};
\node[terminal,label=right:{$y_3$}] (y3) at (7.2,0.55) {};
\node[port,label=above right:{$w$}] (w) at (4.4,1.3) {};
\draw[->,thick,Navy] (x1)--(y1);
\draw[->,thick,Navy] (x2) .. controls (1.5,2.65) and (6.2,2.65) .. (y2);
\draw[->,thick,Maroon] (w) .. controls (5.6,1.3) and (5.9,0.55) .. (y3);
\node at (0.9,0.35) {$X_i$};
\node at (7.25,3.7) {$Y_i$};
\end{tikzpicture}
\caption{A mixed path system inside $Q_i$. Navy paths start in $X_i$, and the
maroon path starts at $w\in C_i$.}
\label{fig:mixed-system}
\end{figure}

Given an integral value-$m$ flow and a mixed path system with the
required core contacts
inside each~$Q_i$ as in Figure~\ref{fig:mixed-system}, following
positive-flow arcs connects $b_i$ ports in every core $C_i$ to $m$
distinct targets in the hub $U$.

\begin{lemma}\label{aff31:clean-fan}
Let a routing configuration be given.
Fix an integral flow of value $m$ with acyclic positive support in its routing network, with entry and exit sets $X_i,Y_i\subseteq Q_i$, and assign to each non-hub index $i$ a
set $A_i$ of $b_i$ labels.
For every $i\ne a$, suppose that $C_i\subseteq Q_i\setminus X_i$
and that $G[Q_i]$ contains disjoint paths from $X_i$ and $b_i$
additional distinct starts in $C_i$ onto $Y_i$.
Suppose each path meets $C_i$ only at an additional start when
the path has such a start, and otherwise avoids $C_i$.
There are pairwise disjoint connected sets, one for every occurrence
$(i,x)$ with $x\in A_i$, each joining a distinct port in $C_i$ to a
distinct vertex of $U$. Each such set meets the cores only at its
corresponding port and meets $U$ only at its corresponding target.\end{lemma}
\begin{proof}
Inside each $Q_i$ orient the paths of the given mixed system from
their starts to their exits. Form a directed graph with one vertex for
each mixed path and one for each vertex outside $\bigcup_{j\ne a}Q_j$ that carries flow. Join these vertices by the positive-flow arcs representing edges
of $G$, in their flow directions. At an entry the incoming arc meets
the start of its mixed path. At an exit the outgoing arc leaves the
end. At a vertex in $X_i\cap Y_i$ the path has length $0$. Such a
vertex is both a prescribed start and a prescribed end, so
disjointness forces the corresponding path to be trivial.
A directed cycle here would give a closed directed walk in the
positive support of the flow. Indeed, at every passage through $Q_i$
we could follow the incoming flow to $c_i^-$, cross to $c_i^+$ and
follow the outgoing flow to the chosen exit. This contradicts
acyclicity, even if the entry and exit belonged to different flow paths.
The directed graph therefore has no cycles. It has indegree and outdegree at most $1$, with the $\sum_{i\ne a}b_i=m$ paths starting in the cores as its sources and the $m$ vertices reached in $U$ as its sinks.
It therefore decomposes into $m$ vertex-disjoint directed paths from the core sources to the sinks in $U$.
Replacing the vertices on each source--sink
path by their mixed paths or exterior vertices yields pairwise disjoint
connected sets in $G$. Each meets the cores only at its start and
$U$ only at its end. A bijection between the $b_i$ core starts and
$A_i$ assigns the required labels.
\end{proof}

\paragraph{The last step.}
Suppose each core is adequate for its assigned graph. Root that
graph at the additional starts, using the resulting bijection to
label the paths. For each label, join its targets inside $G[U]$,
using disjoint connected sets for different labels. Adding the
corresponding paths and local branch sets produces disjoint
connected sets. Each pair is adjacent because it was assigned
to a region. This gives a $K_h$ minor.
\section{A local list-colouring estimate}\label{sec:local-estimate}

This section proves the local list-colouring estimate that controls both
packing histories and fresh-region density in Sections~\ref{sec:mixed},
\ref{sec:list34} and~\ref{sec:colouring-theorem}. A minimal uncolourable list assignment
forces missing edges among the neighbours of each vertex. A random
partial colouring saves colours at a vertex when two neighbours
receive the same colour or a neighbour receives a colour absent
from the vertex's list. We combine the critical matching bound of Kelly and
Postle (Lemma~\ref{repair:critical-matching}) with the retention bounds
of Lemma~\ref{lem:proposal-retention}, Lemma~\ref{pre:concentration} and the Lov\'asz Local Lemma
to prove the local list-colouring rule (Lemma~\ref{hx:rule}) and its
boundary edge-counting consequence (Lemma~\ref{hx:boundary}).

A graph is \defn{$L$-critical} if no proper colouring from the lists
$L$ exists, but every proper induced subgraph has such a colouring.

\subsection{Criticality and random proposals}\label{subsec:local-experiment}

We use the following matching inequality of Kelly and
Postle~\cite{refKellyPostleLocalReed,refKellyPostleCorrigendum}.

\begin{lemma}[Kelly and Postle~{\cite[Theorem~4.1]{refKellyPostleLocalReed}}]\label{repair:critical-matching}
Let $G$ be an $L$-critical graph for lists $L$, and let $T\subseteq V(G)$ be a vertex set.
Put $\defmath{H}:=G[T]$, $\defmath{n}:=|T|$ and $\defmath{s(v)}:=d_G(v)+1-|L(v)|$.
If $M$ is a matching of nonedges of $H$, of size $m$, then
\[
 e(\overline H)\geq m(n-m)-\sum_{v\in T}s(v).
\]
\end{lemma}

The local-maximum independent-set construction is the random-order
argument underlying the Caro--Wei bound~\cite{refCaro,refWei}.
Molloy and Reed suggested resolving colouring conflicts by vertex
priorities~\cite[concluding remarks]{refMolloyReedPriority}.
Hurley, de Joannis de Verclos and Kang analysed this priority
procedure for graphs of bounded local
density~\cite{refHurleyDeVerclosKangPriority}.
Two proposals conflict if their vertices are adjacent and their colours
are equal. We need joint probabilities only for vertices proposing
the same colour.
\begin{lemma}\label{lem:proposal-retention}
Let $F$ be a graph with lists $L(v)$ of sizes $\ell_v\geq2$.
Suppose $d_F(v)\leq A(\ell_v-1)$ for every $v$, where $A>0$.
Put $r(A)=\int_0^1e^{-Au}\,du$ and $R_3(A)=3\int_0^1u^2e^{-Au}\,du$.
For $0<K\leq r(A)$, there is a random proper partial list colouring with independent uniform proposals and the following retention probabilities.
\begin{enumerate}[label=(\roman*)]
\item Each specified colour at $v$ is retained with probability $K/\ell_v$.
\item For nonadjacent vertices $x,y$, the probability that both retain
a specified common colour is at least $K^2/(\ell_x\ell_y)$.
\item For three pairwise nonadjacent vertices $x,y,z$, the probability
that all three retain a specified common colour is at most
\[
 \frac{K^3R_3(A)}{r(A)^3}\frac{1}{\ell_x\ell_y\ell_z}.
\]
\end{enumerate}
\end{lemma}
\begin{proof}
At each vertex, independently propose a uniform colour $c$ and
draw two independent uniforms $U_v,H_v$ on $[0,1]$. Define the
\defn{priority} to be $t=1-U_v/\ell_v$. Here
$r(A)=(1-e^{-A})/A$. A proposal is \defn{blocked} when a
higher-priority conflicting \emph{proposal} is present. The blocking
proposal need not survive. Break ties by a fixed order. Given $c,t$, the probability of no block is
\[
 P_v(c,t)=\prod_{x}(1-\min\{1-t,1/\ell_x\}),
\]
over neighbours whose lists contain $c$. Indeed $c$ is proposed with probability $1/\ell_x$, and its priority is uniform on the top interval of length $1/\ell_x$. Thus
\[
 P_v(c,t)\geq(1-U_v/\ell_v)^{d_F(v)}\geq e^{-AU_v},
\]
since $-\log(1-U_v/\ell_v)\leq U_v/(\ell_v-U_v)\leq U_v/(\ell_v-1)$.
Keep an unblocked proposal exactly when
\[
 H_v\leq\frac{K}{r(A)}\frac{e^{-AU_v}}{P_v(c,t)}.
\]
The right side is at most one. Given the proposed colour and $U_v$,
the survival probability is therefore $Ke^{-AU_v}/r(A)$.
Averaging over $U_v$ gives $K$, proving (i).
Conflicting proposals cannot both survive.

For (ii), condition on both vertices proposing the specified colour
and fix their priorities. At a common neighbour, blocking the proposal
of higher priority also blocks the other one. Thus if the two blocking
probabilities are $b,c$, the probability of blocking neither is
$1-\max\{b,c\}\geq(1-b)(1-c)$. Multiply over the independent
neighbours and apply the two thinning tests. Averaging over the
independent priorities gives a conditional probability at least $K^2$.
The two proposal probabilities give (ii).

For (iii), condition again on the proposals and their priorities.
Since the three vertices are pairwise nonadjacent, the probability
that none is blocked is at most each individual $P_i$.
Choose $i$ with $U_i$ largest. Multiplying $P_i$ by the three thinning
probabilities and using $e^{-AU_j}/P_j\leq1$ for $j\ne i$ gives
the upper bound $(K/r(A))^3\exp(-A\max_i U_i)$.
The maximum has density $3u^2$ on $[0,1]$. Integrating and restoring
the proposal probabilities gives (iii).
\end{proof}

\begin{lemma}\label{hx:rule}
Let $h$ be an integer with $\log h\geq135$, and let $F$ be
a graph with $\Delta(F)\leq45h$ and $\omega(F)\leq h$.
Put $\defmath{\epsilon}:=21/400=0.0525$.
Let $M$ be lists on $F$, and write $\defmath{\ell_v}:=|M(v)|$.
Suppose every vertex $v$ satisfies
\[
 1.01h\leq\ell_v\leq47h,\qquad
 \ell_v\geq(1-\epsilon)(d_F(v)+1)+\epsilon h.
\]
Then $F$ is $M$-colourable.
\end{lemma}
\begin{proof}
We use the critical matching estimate and Lemma~\ref{lem:proposal-retention} to bound the expected savings. Lemma~\ref{pre:concentration} bounds the probability of insufficient
savings at each vertex. The Local Lemma then gives the required
savings at all vertices simultaneously.

\paragraph{Setup.}
Restrict a counterexample to an induced subgraph critical for $M$.
All hypotheses persist.
For a vertex $v$, put $\defmath{s_v}:=d_F(v)+1-\ell_v$ and
$\defmath{g_v}:=d_F(v)+1-h$.
Criticality gives $\ell_v\leq d_F(v)$ and hence $s_v\geq1$.
The list hypotheses also give $s_v\leq\epsilon g_v$ and
$h/100\leq g_v\leq d_F(v)$.
In particular, with $\defmath{a}:=\epsilon/(1-\epsilon)$, every vertex
$x$ satisfies
\[
 s_x\leq a(\ell_x-h).
\]
Apply Lemma~\ref{lem:proposal-retention} with $A=A_0:=1/(1-\epsilon)$ and
$\defmath{K}:=0.61609$. Indeed $\ell_v-1\geq(1-\epsilon)d_F(v)+\epsilon(h-1)$.
The required inequality
$K\leq(1-\epsilon)(1-\exp(-1/(1-\epsilon)))$ is verified in
Appendix~\ref{sec:verification}.

\paragraph{Colours missing from the central list.}
Order the vertices by increasing list size, breaking ties by vertex
index, and write $\defmath{\prec}$ for this order. We shall finish the colouring
greedily in reverse order. Each neighbour can cost $v$ one colour.
There are three ways to save a colour. A retained neighbour may have
a colour outside $M(v)$ ($A_v$). An uncoloured neighbour $x\prec v$
will be coloured after $v$ ($I_v$). Finally, several retained neighbours
may forbid the same colour of $M(v)$. We count these repetitions
only among neighbours in the set $E$ defined below ($R_v$).
Our goal is $A_v+I_v+R_v>s_v$ at every vertex simultaneously.

Fix $v\in V(F)$ and write $\defmath{d}:=d_F(v)$ and $\defmath{g}:=g_v$.
Let $E$ be the neighbours $x$ with $\ell_v\leq\ell_x<2\ell_v$
and put $N=d-|E|$. For each neighbour $x$ write
\[
 \defmath{\delta_x}:=1-\frac{|M(x)\cap M(v)|}{\ell_x}
 \geq 1-\frac{\ell_v}{\ell_x}.
\]
Let $\defmath{\mu_0}$ be the maximum size of a matching in the complement
of $F[E]$. No nonedge joins two unmatched vertices, since adding such a
nonedge would enlarge the matching. Hence the $\defmath{u}:=|E|-2\mu_0$
unmatched vertices together with $v$ form a clique, so $u\leq h-1$.
Lemma~\ref{repair:critical-matching} bounds the number $\defmath{e_0}$
of nonedges of $F[E]$ by
\[
 e_0\geq \mu_0(|E|-\mu_0)-\sum_{x\in E}s_x
      =\frac{(d-N)^2-u^2}{4}-\sum_{x\in E}s_x .
\]
Put $\defmath{c_*}:=1/4-a$.
Since $\ell_v\leq d$ and $\ell_y<2\ell_v$ for $y\in E$,
\[
 \ell_y\leq\ell_v+\ell_y\delta_y\leq\ell_v+2d\delta_y.
\]
The local savings bound $s_y\leq a(\ell_y-h)$ therefore gives
\[
 \sum_{y\in E}s_y\leq adg+2ad\sum_{y\in E}\delta_y.
\]
Since $d^2-u^2\geq d^2-(h-1)^2=g(d+h-1)\geq gd$,
expanding $(d-N)^2$ and dropping $N^2$ gives, with $D=\sum_{x\in E}\delta_x$,
\[
 e_0\geq c_*gd-d(N/2+2aD).
\]

Let $A$ count retained neighbours $x$ with $\ell_x\geq\ell_v$
whose colours lie outside $M(v)$, and let $I$ count uncoloured
neighbours $x\prec v$, including predecessors tied in list size.
Each neighbour outside $E$ contributes at least $K/2$ in expectation.
A shorter list contributes $1-K\geq K/2$ through $I$,
and a list of size at least $2\ell_v$ contributes $K\delta_x\geq K/2$
through $A$. Thus $\mu_{\mathrm{AI}}:=\mathbb E(A+I)\geq K(N/2+D)$.

\paragraph{Repetitions.}
Let $J$ be the complement of $F[E]$, with $e_0$ edges.
For $j\in M(v)$ let $Y_j$ count the vertices of $E$ retaining $j$,
and put $R=\sum_{j\in M(v)}(Y_j-1)^+$.
We use the elementary inequality
$(y-1)^+\geq\binom y2-\binom y3$ for integers $y\geq0$.
The point of summing over colours is that a missing colour reduces
the pair count but contributes to the savings already counted in $A$.

For $x\in E$ put $w_{xj}=(\ell_v/\ell_x)\mathbf1_{j\in M(x)}$.
These weights lie in $[0,1]$ and
$\sum_{j\in M(v)}(1-w_{xj})=\ell_v\delta_x$.
For each edge $xy$ of $J$, Lemma~\ref{lem:proposal-retention}(ii)
bounds the probability that both vertices retain $j$ from below by
$K^2w_{xj}w_{yj}/\ell_v^2$.
Since $1-w_{xj}w_{yj}\leq(1-w_{xj})+(1-w_{yj})$
and each vertex belongs to at most $d$ edges, we obtain
\[
 \sum_{j\in M(v)}\mathbb E\binom{Y_j}{2}
 \geq\frac{K^2}{\ell_v}
 \left(e_0-d\sum_{x\in E}\delta_x\right).
\]

Three vertices retaining $j$ form a triangle of $J$.
For each $z\in E$ the number of triangles containing $z$
is at most $\min\{e_0,d_J(z)^2/2\}\leq d_J(z)\sqrt{e_0/2}$.
Summing and dividing by three gives at most $(2e_0)^{3/2}/6$
triangles. Since each list on $E$ has size at least $\ell_v$,
Lemma~\ref{lem:proposal-retention}(iii) gives
\[
 \sum_{j\in M(v)}\mathbb E\binom{Y_j}{3}
 \leq\frac{C(2e_0)^{3/2}}{6\ell_v^2},
 \qquad C=0.46119.
\]
Appendix~\ref{sec:verification} verifies $K^3R_3(A_0)/r(A_0)^3<C$.

Put
\[
 f(e)=\frac{K^2e}{\ell_v^2}-\frac{C(2e)^{3/2}}{6\ell_v^3}.
\]
On $[0,d^2/2]$ we have
$0<f'(e)=K^2/\ell_v^2-C\sqrt{2e}/(2\ell_v^3)\leq K^2/\ell_v^2$,
since $(1-\epsilon)d\leq\ell_v$.
Thus replacing $e_0$ by $c_*gd$ costs at most
$K^2(c_*gd-e_0)^+/\ell_v^2$ in the lower bound for $f(e_0)$.
Using our bounds on $e_0$ and $\mu_{\mathrm{AI}}$, we obtain
\[
 \begin{aligned}
 \mathbb ER
 &\geq\ell_v f(e_0)-\frac{K^2d}{\ell_v}\sum_{x\in E}\delta_x\\
&\geq\ell_v f(c_*gd)-\frac{K^2d}{\ell_v}\bigl(N/2+(1+2a)D\bigr)\\
 &\geq\ell_v f(c_*gd)-\frac{K(1+2a)}{1-\epsilon}\mu_{\mathrm{AI}} .
 \end{aligned}
\]
The coefficient of $\mu_{\mathrm{AI}}$ is less than $0.734$.
Adding $\mathbb E(A+I)=\mu_{\mathrm{AI}}$ and using
$g\leq d$ and $(1-\epsilon)d\leq\ell_v\leq d$ gives
\[
 \mathbb E(A+I+R)\geq\ell_v f(c_*gd)
 \geq g\underbrace{\left(K^2c_*-
 \frac{Cc_*\sqrt{2c_*}}{3(1-\epsilon)^2}\right)}_{\displaystyle\Phi_0(c_*)}
 >s_v+0.00002g ,
\]
where the last step uses $s_v\leq\epsilon g$ and
Appendix~\ref{sec:verification}.

\paragraph{Concentration of the savings.}
Fix $v$ and put $S=A_v+I_v+R_v$, with subscripts indicating
the vertex at which the savings are counted. Put $\Delta=48h$
and $L=\lceil100\log\Delta\rceil$. Expose the independent
trials within distance two of $v$ in any fixed order. For each such
$w$ and colour $c$ at $w$, define the \defn{load} to be the number
of exposed vertices in $N_F(v)\cap N_F(w)$ proposing $c$.
An \defn{overload} occurs when any such load exceeds $L$.
The full load $Z$ is a sum of independent indicators with
$\mathbb E Z\leq\Delta/h=48$.
Since an indicator of mean $p$ has exponential moment
$1+p(e-1)\leq e^{2p}$ at parameter one, independence gives
$\mathbb E e^Z\leq e^{96}$. Thus Markov's inequality (Lemma~\ref{pre:markov}) gives
$\mathbb P(Z>L)\leq e^{96-L}$.
There are at most $2\Delta^3$ tests. A union bound therefore makes
the probability of any overload less than $\Delta^{-90}$.

Track the conditional expectation of $S$ as we expose the trials. Stop updating
it immediately \emph{after} the first exposure creating an overload.
Thus we count the change at that step and set all subsequent changes
to zero. Each change still has conditional mean zero, since we know
before each trial whether to count its change.

Before a step at $w$, let $a=\mathbf{1}_{w\in N_F(v)}$ and
$n_w=|N_F(v)\cap N_F(w)|$. Let $n^+$ be the number of vertices
in this intersection still unexposed, and let $l(c)$ be the current load. For two possible trials $z,z'$ at $w$ proposing $c,c'$, couple the future identically. Only $w$ itself and neighbours proposing $c$ or $c'$ can change their retained states or colours. No change propagates through a blocked proposal. Each changed neighbour alters each of $A_v,I_v,R_v$ by at most one, since moving a single entry between colour classes changes the total number of repetitions by at most one. Thus the conditional expectation $\psi$ after this step satisfies
\[
 |\psi(z)-\psi(z')|\leq3(a+l(c)+l(c')+2n^+/h)\leq10L .
\]
For two independent trials the average right side before the last inequality is at most $3(a+2n_w/h)$, since $\sum_c l(c)\le n_w-n^+$ and $\ell_w\ge h$. By the identity following Lemma~\ref{pre:concentration}, the
conditional second moment of the change is at most
\[
 \tfrac12(10L)\cdot3(a+2n_w/h)\leq30L(a+n_w/h).
\]
These bounds depend only on the graph and hold also after we stop.
Since $\sum_w a\leq\Delta$ and $\sum_w n_w\leq\Delta^2$,
we may take $V=30L(\Delta+\Delta^2/h)=1470L\Delta$.

Unless an overload occurs, the changes sum to $S-\mathbb ES$.
Apply Lemma~\ref{pre:concentration} to their negatives with
$B=10L$ and $t=10^{-7}h$, and add the probability of an overload.
For $\log h\ge135$,
\[
 \mathbb P(S\leq\mathbb ES-t)
 \leq \Delta^{-90}+\exp\left(-\frac{t^2}{2(1470L\Delta+10Lt/3)}\right)
 <\Delta^{-4}/4.
\]
Indeed the exponent exceeds $10^{-21}h/L>10\log\Delta$ by Appendix~\ref{sec:verification}. Since $g_v\geq h/100$, the margin $0.00002g_v$ exceeds $t$. Thus $S\leq s_v$ has probability less than $\Delta^{-4}/4$. This event depends only on trials within distance two of $v$ and is mutually independent of events at distance greater than four. There are at most $\Delta+\Delta(\Delta-1)+\Delta(\Delta-1)^2+\Delta(\Delta-1)^3\leq\Delta^4$ other vertices at distance at most four. Since $e(\Delta^4+1)/(4\Delta^4)<1$, the Lov\'asz Local Lemma
(Lemma~\ref{pre:local}) gives $A_v+I_v+R_v>s_v$ simultaneously at all vertices.

\paragraph{Completing the colouring.}
For each initially uncoloured vertex $v$, let $\defmath{n_v^{\mathrm{un}}}$ be the
number of initially uncoloured neighbours of $v$, and let
$\defmath{M_{\mathrm{av}}(v)}$ be obtained from $M(v)$ by deleting every
colour retained at a neighbour of $v$.
A colour outside $M(v)$ forbids nothing at $v$.
If $j\geq1$ retained neighbours in $E$ forbid the same colour of $M(v)$,
we lose just one colour and count the other $j-1$ occurrences in $R_v$.
Ignoring other repetitions only weakens the lower bound. Consequently
\[
 \begin{split}
 |M_{\mathrm{av}}(v)|
 &\geq \ell_v-(d_F(v)-n_v^{\mathrm{un}})+A_v+R_v\\
 &=n_v^{\mathrm{un}}+1-s_v+A_v+R_v>n_v^{\mathrm{un}}-I_v.
 \end{split}
\]
Here $n_v^{\mathrm{un}}-I_v$ counts the initially uncoloured neighbours following $v$
in the order $\prec$. Colouring the initially uncoloured vertices in
reverse $\prec$-order encounters only those following neighbours as newly
coloured, leaving an available colour at every step. This extends the
partial colouring to all of $F$, giving an $M$-colouring
and contradicting criticality.
\end{proof}

We now turn Lemma~\ref{hx:rule} into a boundary edge-counting bound for
$A$-critical graphs.

\begin{lemma}\label{hx:boundary}
Let $h$ be an integer with $\log h\geq135$, and put
$\defmath{\epsilon}:=21/400$.
Let $J$ be a graph with $\omega(J)\leq h$ that is
$A$-critical for lists $A$ of size at most $42h$.
Let $X\subseteq V(J)$ and put $\defmath{Y}:=V(J)\setminus X$.
If $Y\ne\varnothing$, then
\[
 \sum_{v\in Y}|A(v)|<
 (2-\epsilon)e(J[Y])+e_J(X,Y)
                  +[1+\epsilon(1.01h-1)]|Y|.
\]
\end{lemma}
\begin{proof}
Put $s_v=d_J(v)+1-|A(v)|$ for $v\in Y$. By criticality $s_v\geq1$,
since otherwise a colouring of $J-v$ would extend to $v$.
If the conclusion fails, substituting
$\sum_{v\in Y}d_J(v)=2e(J[Y])+e_J(X,Y)$ gives
\[
 e(J[Y])\geq\sum_{v\in Y}(1.01h-1+s_v/\epsilon).
\]
Choose a minimal nonempty $U\subseteq Y$ satisfying this inequality
with $U$ in place of $Y$. The summands are positive, so $|U|\geq2$.
Put $F=J[U]$. Deleting any $v\in U$ breaks the inequality, so
$d_F(v)>1.01h-1+s_v/\epsilon$.

By criticality, colour $J-U$. Delete from $A(v)$ the colours used
on neighbours outside $U$, leaving a list $M(v)$. Then
\[
 42h\geq |M(v)|\geq d_F(v)+1-s_v
 \geq\max\{1.01h,(1-\epsilon)(d_F(v)+1)+\epsilon h\}.
\]
In particular $d_F(v)+1\leq42h/(1-\epsilon)<45h$.
Since $\omega(F)\leq h$, Lemma~\ref{hx:rule} extends the colouring
to all of $J$, a contradiction.
\end{proof}

\subsection{How much density remains?}
\begin{lemma}\label{hx:fresh-density-lemma}
Let $h$ be an integer with $\log h\geq135$, put $\epsilon:=21/400=0.0525$, and let $G$ be a $K_h$-minor-free graph.
Let $Z\subseteq V(G)$, let $q\leq42h$ be an integer, let $\eta\geq0$, and let $\mathcal L$ be lists on $U\subseteq V(G)\setminus Z$ satisfying
\[
 |\mathcal L(v)|\leq q,\qquad |\mathcal L(v)|\geq q-\eta h-|N_G(v)\cap Z|\qquad(v\in U).
\]
If $1\leq k\leq4h$ is an integer and $R\subseteq U$ is minimally $k$-non-extendable for $\mathcal L$ with $|R|>8h$, then
\[
 (2-\epsilon)d(G[R])>q-\eta h-1.01\epsilon h-\frac{e_G(R,Z)+400h^2+|R|}{|R|}.
\]
\end{lemma}
\begin{proof}
Let $(P,f,B)$ be a template witnessing the non-extendability of $R$, so $|P|<2k\leq8h<|R|$ and $\sum_{v\in R\setminus P}|B(v)|<2k^2\leq32h^2$. Thus $S:=R\setminus P$ is nonempty.
On $S$, delete the extra bans $B(v)$ and the colours $f(N_G(v)\cap P)$ of precoloured neighbours.
The resulting lists $A$ satisfy $|A(v)|\leq q\leq42h$.
Moreover, $G[S]$ is $A$-critical.
Indeed, an uncolourable proper subset of $S$, together with $P$, would contradict minimality of $R$, because restricting the template cannot increase its cost.
Counting missing colours gives
\[
 (q-\eta h)|R|\leq q|P|+\sum_{v\in S}|A(v)|+e_G(S,P)+e_G(S,Z)+\sum_{v\in S}|B(v)|.
\]
Apply Lemma~\ref{hx:boundary} to $G[S]$ with empty boundary, using $\omega(G)\leq h$ and $|A(v)|\leq42h$.
Since $2-\epsilon>1$ and $e(G[S])+e_G(S,P)\leq e(G[R])$, this bounds $\sum_{v\in S}|A(v)|+e_G(S,P)$ from above by $(2-\epsilon)e(G[R])+1.01\epsilon h|R|+|R|$.
Finally $q|P|+\sum_{v\in S}|B(v)|<336h^2+32h^2<400h^2$ and $e_G(S,Z)\leq e_G(R,Z)$.
Dividing the counting inequality by $|R|$ gives the result.
\end{proof}
\section{Ambient joining and list histories}\label{sec:list-histories}

This section provides two shared primitives for the list-colouring arguments: an ambient list-colouring bound on small vertex sets and a joint history-removal proposition used in Sections~\ref{sec:mixed} and~\ref{sec:list34}.

\begin{lemma}\label{research:ambient-list-order}
Let $h\geq2$ and let $M$ be a $K_h$-minor-free graph. Suppose
$M$ realises every partition of at most $m$ terminals with at most
$h$ nonsingleton parts. Let $2h\leq y\leq m$.
If $D\subseteq V(M)$ and $|D|\leq y$, then $M[D]$ is
$\lceil(y+h)/3\rceil$-choosable.
\end{lemma}
\begin{proof}
In any optimal colouring of a graph, every two distinct classes
are adjacent, since otherwise we could merge them.
If $J:=M[D]$ needed at least $h$ colours, take $h$ such classes.
Together they use at most $m$ vertices, so we could join them by
disjoint connected sets in $M$, giving a $K_h$ minor. Thus $\chi(J)<h$.
The bound of Noel, West, Wu and Zhu~\cite{refNWWZ} gives
\[
 \chi_\ell(J)\leq\max\bigl\{\chi(J),\,\lceil(|D|+\chi(J)-1)/3\rceil\bigr\}\leq\lceil(y+h)/3\rceil. \qedhere
\]
\end{proof}

To delete a coloured history, we must control the colours lost at
vertices outside the history. The proof enlarges its input set $X$
to $X^+$ by adjoining the precoloured vertices and two exceptional sets.
If a remaining vertex has few neighbours in $X^+$, we can simply count
its neighbours in the history. Collect the other remaining vertices
in $T$. We reserve colours for their neighbours in the history, except
for the precoloured and exceptional vertices. Each vertex of $T$ has
few neighbours among these exceptions.
\begin{proposition}\label{research:joint-history}
Let $h$ be an integer with $u:=\log h>190$, and let $M$ be a $K_h$-minor-free graph.
Let $4h\leq k_0\leq 6h$ and $b\geq1$ be integers.
For a real number $q$ put $q_0:=\lceil q\rceil$, and let $q_1$ be
an integer with $1\leq q_1\leq q_0\leq42h$. Let $\eta>0$, $N_{\mathrm{small}}>0$, and $b_0\geq0$ be real, and put $\zeta:=0.02$ and $w:=h^{9/10}$.
Let $X,Y\subseteq V(M)$ be disjoint, and let $S_0\subseteq V(M)$ (allowing $S_0=\varnothing$).
Let $\mathcal L$ be a list assignment on $V(M)$ with $|\mathcal L(v)|=b$ for $v\in V(M)\setminus S_0$ and $|\mathcal L(v)|\leq b$ for $v\in S_0$, and let $(P,f,B)$ witness $k_0$-non-extendability of $V(M)$ for $\mathcal L$. Put
\[
 \kappa:=(1+A_h(\eta))\bigl(|S_0|+2k_0+2k_0A_h(\eta)+2k_0^2/(\eta h)\bigr),
 \qquad
 p_M:=\frac{q+w}{b-(1+2\eta)h}.
\]
Assume that $p_M\in(0,1)$, $p_Mb\leq60h$, $q_0\geq15.796125h+1$, and:
\begin{enumerate}[label=\textup{(\arabic*)}]
\item $b-3k_0>q_0$; and if $S_0\ne\varnothing$, then every $v\in S_0\setminus P$ satisfies $|\mathcal L(v)|-|P|-|B(v)|\geq q_1$ and fewer than $7.1h$ vertices of $S_0\setminus P$ fail $|\mathcal L(v)|-|P|-|B(v)|\geq q_0$;
\item every induced subgraph of $M$ on at most $N_{\mathrm{small}}$ vertices is $\mathcal L'$-colourable whenever $|\mathcal L'(v)|\geq q_0$ for all but at most $7.1h$ vertices and $|\mathcal L'(v)|\geq q_1$ everywhere;
\item $e(M[Q])\leq7.56h|Q|$ for every $Q\subseteq Y$ with $|Q|>b_0$, and $|N_M(v)\cap Y|\leq6.06h$ for every $v\in V(M)\setminus(X\cup Y)$;
\item $(1+A_h(\zeta))(\max\{|X|,b_0\}+\kappa)<N_{\mathrm{small}}$ and $|X|+\kappa+(6.06h+1)A_h(\zeta)(|X|+\kappa)<h^3$.
\end{enumerate}
Then there exist disjoint sets $X^+\supseteq X\cup P\cup S_0$ and
$Y^+=Y\setminus X^+$ with $|X^+|\leq|X|+\kappa$,
and a list assignment $\mathcal L^*$ on
$V(M)\setminus(X^+\cup Y^+)$. The lists are obtained from
$\mathcal L$ by deleting fewer than $\eta h$ forbidden colours
from the template for $M$ at each vertex and the colours used by a
proper colouring on neighbours in $X^+\cup Y^+$.
The graph $M-(X^+\cup Y^+)$ has no $\mathcal L^*$-colouring,
and every $v\in V(M)\setminus(X^+\cup Y^+)$ satisfies
\begin{align}
 |\mathcal L^*(v)|&>(1-p_M)b-(1+2\eta)h-w,\label{research:joint-floor}\\
 |\mathcal L^*(v)|&\geq b-\eta h-|N_M(v)\cap(X^+\cup Y^+)|,\label{research:joint-neighbours}\\
 |\mathcal L^*(v)|&\geq b-\eta h-6.06h-|N_M(v)\cap X^+|.\label{research:joint-typical}
\end{align}
\end{proposition}
\begin{proof}
The witness $(P,f,B)$ satisfies $|P|<2k_0$, $|B(v)|<k_0$, and $\sum_{v\notin P}|B(v)|<2k_0^2$. Put
$\mathcal L^\circ(v):=\mathcal L(v)\setminus(B(v)\cup f(N_M(v)\cap P))$.
Then $M-P$ has no $\mathcal L^\circ$-colouring.

Put $E:=(S_0\setminus P)\cup\{v\in V(M)\setminus P:|N_M(v)\cap P|\geq(1+\eta)h\text{ or }|B(v)|\geq\eta h\}$.
The incidence bound (Lemma~\ref{del:incidence}) and the ban sum give
$|E|<|S_0|+2k_0A_h(\eta)+2k_0^2/(\eta h)$. Put
$T':=\{v\notin P\cup E:|N_M(v)\cap(P\cup E)|\geq(1+\eta)h\}$.
Then $|T'|\leq A_h(\eta)|P\cup E|$. Define
$X^+:=X\cup P\cup E\cup T'$ and $Y^+:=Y\setminus X^+$.
Since $S_0\setminus P\subseteq E$, we have $X\cup P\cup S_0\subseteq X^+$.
These sets satisfy $|X^+|\leq|X|+\kappa$ and
$(1+A_h(\zeta))\max\{|X^+|,b_0\}<N_{\mathrm{small}}$.

Before colouring the history we reserve colours for the vertices
whose choices could leave too few colours outside it.
Let $T$ consist of the vertices outside $X^+\cup Y^+$ with at
least $(1+\zeta)h$ neighbours in $X^+$. The incidence bound gives
$|T|\leq A_h(\zeta)|X^+|$. Put
$N^*:=\bigcup_{x\in T}(N_M(x)\cap Y^+)$, so
$|N^*|\leq6.06h|T|$ by~(3), and put
$K:=(X^+\cup N^*)\setminus(P\cup E)$.
By~(4), there are at most
$|X^+|+(6.06h+1)|T|<h^3$ vertices in $K\cup T$.

Independently reserve each colour with probability $p_M$.
Since $S_0\setminus P\subseteq E$, both $K$ and $T$ avoid $S_0$.
Thus $|\mathcal L^\circ(v)|>b-(1+2\eta)h$ for $v\in K$, giving
$\mathbb E|\mathcal L^\circ(v)\cap R|=p_M|\mathcal L^\circ(v)|>q+w$,
while for $v\in T$ we have $|\mathcal L^\circ(v)|\leq b$ and mean $p_M|\mathcal L^\circ(v)|\leq p_Mb\leq60h$.
Since $\log h>190>135$, Lemma~\ref{pre:simultaneous-reservation}
gives a reservation $R$ with more than $q$ reserved colours in
each list on $K$, hence at least $q_0$ by integrality, and with
$|\mathcal L^\circ(x)\cap R|\leq p_M|\mathcal L^\circ(x)|+w$ on $T$.

On $(X^+\cup Y^+)\setminus P$ use $\mathcal L^\circ(v)\cap R$
at vertices of $K$ and $\mathcal L^\circ(v)$ elsewhere.
Trim these lists to size $q_0$ wherever possible, and to $q_1$
otherwise, obtaining $\mathcal L'$. Indeed, the reservation gives
$q_0$ colours on $K$, and outside $K\cup S_0$ we have more than
$b-3k_0>q_0$ colours. By~(1), only the vertices of $S_0\setminus P$
can need the smaller quota. Fewer than $7.1h$ do so, and each has
at least $q_1$ colours.

If $\mathcal L'$ admits no colouring of $M[(X^+\cup Y^+)\setminus P]$, let $J\subseteq M[(X^+\cup Y^+)\setminus P]$ be a critical subgraph for $\mathcal L'$.
By~(2), $|V(J)|>N_{\mathrm{small}}$. Set $X':=X^+\cap V(J)$ and $Y':=V(J)\setminus X'$.
Since $A_h(\zeta)\geq1$, the size bound gives
\[
 |Y'|> A_h(\zeta)\max\{|X^+|,b_0\}\geq
 \max\{A_h(\zeta)|X'|,b_0\}.
\]
Thus hypothesis~(3) applies to $Y'\subseteq Y$, and
Lemma~\ref{del:incidence} gives $e_J(X',Y')<(1+\zeta)h|Y'|$.
Since $Y'\subseteq Y^+\subseteq V(M)\setminus S_0$, every vertex of $Y'$ has $\mathcal L'$-list size $q_0$, and every vertex of $V(J)$ has list size at most $q_0\leq42h$.
Applying Lemma~\ref{hx:boundary} with $\epsilon=21/400$ and $e(J[Y'])\leq7.56h|Y'|$ gives
\[
 q_0<[(2-\epsilon)7.56+1.02+1.01\epsilon]h+1
 =15.796125h+1\leq q_0,
\]
a contradiction. Thus $M[(X^+\cup Y^+)\setminus P]$ admits an $\mathcal L'$-colouring.

Delete the colours used on neighbours to obtain lists
$\mathcal L^*$ on $V(M)\setminus(X^+\cup Y^+)$, deleting also the
forbidden colours $B(v)$ at each remaining vertex $v$.
Here $|B(v)|<\eta h$ since $E\subseteq X^+$.
A colouring from these lists would combine with the history
colouring and $f$ to respect $(P,f,B)$.
The residual lists are therefore uncolourable.
Every $v\notin X^+\cup Y^+$ lies outside $S_0$, so its original
list had size $b$. Counting the bans and the colours used on actual
neighbours gives~\eqref{research:joint-neighbours}. Since $Y^+\subseteq Y$,
hypothesis~(3) gives $|N_M(v)\cap Y^+|\leq6.06h$,
proving~\eqref{research:joint-typical} for every such $v$.

It remains to prove~\eqref{research:joint-floor}. Outside $T$ the
loss is at most $(1.02+6.06+\eta)h$, which suffices since
$p_Mb>q>7.08h$.
At $x\in T$, all neighbours in $(X^+\cup Y^+)\setminus(P\cup E)$ use reserved colours, and fewer than $(1+\eta)h$
neighbours lie in $P\cup E$. Since $|B(x)|<\eta h$, this gives
\[
 |\mathcal L^*(x)| > b-p_Mb-(1+2\eta)h-w = (1-p_M)b-(1+2\eta)h-w. \qedhere
\]
\end{proof}

\section{Lists of two lengths}\label{sec:mixed}
After we colour the exceptional vertices of a core, some of their
neighbours may have much shorter lists than the others. How can we
colour the rest? We repeat the construction of regions and paths,
this time with five or six occurrences of each label. This reduces
the order of the minor we seek from $p$ to $p_*=\lceil0.402p\rceil$.
We assume the list colouring theorem only at this smaller order.
The assumption will be supplied by induction in Section~\ref{sec:list34}.

In what follows the \defn{path conditions} for $X^+,Y^+$ mean
that the sets are disjoint, the two families $\mathcal P_1,\mathcal P_2$ lie in their union,
are disjoint within each family, cover $Y^+$, have at most $3J_0p$
paths in total, and satisfy~\eqref{pack:three-neighbours} outside
the union with $Y=Y^+$. Enlarging the seed and removing the new
seed vertices from $Y$ preserves these conditions.

\begin{lemma}\label{research:list-transit-core}
Let $p$ be an integer with $v:=\log p\geq599$, put $k:=5p+\lfloor9p/16\rfloor$, $d:=\lceil2.852p\rceil$, $p_*:=\lceil0.402p\rceil$, and $J_0:=7.06\cdot10^{24}v^4$.
Suppose every $K_{p_*}$-minor-free graph is $34(p_*-1)$-choosable.
Let $M$ be a $k$-connected $K_p$-minor-free graph of density greater than $20p$.
Let $R\subseteq V(M)$ be minimally $d$-non-extendable for lists $\mathcal L^*$ obtained from Proposition~\ref{research:joint-history} at scale $p$ with $b:=42(p-1)$ and $\eta:=0.2$ satisfying $|\mathcal L^*(v)|>23.52p$ for every $v\in R$.
Assume that the history $(X^+,Y^+,\mathcal P_1,\mathcal P_2)$ satisfies the path conditions and $(1+A_p(0.02))(2|X^+|+3J_0p+100p)<0.1p^{1.40}$.
Let $X_i,Y_i\subseteq R$ and $a$ be a positive integer with $0.241p<a<0.268p$ and $|X_i|+a=|Y_i|\leq d$.
Then there is a set $C\subseteq R\setminus X_i$ such that $M[C]$ is $a$-connected and contains a $K_{p_*}$ minor.
There is also a mixed system in $M[R]$ from every vertex of $X_i$ and $a$ additional starts in $C$ onto $Y_i$.
Each path meets $X_i\cup C$ only at its start and $Y_i$ only at its end.
Paths starting in $Y_i$ have length~$0$.
\end{lemma}
\begin{proof}
Write $A:=A_p(0.02)$.
By Lemma~\ref{new:list-minimal-density}, $M[R]$ is $d$-connected and hence $|Y_i|$-connected.
Let $(P,f,B)$ be a $d$-template on $R$ witnessing $d$-non-extendability for $\mathcal L^*$.

\paragraph{Reserving colours for the transit paths.}
Since $M[R]$ is $|Y_i|$-connected, choose a minimum-length system $\mathcal Q_{\mathrm{tr}}$ of $|X_i|$ disjoint $X_i$--$Y_i$ paths in $M[R]$ (empty if $X_i=\varnothing$), and put $W:=V(\mathcal Q_{\mathrm{tr}})$. To apply
Lemma~\ref{research:ambient-list-order}, put $n:=v(M)>40p$. Since
$d(M)>20p$ and $3k+10<16.88p<20p$, we have
\[
 e(M)>20pn>\binom k2+(3k+10)(n-k).
\]
Thus $k$-connectivity and Corollary~\ref{hub:dense-connected}
with $m=k$ and $a=p$ give the required partition realisations.
Since $y_0:=|X_i|\leq d-a<2.6111p<k$, Lemmas~\ref{path:density} and~\ref{research:ambient-list-order} show that $M[W]$ is $\lceil3.815p\rceil$-choosable (use $y=\max\{2p,y_0\}<k$ and $y_0+\lceil(y+p)/3\rceil<3.815p$, with the empty case immediate).

We would like to colour $W$ without using too many colours from
the lists of its neighbours. First apply Lemma~\ref{new:prefix-elimination}
at $d$, which we may do since $23.52p>4d$. This extends $f$ to a
colouring of $P^*\supseteq P$. Delete the bans and the colours of
neighbours in $P^*$. The remaining lists are uncolourable and have
size greater than
\[
 23.52p-2.5d>16.3p.
\]
We keep the original paths when counting neighbours, even if some
of their vertices belong to $P^*$.

Put
\[
 T:=\{v\in R\setminus W:|N_M(v)\cap W|\geq3.06p\},
 \qquad S:=N_M(T)\cap(W\setminus P^*).
\]
Only vertices in $T$ risk losing many colours to the paths. By
Lemma~\ref{path:geodesic} each has at most three neighbours on each
path, so it meets at least $1.02p$ paths. Contracting the paths and
applying Lemma~\ref{del:incidence} gives $|T|\leq Ad$, and hence
$|S|\leq3d|T|$.

Independently reserve each colour with probability $1/4$.
Count the reserved colours on $S$ and the unreserved colours on
$T\setminus P^*$.
There are at most $(3d+1)Ad<p^3$ tests, each of mean at most $42p$.
By Lemma~\ref{pre:simultaneous-reservation} we may assume that every
count differs from its mean by less than $w:=p^{9/10}<0.001p$.
On $S$ we have more than $16.3p/4-w>\lceil3.815p\rceil$ reserved
colours. We can therefore colour $W\setminus P^*$ using only reserved
colours on $S$ and the full remaining lists elsewhere.

Delete the colours used on neighbours in $W\setminus P^*$.
Every remaining vertex in $T$ keeps all its unreserved colours.
Each remaining vertex outside $T$ loses fewer than $3.06p$ colours. Thus the lists
$\mathcal L_1$ on $R\setminus(W\cup P^*)$ have size greater than
\[
 \min\{3(16.3p)/4-w,\,16.3p-3.06p\}>12.2p.
\]
They admit no colouring, since such a colouring would extend $f$
and respect the bans.

\paragraph{Finding the smaller minor.}
Since $12.2p>4a$, minimise at $a$ to obtain a set $C$ with witness
$(P',f',B')$. By Lemma~\ref{new:list-minimal-density}, $M[C]$ is
$a$-connected. Apply Lemma~\ref{new:prefix-elimination} again, now
at $a$, extending $f'$ to $P^{\prime *}$. The resulting lists
$\mathcal L_2$ on $C':=C\setminus P^{\prime *}$ are uncolourable
and have size greater than
\[
 12.2p-2.5a>11.5p.
\]

Most lists are much longer. Let $B_*$ consist of the vertices of $C'$
with at least $6.12p$ neighbours in
$X^+\cup Y^+\cup W\cup P^*\cup P^{\prime *}$ or with at least
$0.001p$ bans in either $B$ or $B'$. All the original short-list
vertices lie in $X^+$. Thus by~\eqref{research:joint-neighbours},
counting also the losses to the paths and both prefixes, each list
outside $B_*$ has more than
\[
 42(p-1)-(6.12+0.2+0.002)p>35p
\]
colours, allowing also for the forbidden colours in the template
for $M$. To bound $|B_*|$, work in
$M[X^+\cup Y^+\cup R]$ and add $\mathcal Q_{\mathrm{tr}}$ to
$\mathcal P_1$. Apply Lemma~\ref{pack:averaged-incidences} with
tolerance $0.02$, boundary $X^+$, $Y=Y^+\cup W$ and auxiliary set
$(P^*\setminus W)\cup P^{\prime *}$. The two original ban sums are
less than $2d^2$ and $2a^2$, respectively. Hence
\begin{align*}
 |B_*|&\leq A\bigl(2|X^+|+2.5(d+a)+3J_0p+d\bigr)
               +\frac{2d^2+2a^2}{0.001p}\\
      &<0.11p^{1.40}<p_*^{1.40}.
\end{align*}
Indeed, $2.5(d+a)+d<20p$, so the incidence term is less than
$0.1p^{1.40}$ by the hypothesis on the history. The bans contribute
less than $20000p<0.01p^{1.40}$, and $0.402^2>0.11$.

Suppose $M[C]$ has no $K_{p_*}$ minor. We can afford to reserve
three fifths of the colours for $B_*$, since two fifths of each
long list will suffice for the induction hypothesis.
For the tests choose sublists of size $\lceil11.5p\rceil$ on
$B_*$ and $35p$ elsewhere. Reserve each colour independently with
probability $3/5$. On these sublists test the reserved counts on
$B_*$ and the unreserved counts at
vertices of $C'\setminus B_*$ with at least $1.02p$ neighbours in
$B_*$. By Lemma~\ref{del:incidence} there are at most
$(1+A)p^{1.40}<p^3$ tests, each of mean at most $42p$.
Lemma~\ref{pre:simultaneous-reservation} gives the required counts,
since $p_*<0.403p$ and
\[
 \tfrac35(11.5p)-w>\lceil15.83p_*\rceil,
 \qquad \tfrac25(35p)-w>34(p_*-1).
\]
Now $\log p_*>598$, so Proposition~\ref{koenig-five:small-list}
colours $B_*$ from the reserved colours. From the full lists elsewhere delete only
the colours used on neighbours in $B_*$. Tested vertices keep all their
unreserved colours, and untested vertices lose fewer than $1.02p$
of their $35p$ or more colours. The hypothesis at $p_*$ colours
the rest, contradicting the uncolourability of $\mathcal L_2$.

Thus $M[C]$ contains a $K_{p_*}$ minor. Augmenting $\mathcal Q_{\mathrm{tr}}$ via Lemma~\ref{path:relative-augmentation} completes the mixed system.
\end{proof}

\begin{lemma}\label{mixed}
Let $p$ be an integer with $v:=\log p\geq599$, and put $k:=5p+\lfloor9p/16\rfloor$.
Put $p_*:=\lceil0.402p\rceil$ and suppose every $K_{p_*}$-minor-free
graph is $34(p_*-1)$-choosable.
Give each vertex of a graph a list of $42(p-1)$ colours, except that
up to $p^{1.295}$ vertices may have lists of $28p$ colours.
Every minimally $k$-non-extendable set for these lists induces a
$k$-connected graph containing a $K_p$ minor. Thus if the lists
admit no colouring, such a graph exists by minimising from the empty
template.
\end{lemma}
\begin{proof}
Let $M$ be the graph induced by a minimally $k$-non-extendable set, with short-list set $A_0$ of size at most $p^{1.295}$.
Lemma~\ref{new:list-minimal-density} makes $M$ $k$-connected since
$28p>4k$. Suppose $M$ has no $K_p$ minor.

\paragraph{The initial lists.}
Since $\log p\geq598$, Corollary~\ref{koenig-five:short-lists}
applies up to order $p^{1.40}$. In particular we may allow $5.563p$
lists of length at least $11.30p$ if all the others have length at
least $16.5p$.

Let $(P_0,f_0,B_0)$ witness $k$-non-extendability of $V(M)$. After
deleting bans and colours on precoloured neighbours we have at least
$28p-3k>11.30p$ colours. Fewer than $k$ vertices have fewer than
$16.5p$ colours, as each needs more than $11.5p-|P_0|$ bans and the
total is below $k(2k-|P_0|)$. Thus $M$ has order $n>p^{1.40}$.
Its density exceeds $20p$ by summing degrees over vertices outside $P_0$
whose original lists have $42(p-1)$ colours, giving
$2e(M)\geq42(p-1)(n-2k-p^{1.295})-2k^2$.
Thus Corollary~\ref{hub:dense-connected} gives the joining property
for $k$ terminals and at most $p$ nonsingleton groups.

\paragraph{Twenty-three disjoint regions.}
Apply Theorem~\ref{pack:forest-packing} in $M$ with $45$ regions, setting $d:=\lceil2.852p\rceil$, $B:=\lceil5.6\cdot10^{11}v^2\rceil$, $J_0:=7.06\cdot10^{24}v^4$, and $D_{\mathrm{dist}}:=4.2\cdot10^{10}pv$.
A set $C\subseteq V(M)$ \defn{qualifies} when $d(M[C])>17.2p$ and there exist an allowed history of at most $J_0$ steps (with seed $Z_0$ and path families $\mathcal P_1,\mathcal P_2$) and an output $(X^+,Y^+,\mathcal L^*)$ of Proposition~\ref{research:joint-history} at scale $p$ with $b=42(p-1)$ and $\eta=0.2$ satisfying the path conditions, $(1+A_p(0.02))(2|X^+|+3J_0p+100p)<0.1p^{1.40}$, and $|\mathcal L^*(v)|>23.52p$ everywhere, such that $C\subseteq V(M)\setminus(X^+\cup Y^+)$ is minimally $d$-non-extendable for $\mathcal L^*$.

For Hypothesis~(1) of Theorem~\ref{pack:forest-packing}, Lemma~\ref{pack:pair-schedule} with $B$ classes gives a pair cover of width at most $2\lceil p/B\rceil<3.6\cdot10^{-12}p/v^2$ and step bound $45\binom B2<J_0$. Since $d(M[C])>17.2p>12.27p$ and $v\geq599>152$, Lemma~\ref{pack:woven-district} supplies the required districts of size at most $D_{\mathrm{dist}}$.

For Hypothesis~(2), consider any allowed history, including temporary Menger reservations of size at most $D_{\mathrm{seed}}:=2p\binom{44}{2}=1892p<2496p$. Then $|Z_0|\leq J_0(D_{\mathrm{dist}}+3p)+2496p$ and $|\mathcal P_1|+|\mathcal P_2|\leq3J_0p$. Write $A:=A_p(0.02)$ and $A':=A_p(0.2)$ at scale $p$. By Lemma~\ref{pack:history-decomposition} and~\eqref{pack:discarded-size},
\begin{align*}
 \max\{|X|,B_{\mathrm{hist}}\}&<10^{40}pv^5,\\
 \max\{|X^+|,B_{\mathrm{hist}}\}&\leq10^{40}pv^5+(1+A')(12p+12pA'+360p+p^{1.295}),\\
 (1+A)(2\max\{|X^+|,B_{\mathrm{hist}}\}&+3J_0p+100p)<0.1p^{1.40}
\end{align*}
by substitution at $v=599$ and monotonicity (Appendix~\ref{sec:verification}).
In particular, Proposition~\ref{research:joint-history} applies with $k_0=k$, $b=42(p-1)$, $q=16.5p$, $q_1=\lceil11.30p\rceil$, $\eta=0.2$, $N_{\mathrm{small}}=p^{1.40}$, $b_0=B_{\mathrm{hist}}$, and $S_0=A_0$ (using the list bounds verified in the initial lists, Corollary~\ref{koenig-five:short-lists} for~(2), Lemma~\ref{pack:history-decomposition} for~(3), and $p_M=(16.5p+p^{0.9})/(42(p-1)-1.4p)$ so $p_Mb<18p<60p$ and $<p^3$ reservation tests for~(4)).
This yields $X^+,Y^+$ covering the footprint and reserved set and uncolourable lists $\mathcal L^*$ on $V(M)\setminus(X^+\cup Y^+)$ satisfying
\[
 |\mathcal L^*(v)| > \Bigl(42-\frac{16.5\cdot42}{40.6}-1.4-0.001\Bigr)p > 23.52p
\]
everywhere, losing fewer than $0.2p$ forbidden colours from
the template for $M$ at each vertex and colours used on neighbours
in $X^+\cup Y^+$.

Choose a minimally $d$-non-extendable subset $C\subseteq V(M)\setminus(X^+\cup Y^+)$ for $\mathcal L^*$, with witnessing $d$-template $(P,f,B)$. Since $|\mathcal L^*(v)|>23.52p>4d$, Lemma~\ref{new:list-minimal-density} makes $M[C]$ $d$-connected (hence $2p$-connected).
If $|C|\leq p^{1.40}$, Lemma~\ref{new:prefix-elimination} at $d$
leaves uncolourable lists of size greater than
\[
 23.52p-2.5d>16.38p>\lceil15.83p\rceil,
\]
contrary to Proposition~\ref{koenig-five:small-list}.
Thus $|C|>p^{1.40}$.
Since $A_0\subseteq X^+$, every vertex of $C$ started with
$42(p-1)$ colours. Thus~\eqref{research:joint-neighbours} gives
the required lower bound in Lemma~\ref{hx:fresh-density-lemma}
with $Z=X^+\cup Y^+$.
By Lemma~\ref{pack:averaged-incidences} ($T=\varnothing$, $A_p(0.02)(2|X^+|+3J_0p)<0.1p^{1.40}<|C|$) and Lemma~\ref{hx:fresh-density-lemma} ($q=42(p-1)$, $\eta=0.2$, $(400p^2+|C|)/|C|<0.001p$),
\[
 1.9475\,d(M[C])>42(p-1)-(6.12+0.2+1.01\cdot0.0525+0.001)p>42(p-1)-6.375p>1.9475\cdot17.2p.
\]
Hence $C$ qualifies. Theorem~\ref{pack:forest-packing} produces $45$ regions whose intersection graph is a forest, giving $23$ pairwise disjoint qualifying regions $R_1,\ldots,R_{23}$.

\paragraph{Routing and core induction.}
Put $H_0:=\lfloor9p/16\rfloor$ and $m:=5p+H_0=k$. Since $M$ is $k$-connected and $2(m-d)\leq k$, Lemma~\ref{aff31:central} (with $N=23, r=11, z_{\mathrm{cut}}=k-d, \kappa_{\mathrm{amb}}=k$) selects a hub region $R_a$. Since $d(M[R_a])>17.2p>3.06352k$, Corollary~\ref{research:sdependent-prescribed-hub} supplies a joining set $U\subseteq R_a$ of size at least $k$ realising every partition of at most $k$ terminals with at most $p$ nonsingleton parts. Assign the $22$ sets $A_i,b_i,D_i$ of Lemma~\ref{plane40:loads} (at scale $p$) to the $22$ non-hub regions $Q_i:=R_i$ ($i\ne a$). By Lemma~\ref{plane40:loads}, $0.241p<b_i<0.268p$ and $m-d\leq z_{\mathrm{cut}}$, so $(M,(R_j),a,U,(Q_i),(b_i))$ is a routing configuration with parameters $(m,d,k-d,k)$.
Lemma~\ref{aff31:routing} gives an acyclic integral value-$k$ flow with entry/exit sets $X_i,Y_i\subseteq R_i$ satisfying $|X_i|+b_i=|Y_i|\leq d$.

For each non-hub region $R_i$, Lemma~\ref{research:list-transit-core} (using $34(p_*-1)$-choosability at $p_*$) supplies a $b_i$-connected core $C_i\subseteq R_i\setminus X_i$ containing a $K_{p_*}$ minor together with a mixed system in $M[R_i]$ from $X_i$ and $b_i$ ports in $C_i$ onto $Y_i$.
Since $(0.402-45/112)p=3p/14000>100$, we have
$\lceil45p/112\rceil+100\leq p_*$. Hence Lemma~\ref{plane40:loads}
roots each $D_i$ at the ports of $C_i$. Lemma~\ref{aff31:clean-fan} supplies $k$ disjoint connectors to $U$, and joining the five or six targets of each label in $[p]$ inside $U$ builds a $K_p$-model in $M$, a contradiction.
Finally, if the original lists admit no colouring, then the whole
vertex set is $k$-non-extendable, witnessed by the empty template.
A minimally $k$-non-extendable set therefore exists.
\end{proof}

\section{Four occurrences per label}\label{sec:four}
This section prepares the regional packing and routing construction
shared by both main proofs.
It reduces each main proof to constructing a model inside a single region.
We use $h$ again for the order of the excluded minor. Put
\[
 u=\log h>152,\quad d=\lceil2.154h\rceil,\quad
 p=\lceil0.539h\rceil,\quad B_0=\lceil5.6\cdot10^{11}u^2\rceil .
\]
Thus $p$ is the order of a smaller minor that suffices to make a
line model. The letter $d$ without an argument denotes a connectivity
parameter, whereas $d(G)$ denotes density.

\subsection{The common packing and routing steps}
Apply Theorem~\ref{pack:forest-packing} with $27$ regions. For qualification we require $d$-connectivity, a
subgraph of density at least $12.27h$, and the history and list
data specified in the application. Use Lemma~\ref{pack:pair-schedule}
with $B_0$ classes. Apply Lemma~\ref{pack:woven-district} inside $G[C]$ with
$W$ the set of tips to obtain a district of order at most
$4.2\cdot10^{10}hu$. There are at most $27\binom{B_0}2$ steps.
The only remaining hypothesis is that we can always find a fresh
qualifying region. Once this is proved, we obtain fourteen disjoint
regions.

\begin{lemma}\label{four:assembly}
Let $h$ be an integer with $\log h>152$, and put $d:=\lceil2.154h\rceil$.
Let $M$ be a $4h$-connected $K_h$-minor-free graph that
realises every partition of at most $4h$ terminals with at most $h$
nonsingleton parts. Suppose that $M$ has fourteen disjoint
$d$-connected regions $R_i$, each containing a subgraph of density
at least $12.27h$. Put $Q_i=R_i$ in the routing construction.
Then we can assign the lines of Lemma~\ref{plane:four}
and choose transit systems with the following properties.
\begin{enumerate}[label=(\roman*)]
\item For a line of load $a$, the system in $Q_i$ is a shortest
system of $|X_i|$ disjoint $X_i$--$Y_i$ paths with
$|X_i|+a=|Y_i|\leq d$.
\item Its vertex set $W$ induces a $2(h-1)$-colourable and
$\lceil2.848h\rceil$-choosable graph.
\item For at least one line, $Q_i\setminus W$ contains no
$a$-connected induced subgraph adequate for the graph of that line.
\end{enumerate}
\end{lemma}
\begin{proof}
Each region has more than $4h$ vertices by the density assumption.
Choose the hub by Lemma~\ref{aff31:central} with $N=14,r=6$,
$z_{\rm cut}=2h$ and $\kappa_{\rm amb}=4h$.
Corollary~\ref{research:sdependent-prescribed-hub} gives its joining
set $U$ since $3.06352(4h)<12.27h$. Assign the lines in any order.
Their six smallest loads sum to more than $4h-d$. Thus
Lemma~\ref{aff31:routing} applies with $m=4h$. Choose the shortest
systems by Menger's theorem in the $Q_i$.

For the list bound use Lemmas~\ref{path:density} and
\ref{research:ambient-list-order} with $y=2h$, since
$|X_i|+h\leq d-a+h<2.848h$. The case of no paths is immediate.
For the colouring bound, continue each transit path to the hub by
following the positive flow from its exit, taking the chosen transit
path at each later entry. These continuations are disjoint by unit
capacities and disjointness of the transit systems. Acyclicity
prevents a return to the original region's centre. Hence
Lemma~\ref{aff31:ports} below applies to the induced paths of the
shortest system.

If (iii) fails, choose an adequate core in every $Q_i\setminus W$.
Since the core has at least $a$ vertices, Lemma~\ref{path:relative-augmentation}
inside $Q_i$ adds $a$ starts in the core and makes every path avoid the rest of the core.
Lemma~\ref{aff31:clean-fan} and the final step of
Section~\ref{sec:affine-routing} now produce a $K_h$ minor.
\end{proof}

\begin{lemma}\label{aff31:ports}
Let $h\geq2$ and $m\geq1$ be integers.
Let $G$ be a $K_h$-minor-free graph, and let
$U\subseteq V(G)$ have at least $m$ vertices.
Suppose every partition of at most $m$ vertices of $U$ with at most
$h$ nonsingleton parts is realised in $G[U]$.
Let $\mathcal P$ be a family of at most $m$ pairwise disjoint induced
paths in $G-U$. Suppose one end of each path has a continuation to $U$.
The continuations are required to be pairwise disjoint.
Each continuation meets the path union only at its own initial end
and meets $U$ only at its last vertex.
Then the graph induced by the path union is $2(h-1)$-colourable.
\end{lemma}
\begin{proof}
Form the graph $J$ on $\mathcal P$ in which two paths are adjacent
if an edge of $G$ joins them. If $\chi(J)\geq h$, take $h$
pairwise adjacent colour classes as in the proof of
Lemma~\ref{research:ambient-list-order}. Group their terminals in $U$
by class. There are at most $m$ terminals, so we can join these
groups by disjoint connected sets in $G[U]$. Extend each set along
the corresponding continuations and paths. The contact assumptions
keep these sets disjoint, and the edges between classes make them
a $K_h$-model, a contradiction.

Thus $\chi(J)\leq h-1$. Give each class its own pair of colours
and alternate them along each path in the class. This works since
the paths are induced and paths in the same class are nonadjacent.
\end{proof}

\section{The list colouring theorem}\label{sec:list34}
In the large range we give a larger reserve to vertices with
many neighbours already accounted for or many bans. We also
set aside their neighbours that could lose too many colours.
This lets us use the same small-graph lemma as in the ordinary
colouring proof.

\begin{theorem}\label{list:main}
For every integer $h\geq1$, every $K_h$-minor-free graph is $34(h-1)$-choosable.
\end{theorem}
\begin{proof}
We use strong induction on $h$. We will need the induction hypothesis
only at the very end, when applying Lemma~\ref{mixed}.
Let $G$ be a $K_h$-minor-free graph with an uncolourable list assignment of size $b:=34(h-1)$ at every vertex.
By Corollary~\ref{research:list-finite800}(ii), $u:=\log h>190$.

\paragraph{Choosing a highly connected subgraph.}
The empty template witnesses $4h$-non-extendability of $V(G)$. Choose an
inclusion-minimal vertex set with this property and let $M$ be
the graph induced by that set.
The graph $M$ is $4h$-connected by
Lemma~\ref{new:list-minimal-density}.
Put $\gamma=1.925$ for $u\leq801$ and
$\gamma=1.25$ otherwise. In both ranges, sets of at most $h^\gamma$ vertices
are $\lceil15.83h\rceil$-choosable. In the first range, the $50$ row
of Proposition~\ref{finite800:density} gives a vertex of degree less
than $50h$ in every nonempty subgraph. Removing such vertices in
turn gives the ordering required by Lemma~\ref{small}.
In the second range use Proposition~\ref{koenig-five:small-list}.
Lemma~\ref{new:prefix-elimination} at $4h$ leaves
uncolourable lists of size greater than $b-10h>\lceil15.83h\rceil$.
Hence $v(M)>h^\gamma$ and $d(M)>b/2-4bh/v(M)>16h$.
Corollary~\ref{hub:dense-connected} and
Lemma~\ref{research:ambient-list-order} give the ambient joining and small-set
bounds there with $4h$ terminals.

\paragraph{Fresh regions.}
We apply the common packing argument of Section~\ref{sec:four}.
For each history, Lemma~\ref{pack:history-decomposition} and~\eqref{pack:discarded-size} with $D=4.2\cdot10^{10}hu$ and at most $27\binom{B_0}2<4.24\cdot10^{24}u^4$ steps give $I<2.1\cdot10^{25}hu^4$ shortened paths, $B_{\mathrm{hist}}=300A_h(0.006)I$, and
\begin{gather*}
 W_0:=\max\{|X|,B_{\mathrm{hist}}\}+\kappa_4(h)<10^{42}hu^5,\\
 (1+A_h(0.01))(2W_0+I+100h)<L':=10^{56}hu^6<h^\gamma,
\end{gather*}
where $\kappa_4(h):=(1+A_h(10^{-5}))(8h+8hA_h(10^{-5})+32h\cdot10^5)$ (verified at $u=190$ and $u=801$ in Appendix~\ref{sec:verification}).
In Proposition~\ref{research:joint-history}, take $k_0=4h$, $b=34(h-1)$, $q=15.83h$, $q_1=q_0$, $\eta=10^{-5}$, $N_{\mathrm{small}}=h^\gamma$, $b_0=B_{\mathrm{hist}}$, and $S_0=\varnothing$.
Hypotheses~(1)--(4) hold since $b-12h>21h>q_0$, Lemma~\ref{small} or Proposition~\ref{koenig-five:small-list} supplies~(2), Lemma~\ref{pack:history-decomposition} supplies~(3), $(1+A_h(0.02))W_0<(1+A_h(0.01))W_0<L'<h^\gamma$, $(6.06h+2)h^\gamma<h^3$, and $p_Mb<17h<60h$.
Proposition~\ref{research:joint-history} yields $X^+,Y^+$ covering the footprint and reserved set (with $\max\{|X^+|,B_{\mathrm{hist}}\}\leq W_0$) and uncolourable lists $\mathcal L^*$ on $V(M)\setminus(X^+\cup Y^+)$ losing fewer than $10^{-5}h$ forbidden colours from the template
for $M$ at each vertex and colours used on neighbours in $X^+\cup Y^+$, with
\[
 |\mathcal L^*(v)| > b-\frac{(15.83h+h^{0.9})b}{b-1.00002h}-1.00002h-h^{0.9}>16.68h
\]
everywhere.

Minimise directly at $d=\lceil2.154h\rceil$ to obtain a $d$-connected region $R$.
If $|R|\leq L'$ and $M[R]$ has no subgraph
of density at least $12.27h$, the ordering in Lemma~\ref{small} exists
by degeneracy. Use that lemma on the lists after deleting the
precolouring and bans, since their lengths exceed $16.68h-3d>\lceil9.15h\rceil$.
For larger regions use Lemmas~\ref{pack:averaged-incidences} and~\ref{hx:fresh-density-lemma} with $Z=X^+\cup Y^+$, counting the forbidden colours from the
template for $M$ separately. The density exceeds $12.27h$ since
$34-6.06-0.001-1.01(0.0525)>1.9475(12.27)$.
This verifies the fresh-region hypothesis, taking the history data
$X^+,Y^+$ and the regional witness as part of the regional property.

Thus we have fourteen disjoint regions. Each has order at least
$4h$ since every region contains a subgraph of density at least $12.27h$.
Apply Lemma~\ref{four:assembly}. Fix the line
in part (iii), of load $a$, and let $W$ be the union of its transit paths.
Let $R$ be its region, $(P,f,B)$ the regional witness and $H=X^+\cup Y^+$.

Apply the prefix argument of Lemma~\ref{new:prefix-elimination}
at $d$ to enlarge $P$ to $P^*$, extending $f$ greedily. This is
possible since $16.68h>4d$. We have $|P^*|<2.5d$ and
\[
 |P^*|+|B(v)|<2.5d<5.386h\qquad(v\in R\setminus P^*).
\]
Delete the bans and the colours of neighbours in $P^*$.
We keep the original paths when counting incidences, even if some
vertices of $W$ are now coloured.

\paragraph{The finite range.}
Suppose $u\leq801$. Colour $W\setminus P^*$ directly by
Lemma~\ref{four:assembly}(ii), since its lists exceed
$(16.68-5.386)h$. By Lemma~\ref{path:geodesic} each vertex off
$W$ has at most $3(d-a)<5.541h$ neighbours on the paths.
After deleting their colours the lists still exceed $5.753h$.
They are uncolourable since a colouring would respect the original template.

Minimise at $a$ by Lemma~\ref{new:list-minimal-density}, obtaining
an $a$-connected core $C$. It is not adequate by our choice of line,
so it has no $K_p$ minor by Lemma~\ref{plane:four}.
Clear the second template as above, losing fewer than $2.5a<0.77h$
colours per surviving vertex. Take an induced critical obstruction
to the remaining lists. Its order exceeds $L'$, since $L'<p^{1.925}$,
$151<\log p\leq801$ and the lists exceed
$4.98h>\lceil9.15p\rceil$, so Lemma~\ref{small} applies at smaller orders.
Here the core has no $K_p$ minor, so the $50$ row of
Proposition~\ref{finite800:density} applied to each nonempty subgraph
again gives the ordering, now with fewer than $50p$ later neighbours.
In the subgraph on the region and its history, add the transit paths
to the first path family. Apply Lemma~\ref{pack:averaged-incidences}
to the obstruction with auxiliary set $P^*\setminus W$ together with
the second precoloured set and its prefix, fewer than $7h$ vertices
in all. The two original ban sums total at most $2d^2+2a^2$.
Thus the average list length exceeds $(34-6.062)h$, counting also
the forbidden colours from the template for $M$.
By criticality, each vertex of the obstruction $J$ has degree in
$J$ at least the length of its list. Summing gives
\[
 2d(J)>(34-6.062)h=27.938h>50p,
\]
since $p<0.540h$. This contradicts Proposition~\ref{finite800:density}. (Note that the range $u\leq801$ does not invoke Lemma~\ref{mixed}.)

\paragraph{The large range.}
Suppose $u>801$. Put $F=R\setminus(P^*\cup W)$.
Let $D$ consist of the vertices $v\in F$ with
\[
 |N(v)\cap(H\cup P^*\cup W)|\geq6.06h
 \quad\text{or}\quad |B(v)|\geq0.001h.
\]
As above, include the transit paths in the first family and use
$P^*\setminus W$ as the auxiliary set in
Lemma~\ref{pack:averaged-incidences}. Counting the bans separately gives
\[
 |D|\leq A_h(0.01)(2W_0+I+100h+d)+2d^2/(0.001h)<L'.
\]
Enlarge $D$ to $E$ by adding every vertex of $F\setminus D$ with
at least $2h$ neighbours in $D$. By Lemma~\ref{del:incidence},
\[
 |E|\leq(1+A_h(1))L'<L''=10^{65}hu^7<a^{1.25}.
\]
For $v\in F\setminus D$ put $z=|N(v)\cap(W\setminus P^*)|$.
At most $6.06h-z$ colours were lost to neighbours in $H\cup P^*$.
Allowing also for the forbidden colours from the templates for
$M$ and $R$, the list at $v$
still has more than $(34-6.06-0.002)h+z=27.938h+z$ colours.

We partition the colours into three reserves $\mathcal U$, $\mathcal V$ and $\mathcal Z$.
We use $\mathcal U$ on the uncoloured path vertices adjacent to $E$ and save $\mathcal V$ for $E$.
Among vertices of $E$, only those in $D$ may also use $\mathcal Z$, because their lists may be shorter.
Each vertex outside $E$ in $F$ has fewer than $2h$ neighbours in $D$.

Assign each colour independently to $\mathcal U,\mathcal V,\mathcal Z$
with probabilities $0.28,0.29,0.43$, respectively.
Test the sizes of $\mathcal U,\mathcal V,\mathcal V\cup\mathcal Z$
and $\mathcal U\cup\mathcal Z$ in the remaining lists to within
$h^{0.9}$ on $E$, its neighbours in $W\setminus P^*$, and vertices
of $F\setminus E$ with at least $2h$ neighbours in $E$.
Lemma~\ref{pre:simultaneous-reservation} applies by
Lemmas~\ref{path:geodesic} and~\ref{del:incidence}, since
$4(1+3d+A_h(1))|E|<h^3$.

Colour $W\setminus P^*$ using only $\mathcal U$ at neighbours of $E$.
This is possible by Lemma~\ref{four:assembly}(ii), since
$0.28(16.68-5.386)h-h^{0.9}>2.848h$.
Delete colours used on actual neighbours in $W\setminus P^*$.
On $D$ reserve $\mathcal V\cup\mathcal Z$, and on $E\setminus D$
reserve $\mathcal V$. These colours are untouched by the paths.
Outside $E$ the lists exceed $(34-6.06-0.002)h=27.938h$.

Again the lists are uncolourable. Minimise at $a$ and clear the
second template as in the finite range. Even on $E$ the reserves
exceed $4a$ before this step, since after allowing for the loss of
$0.77h$ they still have more than
\[
 \bigl(\min\{0.72(16.68-5.386),\,0.29\cdot27.938\}-0.771\bigr)h
 >7.33h>23.4a
\]
colours, using $h^{0.9}<0.001h$. The core is not adequate by our
choice of line. As $|E|<a^{1.25}$, Lemma~\ref{root} colours the
surviving vertices of $E$ from their reserves.

Untested vertices outside $E$ retain more than
$(27.93-0.77-2)h>42(p-1)$ colours.
At a tested vertex $v$ outside $E$, count only the proportion $0.71$
in $\mathcal U\cup\mathcal Z$. Apart from the second template, only
neighbours in $W\setminus P^*$ or $D$ can use these colours.
Since $z\leq6.06h$, we retain more than
\[
 0.71(27.938h+z)-z-2h-0.771h
 \geq(0.71\cdot27.938-0.29\cdot6.06-2-0.771)h>15.30h>28p.
\]
There are at most $A_h(1)L''<p^{1.295}$ such vertices.

Trim the lists to these two lengths. Recall that $p=\lceil0.539h\rceil$
and put $p_*:=\lceil0.402p\rceil$. Since $p_*<p<h$, the induction
hypothesis gives $34(p_*-1)$-choosability for every $K_{p_*}$-minor-free
graph. Thus Lemma~\ref{mixed} applies at $p$, since
$\log p\geq801+\log(0.539)>800$. The core has no $K_p$ minor, so
the lemma colours the rest, contradicting non-extendability.
\end{proof}

\section{The colouring theorem}\label{sec:colouring-theorem}
This section proves the $30(h-1)$-colourability bound using the
four-occurrence construction.
A common palette permits two steps that are unavailable for general lists.
We can reserve the same colours throughout a region.
We can also permute colour names on either side of a separator.

\begin{lemma}\label{hx:ambient-connectivity}
Let $h\geq10$ be an integer, put $b:=30(h-1)$, and let $G$ be a
minor-minimal $K_h$-minor-free graph that is not $b$-colourable.
Then $G$ is $4h$-connected and realises every partition of at most $4h$
terminals with at most $h$ nonsingleton parts.
\end{lemma}
\begin{proof}
By minor-minimality, $G$ is connected, every proper minor of $G$ is
$b$-colourable, and $\delta(G)\geq b$.
Put $\defmath{m_0}:=4h$ and $\defmath{\lambda}:=12h+10$, so that
$2\lambda=24h+20\leq b$ (since $h\geq10$).
Suppose for a contradiction that a minimum vertex cut $Z$ of $G$ has size
less than $m_0$. Note that $v(G)>b\geq m_0$. Let $A$ be the vertex
set of a component of $G-Z$, and put $H=G[A\cup Z]$. Because every vertex of $A$ has degree at
least $b$ in $G$ and at least one edge joins $A$ to $Z$,
\[
 \rho_H(A)\geq\frac{b|A|}{2}
     >\lambda|A|=\lambda\bigl(v(H)-|Z|\bigr).
\]
A smaller rooted separation of $(H,Z)$ would yield a smaller cut of $G$,
so $(H,Z)$ is $\lambda$-massed.
The same argument applies to the complementary side of $Z$.

Fix an optimal colouring of $G[Z]$.
Every two distinct colour classes are adjacent, since otherwise the
classes could be merged.
If the colouring uses at least $h$ colours, realising $h$ classes on one
side via Lemma~\ref{hx:mass} (leaving any remaining terminals as
singletons) yields a $K_h$ minor.
Otherwise realise every colour class on each side.
Contract the realising trees on one side and delete the remaining
vertices in that side outside $Z$.
The resulting proper minor has a $b$-colouring, which induces a colouring
of the opposite side that is constant on each class of $Z$.
Repeat this construction with the sides exchanged.
Distinct classes of $Z$ receive distinct colours in both colourings,
because every two classes are adjacent in $G[Z]$.
We can therefore permute colour names to make the colourings agree on $Z$.
Their union is a $b$-colouring of $G$, a contradiction.
Hence $G$ is $m_0$-connected.
Since
$\delta(G)\geq b\geq 6m_0+20=2\lambda$, we have
$e(G)\geq\lambda v(G)>\binom{m_0}2+\lambda(v(G)-m_0)$,
as $\lambda m_0>\binom{m_0}2$.
Thus Corollary~\ref{hub:dense-connected} (with $m=m_0$ and $a=h$) gives the
joining property.
\end{proof}

\begin{theorem}\label{hx:main}
For every integer $h\geq1$, every $K_h$-minor-free graph is $30(h-1)$-colourable.
\end{theorem}
\begin{proof}
By Corollary~\ref{research:list-finite800}(i) we may take $u>152$.
Choose a minor-minimal counterexample $G$ and put $c=30$,
$b=c(h-1)$. Lemma~\ref{hx:ambient-connectivity} supplies the
ambient hypotheses of Lemma~\ref{four:assembly}. Use the packing
of Section~\ref{sec:four} and put
$L=4\cdot10^{35}hu^5A_h(0.008)$.
\paragraph{Fresh regions.}
For every allowed history take $X$ to be just its seed, including
temporary reservations, and $Y$ the remaining footprint. The number
of steps is at most $27\binom{B_0}2<4.24\cdot10^{24}u^4$. Hence
\[
 |X|<1.79\cdot10^{35}hu^5,\quad I<1.28\cdot10^{25}hu^4,\quad
 A_h(0.008)(2|X|+I+100h)<L<p^{1.925},
\]
where $I$ counts shortened paths. The last comparison holds at $152$
and improves thereafter.

The history is $q=\lceil15.83h\rceil$-colourable.
Otherwise let $J$ be a list-critical obstruction to the common $q$ colours on the history.
If $v(J)\leq L$ and $u\leq802$, Lemma~\ref{small} applies using degeneracy and the relevant rows of Proposition~\ref{finite800:density}.
If $v(J)\leq L$ and $u>802$, Proposition~\ref{koenig-five:small-list} applies since $L<h^{1.25}$.
Thus $v(J)>L$.
The part $T$ of $J$ in
$Y$ has size $n>L-|X|$. Here $B_{\rm hist}=300A_h(0.006)I$.
For $u\geq152$ we have $300A_h(0.006)\leq10^{16}u$
and $A_h(0.008)\geq10^{13}$, so
\[
 B_{\rm hist}<1.28\cdot10^{41}hu^5<L-|X|.
\]
The internal estimate~\eqref{pack:history-density} applies with
$Y$ equal to the footprint minus the seed. Thus $e(G[T])\leq7.56hn$.
Since $n>A_h(0.008)|X|$, Lemma~\ref{del:incidence} bounds the edges
from $T$ to the rest of the obstruction by $1.008hn$.
Lemma~\ref{hx:boundary} now contradicts criticality, since
\[
 (2-0.0525)7.56+1.008+1.01(0.0525)+1/h
 =15.784125+1/h<15.83.
\]

Colour the history from $q$ of the $b$ colours and delete only colours
used on neighbours. The exterior lists are uncolourable and contain
the unused palette $K$ of size $b-q>14.169h>4d$. Minimise at $d$.
By Lemma~\ref{new:list-minimal-density} the resulting region $R$ is
$d$-connected. Fix a witnessing template $(P,f,B_1)$ and put
$x=(2d-|P|)/h$. Thus $0<x<4.309$ and $\sum_v |B_1(v)|<dxh$.

\paragraph{Repairing a colouring.}
We will use the following observation three times. Suppose we have
partitioned a subset of $R\setminus P$ into at most $9.82h$ independent
sets. We can colour these vertices from $D:=K\setminus f(P)$
avoiding their bans, so that any $k$ of the sets together use at
most $k+0.22xh$ colours.

Indeed $|D|\geq(9.86+x)h$. Give the sets distinct colours in
$D$ and rotate the colours cyclically through $D$. Each vertex sees
each colour once, so the average number of vertices receiving a
banned colour is less than $dxh/|D|<0.22xh$. Choose a rotation with
fewer than $0.22xh$ such vertices. Split each of them off as a
singleton, discarding empty sets. Any $k$ original sets now give
at most $k+0.22xh$ pieces.

Give the pieces distinct colours from $D$, each allowed throughout
its piece. Indeed, if Hall's condition fails, some family of pieces
has fewer available colours in total than pieces. It contains a new
singleton, since the old pieces still admit their rotated colours.
Thus the family has more than $|D|-d>7.7h$ pieces and misses more
than $|D|-(9.82+0.22x)h\geq(0.04+0.78x)h$ colours.
Each missing colour is banned somewhere in every piece of the family.
This gives more than $7.7(0.04+0.78x)h^2>dxh$ bans, a contradiction.

\paragraph{Density of the region.}
If $|R|\leq L$ and every subgraph has density below $12.27h$,
a degeneracy ordering and Lemma~\ref{small} give a $\lceil9.15h\rceil$-colouring
of $R\setminus P$. Repairing it extends $f$ and respects the template,
a contradiction. If $|R|>L$, Lemmas~\ref{pack:averaged-incidences}
and~\ref{hx:fresh-density-lemma} give
\[
 1.9475d(G[R])>b-(6.048+1.01(0.0525)+0.00001)h>1.9475(12.27)h.
\]
This verifies the fresh-region hypothesis, taking existence of the
history data and minimal set as part of the regional property.

Fix the line supplied by Lemma~\ref{four:assembly}(iii), with
load $a$ and transit union $W$. Use $P,f,B_1,x,K$ for the data
of its region $Q_i$.
Recall that no $a$-connected induced subgraph of $Q_i\setminus W$
can contain a $K_p$ minor. We derive a contradiction in two ranges.

\paragraph{When $152<u\leq600$.}
We need only a modest lower bound on the shortest list, because
Proposition~\ref{finite800:density} is still available at $p$.
By Lemma~\ref{four:assembly}(ii), $W\setminus P$ has a
$2(h-1)$-colouring. Repair it as above. It now uses fewer than
$(2+0.22x)h$ colours.

\paragraph{The core.}
Delete bans and colours used on neighbours in $P\cup W$, retaining
all other colours. The remaining lists are uncolourable. Since at least $(9.86+x)h$
colours of $K$ are unused on $P$, each list has more than
\[
 (9.86+x)h-(2+0.22x)h-d>5.705h>4a
\]
colours. Minimise at $a$ to obtain an $a$-connected core $C$ with
witness $(P',f',B_2)$. Clear this template by the greedy prefix
in Lemma~\ref{new:prefix-elimination}. Delete the new bans and
colours used on neighbours in $P'$ or the prefix. Each surviving
vertex loses fewer than $2.5a<0.77h$ colours. Thus the remaining
lists are uncolourable and have more than
$4.935h>\lceil9.15p\rceil$ colours, since $p<0.539001h$.

For every set $J$ of more than $L$ remaining vertices, the sum
of the list lengths on $J$ exceeds
\begin{equation}\label{average}
 (b-6.048h)|J|-2d^2-2a^2.
\end{equation}
In the subgraph induced by the history and $Q_i$, add the transit
paths to the first family in Lemma~\ref{pack:averaged-incidences} and use as auxiliary set
$(P\setminus W)\cup P'$ together with the greedy prefix.
Here $P'$ and the prefix together have fewer than $0.77h$ vertices.
Lemmas~\ref{path:geodesic} and~\ref{pack:history-three-neighbours} give the three-neighbour condition. Apply
Lemma~\ref{pack:averaged-incidences} at $0.008$ and charge the two ban sums.
Here we use that a precoloured vertex removes its colour only from
the lists of its neighbours.

Take a critical induced subgraph $J$ for these lists.
Since $G[C]$ is $a$-connected, the choice of the line implies that
$G[C]$, and hence $J$, is $K_p$-minor-free.
If $|J|\leq L<p^{1.925}$,
Lemma~\ref{small} applies at $p$ by the $50$ row and
degeneracy. Otherwise Lemma~\ref{hx:boundary} with empty boundary at $h$
and~\eqref{average} give
\[
 1.9475d(J)>(c-6.103)h>
 1.9475\,Cp/2,\qquad
 C=45.
\]
This contradicts the $45$ row of Proposition~\ref{finite800:density}.

\paragraph{When $u>600$.}
Here we need to keep many colours on most vertices. We will colour
the transit paths together with the exceptional vertices. Note
that $L<a^{1.25}$ by substitution at $u=600$.
Let $E$ comprise the vertices outside $P\cup W$ in $Q_i$
having at least $6.048h$ neighbours in the history together with
$P\cup W$, or at least $0.001h$ bans. Then $|E|\leq L$ by
Lemma~\ref{pack:averaged-incidences} as in the proof of~\eqref{average}, adjoining the transit paths to the first family,
working on the history together with $Q_i$, using $P\setminus W$ as auxiliary set and adding $2d^2/(0.001h)$
for the bans. By Lemma~\ref{root} and Theorem~\ref{pre:nguyen} (Nguyen),
\[
 \chi(G[E])\leq\lceil23.4a\rceil+2a<7.82h .
\]
Indeed, otherwise Theorem~\ref{pre:nguyen} with $k=a$ gives an
$a$-connected induced subgraph $J$ of $G[E]$ with
$\chi(J)>\lceil23.4a\rceil$. Since $E\subseteq Q_i\setminus W$,
Lemma~\ref{four:assembly}(iii) shows that $J$ is not adequate for
the graph of the chosen line. As $v(J)\leq|E|\leq L<a^{1.25}$,
Lemma~\ref{root} with $C=J$ makes $J$ $\lceil23.4a\rceil$-choosable,
a contradiction.

\paragraph{Colour the two sets together.}
Give $E$ and $W\setminus P$ disjoint sets of colour classes,
at most $9.82h$ in all. Repair this colouring as above.
The vertices of $E$ use at most
\[
 7.82h+0.22xh<8.77h
\]
colours. Remove the bans and the colours of actual neighbours in
$P\cup W\cup E$. The remaining lists are uncolourable. Before charging
$E$ they have length greater than $23.94h$, so all have more than
$28p$ colours and those with fewer than $1.25h$ neighbours in $E$
have more than $42(p-1)$. Lemma~\ref{del:incidence} bounds the exceptions by
$A_h(0.25)L<p^{1.295}$ (check at $u=600$).
Trim to $28p$ colours at the exceptional vertices and $42(p-1)$
elsewhere. The lists remain uncolourable. Since $\log p>599$, we may apply Lemma~\ref{mixed},
using Theorem~\ref{list:main} at $p_*=\lceil0.402p\rceil$.
The lemma gives a $k$-connected induced subgraph containing
a $K_p$ minor, where $k=5p+\lfloor9p/16\rfloor>a$.
This is an adequate core for the chosen line, contradicting
Lemma~\ref{four:assembly}(iii).
\end{proof}

Taking $h=\had(G)+1$ in Theorems~\ref{hx:main} and~\ref{list:main}
proves Theorems~\ref{thm:ordinary-main} and~\ref{thm:list-main}.

\AddToHook{env/thebibliography/begin}{\small}
\phantomsection
\addcontentsline{toc}{section}{References}
\providecommand{\noopsort}[1]{}
\providecommand{\bysame}{\leavevmode\hbox to3em{\hrulefill}\thinspace}
\providecommand{\MR}{\relax\ifhmode\unskip\space\fi MR }
\providecommand{\MRhref}[2]{%
  \href{http://www.ams.org/mathscinet-getitem?mr=#1}{#2}
}
\providecommand{\href}[2]{#2}

\appendix
\section{Numerical verification}\label{sec:verification}

This appendix explains how to reproduce the numerical comparisons used in the proof.
The accompanying script checks the comparisons by rational arithmetic and explicit bounds on exponential functions.

\paragraph{The finite density calculation.}
Here are reproducible instructions for checking the interval covers
in Proposition~\ref{finite800:density}. The calculations use only integer
arithmetic, including comparisons of fractions by cross multiplication.
For each triple $(C_{\rm eff},v_0,S_0)$ set
$K=\lfloor5000 C_{\rm eff}\rfloor$, $s=10^4S_0$, $k_0=K-10$.
Use the intervals
$[k_0-s,K]$ in case $\mathrm S$ and $[k_0,2K]$ in case $\mathrm R$.
For each integer $8\leq b\leq\lfloor C_{\rm eff}\rfloor$
let $a_b$ be the least positive integer such that
\[
 200 b^2 a_b^b\geq101 C_{\rm eff}(27183/10000)^{v_0}.
\]
For a proposed interval $[l,u]$ set $z=k_0$ in case $\mathrm R$
and $z=\lfloor u(1-s/l)\rfloor$ in case $\mathrm S$. Put $p=z/u$. If $p\geq1/2$, one possible bound is
$D=4(1-p)(2(1-p))^{b-2}$. In case $\mathrm R$ also use
$D=2(1-p)(1-(s-10)/u)^{b-1}/(p-(s-10)/u)$ whenever
$(b-1)(p-s/l)>1$. If neither bound applies, the test fails.
Otherwise take the least available bound for $D$.
A test passes if $10^4b<l$ and
\[
 \frac{10^4 b}{l}+a_b(1-p)^b+D+\frac4{a_b}
       +\frac1{40000}+\frac1{1000}<1 .
\]
The other row inequality follows from the definition of $a_b$.
The following pseudocode gives the last column of the proposition.
The script \path{hadwiger-30-check.py} in the repository linked in
Appendix~\ref{sec:lean} implements these tests with rational arithmetic.
The script reads \path{NUMERICAL-DATA.json} from the same directory.
\begin{quote}\small
Start the count at zero. For each of the two cases set $l$ to
the left endpoint and $R$ to the right endpoint.\\
\hspace*{1em}While $l<R$, set $w=l$.\\
\hspace*{2em}For each allowed $b$ with $10^4b<l$, do the following.\\
\hspace*{3em}If $w=R$, exit the inner loop. Skip $b$ if $[l,w+1]$ fails.\\
\hspace*{3em}Set $i=w+1$, $j=R+1$.\\
\hspace*{3em}While $j>i+1$, set $u=\lfloor(i+j)/2\rfloor$.\\
\hspace*{4em}If $[l,u]$ passes for $b$, put $i=u$. Otherwise put $j=u$.\\
\hspace*{3em}If $i>w$, check $[l,i]$ and put $w=i$.\\
\hspace*{2em}Check $w>l$, increase the count by one and set $l=w$.
\end{quote}
Each accepted interval is checked at its actual endpoints. Thus
correctness requires only that the algorithm reaches the right
endpoint, regardless of whether it finds the longest possible intervals.

\paragraph{Bounds involving exponentials.}
For the transition window in Corollary~\ref{research:list-finite800},
use $1/h<1/40000$ in the displayed comparison. In Lemma~\ref{small}
use $e^{0.2}<1.22141$, $T_{40}(3.2928)>26.91$ and $T_{40}(11.325)>82800$.
For inequalities of the form $P(u)<e^{cu}$ with $P$ a polynomial of
degree $k$ with nonnegative coefficients, it suffices to check the
lower endpoint $u_0$ if $cu_0>k$. Indeed $P(u)e^{-cu}$ then decreases.
We use $T_{400}(cu_0)$ as a lower bound when $cu_0\leq300$.

For Lemma~\ref{sg:stage-core}, use
$e^{10/17}\leq E_{40}(10/17)<2$ and put $u_0=598$.
At this endpoint we have $6\cdot10^{15}u_0^2<10^{28}<10^{40}<T_{125}(u_0)$,
$8000u_0<T_{400}(u_0/25)$, and $23400(2000u_0)^3(u_0/25)\cdot10^{12}<T_{150}(u_0)$,
together with the three denominator bounds with logarithms below $116$, $171$, and $107$, respectively.
The preceding observation extends these comparisons with the
corresponding exponentials to $u\geq u_0$.
Since $n^2\leq h^{2.80}$, the leaf-search failure probability satisfies
$2(2n^2+1)e^{-100u}<0.1$, and similarly the remaining union bounds in the construction and the thinning stages hold at $u\geq598$ (with matching failure probability at most $e^{-3.5u^2h^{0.40}}$).

\paragraph{Checking the thinning stages.}
For the five columns of Table~\ref{tab:koenig-five-stages} and
the two rows of Lemma~\ref{root}, we use rational comparisons, bounding exponentials as follows. For $e^{-P}<p$
use $pT_{100}(P)>1$. To bound $w=(1-p)^q$, use
\[
 1/E\leq w\leq1/T_{40}(qp),\qquad
 E=E_{40}\bigl(qp/(1-p)\bigr).
\]
These follow from $-p/(1-p)\leq\log(1-p)\leq-p$.
If these bounds are too coarse use $x=\sum_{i=1}^{20}qp^i/i$ and
$y=x+qp^{21}/(21(1-p))$ instead, giving
$1/E_{40}(y)\leq w\leq1/T_{40}(x)$.
For the geometric tail, put $x=1029\bar p_2$ and
$z=x/(1-\sigma^2\bar p_2)<1$. Direct substitution gives
\[
 \bar p_2T_{120}(c_2)>1,\qquad
 1/E_{40}(z)>\eta_{\mathrm{sg}}+\delta_*,\qquad
 \frac{1-1/T_{40}(x)}{x}>\omega_{\mathrm{sg}}.
\]
These prove the exponential estimates in
\eqref{sg:allocation-rates} and the bound on $e^{-c_2}$.
The remaining comparisons in
\eqref{sg:local-rates}--\eqref{sg:initial-private} are rational.
Also $\log9<2.197225$ and
$\log(729/0.043966)<9.716013$ follow by the positive exponential
series. From stage three onwards the total quota, including
cleanup and ceilings, satisfies
\begin{multline*}
 \frac{\text{total quota from stage three}}{h}\leq (1+10^{-6})\bigl(0.05836(13.795)+0.00624(18.68)\\
 +(0.043966/81)(23.08)+0.0019771\bigr)+1/1400+10^{-6}<0.938 .
\end{multline*}
For Lemmas~\ref{hx:rule} and~\ref{hx:boundary}, Taylor bounds give
$T_{101}(135)>2\cdot10^{24}(135+4)^2$. Thus for $u\geq135$ we have
$10^{-21}h/(101(u+4))>10(u+4)$.
For $\epsilon=21/400$, put $A_0=1/(1-\epsilon)=400/379$.
Integration by parts gives
\[
 r(A_0)=\frac{1-e^{-A_0}}{A_0},\qquad
 R_3(A_0)=\frac{3}{A_0^3}
 \bigl(2-(A_0^2+2A_0+2)e^{-A_0}\bigr).
\]
Bound $e^{-A_0}$ below and above by its Taylor polynomials of degrees
$9$ and $10$, respectively. Substitution gives
\[
 r(A_0)>0.61772>K=0.61609,\qquad
 \frac{K^3R_3(A_0)}{r(A_0)^3}<0.45962<C=0.46119.
\]
With $a=21/379$ and $c_*=1/4-a$,
we obtain $\Phi_0(c_*)>\epsilon+0.00056$.
For the short lists in Corollary~\ref{koenig-five:short-lists},
$7.87/2.000002>3.934$ and $0.139T_{15}(3.934)>7.1$.

\paragraph{Sizes in the main proofs.}
The following endpoint comparisons give the order estimates used
in the two final sections. Write $A=A_h$ and divide sizes by $h$.
With $L$ from Theorem~\ref{hx:main}, and $L',L''$ from
Theorem~\ref{list:main}, use
\[
\begin{array}{rlr}
 L/h&<0.539^2 e^{0.925u}&u=152\\
 L/h&<0.307^2 e^{0.25u}&u=600\\
 A(0.25)L/h&<0.539^2 e^{0.295u}&u=600\\
 L'/h&<0.539^2 e^{0.925u}&u=190\\
 L''/h&<0.307^2 e^{0.25u}&u=801\\
 A(1)L''/h&<0.539^2 e^{0.295u}&u=801 .
\end{array}
\]
For Lemma~\ref{mixed}, dividing $(1+A_p(0.02))(2\max\{|X^+|,B_{\mathrm{hist}}\}+3J_0p+100p)$ by $p^{1.40}$ at $v=599$ leaves polynomials of bounded degree times $e^{-0.40v}$ and $e^{-0.105v}$ (the $p^{1.295}$ term), whose sum stays below $0.1$.

\section{Lean formalisation}\label{sec:lean}

This appendix describes the formalisation of the proof in
Section~\ref{sec:simple} and both main proofs in Lean~4~\cite{refLean4}
using the mathematical library Mathlib~\cite{refMathlib}. The Lean
source and verification records are available at
\url{https://github.com/davidwooddavid/Hadwiger30}.
The project uses version 4.36.0 of both Lean and Mathlib.
The following declarations are in the namespace \texttt{Hadwiger30}.

\begin{center}
\begin{tabular}{@{}lll@{}}
\toprule
Theorem & Lean declaration & Conclusion \\
\midrule
\ref{hx:main} & \texttt{ordinary\_30} & $G$ is $30(h-1)$-colourable \\
\ref{list:main} & \texttt{list\_34} & $G$ is $34(h-1)$-choosable \\
\ref{thm:ordinary-main} & \texttt{chromatic\_bound} & $\chi(G)\leq30\,\had(G)$ \\
\ref{thm:list-main} & \texttt{list\_chromatic\_bound} & $\chi_\ell(G)\leq34\,\had(G)$ \\
\bottomrule
\end{tabular}
\end{center}

The first two declarations assume that $G$ is a simple $K_h$-minor-free graph. In Lean, a model of $K_h$ consists of $h$ pairwise
disjoint nonempty vertex sets, each inducing a connected subgraph, with
an edge between every two sets. Taking $h=\had(G)+1$ gives the last two
declarations.

The definition of choosability in the project uses natural numbers as
colours.
We can number all colours in the union of the lists, using the same number for a colour wherever that colour occurs.
After colouring $G$ we replace
each number by its original colour. The declaration
\texttt{list\_34\_palette} gives this result for an arbitrary set of colours.

The declaration \texttt{list\_221} proves Theorem~\ref{simple:main}
by induction on $t$. For $\log t<598$ it uses Theorem~\ref{pre:kostochka}.
For larger $t$ the same observation about connected subgraphs is
used three times, on the original graph, outside the history and
off the transit paths. Only $X$ is restricted to reserved colours.
The induction hypothesis applies at $p=\lceil0.539t\rceil$.
The audit checks that the proof is independent of both main theorems,
Proposition~\ref{finite800:density}, Proposition~\ref{research:joint-history}
and Lemma~\ref{new:prefix-elimination}.

For the density calculation in Section~\ref{sec:finite-range}, Lean
checks the same $59$ intervals as Appendix~\ref{sec:verification}.
In Section~\ref{sec:affine-routing}, Lean represents a centre of
capacity $d$ by $d$ unit slots. The integral max-flow theorem supplies
a routing in \texttt{flow\_of\_cut\_bound}. In \texttt{exists\_ranked},
cancelling a cycle frees the slots it used. Two incoming units at
the same centre can exchange slots at no cost, so the ordering of
the centres is independent of the slots.

The formal proofs follow Sections~\ref{sec:mixed}, \ref{sec:list34}, and~\ref{sec:colouring-theorem}. For
$\log h>600$ the colouring proof uses Lemma~\ref{root} to
bound the number of colours needed on the exceptional vertices. For
$\log h>801$ the list colouring proof uses the same lemma to
colour those vertices from their reserves. Lean proves
Theorem~\ref{list:main} by strong induction on $h$. It supplies
the hypothesis of Lemma~\ref{mixed} at $p_*=\lceil0.402p\rceil$
using the induction hypothesis in the list colouring proof and
the completed theorem in the ordinary colouring proof.
In Lemma~\ref{research:list-transit-core}, \texttt{mixed\_transit\_core}
clears a prefix before reserving a quarter of the colours for the
paths and a second prefix after minimising at $a$.
The declaration \texttt{mixed\_core\_contradiction} then uses a
separate reservation of three fifths of the colours and applies
\texttt{small\_list\_colourable} to $B_*$.
The prefix argument in Lemma~\ref{weighted-prefix} is formalised as
\texttt{exists\_weighted\_prefix}.

In Subsection~\ref{subsec:pack-history}, \texttt{history\_edges}
uses~\eqref{count} on incidences with paths in the footprint immediately
before each vertex arrives. The ordinary and list proofs share this
estimate for subsets of order greater than $B_{\rm hist}$.
In Section~\ref{sec:colouring-theorem}
the three applications of the repair argument share the declaration
\texttt{repair\_classes}, which uses Hall's theorem in \texttt{match\_pieces}.

In Lemma~\ref{hx:rule}, Lean proposes the last colour in a uniform
random ordering of the list at $v$. An independent uniform variable
$Z_v$ gives this proposal priority $(\ell_v-1+Z_v)/\ell_v$, which is
$1-U_v/\ell_v$ with $U_v=1-Z_v$. Only proposals can block other
proposals. The declaration \texttt{savings\_changes} bounds the effect
of replacing one trial on $A_v+I_v+R_v$. The proof of
\texttt{proposal\_tail} uses this bound to control the successive
conditional expectations up to the first overload. Finally,
\texttt{exists\_good\_savings} applies the local lemma to the events
$A_v+I_v+R_v\leq s_v$.

\paragraph{Checking the proofs.}
Run the following commands in the root directory of the repository.
\begin{verbatim}
lake build
lake env lean scripts/audit.lean
lake env lean --run scripts/replay.lean
\end{verbatim}
The second command checks the theorem statements and their dependence
on axioms. The only axioms used are propositional extensionality, the
axiom of choice and the soundness of quotients. The last command asks
Lean's kernel to check the proofs again, starting with the external
libraries and adding the declarations of the project.
\end{document}